\documentclass[10pt,a4paper]{article}
\usepackage[T1]{fontenc}
\usepackage{lmodern}
\usepackage[left=28mm,right=28mm,top=27mm,bottom=28mm,headheight=14pt]{geometry}
\usepackage{amsmath,amssymb,amsthm,mathtools,mathrsfs,bm}
\usepackage{microtype,xcolor,fancyhdr,booktabs}
\usepackage{iftex}
\ifPDFTeX
  \input{glyphtounicode}
\fi
\usepackage[unicode,hypertexnames=false,pdfdisplaydoctitle=true,bookmarksnumbered=true]{hyperref}
\definecolor{navy}{HTML}{16374D}
\hypersetup{colorlinks=true,linkcolor=navy,citecolor=navy,urlcolor=navy,
 pdftitle={Invariant Lagrangian tori near a Diophantine elliptic fixed point},
 pdfauthor={XY},pdfsubject={Herman's conjecture on invariant tori for real analytic symplectic maps},
 pdfkeywords={elliptic fixed point, KAM theory, symplectic maps, Birkhoff normal form},
 bookmarksopen=false,bookmarksdepth=2}
\newtheorem{theorem}{Theorem}[section]
\newtheorem{proposition}[theorem]{Proposition}
\newtheorem{lemma}[theorem]{Lemma}
\newtheorem{corollary}[theorem]{Corollary}
\theoremstyle{definition}
\theoremstyle{remark}\newtheorem{remark}[theorem]{Remark}
\newcommand{\dd}{\partial}
\DeclareMathOperator{\DC}{DC}
\DeclareMathOperator{\dist}{dist}
\newcommand{\ZZ}{\mathbb Z}
\newcommand{\RR}{\mathbb R}
\newcommand{\CC}{\mathbb C}
\newcommand{\TT}{\mathbb T}
\newcommand{\avg}[1]{\langle #1\rangle}
\newcommand{\ii}{\mathrm i}
\newcommand{\Span}{\operatorname{span}}
\newcommand{\rank}{\operatorname{rank}}
\newcommand{\Id}{\mathrm{Id}}
\newcommand{\wt}{\mathrm{wt}}
\newcommand{\st}{\mathrm{std}}
\newcommand{\eps}{\varepsilon}
\allowdisplaybreaks[2]
\newcommand{\paperauthor}{Xiaopng Yuan}
\newcommand{\paperaffiliation}{Fudan University}
\begin{document}
\thispagestyle{plain}
\begin{center}
{\LARGE\bfseries Invariant Lagrangian tori near a\\[4pt]
Diophantine elliptic fixed point\par}
\medskip{\large\paperauthor\par}
{\small\itshape\paperaffiliation\par}
\end{center}

\begin{abstract}
We give a proof of Herman's conjecture that every neighborhood of a
Diophantine elliptic fixed point of a real analytic symplectic map
contains a positive-measure union of invariant Lagrangian tori.
\end{abstract}
\begingroup\small
\par\endgroup

\medskip
{\small\tableofcontents}
\clearpage
\section{Introduction and main results}\label{sec:intro}

Let $F$ be a real analytic symplectic germ at a fixed point, with
linear part symplectically conjugate to a product of rotations.
In his 1998 ICM lecture, Herman asked whether a Diophantine condition
on the rotation vector alone guarantees a positive-measure union of
invariant Lagrangian tori in every neighborhood of the point
\cite[Conjecture 3.4]{Herman}. The measure in question is spatial
Lebesgue measure. Even a continuous family of invariant tori can
have zero total measure if it lies in a proper submanifold.

A basic difficulty already occurs for integrable Hamiltonians.
The frequency map may have small rank or even be constant. In the
latter case an open set may be foliated by tori with a single
Diophantine frequency. The rank of the frequency map therefore
need not count the parameters needed to fill phase space.
Our construction chooses some of the actual frequencies as
parameters. It uses the rank of the formal Hessian at each stage to
determine how many further frequencies can be varied. The remaining
parameters describe changes of the embedding at fixed frequency.

\subsection{Conventions and statements}
Write $\TT=\RR/(2\pi\ZZ)$, use column gradients, and take
$\sigma=\sum_i dq_i\wedge dp_i$ with $\iota_{X_H}\sigma=dH$.
Thus $X_H=(H_p,-H_q)$. With
$I_i=(q_i^2+p_i^2)/2$ the positive angle is the argument of $q_i-\ii p_i$.
For a vector $v\in\RR^m$ write
\[
 v\in\DC(\gamma,\tau)
 \quad\Longleftrightarrow\quad
 |k\cdot v|\ge\gamma |k|_1^{-\tau}
 \quad(0\ne k\in\ZZ^m),
 \qquad \DC_\tau=\bigcup_{\gamma>0}\DC(\gamma,\tau).
\]
Here $|k|_1=\sum_i|k_i|$. We use Euclidean norms on real and complex
spaces unless another norm is indicated. For maps we measure rotation
numbers in turns in the above angular convention, so the discrete condition is
\[
 \rho\in\DC_{\rm map}(\gamma,\tau)
 \quad\Longleftrightarrow\quad
 \dist(k\cdot\rho,\ZZ)\ge\gamma |k|_1^{-\tau}
 \quad(0\ne k\in\ZZ^d).                                      \tag{1}
\]
In both definitions $\gamma,\tau>0$. We use Lebesgue measure on
Euclidean domains and normalized Haar measure for angle averages.
Volume integrals in angular coordinates use unnormalized Lebesgue
measure, so $\TT^d$ has volume $(2\pi)^d$.

\begin{theorem}[Elliptic fixed point of a map]\label{thm:map}
Let $d\ge1$ and let $F$ be a germ of a real analytic symplectic
diffeomorphism of $\RR^{2d}$ fixing $0$. Suppose $DF(0)$ is conjugate
by a real linear symplectic map to rotations through $2\pi\rho_i$
with $\rho$ satisfying (1). In every open neighborhood of $0$ there
is a compact set of positive $2d$-dimensional measure which is a
union of real analytic invariant Lagrangian $d$-tori. On each torus
$F$ is analytically conjugate to a Diophantine translation.
\end{theorem}

We reduce Theorem~\ref{thm:map} to a statement for periodic Hamiltonians.
Write $\varphi=\nu t\bmod 2\pi$ with $\nu>0$ and $T=2\pi/\nu$.
An additive function of $\varphi$ can be subtracted from the Hamiltonian.
For $\mathbb F=\RR$ or $\CC$ and $r,s>0$ write
\[
 B_r^{\mathbb F}=\{z\in\mathbb F^{2d}:|z|<r\},\qquad
 \TT_s^k=\{\theta\in(\CC/2\pi\ZZ)^k:|\Im\theta|_\infty<s\}.
\]
We set $\TT_s=\TT_s^1$ and use $\|\cdot\|_s$ for the supremum
norm on an angle strip of width $s$. The phase point
$z=(q,p)\in\RR^d\times\RR^d$ has independent complex coordinates
on complexification. In particular $I_i(z)=(q_i^2+p_i^2)/2$
extends as a holomorphic quadratic polynomial.

\begin{theorem}[Prescribed period]\label{thm:periodic}
Fix $d\ge1$, $\nu,r_H,s_H,\gamma_0,\tau_0>0$ and $M_H\ge0$.
Let $\alpha\in\RR^d$ satisfy
\[
 |k\cdot\alpha+j\nu|\ge\gamma_0(|k|_1+|j|)^{-\tau_0}
 \qquad ((k,j)\in\ZZ^d\times\ZZ,\ (k,j)\ne0).
\]
Let $H:B_{r_H}^{\RR}\times\TT\to\RR$ have a jointly holomorphic
extension to $B_{r_H}^{\CC}\times\TT_{s_H}$ of the form
\[
 H(z,\varphi)=\alpha\cdot I(z)+R(z,\varphi),\qquad
 |R(z,\varphi)|\le M_H|z|^3
 \quad ((z,\varphi)\in B_{r_H}^{\CC}\times\TT_{s_H}).             \tag{2}
\]
For every $0<r<r_H$ there exist a compact set
$\mathcal P\subset\RR^d$ with $|\mathcal P|_d>0$, constants
$0<s_r<s_H$ and $\gamma_r,\tau_r,j_r>0$, and a continuous family
of vectors $u_a\in\RR^d$ and maps
$K_a:\TT^d\times\TT\to B_r^{\RR}$, $a\in\mathcal P$, with the
following properties.

\begin{enumerate}
\item Each $K_a$ extends holomorphically to $\TT_{s_r}^{d+1}$,
with $\sup_{a\in\mathcal P}\|K_a\|_{s_r}<r$. The dependence on
$a$ is continuous in this norm. For every $a\in\mathcal P$,
$(u_a,\nu)\in\DC(\gamma_r,\tau_r)$ and
\[
 (\nu\partial_\varphi+u_a\cdot\partial_\vartheta)K_a
      = X_{H(\cdot,\varphi)}(K_a).                               \tag{3}
\]
\item For each $\varphi\in\TT$ the maps $K_a(\cdot,\varphi)$ are
Lagrangian embeddings with pairwise disjoint images. Their union
$\Lambda_\varphi=\{K_a(\vartheta,\varphi):
             (a,\vartheta)\in\mathcal P\times\TT^d\}$ satisfies
\[
 |\Lambda_\varphi|_{2d}=|\Lambda_0|_{2d}
       \ge (2\pi)^d j_r|\mathcal P|_d>0 .
\]
\end{enumerate}
The constants are common to the selected family at radius $r$.
They may depend on the Hamiltonian and on the family.
\end{theorem}

\paragraph{The analytic domain and the size of the perturbation.}
The domain formulation applies to a real analytic germ along
$\{0\}\times\TT$ with the prescribed quadratic part and a remainder
vanishing to third order in $z$. Compactness of the time circle
gives a product of a complex ball and a strip on which the local
extensions agree. On a smaller product the third spatial derivative
of $R$ is bounded. The coefficients through order two vanish also
for complex $\varphi$ by analyticity. Taylor's formula on the
segment from $0$ to $z$ therefore gives (2), for example with
$M_H=\sup\|D_z^3R\|/6$ on that smaller product. Conversely (2)
implies the stated vanishing of the lower Taylor coefficients.

No small upper bound on $M_H$ is required. For $0<r<r_H$,
\[
 \sup_{(\zeta,\varphi)\in B_1^{\CC}\times\TT_{s_H}}
 \big|r^{-2}H(r\zeta,\varphi)-\alpha\cdot I(\zeta)\big|\le M_H r.
\]
The factor $r^{-2}$ compensates for the pullback $r^2\sigma$ of
the symplectic form, so the time frequency remains $\nu$.
The construction can use smaller scales inside the target ball.

Given an open neighborhood $U$ of the origin, choose
$\overline{B_r^{\RR}}\subset U$ with $r<r_H$. For an initial phase
$\varphi_0$ the motion is
$K_a(\vartheta+u_a t,\varphi_0+\nu t)$. Each spatial slice is
therefore invariant under the corresponding return map. The
constant $j_r$ will be obtained from the parameter and angle
Jacobian in Section~\ref{sec:volume}. Neither $j_r$ nor
$|\mathcal P|_d$ is asserted to have a uniform lower bound as
$r\downarrow0$. In particular, the theorem makes no density
assertion at the origin.

\begin{corollary}[Autonomous systems and auxiliary clocks]\label{cor:clock}
Let $\alpha\in\DC(\gamma,\tau)$ and fix $\tau'>\max(d,\tau)$.
For almost every $\nu\in[1,2]$ there exists $\gamma_0(\nu)>0$
such that $(\alpha,\nu)\in\DC(\gamma_0(\nu),\tau')$.
The exceptional set can be chosen independently of $R$ and $U$.
For an autonomous $H$ as in (2) the construction yields a positive-measure
union of invariant Lagrangian tori of its flow in every neighborhood
of $0$, with Diophantine translation dynamics.
\end{corollary}

\begin{proof}
Take $0<\epsilon<\min(1,\gamma)$.
For $(k,j)\ne0$ consider
$|k\cdot\alpha+j\nu|<\epsilon(|k|_1+|j|)^{-\tau'}$.
There are no such $\nu$ when $k=0$ or $j=0$.
For $|k|_1=N\ge1$, an interval intersecting $[1,2]$ has
$1\le |j|\le C N$ and length at most $2\epsilon N^{-\tau'}/|j|$.
The sum of the lengths is at most
$C'\epsilon\sum_{N\ge1}N^{d-1-\tau'}\log(2N)$, which tends to zero
with $\epsilon$. Taking the intersection of the exceptional sets
for a sequence $\epsilon\downarrow0$ proves the first assertion.

Fix one admissible $\nu$ and apply Theorem~\ref{thm:periodic} to
the autonomous Hamiltonian. Put $T=2\pi/\nu$ and
$K_a^0=K_a(\cdot,0)$. By (3) the time-$T$ map on the image of
$K_a^0$ is conjugate to the translation
$R_a(\vartheta)=\vartheta+Tu_a$. Every orbit of $R_a$ is dense.
Indeed, $n\cdot Tu_a=2\pi j$ with $0\ne n\in\ZZ^d$ would give
the forbidden joint relation $(n,-j)\cdot(u_a,\nu)=0$.

Conservation of $H$ makes $H\circ K_a^0$ invariant under $R_a$,
hence constant. Thus $dH$ annihilates the tangent space of the
torus. Its symplectic orthogonal is the tangent space itself by
the Lagrangian property, so $X_H$ is tangent to the torus. The
restricted flow is complete by compactness. In the angles of
$K_a^0$ its vector field $Y_a$ commutes with its time-$T$ map.
Consequently
\[
 Y_a(R_a\vartheta)=DR_a(\vartheta)Y_a(\vartheta)=Y_a(\vartheta).
\]
Density gives $Y_a\equiv v_a$. Comparing the two expressions for
the time-$T$ translation yields $v_a=u_a+\nu k_a$ for some
$k_a\in\ZZ^d$. For $0\ne n\in\ZZ^d$ the joint estimate gives
\[
 \begin{aligned}
 |n\cdot v_a|
   &=|(n,n\cdot k_a)\cdot(u_a,\nu)|\\
   &\ge\gamma_r\bigl(|n|_1+|n\cdot k_a|\bigr)^{-\tau_r}
    \ge\frac{\gamma_r}{(1+|k_a|_\infty)^{\tau_r}}|n|_1^{-\tau_r}.
 \end{aligned}
\]
The same time-zero tori therefore carry Diophantine flows, and
their union still has volume $|\Lambda_0|_{2d}>0$. This proof
works for every family in the theorem. Section~\ref{sec:termination}
also gives a direct choice of charts for which $k_a=0$.
\end{proof}

\paragraph{An example with two kinds of parameters.}\label{sec:example}
Consider the integrable three-oscillator example
\[
 H=\alpha\cdot I+\tfrac12(I_1+I_2)^2,\qquad
                 (\alpha,\nu)\in\DC(\gamma_0,\tau_0).
\]
The formal Hessian has rank one. For $I_1=x>0$, $I_2=I_3=0$,
the first oscillator has actual frequency $b=\alpha_1+x$.
The remaining frequencies are $\alpha_2+x,\alpha_3$.
On the plane $I_1+I_2=x$, all three frequencies stay fixed.
Thus the three independent action parameters can be taken to be
$b$, $I_2$ and $I_3$, with $0<I_2<x$ and $I_3>0$ small.
The action Jacobian has absolute determinant one. This elementary
example also illustrates two issues with extending the calculation
to a nonintegrable system. One needs a positive-measure set of $b$
with a joint arithmetic bound, and one needs a genuine family of
tori along the directions that preserve frequency. A formal action
plane alone cannot supply the second conclusion.

\subsection{Relation to earlier results}

For an autonomous Hamiltonian near an elliptic equilibrium, Eliasson,
Fayad and Krikorian \cite{EFK} proved positive-measure accumulation
by real tori under R\"ussmann's transversality condition on the
Birkhoff normal form. In the degenerate case they obtained a complex
analytic variety foliated by invariant complex tori of the original
frequency. A real measure estimate in this case requires additional
information on the real locus and on the variation of the tori.
Their work on a pre-existing torus \cite{EFKtorus} also shows how
degeneracy can lead to families with a common frequency. See
\cite{GvSiso} for a related construction of isochronous tori.

Fayad and Krikorian \cite[Conjecture 4.2]{FK} discuss both an elliptic
equilibrium and a Diophantine Lagrangian torus for Hamiltonian flows.
Si \cite{Si} gives a real analytic example in twelve degrees of freedom
in which the union of local KAM tori near such a torus has measure zero.
The arithmetic issue is that an identity between Taylor series of
smooth frequencies need not hold between the frequencies themselves.
The withdrawal notices for \cite{GvS1,GvS2} identify a gap concerning
nondegeneracy. We use a comparison of actual frequency values on
overlapping sets. The comparison relies on holomorphic continuation
along lines in finitely many directions.

The fixed point supplies the transverse oscillators used in both
constructions. For a Cartesian monomial $X^bY^f$ in oscillator variables
$X=(q-\ii p)/\sqrt2$, $Y=(q+\ii p)/\sqrt2$, the angular index is
$b-f$ and the degree is at least $|b-f|_1$. When an oscillator becomes
a new angle, the square root of its action is available as a small
holomorphic parameter. This fact provides the common analytic
domains of Section~5. It is also used when the last oscillators are
excited in Section~8. A full-dimensional torus supplied at the outset
has no such oscillators. Moreover a general existing torus need not
have an invertible tangential twist or belong to a family parameterized
by its actual frequencies. Section~7 proves these properties for the
intermediate tori constructed here.

\subsection{The two uses of a counterterm}
\label{sec:strategy}

Small changes of frequency can have large arithmetic consequences.
For instance, if a scalar divisor on $[-1,1]$ is $t^M$, then the set
where its modulus is less than $\delta$ has length $2\delta^{1/M}$
for $0<\delta<1$. For any fixed $\delta$ this approaches the length
of the whole interval as $M$ increases. Smallness of the change in a
frequency map gives little information about the order of contact
of its image with a resonance. We therefore separate the construction
of the map from the arithmetic study of its values.

In both applications of Theorem~\ref{thm:counter} we fix the external
spatial frequency $u$ throughout a Newton iteration. Write $x$
for the parameters of the Hamiltonian
and $A$ for the actions in its initial coordinates. The equation,
at an admissible $u$, has the form
\[
 \big[H_x+(u-G(x,u))\cdot A\big]\circ\Phi_{x,u}
     = e_{x,u}+\nu E+u\cdot A+\text{terms of higher weight}.
\]
The coefficient $u-G(x,u)$ measures the correction needed to impose
the frequency $u$. Theorem~\ref{thm:counter} constructs $G$ and
$\Phi$ on an open frequency box. They are holomorphic in the
amplitude at fixed $u$ and have controlled real derivatives in
$u$. The displayed identity holds on the subset specified by the
small-divisor inequalities. These two domains serve different
purposes. We need the open box to solve an implicit equation
before we know which frequencies are admissible. We need the
identity on the admissible set to obtain an invariant torus.

\paragraph{Increasing the dimension.}
An intermediate torus has $h$ spatial angles and $d-h$ transverse
oscillators. Let $l$ be the rank of the Hessian of its formal normal
form over the fraction field. If $l>h$, we excite $l-h$ oscillators
on a coordinate face selected in Section~\ref{sec:face}. We solve
$u=G(x,u)$ for each $x$ by contraction. The solution can drift with
$x$, and gives a torus wherever the required small-divisor bounds
hold. For this step only normal indices of length at most two occur.

To use the new torus as a reference for a further increase, we need
bounds for all indices. In Section~\ref{sec:arithmetic} the bounds
for short indices give holomorphic extensions along selected complex
lines. Theorem~\ref{thm:comparison} in Appendix~\ref{sec:comparison}
uses these extensions to compare every integer linear form with
its value at the preceding reference frequency. Each coordinate
comparison costs a fixed power of the index. The overlaps identify
the real spans of the frequency images without further loss.
Proposition~\ref{prop:slice} gives a lower bound for the measure of
the resulting set of physical parameters. Only the exponent is fixed
across the boxes. The Diophantine constant can be chosen after
selecting a box, since any further Newton iteration will have a fresh
amplitude parameter. Section~\ref{sec:exactdrift} records a consequence
for polynomial frequency drift.

Section~\ref{sec:twist} recovers the new tangential
twist from the variation of the actual frequencies. This application of
the counterterm theorem may recur several times. To stop the
induction we maximize the dimension over all attainable families. Even a single member of higher rank
would generate a family of larger dimension. Thus the rank at
termination is known at every retained parameter.

\paragraph{Keeping the frequency fixed.}
When $l=h<d$, we fix a member of the terminal family, with
joint frequency $(u_b,\nu)$. The remaining $d-h$ parameters should
move the torus while preserving that frequency. Section~\ref{sec:terminal}
first locates a plane with this property in the formal normal form.
We then evaluate the counterterm at $u_b$ for every value of the
new amplitude $\xi$. A comparison of action periods rules out a first
nonzero Taylor coefficient of the counterterm. Here we use holomorphy
in $\xi$ at fixed $u_b$. When $h=d$, the family already has the
required dimension and this last construction is unnecessary.
Section~\ref{sec:volume} computes the spatial Jacobian in both cases
from the periods of the Liouville form. This calculation detects
all $d$ transverse directions even when the rank of the frequency
map is smaller than $d$.

\section{Analytic suspension and the return map}\label{sec:suspension}

\begin{lemma}[Prescribed period]\label{lem:suspension}
Let $\mathbb J=\left(\begin{smallmatrix}0&\Id_d\\-\Id_d&0\end{smallmatrix}\right)$.
If a real analytic symplectic germ $F(z)=\Lambda z+O(|z|^2)$ satisfies
$\Lambda=\exp(\mathbb J A)$ with $A$ real symmetric, then for any
$T>0$ it is the time-$T$ map, from initial time zero, of a jointly real
analytic $T$-periodic Hamiltonian
\[
                  H_T(z,t)=\tfrac1{2T}z^tAz+O(|z|^3).
\]
\end{lemma}

\begin{proof}
Apply Kuksin and P\"oschel \cite[Theorem 2]{KP} with the given
logarithm to obtain $H_1(z,s)=z^tAz/2+O(|z|^3)$ with period one and
$\Phi_{H_1}^{1,0}=F$. A change of convention for the sign of the
symplectic matrix is accompanied by a change of sign of the
Hamiltonian and of $A$. Set $H_T(z,t)=T^{-1}H_1(z,t/T)$. Direct
differentiation and uniqueness of the initial value problem give
\[
 \Phi_{H_T}^{t,0}=\Phi_{H_1}^{t/T,0},\qquad
                    \Phi_{H_T}^{T,0}=F .                       \tag{4}
\]
The origin is fixed throughout the period. Shrinking the initial
neighborhood makes the flow defined on the whole interval $[0,T]$.
In particular, if $\Lambda=\exp(T\mathbb J B)$, take $A=TB$.
\end{proof}

\begin{proof}[Proof of Theorem~\ref{thm:map} assuming Theorem~\ref{thm:periodic}]
In linear symplectic coordinates lift the rotation numbers to real
numbers and take $A=2\pi\operatorname{diag}(\rho,\rho)$, where each
copy of $\rho$ supplies $d$ consecutive diagonal entries. Choose
$\nu>0$ and $T=2\pi/\nu$. The phase form of the suspension is
\[
 H(z,\varphi)=T^{-1}H_1(z,\varphi/(2\pi))
               =\nu\rho\cdot I(z)+O(|z|^3).
\]
If the period-one Hamiltonian has spatial radius $r_H$, time
strip $|\Im t|<s_1$ and cubic bound $M_1|z|^3$ on a product as
above, the substitution gives $s_H=2\pi s_1$ and $M_H=M_1/T$ in
(2), with the same spatial radius. For $k\ne0$,
$|\nu(k\cdot\rho+j)|\ge\nu\gamma |k|_1^{-\tau}$ for every integer
$j$. For $k=0$ and $j\ne0$, the divisor has modulus $\nu|j|$.
Thus one can take $\gamma_0=\nu\min(1,\gamma)$ and $\tau_0=\tau$.
This verifies the hypotheses of Theorem~\ref{thm:periodic} for
every prescribed $\nu>0$. A result for almost every $\nu$ at
fixed $\alpha$ would not suffice when $\alpha=\nu\rho$.

Conversely, given $(u,\nu)\in\DC(\gamma',\tau')$, choose a nearest
integer $j$ to $-k\cdot u/\nu$. For $k\ne0$ one has $|j|\le C|k|_1$,
so
\[
 \dist(k\cdot u/\nu,\ZZ)
 \ge\frac{\gamma'}{\nu(1+C)^{\tau'}}|k|_1^{-\tau'}.              \tag{5}
\]
For a bounded family of $u$ the same $C$ works throughout.
Choose a ball in the prescribed neighborhood, small enough for the
suspension and (4). Apply Theorem~\ref{thm:periodic} there. For
$\kappa_a(\vartheta)=K_a(\vartheta,0)$, equations (3) and (4) give
\[
 F\circ\kappa_a(\vartheta)=\kappa_a(\vartheta+Tu_a).
\]
By (5) this translation has Diophantine rotation vector $u_a/\nu$.
The union at phase zero is the continuous image of
$\mathcal P\times\TT^d$, hence compact, and has positive measure by
Theorem~\ref{thm:periodic}. The inverse linear symplectic conjugacy
preserves both volume and the Lagrangian property. As the construction
fixes the time angle, every parameterized torus returns to its own
phase-zero section.
\end{proof}

\section{Reference charts and the increase of dimension}\label{sec:charts}

We now turn to Theorem~\ref{thm:periodic}. Fix $H,\nu$ and a target
radius $0<r<r_H$. Throughout the construction let $U$ be an open
neighborhood of the origin contained in $B_r^{\RR}$. We may take
$U=B_r^{\RR}$ itself. All centers and, ultimately, all the real
tori will lie in $U$.
Adjoin a momentum $E$ conjugate to the time angle $\varphi$ and put
\[
   \mathscr H=\nu E+H(z,\varphi),\qquad
   \widehat\sigma=d\varphi\wedge dE+\sigma .
\]
We allow $E$ to range over the whole real line. All the changes of
variables below act affinely on this coordinate.

For $0\le h\le d$ use spatial coordinates
\[
   (\theta,J,Z)\in\TT^h\times\RR^h\times\RR^{2(d-h)},\qquad
   Z=(q,p),\qquad A=(J,I_Z),\qquad I_{Z,i}=(q_i^2+p_i^2)/2 .
\]
Write $\sigma_{\st}=d\theta\wedge dJ+dq\wedge dp$, with summation over
the respective pairs, and $\widehat\sigma_0=d\varphi\wedge dE+\sigma_{\st}$.
An $h$-dimensional chart is a real analytic conformally symplectic
embedding on a neighborhood
of $J=Z=0$ of the form
\[
 \begin{aligned}
   \widehat\Psi(\varphi,E,\theta,J,Z)
     &=\bigl(\varphi,cE+g_\varphi(\theta,J,Z),
                         \psi_\varphi(\theta,J,Z)\bigr),\\
   \widehat\Psi^*\widehat\sigma&=c\,\widehat\sigma_0,\qquad c>0 .
 \end{aligned}                                                   \tag{6}
\]
Here $c$ is constant on phase space. At a fixed $\varphi$ the spatial
map $\psi_\varphi$ is itself an embedding. Indeed, a coincidence of
two spatial images could be lifted to a coincidence in the extended
space by choosing the two values of $E$ appropriately. We require the
center
\[
  K=\{\psi_\varphi(\theta,0,0):(\theta,\varphi)\in\TT^h\times\TT\}
\]
to lie in $U$. The integer $h$ counts only spatial angles.

On the spatial variables $(\theta,J,Z)$ define the one-form
$\rho_\varphi(V)=\sigma(\dd_\varphi\psi_\varphi,D_{\rm sp}\psi_\varphi V)$.
Evaluating the pullback in (6) on pairs of spatial vectors and then
on $(\dd_\varphi,V)$ gives the two identities
\[
 \psi_\varphi^*\sigma=c\,\sigma_{\st},\qquad
 d_{\rm sp}g_\varphi=-\rho_\varphi .
\]
The first yields the spatial volume factor $c^d$. The second cancels
the mixed term $d\varphi\wedge\rho_\varphi$. It is a genuine restriction
on a time-dependent family of spatial maps. For example, in one
angle--action pair the translation $I=a(\varphi)+cJ$ with unchanged
angle would require $d_{\rm sp}g_\varphi=a'(\varphi)d\theta$. Its
period is nonzero whenever $a'(\varphi)\ne0$. In our construction the
energy component is specified at each step. Under composition the
factors multiply, and an outer chart with data $(c_1,g_1)$ and an
inner chart with data $(c_2,g_2)$ give the energy translation
$c_1g_2+g_1\circ\psi_2$ at fixed $\varphi$.

The Hamiltonian in the new chart is
\[
   \mathscr H_{\widehat\Psi}
     =c^{-1}\mathscr H\circ\widehat\Psi
     =\nu E+c^{-1}\bigl(H(\psi_\varphi,\varphi)+\nu g_\varphi\bigr).
\]
Indeed, contraction with the pulled-back form gives
\[
   \iota_{(D\widehat\Psi)^{-1}(X_{\mathscr H}\circ\widehat\Psi)}
                   \widehat\sigma_0
     =c^{-1}\widehat\Psi^*d\mathscr H
     =d\mathscr H_{\widehat\Psi}.
\]
In particular the physical time is unchanged. Taking the spatial
component of the conjugacy gives
\[
   D_{\rm sp}\psi_\varphi\,X^{\rm sp}_{\mathscr H_{\widehat\Psi}}
       +\nu\dd_\varphi\psi_\varphi
       =X_{H(\cdot,\varphi)}\circ\psi_\varphi .
\]
The term $\nu g_\varphi/c$ in the Hamiltonian accounts for the motion
of the chart with the time angle.

Give $J$ weight two, $Z$ weight one and all angles weight zero.
After separating $\nu E$, all terms are independent of $E$.
We write $O_{\wt}(r)$ for a function whose Taylor expansion in $(J,Z)$
has no monomial of weight less than $r$. We shall work with charts
satisfying
\[
 \begin{aligned}
   \mathscr H_{\widehat\Psi}
       &=e+\nu E+\alpha_T\cdot J+\alpha_N\cdot I_Z+O_{\wt}(3),\\
   (\alpha_T,\nu,\alpha_N)&\in\DC(\gamma_0,\tau_0).
 \end{aligned}                                                   \tag{7}
\]
Here $e$ is constant. At $J=Z=0$ Hamilton's equations reduce to
$\dot\theta=\alpha_T$ and $\dot\varphi=\nu$, with $J,Z,E$ constant.
The identity chart with $h=0$ satisfies (7) by (2). In a new chart we
may choose new spatial frequencies $\alpha=(\alpha_T,\alpha_N)$ and
new Diophantine constants. Throughout the proof $\nu$ stays fixed.

\subsection{Finite normalization and formal rank}\label{sec:finite-formal}

Fix a chart satisfying (7). We shall use its Birkhoff normal form in
two ways. To decide how many oscillators to excite, we need algebraic
information at all orders. To construct new tori, we need an analytic
change of coordinates through a suitably chosen finite order. We
first describe a single normalization procedure that serves both
purposes.

\paragraph{The homological equation at a given weight.}

Introduce $X=(q-\ii p)/\sqrt 2$ and $Y=(q+\ii p)/\sqrt 2$, so that
$I_{Z,i}=X_iY_i$. Denote the linear integrable part by
$H_{\rm lin}=\nu E+\alpha_T\cdot J+\alpha_N\cdot I_Z$.
With the convention $\{F,H\}=dF(X_H)$ the operator
$F\mapsto\{F,H_{\rm lin}\}$ acts on
\[
   e^{\ii(k\cdot\theta+j\varphi)}J^aX^bY^f
   \quad\hbox{by the multiplier}\quad
   \ii\bigl(k\cdot\alpha_T+j\nu+(b-f)\cdot\alpha_N\bigr).
\]
By (7) its kernel consists of the modes with $k=0$, $j=0$ and $b=f$.
These are monomials in the actions $A$. Let $\Pi$ denote the projection
onto those modes.

Starting at weight $r=3$, let $H_r$ be the current term of weight $r$.
Choose the periodic generator $F_r$ of that weight by solving
\[
      \{F_r,H_{\rm lin}\}=H_r-\Pi H_r,\qquad \Pi F_r=0 .
\]
For each fixed weight only finitely many spatial monomials occur.
For one of these monomials let $M_r$ bound its analytic coefficient
on an angle strip of width $\sigma$. Put $n=|k|_1+|j|$. Since
$|b-f|_1\le r$, division by the nonzero multipliers bounds the
corresponding coefficient of $F_r$ on the strip of width $\sigma-\delta$
by
\[
  C_h\gamma_0^{-1} M_r
  \sum_{n\ge0}(1+n)^h(n+r)^{\tau_0} e^{-n\delta}
  \qquad(0<\delta<\sigma).
\]
This is finite for every $\delta>0$. Complex conjugation interchanges
$(k,j,b,f)$ and $(-k,-j,f,b)$, so $F_r$ is real on the real slice.
Pullback by the time-one flow of $F_r$ adds
$\{H_{\rm lin},F_r\}$ at weight $r$, with the opposite sign to the
left side of the homological equation. The bracket of two $E$-independent
homogeneous functions of weights $i,j$ has weight $i+j-2$, whereas
bracketing with $\nu E$ differentiates only in $\varphi$. Hence this
step leaves every lower weight unchanged and replaces $H_r$ by
$\Pi H_r$.
Starting from $H_{\rm lin}$, the second bracket already has weight
$2r-2>r$. Each further bracket increases weight by $r-2$. These
statements also follow from a finite Taylor expansion along the flow
with integral remainder.

Each $F_r$ is independent of $E$. Its flow fixes $\varphi$, translates
$E$ and, on each time section, is exact symplectic. In fact for
$\lambda=J\cdot d\theta+p\cdot dq$ we have $d\lambda=-\sigma_{\st}$,
and the spatial flow $\phi^t$ satisfies
\[
    \frac{d}{dt}(\phi^t)^*\lambda
       =d_{\rm sp}\bigl[(\lambda(X^{\rm sp}_{F_r})-F_r)\circ\phi^t\bigr].
\]
The flow fixes the center pointwise. To see also that every finite
normalization is analytic on an actual neighborhood, take
$|J|\le r_0^2$, $|Z|\le r_0$ and leave a fixed margin in the angle
strip. The speeds of $\theta,J,Z,E$ under $F_r$ are respectively
\[
     O(r_0^{r-2}),\qquad O(r_0^r),\qquad
     O(r_0^{r-1}),\qquad O(r_0^r).
\]
For $r\ge3$ an orbit starting with the radii reduced by half stays in
the outer domain up to time one when $r_0$ is small enough. Applying
this argument a finite number of times gives a common domain for any
prescribed finite list of steps. The domain may shrink with the list.

\paragraph{Finite analytic normalizations.}
Fix an integer $q\ge2$ and stop the procedure at weight $2q$.
Writing $\phi_{F_r}^1$ for the time-one map in the extended space,
put
\[
 \widehat\Lambda^{[2q]}
   =\phi_{F_3}^1\circ\phi_{F_4}^1\circ\cdots\circ\phi_{F_{2q}}^1 .
\]
The order of composition reflects the successive pullbacks. Every
resonant monomial $J^a I_Z^b$ has weight $2(|a|_1+|b|_1)$.
Consequently the projection at an odd weight vanishes, and at
weight $2j$ it gives a homogeneous polynomial $N_j(A)$ of action
degree $j$. With $\alpha=(\alpha_T,\alpha_N)$, we obtain on a
neighborhood $\mathcal V_q$ of the center the analytic identity
\[
 \begin{aligned}
 \mathscr H_{\widehat\Psi}\circ\widehat\Lambda^{[2q]}
     &=e+\nu E+N^q(A)+R_q(\theta,\varphi,J,Z),\\
 N^q(A)&=\alpha\cdot A+\sum_{j=2}^{q}N_j(A),\qquad
 R_q=O_{\wt}(2q+1).
 \end{aligned}
\]
Here the superscript in $N^q$ denotes truncation in the actions.
For each finite $q$ the map is an analytic symplectic embedding and
the remainder is analytic on $\mathcal V_q$. Both the size of this
neighborhood and the bounds on the remainder may depend on $q$.

\paragraph{The formal normal form.}
Consider two stopping orders $2q'$ and $2q$ with $q'>q$.
The homological equations up to weight $2q$ are identical, since
the condition $\Pi F_r=0$ fixes each generator uniquely. Subsequent
steps leave those weights unchanged. Thus, writing
$\mathfrak m=(A_1,\ldots,A_d)$ for the ideal of series with zero
constant term in $\RR[[A]]$, we have
\[
              N^{q'}-N^q\in\mathfrak m^{q+1}.
\]
Thus we may read off $N_j$ from any finite normalization through
weight at least $2j$ in this fixed reference chart, provided we
use the same projection and impose $\Pi F_r=0$ at every step.
The compatibility concerns different stopping orders for this
prescription. It gives a unique formal series
\[
 N(A)=\alpha\cdot A+\sum_{j\ge2}N_j(A)\in\RR[[A]],
 \qquad N-N^q\in\mathfrak m^{q+1}\quad(q\ge2).
\]
This coefficientwise construction is the meaning of normalization
to all orders here. We neither take a limit of the analytic maps
$\widehat\Lambda^{[2q]}$ on a common neighborhood nor assume that
$N$ converges at any nonzero action. In particular, no estimate
uniform in $q$ is required.

After omission of the constant, the full formal normal form is
$\nu E+N(A)$. Its spatial part is $N$. The associated formal
frequency map and its derivative are, respectively,
\[
 N_A=\nabla_A N=\alpha+\sum_{j\ge2}\nabla_A N_j,
 \qquad N_{AA}=D_A^2N=\sum_{j\ge2}D_A^2N_j.
\]
These derivatives are taken term by term. The time frequency $\nu$
is fixed, and the energy variable $E$ does not enter the spatial
Hessian.

\paragraph{The tangential block.}
We call a chart satisfying (7) a \emph{reference chart} if the
$h$-by-$h$ block $N_{JJ}(0)$ is invertible, with the empty block
invertible by convention. Only $N_2$ contributes to this matrix.
Hence normalization through weight four already decides whether
a given chart is a reference chart.

It matters that the tangential Hessian is taken \emph{after}
normalization. A weight-three term $J_iZ_j$ in the generator can
give a nontrivial differential of the flow at the center. Write
$H_3,H_4$ for the two terms before either flow. Since $\Pi H_3=0$,
the weight-four term after the first flow is
\[
 H_4+\{H_3,F_3\}+\tfrac12\{\{H_{\rm lin},F_3\},F_3\}
       = H_4+\tfrac12\{H_3,F_3\}.
\]
The weight-four flow preserves its resonant projection. In particular
\[
 N_{JJ}(0)=\dd_J^2\Pi\bigl(H_4+\tfrac12\{H_3,F_3\}\bigr).
\]
For example, take one spatial angle and one oscillator, $\nu=1$,
and put $Q=q\cos\varphi+p\sin\varphi$,
$P=p\cos\varphi-q\sin\varphi$. For
$H_{\rm lin}=E+\omega J+\Omega I_Z$ satisfying (7), let
$H_3=JQ$ and $H_4=\lambda J^2/2$. Then
$\{P,H_{\rm lin}\}=-(1+\Omega)Q$, so $F_3=-JP/(1+\Omega)$ and
\[
                   N_{JJ}(0)=\lambda-(1+\Omega)^{-1}.
\]
The term $1$ in the denominator comes from the time derivative.
The correction can create or cancel the twist.

\paragraph{Formal rank and finite information.}
For a reference chart define
\[
       l=\rank_{\operatorname{Frac}(\RR[[A]])}N_{AA},
                       \qquad h\le l\le d .                     \tag{8}
\]
The lower bound follows because $\det N_{JJ}$ has nonzero constant
term and hence is a unit in $\RR[[A]]$. Equivalently, $l$ is the
largest size of a minor of $N_{AA}$ that is nonzero as a formal
series, with the empty minor equal to one. This defines an integer
for the fixed chart before any truncation order is chosen.

For example, consider two actions and
\[
 N(A_1,A_2)=\alpha\cdot A+\tfrac12 A_1^2+A_2^M,\qquad M\ge3.
\]
The numerical rank of $N_{AA}(0)$ is one, whereas
$\det N_{AA}=M(M-1)A_2^{M-2}$ gives $l=2$. If $M=1000$, even
normalization through action degree $999$ gives the same polynomial
as for the system with $A_2^{1000}$ omitted, whose formal rank is
one. Since $M$ can be arbitrarily large, no prescribed finite order
distinguishes these two ranks in general.

There is nevertheless a precise sense in which a nonzero minor
can be detected at finite order. For equally sized row and column
sets $P,Q$, write
$\Delta_{P,Q}(N)=\det (N_{AA})_{P,Q}$. Differentiating the truncation
identity twice gives
\[
 N_{AA}-(N^q)_{AA}\in
      \mathfrak m^{q-1}\operatorname{Mat}_{d\times d}(\RR[[A]]) .
\]
By multilinearity, every term in the difference of corresponding
determinants contains at least one column of this error matrix.
The remaining entries have nonnegative order. It follows that
\[
       \Delta_{P,Q}(N)-\Delta_{P,Q}(N^q)\in\mathfrak m^{q-1}.
\]
Thus the coefficients through total degree $n$ of \emph{every}
Hessian minor are determined by $N^{n+2}$. In particular, a
nonzero coefficient of degree $n$ in an $(h+1)$-rowed minor proves
$l>h$ and is already visible at weight $2(n+2)$. Conversely, the
absence of such coefficients up to any given degree alone cannot
prove $l=h$ when $h<d$. That equality requires all the
$(h+1)$-rowed minors to vanish as formal series. Even a nonzero
term in a minor of $(N^q)_{AA}$ may disappear at a later stage
if its degree exceeds $q-2$. For instance, the formal Hessian of
$x^2/(2(1-y))$ has rank one, whereas its cubic truncation
$x^2(1+y)/2$ has Hessian determinant $-x^2$.

\paragraph{Why the rank can be fixed before the truncation order.}
Suppose $l>h$. For $1\le j\le l$ let $\beta_j$ be the least order
of a $j$-rowed minor of $N_{AA}$, where order means the first
nonzero total degree and the zero series has order $+\infty$.
Put $\beta_0=0$ and $\beta=\beta_l$. By (8), each minimum is finite.
Expansion along a row gives $\beta_{j-1}\le\beta_j$. In particular,
some $l$-rowed minor has a nonzero homogeneous term of degree $\beta$.

Two consequences of (8) enter at different points. The vanishing of
all larger minors is an identity in the formal series ring. It is
used in Lemma~\ref{lem:geometry-face} to choose a coordinate face
containing the old tangential indices and a positive ray on that
face along which all the minimum orders $\beta_j$ are preserved.
Once the face and the ray have been selected, we need only the
coefficients through degree $\beta$ to retain these orders.
Indeed, restriction to the face and substitution along the ray
cannot lower the order of the truncation error. The preceding
determinant calculation therefore shows that $q\ge\beta+2$ suffices
for this purpose. It makes no assertion that the polynomial Hessian
$(N^q)_{AA}$ itself has rank $l$.

The analytic estimates in Section~\ref{sec:frequency} require a
little more. There we put $a=\beta+2$ and require
\[
      L_*=q-\tfrac12>a+1=\beta+3.
\]
Thus we may choose any integer $q\ge\beta+4$. The half-integer
arises because a remainder of weight $2q+1$ acquires the factor
$z^{2q+1}$ under the scaling of that section. Division of the
Hamiltonian by $z^2$ leaves $z^{2q-1}=s^{q-1/2}$ on the ray
$z=\sqrt{s}$. We first fix this finite $q$ and its analytic
neighborhood $\mathcal V_q$, and only then take $s$ sufficiently
small. All smaller scales use the same finite transformation.

This is an existence argument. The formal series determines $l$,
which determines the size of the minors to inspect. Their minimum
order $\beta$ then gives a finite choice of $q$ for this chart.
The argument does not require an algorithm that recovers the exact
rank from a finite initial segment of the normal form. In particular,
the equality $l=h$ at the terminal stage will follow from maximality
of the attainable dimension, as explained below.

\paragraph{The two infinite procedures.}
The Newton iteration of Appendix~\ref{sec:counter} has a different
purpose. For a prescribed frequency it converges on a common smaller
domain to an analytic change of variables satisfying the required
low-weight equations at admissible frequencies. It supplies the
actual invariant tori once the counterterm vanishes. In
Section~\ref{sec:terminal}, for example, the counterterm is holomorphic
in the amplitude $\xi$ at fixed frequency. If its first nonzero
coefficient had degree $k$, one would continue the Birkhoff
normalization only through weight $k+2$. The remaining terms would
have weight at least $k+3$ and would contribute $O_k(\xi^{k+1})$
after scaling and division by $\xi^2$. This finite comparison
can be made on a neighborhood depending on $k$. It is the
holomorphy of the counterterm that permits the conclusion from
its Taylor coefficients. The Birkhoff normal form is used only
coefficient by coefficient.

\subsection{The induction on the number of angles}
\begin{proposition}[Increase of the tangential dimension]\label{prop:raise}
Suppose an $h$-dimensional reference chart has $l>h$ in (8).
For any open neighborhood of its center there is a family of
$l$-dimensional reference charts with centers in that neighborhood.
The parameter is the actual spatial tangential frequency
$b\in S\subset\RR^l$, where $S$ is compact and has positive Lebesgue
measure. The full frequencies, including $\nu$, obey a common
Diophantine bound on $S$. The frequency vector and the factor $c_b$
extend as $C^1$ functions to an open real neighborhood of $S$.
On this neighborhood the spatial maps and energy translations extend
as $C^1$ functions of $b$ with values in the space of bounded
holomorphic functions on a common smaller complex phase domain,
equipped with the supremum norm. On $S$ the Hamiltonians in the
new charts can be taken in normal form through weight four. The
normal form identity and the common Diophantine bound are required
only on $S$.
\end{proposition}

The proof of Proposition~\ref{prop:raise} starts from a single
reference chart in Section~\ref{sec:face} and ends in
Section~\ref{sec:variation}. We first derive its consequence for the
induction. The dimension of a family will mean the number of spatial
angles in each of its charts.

\paragraph{Attainable dimensions.}
Fix the open neighborhood $U$ of the origin. For a reference chart
$\widehat\Psi$ write $l(\widehat\Psi)$ for the formal rank in (8).
Call a family \emph{attainable in $U$} if it is the last term of a
finite sequence of families
\[
             \mathcal F_0,\mathcal F_1,\ldots,\mathcal F_m
             \qquad (m\geq 0)
\]
with the following properties. Write $h_i=\dim\mathcal F_i$.
The family $\mathcal F_0$ consists of the identity chart at the
origin, with $h_0=0$. For each $i<m$ choose one chart
$\widehat\Psi_i\in\mathcal F_i$ and an open neighborhood $V_i$ of
its center such that
\[
       h_{i+1}=l(\widehat\Psi_i)>h_i,\qquad
       \overline{V_i}\subset U .
\]
The family $\mathcal F_{i+1}$ must satisfy all the conclusions of
Proposition~\ref{prop:raise} for this chart and this neighborhood.
In particular, its centers lie in $V_i$, and we take its charts
normalized through weight four. We impose no upper bound on the
formal ranks in $\mathcal F_m$ beyond the ambient dimension $d$.
In particular, a sequence may end even if a further increase is possible.

\begin{lemma}[Maximal attainable dimension]\label{lem:maximal-dimension}
Assume Proposition~\ref{prop:raise}. The set
\[
 \mathcal D(U)=
 \{h\in\{0,\ldots,d\}:\text{an $h$-dimensional family is attainable in $U$}\}
\]
has a largest element $h_*$. For every attainable family
$\mathcal F_*=\{\widehat\Psi_b:b\in S_*\}$ of dimension $h_*$,
\[
          l(\widehat\Psi_b)=h_* \qquad\text{for every }b\in S_* .
\]
Here $S_*$ is a singleton if $h_*=0$. If $h_*>0$, it is a compact
subset of $\RR^{h_*}$ of positive Lebesgue measure.
\end{lemma}

\begin{proof}
The identity chart satisfies (7) by (2), and its empty tangential
block is invertible by convention. Taking $m=0$ thus gives
$0\in\mathcal D(U)$. Since $\mathcal D(U)$ is a
subset of the finite set $\{0,\ldots,d\}$, its maximum $h_*$ belongs
to $\mathcal D(U)$. Fix any family attaining it and a sequence
ending in that family. If $h_*>0$, the last step gives the stated
properties of $S_*$.

For each $b\in S_*$ let $N_b$ be the formal normal form in the
chart $\widehat\Psi_b$, with the constant and the time term omitted.
The tangential minor $\det (N_b)_{JJ}$ has nonzero constant term.
It follows from (8) that $l(\widehat\Psi_b)\ge h_*$ for every $b$.

Suppose that even one parameter $b_0\in S_*$ satisfies
$r:=l(\widehat\Psi_{b_0})>h_*$. The center $K_{b_0}$ is the continuous
image of $\TT^{h_*}\times\TT$ and is compact in $U$. Choose an open
set $V$ with $K_{b_0}\subset V$ and $\overline V\subset U$.
Proposition~\ref{prop:raise} applied to $\widehat\Psi_{b_0}$ in $V$
gives a family of dimension $r$. Appending it to the chosen sequence
shows that $r\in\mathcal D(U)$, contrary to $r>h_*=\max\mathcal D(U)$.
This proves the equality for every member.
\end{proof}

\paragraph{What maximality decides.}
The new parameter set in the proof has positive measure in $\RR^r$
by Proposition~\ref{prop:raise} itself. Thus a single exceptional
parameter would suffice, even if it were isolated in $S_*$. We
never intersect the parameter sets from different steps. We need
neither measurability of $b\mapsto l(\widehat\Psi_b)$ nor a common
truncation order for all members of a family.

For $h_*<d$, consider any $(h_*+1)$-rowed minor of $(N_b)_{AA}$.
A nonzero coefficient at \emph{any} finite degree would imply
$l(\widehat\Psi_b)>h_*$ and hence give the contradiction above.
This excludes every such coefficient, however late it might occur.
The exact rank $r$ of a hypothetical exceptional member is defined
by its full formal series. Once $r$ is fixed, the finite order
needed for that one increase can be chosen as in
Section~\ref{sec:finite-formal}. There are at most $d$ increases, but the
first nonzero coefficient of a minor may occur arbitrarily late.
Maximizing over the attainable dimensions avoids any need for a
finite test for $l=h$.
\paragraph{A choice of chains for autonomous data.}
For autonomous $H$, call a chart in (6) autonomous if its spatial
map is independent of $\varphi$ and $g_\varphi=0$. For a family
we require the same properties of the extensions to the open
parameter neighborhood.

Let $\mathcal D_{\rm aut}(U)$ consist of the final dimensions of
attainable chains all of whose charts and extensions are autonomous.
The identity supplies dimension zero. To use maximality within
this class we must show that a single member of excess rank can
be extended within the class. We verify this in
Section~\ref{sec:termination}, once the construction of
Proposition~\ref{prop:raise} is available.

\paragraph{Divisors at successive stages.}
For a chart with $a$ spatial angles, write a divisor as
\[
 k\cdot\omega+j\nu+m\cdot\Omega,\qquad
 (k,j,m)\in\ZZ^a\times\ZZ\times\ZZ^{d-a}.
\]
Exciting an oscillator moves its index from $m$ to $k$. The length
restriction below always applies to the oscillators that remain.
In particular $k$ and $j$ range over their full lattices throughout.

\begin{center}
\small
\renewcommand{\arraystretch}{1.18}
\begin{tabular}{@{}p{.38\linewidth}@{\quad}p{.26\linewidth}@{\quad}p{.28\linewidth}@{}}
\toprule
\textbf{Operation} & \textbf{Frequency} & \textbf{Bound used}\\
\midrule
Finite normalization &
Old, $a=h$ & (7), all indices\\[3pt]
Newton iteration with a counterterm &
External, $a=l$ & Cutoff inverse on the open box, $|m|_1\le2$\\[3pt]
Verification of the new invariant torus &
Actual, $a=l$ & (16) after rescaling, $|m|_1\le2$\\[3pt]
Use of that torus as a new reference &
Same actual vector & (19), all indices\\
\bottomrule
\end{tabular}
\end{center}

The divisors used to solve the homological equations through
weight $r$ involve only $|m|_1\le r$. Indeed each oscillator factor
contributes at most one unit to the imbalance. The Taylor series of
the finite flows and of the analytic remainder may still contain
arbitrarily large imbalances. The freedom to choose $r$ arbitrarily
large explains the full hypothesis in (7). The two bounds on the new frequency have
different constants and exponents. We retain both on the same set
of parameters.

\section{A coordinate face for the formal Hessian}\label{sec:face}

Fix the reference chart of Proposition~\ref{prop:raise}. We want to
retain the $h$ old tangential actions, excite $l-h$ oscillators and
set the remaining actions equal to zero. This last operation can
destroy the first nonzero term of a minor. For example, restriction
to $y=0$ raises the order of $y+x^{100}$ from one to one hundred,
and kills the series $y$ altogether. We shall see how the Hessian
structure allows us to choose the oscillators so that enough minors
retain their leading terms.

Put $R=\RR[[A_1,\ldots,A_d]]$ and $\mathcal H=N_{AA}$. For a
nonzero series $f$ let $\operatorname{ord}_A f$ be the total degree
of its first nonzero homogeneous part, and set
$\operatorname{ord}_A0=+\infty$. The product of two nonzero leading
homogeneous parts is nonzero, so the order is additive under
multiplication and extends by subtraction to $\operatorname{Frac}(R)$.
For a matrix $P$ over a ring of power series we write
\[
 m_0(P)=0,\qquad
 m_j(P)=\min_{|I|=|J|=j}\operatorname{ord}\det P_{I,J},\qquad
 \beta_j=m_j(\mathcal H)\quad(0\le j\le l),\qquad \beta=\beta_l .
\]
The order is taken in the variables of the indicated ring. We choose
the row and column sets independently. For instance, the Hessian
of $A_1A_2$ has a constant off-diagonal entry and zero diagonal.
By (8) all the $\beta_j$ above are finite. Expanding along a row gives
$\beta_{j-1}\le\beta_j$. The invertible tangential block at the
origin gives $\beta_j=0$ for $0\le j\le h$.

\subsection{Restriction and a common positive ray}

\begin{lemma}[Restriction to a coordinate face]\label{lem:geometry-face}
Let $N\in R$ have Hessian of rank $l$ over $\operatorname{Frac}(R)$.
Let $T_0$ be a prescribed set of $h<l$ indices such that
$\det\mathcal H_{T_0,T_0}(0)\ne0$, allowing $T_0=\varnothing$.
There is an $l$-element set $S\supset T_0$ such that
$\operatorname{ord}_A\det\mathcal H_{S,S}=\beta$.
For any such choice, order the coordinates as $A=(x,y)$ with
$x=A_S$ and put $L=N_{xx}$. There is a vector $v\in(0,\infty)^l$
with $v_1=1$ such that for every $1\le j\le l$,
\[
    m_j\bigl(L(x,0)\bigr)=m_j\bigl(L(sv,0)\bigr)=\beta_j ,
\]
where the orders are taken in $x$ and $s$, respectively.
In particular the coefficient of $s^\beta$ in $\det L(sv,0)$
is nonzero.
\end{lemma}

The assertion concerns the \emph{minimum} for each size $j$.
Individual minors may vanish on the face. Passing to a submatrix
and setting $y=0$ can only increase the minimum, so the main
point is to prove $m_j(L(x,0))\le\beta_j$. Even symmetry and the
rank hypothesis together would be insufficient for a general
matrix. For $\operatorname{diag}(y,0)$ in the variables $(x,y)$,
the first diagonal entry attains the minimum order one, yet it
vanishes on $y=0$. Such a matrix cannot be a Hessian, since it
violates $\dd_y\mathcal H_{11}=\dd_x\mathcal H_{12}$. In the proof
we use the gradient of $N$ to relate a general point to a point
on the chosen face.

\begin{proof}
\emph{Choosing a principal minor of minimum order.}
First suppose $h=0$. Over the fraction field the image of
$\mathcal H$ has dimension $l$, so its $l$th exterior power has
dimension one. The matrix of $\bigwedge^l\mathcal H$ in the
coordinate exterior bases is the symmetric matrix with entries
$\det\mathcal H_{P,Q}$, where $|P|=|Q|=l$. It has rank one. Its
two-rowed principal minors therefore vanish, giving
\[
   \bigl(\det\mathcal H_{P,Q}\bigr)^2
       =\det\mathcal H_{P,P}\det\mathcal H_{Q,Q}.
\]
Choose $P,Q$ attaining $\beta$. The orders of the two factors on
the right add to $2\beta$ and each is at least $\beta$. Thus both
principal minors have order $\beta$.

For $h>0$ we must also retain the prescribed indices. Put them
first and write
\[
   \mathcal H=\begin{pmatrix}U_0&C\\ C^t&D\end{pmatrix},
   \qquad U_0=\mathcal H_{T_0,T_0},\qquad R_0=D-C^tU_0^{-1}C .
\]
Since $\det U_0$ has nonzero constant term, $U_0^{-1}$ has entries
in $R$. Block elimination gives
\[
   \begin{pmatrix}\Id&0\\-C^tU_0^{-1}&\Id\end{pmatrix}
   \mathcal H
   \begin{pmatrix}\Id&-U_0^{-1}C\\0&\Id\end{pmatrix}
      =\begin{pmatrix}U_0&0\\0&R_0\end{pmatrix}.
\]
We will use the following consequence of Cauchy--Binet several
times. For compatible matrices $P,H,Q$ over a power series ring,
\[
 \det(PHQ)_{I,J}
   =\sum_{|K|=|K'|=j}
       \det P_{I,K}\,\det H_{K,K'}\,\det Q_{K',J},
              \qquad |I|=|J|=j .
\]
The outside factors have nonnegative order, so
$m_j(PHQ)\ge m_j(H)$. If $P,Q$ are invertible over the same ring,
applying this inequality to $H=P^{-1}(PHQ)Q^{-1}$ gives equality.
Both triangular matrices in the elimination have this property.

The symmetric matrix $R_0$ has rank $l-h$. A nonzero $l$-rowed
minor of the block diagonal matrix must use all $h$ rows and all
$h$ columns of $U_0$, since the second block can contribute at most
$l-h$ to the rank. Hence
\[
       \beta=\operatorname{ord}_A\det U_0+m_{l-h}(R_0)
             =m_{l-h}(R_0).
\]
Applying the exterior power argument to $R_0$ gives a principal
minor on an index set $I$ of size $l-h$ and order $\beta$. The
Schur determinant formula in the original coordinates gives
\[
    \det\mathcal H_{T_0\cup I,T_0\cup I}
          =\det U_0\,\det(R_0)_{I,I}.
\]
This proves the assertion about $S=T_0\cup I$.

\medskip
\noindent\emph{Controlling the slopes along a general line.}
Fix any $S$ as in the statement. If $l=d$, then $L=\mathcal H$
and only the choice of the ray at the end of the proof remains.
Suppose $l<d$ and write
\[
 \mathcal H=\begin{pmatrix}L&N_{xy}\\N_{yx}&N_{yy}\end{pmatrix},
 \qquad L=N_{xx},\qquad B=L^{-1}N_{xy}.
\]
For now the entries of $B$ lie in $\operatorname{Frac}(R)$.
By Cramer's rule the numerator of $B_{ij}$ is the determinant
obtained by replacing column $i$ of $L$ by column $j$ of $N_{xy}$.
Up to sign this is an $l$-rowed minor of $\mathcal H$. Its order
is at least $\beta$, whereas the denominator $\det L$ has order
exactly $\beta$. Thus $\operatorname{ord}_A B_{ij}\ge0$. This
inequality alone does not place $B_{ij}$ in $R$. For example,
$A_1/A_2$ has order zero.

Introduce $d$ algebraically independent indeterminates
$X=(X_x,X_y)$ and a further indeterminate $t$. Put
\[
        \mathbb F=\RR(X),\qquad
        \mathcal O=\mathbb F[[t]],\qquad
        \mathbb K=\mathbb F((t)),\qquad c=tX .
\]
If the first nonzero homogeneous part of $f\in R$ is $f_k$, then
\[
         f(tX)=t^k\bigl(f_k(X)+O(t)\bigr).
\]
Algebraic independence gives $f_k(X)\ne0$ in $\mathbb F$, so the
parenthesis is a unit of $\mathcal O$. Thus substitution along
this line preserves orders, also for quotients of nonzero series.
In particular
\[
     B(c)\in\mathcal O^{l\times(d-l)},\qquad
     m_j(\mathcal H(c))=\beta_j\quad(1\le j\le l).
\]
The coefficients of $B(c)$ may have poles in $X$. What matters
here is the absence of negative powers of $t$.

\medskip
\noindent\emph{From the kernel of the Hessian to an affine plane.}
Since $L$ is invertible over the fraction field and the full Hessian
has rank $l$, block elimination gives
\[
    N_{yy}-N_{yx}L^{-1}N_{xy}=0,\qquad
    \mathcal H\begin{pmatrix}-B\\ \Id_{d-l}\end{pmatrix}=0 .
\]
The second identity says that the differential of $\nabla N$ at
$c$ kills each vector $(-B(c)Y,Y)$. We need the gradient to remain
constant along the entire affine plane with these directions.
The first-order identity at $c$ alone would give no information
about the higher powers of $Y$. We use a partial Legendre transform
to control all of them.

First expand $N(c+\Delta)$ in $\mathbb F[[t,\Delta]]$. This
substitution is well defined because all the arguments have zero
constant term in $(t,\Delta)$. Grouping by powers of $\Delta$
embeds the result into $\mathbb K[[\Delta]]$. In this ring
$L(c)$ is invertible over the coefficient field, even when
$\det L(c)$ has positive $t$-order.

Put $v'=N_x(c)+p$, where $p$ consists of $l$ new indeterminates,
and introduce $d-l$ indeterminates $Y$. Using the expansion at $c$,
solve
\[
       N_x(g(v',Y),c_y+Y)=v',\qquad g(N_x(c),0)=c_x .
\]
Indeed, the unknown $g-c_x$ has zero constant term in $(p,Y)$.
At each positive degree its new homogeneous part is multiplied by
$L(c)$, so the formal implicit function theorem gives a unique
solution over $\mathbb K$. Differentiating in $Y$ at fixed $v'$
gives $L g_Y+N_{xy}=0$, where the derivatives of $N$ are evaluated
at $(g(v',Y),c_y+Y)$.

Define the partial Legendre transform
\[
       G(v',Y)=N(g(v',Y),c_y+Y)-v'\cdot g(v',Y).
\]
The terms in $dg$ cancel in the differential because $N_x=v'$.
Thus
\[
   dG=-g\cdot dv'+N_y\cdot dY,\qquad
   G_{v'}=-g,\qquad G_Y=N_y .
\]
Differentiating the last identity and using the equation for $g_Y$
yields
\[
   G_{YY}=N_{yx}g_Y+N_{yy}=N_{yy}-N_{yx}L^{-1}N_{xy}=0.
\]
To justify the last equality after substitution, multiply each
entry of the Schur complement by $\det L$. The result is the
bordered minor obtained by adding the corresponding row and column
to $L$. All these $(l+1)$-rowed minors vanish in $R$, hence also
after expansion at $c$ and substitution of $g-c_x$ and $Y$.
The translated and substituted determinant has constant term
$\det L(c)\ne0$ in the variables $(p,Y)$, so it is a unit in
$\mathbb K[[p,Y]]$.

In characteristic zero $G_{YY}=0$ implies
$G(v',Y)=a(v')+\lambda(v')\cdot Y$ with coefficients formal in $p$.
Hence $g=-G_{v'}$ is affine in $Y$. At $p=0$ its constant term
is $c_x$ and its derivative at $Y=0$ is $-L(c)^{-1}N_{xy}(c)$.
It follows that
\[
          g(N_x(c),Y)=c_x-B(c)Y .
\]
The first $l$ components of the gradient are fixed by the implicit
equation. The remaining components equal $G_Y$, which is independent
of $Y$. We have proved in $\mathbb K[[Y]]$ that
\begin{equation}
       \nabla N(c_x-B(c)Y,c_y+Y)=\nabla N(c).
       \tag{9}\label{eq:face-plane}
\end{equation}

\medskip
\noindent\emph{Why the substitution in \eqref{eq:face-plane} is legitimate.}
The plane meets $y=0$ at $Y=-c_y=-tX_y$. Before making this
substitution we must control the negative powers of $t$ that the
implicit solution could contain. In general one cannot substitute
a multiple of $t$ for a variable in $\mathbb K[[Y]]$. For example,
\[
                    \sum_{n\ge0}t^{-n}Y_1^n
                        \in\mathbb K[[Y]]
\]
would give infinitely many contributions of $1$ to the constant
term upon setting $Y_1=t$. The fact that each individual coefficient
is a Laurent series does not rule this out.

The affine formula at $p=0$ removes this difficulty. Since
$B(c)\in\mathcal O^{l\times(d-l)}$, every component of
\[
               c_x-B(c)Y,\qquad c_y+Y
\]
belongs to the ideal $(t,Y)$ of $\mathbb F[[t,Y]]$. Consequently
one can compose the original formal gradient with these arguments
in $\mathbb F[[t,Y]]$. For any given total degree only finitely many
terms of the gradient contribute. Under the natural injection
\[
    \mathbb F[[t,Y]]=\mathcal O[[Y]]
                    \ \hookrightarrow\ \mathbb K[[Y]],
\]
this composition gives exactly the left side of
\eqref{eq:face-plane}. Indeed, expanding first at $c$ and then
inserting $\Delta=(-B(c)Y,Y)$ gives the same series by associativity
of formal composition in the ideal $(t,Y)$. The right side is
in $\mathcal O^d$. Injectivity therefore proves \eqref{eq:face-plane}
componentwise in $\mathbb F[[t,Y]]$ itself.

Now $Y\mapsto-tX_y$ defines a homomorphism from this smaller ring
to $\mathcal O$. Each monomial $t^nY^\alpha$ becomes a multiple of
$t^{n+|\alpha|_1}$, so only finitely many pairs $(n,\alpha)$ can
contribute to any prescribed power of $t$. With
\[
        b=c_x+B(c)c_y=t\bigl(X_x+B(tX)X_y\bigr)\in t\mathcal O^l
\]
we obtain the identity
\[
                    \nabla N(b,0)=\nabla N(tX).
\]
Thus the gradient at the general point is realized on the face
after a change of the retained coordinates of order at least one
in $t$.

\medskip
\noindent\emph{Transferring the minimum orders to the face.}
Differentiate the first $l$ components $N_x(b,0)=N_x(tX)$ with
respect to $X_x$, keeping $t$ and $X_y$ fixed. The chain rule gives
\[
           L(b,0)D_{X_x}b=tL(tX).
\]
Writing $M=D_{X_x}(b/t)$ and cancelling $t$ yields
\[
           L(tX)=L(b,0)M,\qquad
           Mu=u+\bigl(D_{X_x}B(tX)[u]\bigr)X_y .
\]
Here $D_{X_x}$ differentiates the full series $X\mapsto B(tX)$.
It acts on each rational coefficient in $\mathbb F$ and leaves
the powers of $t$ unchanged. In particular $M$ has entries in
$\mathcal O$. We need no assumption on the invertibility of $M$
at $t=0$.

To recover the full Hessian, use $N_{xy}=LB$, symmetry and the
vanishing Schur complement. Setting $W=(\Id_l\ \ B(tX))$, we find
\[
 \mathcal H(tX)=
 \begin{pmatrix}L&LB\\ B^tL&B^tLB\end{pmatrix}_{\!A=tX}
               =W^tL(tX)W .
\]
By Cauchy--Binet, $m_j(\mathcal H(tX))\ge m_j(L(tX))$ since $W$
has entries in $\mathcal O$. The reverse inequality follows because
$L(tX)$ is a submatrix. Thus already $m_j(L(tX))=\beta_j$ for
every $j\le l$. Combining the two factorizations gives
\[
             \boxed{\mathcal H(tX)=W^tL(b,0)MW.}
\]
For clarity, if $|I|=|J|=j$, the corresponding minor is
\[
 \det\mathcal H(tX)_{I,J}
    =\sum_{\substack{P,Q\subset\{1,\ldots,l\}\\ |P|=|Q|=j}}
      \det(W^t)_{I,P}\,\det L(b,0)_{P,Q}\,\det(MW)_{Q,J}.
\]
The two outside factors in each summand have nonnegative $t$-order.
For the middle factor, each monomial $x^\alpha$ in a minor of
$L(x,0)$ becomes $b^\alpha\in t^{|\alpha|_1}\mathcal O$, since
every component of $b$ is divisible by $t$.
If all $j$-rowed minors of $L(x,0)$ had order at least $\beta_j+1$,
the same would therefore hold for $L(b,0)$.
The formula would then put \emph{every} $j$-rowed minor of
$\mathcal H(tX)$ in $t^{\beta_j+1}\mathcal O$, contradicting the
definition of $\beta_j$ and preservation of order on the general
line. Equivalently,
\[
 \beta_j=m_j(\mathcal H(tX))
     \ \ge\ m_j(L(b,0))
     \ \ge\ m_j(L(x,0))
     \ \ge\ \beta_j .
\]
For the last inequality, each minor of $L(x,0)$ is the restriction
of a minor of $\mathcal H(x,y)$. Setting $y=0$ discards monomials
but cannot introduce any term of lower degree. Every inequality is
therefore an equality. The same factorization works for all
$1\le j\le l$.

\medskip
\noindent\emph{Choosing one positive ray.}
For each $j$ choose a $j$-rowed minor $\Delta_j(x)$ of $L(x,0)$
of order $\beta_j$ and denote its first homogeneous part by $p_j(x)$.
The product $\prod_{j=1}^l p_j$ is a nonzero polynomial. It cannot
vanish on the entire open positive orthant. Choose $v$ in that
orthant where the product is nonzero and divide $v$ by $v_1$.
Homogeneity preserves all the nonvanishing conditions. Now
\[
       \Delta_j(sv)=s^{\beta_j}p_j(v)+O(s^{\beta_j+1}),
               \qquad p_j(v)\ne0 \quad (1\le j\le l).
\]
Since restriction to a line cannot decrease order, these minors
attain the required minima on the same ray. This also proves the
assertion for $l=d$.
\end{proof}

\paragraph{Application to the reference chart.}
Apply Lemma~\ref{lem:geometry-face} with $T_0$ the old tangential indices. Their momenta
are allowed to take both signs near the center, so positivity of
their components on the chosen ray imposes no restriction. For the
new oscillators, positivity will permit a common branch of the
polar coordinates. Fix $S$ and $v$ from now on, keeping the old
tangential indices first in $S$. Relabel the spatial frequencies as
$(\alpha_T,\alpha_N)$ in the order $(x,y)$. The blocks now have
lengths $l$ and $d-l$, respectively. This permutation preserves the
Diophantine bound in (7).

The use of one ray for all the minors is important for inversion.
The entries of the adjugate of $L(sv,0)$ are signed cofactors.
On the chosen ray the determinant has order $\beta_l$ and the
minimum cofactor order is $\beta_{l-1}$, with the empty cofactor
equal to one when $l=1$. Thus the most singular entry of the
formal inverse has order $\beta_{l-1}-\beta_l$. In
Section~\ref{sec:frequency} we transfer both orders to a single
finite truncation before making numerical estimates.

\section{A single frequency map for all scales}\label{sec:frequency}

We now pass from the formal Hessian to a map of actual parameters.
The choice of the normalizing order, the domains of the rescaled
Hamiltonian and the counterterm construction will be made once.
In particular the maps obtained at adjacent scales will come from
the same implicit equation.

\subsection{Finite truncation and scaling}\label{sec:truncation}

\paragraph{The two derivatives on the chosen face.}
Keep the splitting $A=(x,y)$ and the ray $x_s=sv$ of
Lemma~\ref{lem:geometry-face}. For an integer $q\ge2$ let
$N^q=\alpha\cdot A+\sum_{j=2}^q N_j(A)$ be the truncation in the
actions. The corresponding polynomial frequency map is
\[
 \omega_P(x)=\nabla N^q(x,0)
     =\binom{\omega_{P,T}(x)}{\omega_{P,N}(x)}
     =\binom{N^q_x(x,0)}{N^q_y(x,0)} .
\]
We take the gradient in all $d$ actions before setting $y=0$.
Varying just the $l$ retained actions gives the two matrices
\[
  A_s=D_x\omega_{P,T}(x_s)=N^q_{xx}(x_s,0),\qquad
  C_s=D_x\omega_{P,N}(x_s)=N^q_{yx}(x_s,0).
\]
When $A_s$ is invertible, an infinitesimal change $\delta b$ of the
tangential frequency produces the changes
\[
              \delta x=A_s^{-1}\delta b,\qquad
              \delta\omega_{P,N}=C_sA_s^{-1}\delta b .
\]
We shall determine the rate at which $\|A_s^{-1}\|$ can grow
as $s$ tends to zero and show that $C_sA_s^{-1}$ has a finite limit.
Both conclusions will follow from finitely many coefficients of the
formal normal form.

\paragraph{The determinant and its cofactors.}
Begin with the full formal series $N$ and write
\[
      L_s=N_{xx}(sv,0),\qquad K_s=N_{yx}(sv,0),\qquad
      \beta=\beta_l,\qquad \eta=\beta_l-\beta_{l-1}.
\]
At this stage $s$ is an indeterminate. We use $O_{\rm f}(s^k)$
for membership in $s^k\RR[[s]]$, entrywise for matrices, allowing
$k$ to be negative for Laurent series. This notation entails no
convergence assertion. Recall that $0\le\eta\le\beta$.

Lemma~\ref{lem:geometry-face} gives $m_j(L_s)=\beta_j$ on the
\emph{same} ray for all $1\le j\le l$. The only $l$-rowed minor of
$L_s$ is its determinant. Its $(l-1)$-rowed minors, up to signs,
are precisely the entries of its adjugate. Thus
\[
 \begin{aligned}
 \det L_s&=s^\beta\bigl(c_*+O_{\rm f}(s)\bigr),&
                  c_*&\ne0,\\
 \operatorname{adj} L_s
      &=s^{\beta_{l-1}}\bigl(D_*+O_{\rm f}(s)\bigr),&
                  D_*&\ne0 .
 \end{aligned}
\]
Here $D_*$ is a real matrix. At least one cofactor attains the
minimum order $\beta_{l-1}$, which is exactly what ensures
$D_*\ne0$. For $l=1$ the empty cofactor is one and $\beta_0=0$.
Division in $\RR((s))$ gives
\[
    L_s^{-1}=\frac{\operatorname{adj} L_s}{\det L_s}
       =s^{-\eta}\bigl(P_*+O_{\rm f}(s)\bigr),
       \qquad P_*=\frac{D_*}{c_*}\ne0 .
\]
In particular, writing $\operatorname{cof}_{ji}$ for the signed
cofactor in row $j$ and column $i$, we obtain
\[
  \min_{i,j}\operatorname{ord}_s (L_s^{-1})_{ij}
    =\min_{i,j}\operatorname{ord}_s\operatorname{cof}_{ji}(L_s)
         -\operatorname{ord}_s\det L_s
    =\beta_{l-1}-\beta_l=-\eta .
\]
For instance,
$\operatorname{diag}(s^2,s^5)$ has determinant of order seven and
minimum cofactor order two. Its inverse has a pole of order five.
The determinant alone would give only the upper bound seven for the
pole order.

\paragraph{Mixed minors and the limiting slope.}
Suppose $l<d$. For $1\le\mu\le d-l$ let $k_\mu$ be row $\mu$
of $K_s$. For $1\le i\le l$ denote by $\Delta_{\mu i}(s)$ the
determinant obtained by replacing row $i$ of $L_s$ by $k_\mu$.
Row $\mu$ of $K_sL_s^{-1}$ is the solution $w$ of $wL_s=k_\mu$.
Applying Cramer's rule to the transposed system gives
\[
              (K_sL_s^{-1})_{\mu i}
                    =\frac{\Delta_{\mu i}(s)}{\det L_s}.
\]
For example, if $l=2$ and $k_\mu=(p_1,p_2)$, then
\[
 L_s=\begin{pmatrix}a_{11}&a_{12}\\a_{12}&a_{22}\end{pmatrix},
 \qquad
 k_\mu L_s^{-1}
   =\frac{(p_1a_{22}-p_2a_{12},\,a_{11}p_2-a_{12}p_1)}
           {a_{11}a_{22}-a_{12}^2}.
\]
Both numerators are two-rowed minors, up to sign, of the matrix
obtained by adjoining $k_\mu$ to $L_s$.

In general the first $l$ columns of the full Hessian on the ray
form the matrix $\binom{L_s}{K_s}$. Each $\Delta_{\mu i}$ is
therefore, up to a row permutation, the restriction of an $l$-rowed
minor of $\mathcal H=N_{AA}$. By the definition of $\beta$ in
Section~\ref{sec:face}, \emph{every} such minor has order at least
$\beta$ in $A$. Substitution of $A=(sv,0)$ cannot lower its order.
The special choice of the face and the ray guarantees that the
denominator retains order exactly $\beta$. Consequently
\[
 \Delta_{\mu i}(s)=s^\beta\bigl(d_{\mu i}+O_{\rm f}(s)\bigr),
 \qquad (K_sL_s^{-1})_{\mu i}
       =\frac{d_{\mu i}+O_{\rm f}(s)}{c_*+O_{\rm f}(s)}
       =\frac{d_{\mu i}}{c_*}+O_{\rm f}(s).
\]
In particular there are no negative powers in this product. We have
\[
     K_sL_s^{-1}=B_0+O_{\rm f}(s),\qquad
     B_0=(d_{\mu i}/c_*)_{\mu,i}\in\RR^{(d-l)\times l}.
\]
A numerator of order greater than $\beta$ gives $d_{\mu i}=0$.
The argument requires no nonvanishing assumption on $B_0$.
For $l=d$ the normal block is empty and all assertions about it
are vacuous.

\paragraph{Which coefficients survive truncation?}
The two divisions above involve a denominator that can vanish at
the origin. We first compare the determinants in the numerators
and denominators, before taking either quotient. Put
$\mathfrak m=(A_1,\ldots,A_d)$ in $\RR[[A]]$. Since
$N-N^q\in\mathfrak m^{q+1}$, differentiation twice gives
\[
       N_{AA}-(N^q)_{AA}
           \in\mathfrak m^{q-1}\operatorname{Mat}_{d\times d}(\RR[[A]]) .
\]
On the ray this gives $L_s-A_s=O_{\rm f}(s^{q-1})$ and
$K_s-C_s=O_{\rm f}(s^{q-1})$.

To see the effect on a minor of any size $j$, write its columns
as $U_i+E_i$, where $U_i$ is the truncated column and
$E_i=O_{\rm f}(s^{q-1})$. For $I\subseteq\{1,\ldots,j\}$ let
$V_i^I=E_i$ if $i\in I$ and $V_i^I=U_i$ otherwise. Multilinearity gives
\[
 \det(U_1+E_1,\ldots,U_j+E_j)-\det(U_1,\ldots,U_j)
     =\sum_{\varnothing\ne I\subseteq\{1,\ldots,j\}}
         \det(V_1^I,\ldots,V_j^I).
\]
A summand has order at least $|I|(q-1)$ because the other columns
have nonnegative order. Thus the difference has order at least
$q-1$, independently of $j$. This argument applies to $\det L_s$,
to every signed cofactor and to the mixed determinants
$\Delta_{\mu i}$. In particular, a coefficient of degree $n$ in a
Hessian minor depends only on the action terms through degree $n+2$.

For the two matrix estimates it suffices to have
\[
                      q-1>\beta,\qquad\text{or equivalently}\qquad
                      q\ge\beta+2 .
\]
Indeed $\beta_{l-1}\le\beta$, so all coefficients through both
required orders agree with their formal counterparts. Write
$\Delta^q_{\mu i}$ for the determinant formed by replacing row
$i$ of $A_s$ by row $\mu$ of $C_s$. We have obtained the following
\emph{polynomial identities}, with polynomial remainders $f,D,f_{\mu i}$,
\[
 \begin{aligned}
   \det A_s&=s^\beta\bigl(c_*+s f(s)\bigr),\\
   \operatorname{adj} A_s&=s^{\beta_{l-1}}\bigl(D_*+s D(s)\bigr),\\
   \Delta^q_{\mu i}(s)&=s^\beta\bigl(d_{\mu i}+s f_{\mu i}(s)\bigr).
 \end{aligned}
\]
In particular the constants $c_*,D_*,d_{\mu i}$ are unchanged.
When $d_{\mu i}=0$ we need only the vanishing of the numerator
through degree $\beta$. Its first nonzero term at a higher order
may change under truncation.

\paragraph{Numerical estimates for the truncated matrices.}
Fix $q\ge\beta+2$ and now take $s>0$ real. For all sufficiently
small $s$ we have $|c_*+s f(s)|\ge |c_*|/2$. Thus $A_s$ is invertible, and ordinary
division of the preceding polynomials yields
\[
 \begin{aligned}
   s^\eta A_s^{-1}
       &=\frac{D_*+sD(s)}{c_*+s f(s)}=P_*+O(s),\\
   (C_sA_s^{-1})_{\mu i}
       &=\frac{d_{\mu i}+s f_{\mu i}(s)}{c_*+s f(s)}
          =(B_0)_{\mu i}+O(s).
 \end{aligned}
\]
These are estimates of actual functions. In particular, decreasing
the upper bound on $s$ so that
$\|s^\eta A_s^{-1}-P_*\|\le\|P_*\|/2$ gives
\[
   \tfrac12\|P_*\|s^{-\eta}
       \le \|A_s^{-1}\|\le \tfrac32\|P_*\|s^{-\eta}.
\]
The lower bound uses only that $P_*$ is nonzero, even if it is
singular. We have proved, with constants independent of $s$,
\[
 \boxed{\displaystyle
       \|A_s^{-1}\|\asymp s^{-\eta},\qquad
       C_sA_s^{-1}=B_0+O(s).}
\]
Since $0\le\eta\le\beta$, the coarser bound
$\|A_s^{-1}\|\le C s^{-\beta}$ holds for $0<s\le1$ in this range.

Throughout the argument only polynomials and their quotients were
evaluated at nonzero $s$. The full formal series $N$ need not
converge. Nor need its exact Hessian rank survive truncation.
For instance the Hessian of $J^2/(2(1-Y))$ has determinant zero,
whereas the Hessian of its cubic truncation $J^2(1+Y)/2$ has
determinant $-J^2$. The latter term has degree two, beyond the
degrees fixed by a cubic truncation.

\paragraph{Choice of the order for the analytic construction.}
For the rest of this section put
\[
  p_*=d+1,\qquad a=\beta+2,\qquad b'=a+\beta+1,\qquad b_*=b'+1 .
\]
We fix one integer $q$ satisfying
\[
               L_*=q-\tfrac12>a+1,\qquad\text{that is,}\qquad
               q\ge\beta+4 .
\]
This stronger choice leaves room for differentiation of the frequency
correction. As we show below, the rescaled error is $O(s^{L_*})$.
The first derivative in (11) costs a factor $s^{-1}$, so
$s^{L_*-1}=o(s^a)$. On $|x-x_s|\le s^a$ the polynomial Hessian
itself varies by $O(s^a)$. After multiplication by $A_s^{-1}$ the
combined error is therefore $O(s^{a-\beta})=O(s^2)$, as needed to
invert the actual tangential frequency map in Section~5.3. The two
extra degrees in the choice of $q$ serve this analytic estimate.

\paragraph{Scaling the selected oscillators.}
Perform the finite normalization through spatial weight $2q$ in
the fixed reference chart. Write $\widehat\Lambda$ for the resulting
change of coordinates. By Section~\ref{sec:finite-formal}, up to
an additive constant the transformed Hamiltonian is
\[
       \nu E_{\rm old}+N^q(A_{\rm old})+R_{\rm old},\qquad
       R_{\rm old}=O_{\wt}(2q+1).
\]
This is an analytic identity on a fixed neighborhood, whose size
may depend on $q$. All sufficiently small scales will use this
one neighborhood and transformation.

An action of size $s$ corresponds to an oscillator amplitude of
size $\sqrt{s}$. Accordingly, from now on $z$ denotes a scalar
amplitude and we put $x=z^2V$, where $V_1=1$ and $V$ lies in a small
complex neighborhood of $v$ in that hyperplane. For positive real
$x$ near the ray we take $z=\sqrt{x_1}>0$ and $V=x/x_1$. The
normalization $v_1=1$ gives $z=\sqrt{s}$ and $V=v$ at $x=x_s$.

Use $l$ angles $\theta$, their momenta $J$ and $d-l$ remaining
oscillators $Z$. Define $\widehat R_x$ from the new variables to
the old ones by preserving $\varphi$ and the first $h$ angles and
setting
\[
 \begin{aligned}
   E_{\rm old}&=z^2 E,\qquad Z_{\rm old,rem}=z Z,\\
   (J_{\rm old})_i&=z^2(V_i+J_i)
                                      &&(1\le i\le h),\\
   (q_{\rm old},p_{\rm old})_i
      &=z\sqrt{2(V_i+J_i)}(\cos\theta_i,-\sin\theta_i)
                                      &&(h<i\le l).
 \end{aligned}
\]
The oscillator labels agree with the reordered actions.
Since $v_i>0$, the square roots have a common holomorphic branch,
positive on the real domain, for $V$ near $v$ and $J$ small.
For fixed positive $z$ and real $V$ this map is an embedding.
Each newly excited oscillator has action
\[
        \frac{(q_{\rm old})_i^2+(p_{\rm old})_i^2}{2}
             =z^2(V_i+J_i),
\]
and the vector of remaining old actions is $z^2 I_Z$.
Thus, writing $A'=(J,I_Z)$,
we obtain the exact translation and dilation
\[
                      A_{\rm old}=(x,0)+z^2A'.
\]

\paragraph{The symplectic factor and the polynomial part.}
Hold the parameters $z,V$ fixed when taking phase differentials.
For a newly excited pair our angular convention gives
\[
  d(q_{\rm old})_i\wedge d(p_{\rm old})_i
    =d\theta_i\wedge d\bigl(z^2(V_i+J_i)\bigr)
    =z^2 d\theta_i\wedge dJ_i .
\]
The old angle--momentum pairs and the remaining oscillator pairs
contribute the same factor. The choice $E_{\rm old}=z^2E$ ensures
that $d\varphi\wedge dE_{\rm old}=z^2d\varphi\wedge dE$ as well.
Consequently the pullback of the extended symplectic form is
$z^2$ times the new one. As in Section~\ref{sec:charts}, dividing
the pulled-back Hamiltonian by this factor preserves the time
variable and in particular the frequency $\nu$.

Subtracting the parameter-dependent constant $N^q(x,0)$ before
division, we obtain for the polynomial part
\[
 \begin{aligned}
 \frac{N^q\bigl((x,0)+z^2A'\bigr)-N^q(x,0)}{z^2}
   &=\nabla N^q(x,0)\cdot A'+Q_{\ge4},\\
 Q_{\ge4}
   &=\sum_{j=2}^q\frac{z^{2j-2}}{j!}D^jN^q(x,0)[A',\ldots,A'] .
 \end{aligned}
\]
Every $A'_i$ has new weight two, so the summand with $j=2$ has
weight four and all subsequent ones have higher weight. In particular
the coefficient of the linear term in $A'$ is precisely
$\omega_P(x)$. Its derivative with respect to $x$ at $x_s$ has blocks
$A_s$ and $C_s$. Differentiating the rescaled polynomial twice
with respect to $A'$ gives $z^2D^2N^q(x,0)$ at $A'=0$.

\paragraph{The analytic remainder.}
An old monomial $J_{\rm old}^{\alpha} Z_{\rm old}^{\gamma}$ of
weight $j=2|\alpha|_1+|\gamma|_1$ acquires a factor $z^j$ under
$\widehat R_x$. This holds for both the newly excited and the
remaining oscillators. All old weights in $R_{\rm old}$ are at
least $2q+1$. It follows that
\[
           R_{\rm old}\circ\widehat R_x=z^{2q+1}R
\]
with $R$ holomorphic also at $z=0$. Indeed, on a fixed finite
strip in the new angles the sines and cosines are bounded. Taking
a narrower strip in the old angles and a small amplitude disc
places the substitution inside the domain of the old convergent
Taylor expansion. The first $2q+1$ coefficients in $z$, of degrees
zero through $2q$, vanish identically. Division by $z^{2q+1}$
therefore gives a holomorphic function bounded on a fixed smaller
domain. Only the forward substitution is needed at $z=0$.

Combining the three parts and accounting for division by $z^2$,
we arrive at
\begin{equation}
    H_0=\nu E+\omega_P(x)\cdot A'+Q_{\ge4}+z^{2q-1}R,\qquad
    \omega_P(x)=\nabla N^q(x,0).
    \tag{10}\label{eq:scaled-polynomial}
\end{equation}

\paragraph{The domains used in the Newton construction.}
Choose $\epsilon_V>0$ small and fix
\[
 \mathcal A_V=\{(V_2,\ldots,V_l)\in\CC^{l-1}:
                       |V_i-v_i|<\epsilon_V\ (2\le i\le l)\},
 \qquad V_1=1 .
\]
This factor is absent for $l=1$. For instance, we may impose
$\epsilon_V+r_J<\tfrac12\min_{1\le i\le l}v_i$ for the new momentum
radius $r_J$. Then $\Re(V_i+J_i)>v_i/2$ for every newly excited
oscillator. Reduce the fixed radii and angle widths if needed for
the finite normalization. In the notation of
Theorem~\ref{thm:counter}, the data in \eqref{eq:scaled-polynomial}
are bounded and holomorphic on
$\mathcal V(1)\times\mathbb D_{\rho_0}\times\mathcal A_V$ after
removing $\nu E$. The notation $\mathcal V(1)$ uses independent
complex variables for the remaining oscillator pairs. Their linear
change of coordinates permits a fixed smaller polydisc.
We also fix a bounded conjugation-invariant open frequency box
$\mathcal U\subset\CC^d$ containing $\alpha=(\alpha_T,\alpha_N)$
in its interior. Since $\omega_P(0)=\alpha$ and $V$ is bounded,
we can decrease the input radius $\rho_0$ once so that
\[
 d_0:=\inf_{\substack{|z|<\rho_0\\(V_2,\ldots,V_l)\in\mathcal A_V}}
 \dist\bigl(\omega_P(z^2V),\CC^d\setminus\mathcal U\bigr)>0 .
\]
Here and below the infimum for $l=1$ uses $V=1$. This margin will
allow us to solve the implicit equation. We fix the input domains
and a common bound $B_{\rm in}$ on the data before choosing any
output radius. The constants in Theorem~\ref{thm:counter} may
depend on these choices.

\paragraph{The initial error and the divisor threshold.}
After the average of the weight-zero term has been absorbed
into the constant, the initial error in Theorem~\ref{thm:counter}
comes from the terms of new weights zero, one and two in
$z^{2q-1}R$. The polynomial $Q_{\ge4}$ in (10) has zero projection
under $P_{\le2}$. Its only contribution at these weights in the
first variation is $\{P_4Q_{\ge4},F_0\}$, where $F_0$ is the
weight-zero part of the generator. The full high part at step zero
is
\[
 Q^{(0)}=Q_{\ge4}+z^{2q-1}(\Id-P_{\le2})R .
\]
Put $M=2q-1$. When $l<d$, the second term may already contain
monomials of weight three. To see the different orders contributed
by the two summands, let $F$ be the generator of the first Newton
step. For fixed divisor threshold and initial loss of width,
\eqref{eq:counter-A5} gives $F=O(|z|^M)$ on a smaller domain.
Cauchy estimates in the phase variables and the factor $z^2$ in
the quartic coefficient of the polynomial part give
\[
 \begin{aligned}
 \{z^M(\Id-P_{\le2})R,F\}&=O(|z|^{2M}),\\
 \{P_4Q_{\ge4},F_0\}&=O(|z|^{M+2}).
 \end{aligned}
\]
The second bracket has weight two. It enters the linear equations
of Section~\ref{sec:newtonstep} even though $P_{\le2}Q_{\ge4}=0$.
The order $2M$ in the first line comes from the two separate
factors of order $M$.

The low part of $R$ can depend on the angles even at weight
zero, because the new
origin corresponds to the displaced actions $(x,0)$. On
$|z|\le C\sqrt s$ the uniform bounds give
\[
       \epsilon_{\rm in}(s)\le C_{\rm in}s^{(2q-1)/2}
                           =C_{\rm in}s^{q-1/2}
                           =C_{\rm in}s^{L_*}.
\]
We specify the divisor threshold before choosing $s$. Fix
\[
       \lambda>l+b_*(\tau_0+1),\qquad
       0<\kappa\le\gamma_0/10000 .
\]
In Theorem~\ref{thm:counter} take $n=l$, $M=2q-1$,
$\tau=\lambda$, $p_*=d+1$ and no real parameter $y$. Write
$\underline\kappa=\min(1,\kappa)$ and set
\[
 a_*=l+1+p_*+(p_*+1)\lambda,\quad
 m_{\rm inv}=\begin{cases}3&l<d,\\2&l=d,\end{cases}
 \quad N_{\rm it}=2m_{\rm inv}(a_*+2).
\]
Take $\delta_0>0$ at most $1/256$ of the minimum of one and the
initial phase widths and radii. With the input domains now fixed,
let $c$ be the smallness constant in Theorem~\ref{thm:counter}.
For $0\le j\le p_*$ let $C_j=C'_j\underline\kappa^{1-m_{\rm inv}-j}$
be the constants in its estimates for the $j$th real frequency
derivative of $G-\omega_P$, using operator norms. Choose one
output radius $\rho$ satisfying
\[
 \begin{gathered}
 0<\rho\le\min(1,\rho_0),\qquad
 \rho^M\le c\,\underline\kappa^{2m_{\rm inv}}
                         (\delta_0/2)^{N_{\rm it}},\\
 C_0\rho^M<d_0/2,\qquad C_1\rho^M<1/2 .
 \end{gathered}
\]
The first line ensures convergence of the Newton iteration. The
second gives a self-map and a contraction in the external frequency.
All four constants $c,d_0,C_0,C_1$ are independent of $s$ and of
the output radius. We now take $s$ small enough that $C\sqrt s<\rho$.
One frequency map then serves at all smaller scales.

\paragraph{Which conclusions hold on which set.}
On the entire external frequency box the theorem gives a map $G$
and a change of phase coordinates on $\mathcal V(1/2)$.
At fixed external frequency they are holomorphic in $z$ and the
free entries of $V$. The estimates hold through $p_*$ real
frequency derivatives. We use these bounds to choose the frequency
in Section~\ref{sec:implicit-frequency}. At each weakly admissible
frequency, \eqref{eq:counter-A1} gives the vanishing of the low-weight
conjugacy error and of its real frequency differential.
Equation~\eqref{eq:counter-A2} gives the vanishing of the
antiholomorphic frequency derivatives of $G$ at that point.
In Section~\ref{sec:terminal} we will already have a
prescribed admissible frequency and will keep it fixed as the
amplitude varies.

\subsection{The implicit frequency map and its derivatives}\label{sec:implicit-frequency}

We now choose the frequency that cancels the counterterm introduced
by applying Theorem~\ref{thm:counter} to \eqref{eq:scaled-polynomial}.
Corollary~\ref{cor:implicit} gives a
single implicit solution on a fixed parameter domain.
Corollary~\ref{cor:scaled} controls its difference from $\omega_P$
on balls of radius proportional to $s$ in the actions. We give the
details because the two steps use different regularity properties
of the Newton construction.

\paragraph{The equation for the external frequency.}
Write $w\in\CC^d$ for the independent external frequency in
Theorem~\ref{thm:counter} and reserve $u$ for the frequency to
be chosen. We keep $V=(1,V_2,\ldots,V_l)$, with its free entries
in $\mathcal A_V$, and write $G(z,V,w)$ for the resulting map.

For each fixed $w$ the initial correction
$(w-\omega_P(z^2V))\cdot A'$ puts $w$ in the homological operator.
The subsequent corrections $\mu_j$ are all expressed in the same
initial actions $A'$. Thus the coefficient of the total counterterm is
\[
 w-\omega_P(z^2V)+\sum_{j\ge0}\mu_j(z,V,w)
       =w-G(z,V,w).
\]
This explains the fixed point equation. Solving $w=G(z,V,w)$
removes the entire correction, including the one made before the
first Newton step.

\paragraph{Contraction and regularity of the solution.}
Use the box $\mathcal U$, margin $d_0$ and radius $\rho$ fixed in
Section~\ref{sec:truncation}. Theorem~\ref{thm:counter} gives
\[
 \sup_{w\in\mathcal U}
 \big\|D_{\RR,w}^{\,j}\big(G(z,V,w)-\omega_P(z^2V)\big)\big\|
       \le C_j|z|^M,\qquad 0\le j\le p_* .
\]
Here $D_{\RR,w}$ differentiates in the real and imaginary parts of
$w$. The constants $C'_j$ in the preceding choice of $C_j$ are
independent of $\kappa$ and $s$. For $j\ge1$ the polynomial term
drops out. At fixed $w$ the differentiated functions are holomorphic
in $z$ and the free components of $V$.

To apply Corollary~\ref{cor:implicit}, recall that
$C_0\rho^M<d_0/2$ and $C_1\rho^M<1/2$. For $|z|<\rho$ the estimate
with $j=0$ shows that
$w\mapsto G(z,V,w)$ maps the closed ball
$\overline B(\omega_P(z^2V),d_0/2)$ into itself. Integrating
the first derivative along a segment in this ball gives
\[
 |G(z,V,w_1)-G(z,V,w_2)|\le\tfrac12|w_1-w_2| .
\]
Thus iteration from $w_0=\omega_P(z^2V)$ converges to the unique
fixed point in the ball. Denote it by $u_*(z,V)$. Substitution
in the zeroth order bound gives
\[
 u_*(z,V)=G(z,V,u_*(z,V)),\qquad
 |u_*(z,V)-\omega_P(z^2V)|\le C_0|z|^M .
\]
For real $z,V$ the initial frequency $w_0$ is real, and the
real structure of the data makes every iterate real. The same
holds for the limit.

The derivative in $w$ of $w-G(z,V,w)$ is invertible as a real
linear map. The Neumann series gives the uniform bound
\[
       \big\|(\Id-D_{\RR,w}G)^{-1}\big\|\le2 .
\]
Cauchy's formula in $(z,V)$ at fixed $w$, applied also to the real
$w$-derivatives, supplies the mixed derivatives needed by the real
implicit function theorem. It follows that $u_*$ is $C^{p_*}$ in
the real and imaginary parts of $(z,V)$. The local solutions agree
by uniqueness, since the fixed point lies in the interior of its ball.

\paragraph{Admissibility and complex linearity.}
Use the branch of $\sqrt{x_1}$ positive on the real ray to set
\[
 u(x)=u_*\bigl(\sqrt{x_1},x/x_1\bigr)
        =(\omega(x),\Omega(x))\in\CC^l\times\CC^{d-l}.
\]
The counterterm vanishes on the entire domain of this substitution.
The cutoff in the homological equation can still leave unsolved
Fourier modes. For the original Hamiltonian, \eqref{eq:counter-A1}
gives the normal form at points $u(x)\in\mathcal D$, where the weak
condition reads
\[
 |k\cdot\omega(x)+j\nu+m\cdot\Omega(x)|\ge\kappa K^{-\lambda},
 \qquad K=|k|_1+|j|+|m|_1>0,\qquad |m|_1\le2
\]
for $(k,j,m)\in\ZZ^l\times\ZZ\times\ZZ^{d-l}$. At such points the
fixed point equation reduces \eqref{eq:counter-A1} to
\[
 H_0\circ\Phi_{z,V,u(x)}
       =e+\nu E+u(x)\cdot A'+O_{\wt}(3).
\]
In particular, for real admissible parameters $\omega(x)$ gives the
actual tangential frequency of the torus.

To see the role of \eqref{eq:counter-A2}, let $\xi$ denote $z$ or a
free component of $V$. Differentiate the fixed point identity in the
ambient open domain using Wirtinger derivatives. The direct
$\dd_{\bar\xi}$ derivative of $G$ at fixed $w$ vanishes, so
\[
    (\Id-G_w)\dd_{\bar\xi}u_*
          =G_{\bar w}\,\overline{\dd_\xi u_*},
          \qquad w=u_*(z,V).
\]
Here $G_w$ and $G_{\bar w}$ are the Wirtinger matrices, and
$\|G_w\|\le\|D_{\RR,w}G\|<1/2$. At an admissible point
\eqref{eq:counter-A2} gives $G_{\bar w}=0$. Thus
$\dd_{\bar\xi}u_*=0$ there, and the holomorphic substitution from
$x$ to $(z,V)$ makes $D_{\RR}u(x)$ complex linear at that point.
This conclusion is pointwise. It supplies no open neighborhood of
admissible frequencies on which to apply Cauchy's formula to $u$.

\paragraph{The estimate on a complex ball.}
Recall that $x_s=sv$, $v_1=1$ and $L_*=M/2=q-\tfrac12$.
We claim that there are $c_1,s_0>0$ such that for $0<s<s_0$,
\begin{equation}
 \sup_{\substack{x\in\CC^l\\ |x-x_s|\le c_1s}}
    \big\|D_{\RR}^{\,i}(u-\omega_P)(x)\big\|
             \le C_i s^{L_*-i},\qquad 0\le i\le p_* .
 \tag{11}\label{eq:implicit-derivatives}
\end{equation}
The constants are independent of $s$. The estimate is for real
differentials on the full complex ball, including points at which
$u(x)$ fails the weak condition.

To apply Corollary~\ref{cor:scaled}, write
\[
 x=x_s+r_s\zeta,\qquad r_s=2c_1s,\qquad \zeta\in\CC^l,\quad |\zeta|<1 .
\]
The two parameters in the fixed point equation become
\[
 z_s(\zeta)=\sqrt{s}\sqrt{1+2c_1\zeta_1},\qquad
 V_s(\zeta)=\frac{v+2c_1\zeta}{1+2c_1\zeta_1}.
\]
For $0<c_1<1/4$ the real part of $1+2c_1\zeta_1$ exceeds $1/2$,
so the square root has a single holomorphic branch with value one
at $\zeta=0$. Also
\[
 V_s(\zeta)-v=\frac{2c_1(\zeta-\zeta_1v)}{1+2c_1\zeta_1},
 \qquad |V_s(\zeta)-v|\le 4c_1(1+|v|).
\]
We can therefore choose $c_1$ once to keep $V_s$ in the fixed
parameter neighborhood. Since $|z_s|\le C\sqrt{s}$, a single
choice of $s_0$ keeps $z_s$ in the amplitude disc. These are the
substitutions of Corollary~\ref{cor:scaled} with $h=\zeta$,
$\sigma=1/2$, $Z_s(\zeta)=\sqrt{1+2c_1\zeta_1}$ and the extra
complex parameters given by the last $l-1$ entries of $V_s$.
In particular $\sigma M=L_*$. We verify the derivative estimate
of that corollary here, keeping track of the order of differentiation
and substitution.

\paragraph{Cauchy estimates before insertion of the fixed point.}
For the rest of this proof put
\[
 \begin{aligned}
    P_s(\zeta)&=\omega_P(x_s+r_s\zeta),&
    B_s(\zeta,w)&=G(z_s(\zeta),V_s(\zeta),w)-P_s(\zeta),\\
    U_s(\zeta)&=u(x_s+r_s\zeta),&
    W_s(\zeta)&=U_s(\zeta)-P_s(\zeta).
 \end{aligned}
\]
We need to estimate the derivatives of $W_s$ in the equation
\[
          W_s(\zeta)=B_s\bigl(\zeta,P_s(\zeta)+W_s(\zeta)\bigr).
\]
First keep $w$ independent. For each choice of fixed real
directions $e_1,\ldots,e_j\in\RR^{2d}$, the $\CC^d$-valued function
\[
  \zeta\longmapsto D_{\RR,w}^{\,j} B_s(\zeta,w)[e_1,\ldots,e_j]
\]
is holomorphic by Theorem~\ref{thm:counter} and the holomorphic
substitution above. For $j=0$ this means $B_s$ itself.
Since $z_s^2 V_s=x_s+r_s\zeta$, the subtracted term $P_s$ is
exactly the polynomial frequency in Theorem~\ref{thm:counter}.
The bound for $G-\omega_P$ in that theorem gives
\[
 \sup_{|\zeta|<1,\ w\in\mathcal U}
       \|D_{\RR,w}^{\,j}B_s(\zeta,w)\|
       \le \widetilde C_j s^{M/2}=\widetilde C_j s^{L_*},
             \qquad 0\le j\le p_* .
\]
Here $\widetilde C_j=(1+2c_1)^{M/2}C_j$, because
$|z_s(\zeta)|^M\le (1+2c_1)^{M/2}s^{M/2}$. On the half ball
Cauchy's estimate now supplies bounds of this same order after
any fixed number of $\zeta$ derivatives. This argument holds
the external frequency fixed until all these estimates are available.

Write $D$ for real differentiation in $\zeta$. Since $P_s$ is
a fixed polynomial evaluated at $x_s+r_s\zeta$, its derivatives
are uniformly bounded. In the $i$th differentiated equation
for $W_s$, the only occurrence of $D^iW_s$ on the right is
$(D_{\RR,w} B_s)D^iW_s$. Every other term contains a derivative
of $B_s$ times a product of derivatives of $P_s$ and lower-order
derivatives of $W_s$. The inverse of $\Id-D_{\RR,w}B_s$ has
norm at most two. Starting from the value estimate, induction
gives $\|D^i W_s\|\le C s^{L_*}$ for $0\le i\le p_*$.
The change of variables costs $r_s^{-i}$, proving
\eqref{eq:implicit-derivatives}. The bound permits growth for
$i>L_*$. We need uniform smallness only for the first derivative.
The chosen square root and the implicit solution are common to
all these balls.

\subsection{Local inverses and agreement at adjacent scales}\label{sec:local-inverses}

We shall use the tangential frequency $b$ as a parameter in place
of the actions $x$. Write $x_s=sv$ and $\omega_s=\omega(x_s)$.
Since $\omega_P$ is a fixed polynomial with $\omega_P(0)=\alpha$,
the zeroth order estimate in \eqref{eq:implicit-derivatives} gives
\[
 u(x_s)=\omega_P(sv)+O(s^{L_*})=\alpha+O(s),
 \qquad \omega_s=\alpha_T+O(s).
\]
The derivative of $\omega$ may become singular in the limit $s\to0$.
We therefore need quantitative control of both the domain of each
inverse branch and the location of its values.

Recall the choices in Section~\ref{sec:truncation},
\[
 a=\beta+2,\qquad b'=a+\beta+1,\qquad b_*=b'+1,\qquad L_*-1>a .
\]
For small $s>0$ consider the two closed balls
\[
 \mathcal X_s=\{x\in\CC^l:|x-x_s|\le s^a\},\qquad
 \mathcal W_s=\{b\in\CC^l:|b-\omega_s|\le s^{b'}\}.
\]
We prove that $\omega$ is injective on $\mathcal X_s$, that
$\mathcal W_s\subset\omega(\mathcal X_s)$, and that the inverse
branch $x^{(s)}$ so obtained satisfies
\[
             \sup_{b\in\mathcal W_s}|x^{(s)}(b)-x_s|\le Cs^{a+1}.
\]
The extra factor $s$ relative to the radius of $\mathcal X_s$ will
allow us to compare inverse branches at consecutive scales. Throughout
the construction we identify $\CC^l$ with $\RR^{2l}$ and take real
differentials. In particular we may compose the complex linear
matrices $A_s,C_s$ with operators that are only real linear.

\paragraph{Relative error in the tangential derivative.}
Since $a>1$, we have $s^a<c_1s$ for all sufficiently small $s$.
Thus \eqref{eq:implicit-derivatives} holds throughout $\mathcal X_s$.
Use the two blocks
\[
 A_s=D_x\omega_{P,T}(x_s),\qquad C_s=D_x\omega_{P,N}(x_s)
\]
to write
\[
 D_{\RR}\omega(x)=A_s+\Delta_s(x),\qquad
 D_{\RR}\Omega(x)=C_s+\Delta'_s(x).
\]
There are two sources of error. For the tangential block we have
\[
 \Delta_s(x)
   =D_{\RR}(\omega-\omega_{P,T})(x)
       +\bigl(D_x\omega_{P,T}(x)-D_x\omega_{P,T}(x_s)\bigr).
\]
The first term is bounded by $Cs^{L_*-1}$ by
\eqref{eq:implicit-derivatives} with $i=1$. For the second, the
fundamental theorem of calculus along the segment from $x_s$ to $x$
gives
\[
 \begin{aligned}
 D_x\omega_{P,T}(x)-D_x\omega_{P,T}(x_s)
   &=\int_0^1 D_x^2\omega_{P,T}(x_s+t(x-x_s))[x-x_s,\,\cdot\,]\,dt .
 \end{aligned}
\]
The integrand has norm at most $C|x-x_s|$ since the polynomial
$\omega_{P,T}$ has bounded second derivatives on a fixed neighborhood
of the origin. The same argument for the normal block gives
\[
 \sup_{\mathcal X_s}\bigl(\|\Delta_s\|+\|\Delta'_s\|\bigr)
        \le C(s^{L_*-1}+s^a)\le C's^a .
\]

Small absolute errors can destroy invertibility when $A_s$ tends to
a singular matrix. Even in dimension one, a perturbation $-s^3$
would cancel a derivative $s^3$. We use the relative error instead.
Section~\ref{sec:truncation} gives
$\|A_s^{-1}\|\asymp s^{-\eta}\le C s^{-\beta}$ since
$0\le\eta\le\beta$. Consequently
\[
 \sup_{\mathcal X_s}\|A_s^{-1}\Delta_s\|
       \le Cs^{a-\beta}=Cs^2<\tfrac14
\]
after decreasing the upper bound on $s$. Factoring
$D_{\RR}\omega=A_s(\Id+A_s^{-1}\Delta_s)$ and using the Neumann
series, we obtain
\[
 \big\|(D_{\RR}\omega(x))^{-1}\big\|
 \le \frac{\|A_s^{-1}\|}{1-\|A_s^{-1}\Delta_s(x)\|}
 \le \tfrac43\|A_s^{-1}\|\le Cs^{-\beta}
 \qquad (x\in\mathcal X_s).
\]
This proves local invertibility at each point. To compare two
preimages later, we need injectivity on the whole ball.

\paragraph{Injectivity on the action ball.}
Set $x=x_s+s^aX$. The linear approximation to
$\omega(x)-\omega_s$ supplied by the polynomial is $s^a A_s X$.
Applying the inverse of this linear map to the frequency increment,
define
\[
 \mathcal F_s(X)=s^{-a}A_s^{-1}
       \bigl(\omega(x_s+s^aX)-\omega_s\bigr)=X+f_s(X),
              \qquad |X|\le1 .
\]
We have $f_s(0)=0$. The two factors $s^{-a}$ and $s^a$ cancel
upon differentiation, giving
\[
 \begin{aligned}
 D_{\RR}\mathcal F_s(X)
   &= A_s^{-1}D_{\RR}\omega(x_s+s^aX)
    =\Id+A_s^{-1}\Delta_s(x_s+s^aX),\\
 \sup_{|X|\le1}\|D_{\RR}f_s(X)\|&\le Cs^2<\tfrac14 .
 \end{aligned}
\]
If $|X_1|,|X_2|\le1$, the segment joining them lies in the unit ball.
Integration along that segment yields
\[
 |f_s(X_1)-f_s(X_2)|\le\tfrac14|X_1-X_2|.
\]
By the reverse triangle inequality,
\[
 |\mathcal F_s(X_1)-\mathcal F_s(X_2)|
   \ge |X_1-X_2|-|f_s(X_1)-f_s(X_2)|
   \ge\tfrac34|X_1-X_2|.
\]
Thus $\mathcal F_s$ is injective on the closed unit ball. Undoing
the two invertible affine changes proves injectivity of $\omega$
on $\mathcal X_s$.

\paragraph{Solving for the actions and locating the inverse image.}
Given $b$, put
\[
                     Y=s^{-a}A_s^{-1}(b-\omega_s).
\]
The equation $\omega(x)=b$ is equivalent to $\mathcal F_s(X)=Y$,
or $X=T_Y(X)$ with $T_Y(X)=Y-f_s(X)$. For $|Y|\le1/2$ and
$|X|\le1$ we have
\[
 |T_Y(X)|\le |Y|+|f_s(X)-f_s(0)|
              \le\tfrac12+\tfrac14|X|\le\tfrac34 .
\]
Moreover $|T_Y(X_1)-T_Y(X_2)|\le |X_1-X_2|/4$. The contraction
principle gives a unique solution on the closed unit ball, and at
this solution
\[
 |X|\le |Y|+\tfrac14|X|,\qquad |X|\le\tfrac43|Y|.
\]
For $b\in\mathcal W_s$ the choice of $b'$ gives
\[
 |Y|\le s^{-a}\|A_s^{-1}\|\,s^{b'}
       \le Cs^{b'-a-\beta}=Cs<\tfrac12 .
\]
Hence $x^{(s)}(b)=x_s+s^aX$ is the unique solution in $\mathcal X_s$.
The bound for $X$ gives the more precise estimate
\[
 \begin{aligned}
 |x^{(s)}(b)-x_s|
 &\le\tfrac43\|A_s^{-1}\|\,|b-\omega_s|\\
 &\le Cs^{b'-\beta}=Cs^{a+1}.
 \end{aligned}
\]
Thus the exponent $a+\beta$ compensates for the rescaling of the
actions and the possible growth of the inverse matrix. Increasing this
exponent by one gives $b'=a+\beta+1$ and makes the ratio of the
last bound to the radius $s^a$ of $\mathcal X_s$ tend to zero.

\paragraph{Regularity and real parameters.}
For all sufficiently small $s$ we use the open neighborhood
\[
 \mathcal W_s^+=\{b\in\CC^l:|b-\omega_s|<2s^{b'}\}
       \supset\mathcal W_s .
\]
Throughout this ball,
\[
 |Y|\le 2s^{b'-a}\|A_s^{-1}\|\le Cs<1/2,\qquad
 |x^{(s)}(b)-x_s|\le\tfrac43 s^a|Y|\le Cs^{a+1}
\]
after enlarging the constants. In particular the preimages lie in
the interior of $\mathcal X_s$. The real inverse function
theorem at each preimage gives a local $C^{p_*}$ inverse. All these
local inverses with values in $\mathcal X_s$ agree wherever their
domains overlap, by the injectivity just proved. Differentiating
$\omega(x^{(s)}(b))=b$ gives
\[
 D_{\RR}x^{(s)}(b)
       =\bigl(D_{\RR}\omega(x^{(s)}(b))\bigr)^{-1},
 \qquad \|D_{\RR}x^{(s)}(b)\|\le Cs^{-\beta}.
\]
For real $b\in\mathcal W_s^+$, both $Y$ and the iterates of $T_Y$
starting at zero are real. Thus $x^{(s)}(b)$ is real, and each coordinate satisfies
\[
                  x_i^{(s)}(b)\ge s(v_i-Cs^a)>0
\]
for small $s$, since the chosen ray has $v_i>0$.

\paragraph{The normal frequency as a function of the tangential frequency.}
Define $\Omega_s(b)=\Omega(x^{(s)}(b))$, so that
$u(x^{(s)}(b))=(b,\Omega_s(b))$. When $l=d$ the normal block is
empty. For $l<d$, evaluate $\Delta_s,\Delta'_s$ at $x^{(s)}(b)$.
The chain rule gives
\[
 D_{\RR}\Omega_s(b)
    =D_{\RR}\Omega(x^{(s)}(b))D_{\RR}x^{(s)}(b)
    =(C_s+\Delta'_s)(A_s+\Delta_s)^{-1}.
\]
To compare this expression with the polynomial slope, first
multiply the difference on the right by $A_s+\Delta_s$. We obtain
the exact cancellation
\[
 \begin{aligned}
 (D_{\RR}\Omega_s(b)-C_sA_s^{-1})(A_s+\Delta_s)
   &= C_s+\Delta'_s-C_sA_s^{-1}(A_s+\Delta_s)\\
   &= \Delta'_s-C_sA_s^{-1}\Delta_s .
 \end{aligned}
\]
By Section~\ref{sec:truncation}, $C_sA_s^{-1}=B_0+O(s)$ is bounded.
Thus the norm of the last line is at most $Cs^a$. Multiplication
on the right by $(A_s+\Delta_s)^{-1}$ costs at most $Cs^{-\beta}$.
Uniformly for $b\in\mathcal W_s$ this proves
\begin{equation}
 \begin{aligned}
 D_{\RR}\Omega_s(b)
    &=C_sA_s^{-1}
       +(\Delta'_s-C_sA_s^{-1}\Delta_s)(A_s+\Delta_s)^{-1}\\
    &=C_sA_s^{-1}+O(s^{a-\beta})
      =B_0+O(s).
 \end{aligned}
 \tag{12}\label{eq:normal-slope}
\end{equation}
The perturbation of the polynomial slope is $O(s^2)$. The
$O(s)$ term in \eqref{eq:normal-slope} comes from the polynomial
slope itself. Estimating $C_s$ and $A_s^{-1}$ separately in the
correction would give only
\[
 \|C_s\|\|A_s^{-1}\|\|\Delta_s\|\|(A_s+\Delta_s)^{-1}\|
        \le Cs^{a-2\beta}=Cs^{2-\beta}.
\]
This bound need not tend to zero. The mixed minors in
Section~\ref{sec:truncation} give the uniform bound for the product
$C_sA_s^{-1}$ that avoids this loss.

The leading matrix $B_0$ acts complex linearly. For the full
differentials we also have a pointwise conclusion. At any $b$
such that $(b,\Omega_s(b))\in\mathcal D$, Corollary~\ref{cor:implicit}
and Section~\ref{sec:implicit-frequency} give complex linearity of
$D_{\RR}u(x^{(s)}(b))$. Its tangential block commutes with multiplication
by $\ii$, and so does its inverse. Hence $D_{\RR}x^{(s)}(b)$ and,
by composition, $D_{\RR}\Omega_s(b)$ are complex linear there.
Section~\ref{sec:arithmetic} will use this fact on open subsets of
one-dimensional complex slices on which every point is admissible.

\paragraph{Overlap of consecutive frequency balls.}
Choose $s_1\in(0,1)$ sufficiently small for the preceding estimates
and set
\[
                s_{j+1}=s_j-s_j^{\,b_*+2}.
\]
This sequence is positive and strictly decreasing. Its limit
$s_\infty$ satisfies $s_\infty^{b_*+2}=0$, so $s_j\to0$.
Write $s=s_j$ and $s'=s_{j+1}$. Then
\[
 \frac{s'}s=1-s^{b_*+1}\longrightarrow1,\qquad
 |x_s-x_{s'}|=|v|s^{b_*+2}.
\]
The segment between $x_s$ and $x_{s'}$ lies in the ball of
\eqref{eq:implicit-derivatives} about $x_s$. The first derivative
of $\omega$ is bounded there independently of $s$, by the same
estimate and boundedness of the polynomial derivative. Integrating
along this segment gives
\[
 |\omega_s-\omega_{s'}|\le C|x_s-x_{s'}|
                  \le C s^{b_*+2}=C s^{b'+3}.
\]
In units of the radius $s^{b'}$ of $\mathcal W_s$, the displacement
of the centers is $O(s^3)$ and the second radius is
$(s'/s)^{b'}=1+o(1)$. For any fixed $0<\theta<1$, the ball about
$\omega_s$ of radius $\theta s^{b'}$ is therefore contained in both
frequency balls for small $s$. Indeed,
$\theta s^{b'}+|\omega_s-\omega_{s'}|<(s')^{b'}$ eventually.
It follows by letting $\theta$ increase to one that the intersection
occupies a fraction tending to one of each ball. Even at the smaller
radius $s^{b_*}$ used in Section~\ref{sec:arithmetic}, the relative
displacement is only $O(s^2)$.

\paragraph{Uniqueness on the overlap.}
Overlap in the frequency space alone does not identify two inverse
branches. For example, $t\mapsto t^2$ has two distinct local inverses
$\sqrt b$ and $-\sqrt b$ near $b=1$. In our setting we must verify
that the two preimages solve the same equation and belong to a
common set of injectivity.

First, the finite normalization $\widehat\Lambda$, the amplitude
disc, the branch of $\sqrt{x_1}$ and the implicit solution $u_*$
were all fixed before choosing the sequence of scales. At every
scale $\omega$ is the tangential component of the single map
\[
                  u(x)=u_*\bigl(\sqrt{x_1},x/x_1\bigr).
\]
The Newton iteration has already converged. Only the centers and
the domains used for inversion vary with $s$.

Now take any $b\in\mathcal W_s\cap\mathcal W_{s'}$ and set
$x=x^{(s)}(b)$ and $x'=x^{(s')}(b)$. Then
$\omega(x)=\omega(x')=b$. We know that $x\in\mathcal X_s$, while
the estimate at scale $s'$ initially locates $x'$ relative to
$x_{s'}$. To compare the two preimages, measure both distances
from $x_s$. Since $s'<s$,
\[
 \begin{aligned}
 |x'-x_s|
    &\le |x'-x_{s'}|+|x_{s'}-x_s|\\
    &\le C(s')^{a+1}+|v|s^{b_*+2}\\
    &\le s^a\bigl(Cs+|v|s^{\beta+4}\bigr)<s^a .
 \end{aligned}
\]
Here $b_*+2-a=\beta+4$ and the expression in parentheses tends to
zero. Thus $x'$ also lies in $\mathcal X_s$. Injectivity of $\omega$
on this one ball forces $x'=x$. Applying the same normal component
$\Omega$ to both points proves
\[
 \boxed{\displaystyle
 x^{(s')}(b)=x^{(s)}(b),\qquad \Omega_{s'}(b)=\Omega_s(b)
 \quad (b\in\mathcal W_s\cap\mathcal W_{s'}).}
\]
The equality holds on the full intersection of the complex balls,
before we restrict $b$ by the weak divisor condition. The proof
requires no injectivity of $\omega$ on the union of all the action
balls.

This exact agreement will allow us to apply
Lemma~\ref{lem:propagation}. In the coordinates of
Section~\ref{sec:arithmetic}, the same $w=(p,r)$ determines the same
$b=\nu p/r$ at both scales. Thus $F_s(w)=(r/\nu)(b,\nu,\Omega_s(b))$ agrees with
$F_{s'}(w)$ on the overlap. For every polynomial $P$ we have there
\[
        P(w,F_s(w))=0\quad\Longrightarrow\quad P(w,F_{s'}(w))=0.
\]
A bound $F_s-F_{s'}=O(s^N)$ for every $N$ would be insufficient
for this implication.

\section{From short normal indices to a full Diophantine bound}
\label{sec:arithmetic}

We have solved $u=G$ on an open set. To obtain the conjugacy
for the original Hamiltonian we must check the weak divisor
inequalities at the actual values $(b,\Omega_s(b))$. To use the
resulting torus as a new reference we need the full Diophantine
condition. The two tests concern the same frequencies.

For example, with one tangential angle and two remaining oscillators,
put $a=kb+j\nu$ and $\Omega_s=(\Omega_1,\Omega_2)$. The divisors
in the Newton equations, apart from the zero index, are
\[
 a,\qquad a\pm\Omega_i,\qquad a\pm2\Omega_i,\qquad
 a\pm\Omega_1\pm\Omega_2 .
\]
Indeed, the normal monomials through weight two contain at most two
oscillator factors. A future normalization about the new torus can
also involve $a+m_1\Omega_1+m_2\Omega_2$ with arbitrary integers
$m_1,m_2$. The derivative $k+m_1\Omega'_1+m_2\Omega'_2$ may then
be small even for large $|k|$. We estimate the measure of resonant
strips directly for the first list. We then compare each integer linear form with its value at
the preceding reference frequency. This comparison gives the full
bound without a uniform estimate for the order of contact with
resonances.

Set $L=l+1$, $D=d+1$ and
$\alpha_*=(\alpha_T,\nu,\alpha_N)\in\RR^D$, in the ordering of
Section~\ref{sec:frequency}. The coordinate $j$ of a Fourier index
ranges over all integers. We also use the time component to choose
the directions of complex continuation.

\subsection{Homogeneous coordinates at a fixed time frequency}\label{sec:homogeneous}

Section~\ref{sec:local-inverses} allows us to use $b$ as the
tangential frequency. For $b\in\mathcal W_s$ the joint frequency
and the corresponding divisor are
\[
 U_s(b)=(b,\nu,\Omega_s(b)),\qquad
 d_{k,j,m}(b)=k\cdot b+j\nu+m\cdot\Omega_s(b).
\]
The time angle satisfies $\dot\varphi=\nu$ throughout the
construction. We explain why it is useful to introduce a variable
in the time component of the frequency vector even though $\nu$
is prescribed.

\paragraph{The difficulty with fixed spatial directions.}
On the real parameter ball, \eqref{eq:normal-slope} gives, for
$\xi\in\RR^l$,
\[
 \dd_\xi d_{k,j,m}(b)
      =(k^t+m^tB_0)\xi+O(s|m|\,|\xi|).
\]
For a measure estimate in the whole ball one can often choose a
direction separately for each index. Here we also need estimates
on every nonempty section in each of a fixed set of directions.
The same directions will be used for complex continuation in
Section~\ref{sec:cones} and for propagation in
Lemma~\ref{lem:propagation}. The Diophantine condition (7) constrains
the values of the reference frequencies, but it allows $B_0$ to have
entirely rational entries. For an affine normal frequency, spatial
differentiation loses all information carried by the constant term.

\paragraph{A common rescaling of all frequency components.}
Multiplying a vector by a nonzero scalar preserves the zeros of
every linear form on that vector. We apply this observation to
$U_s(b)$ with scalar $r/\nu$ and use $p=(r/\nu)b$ for the first
$l$ components. Thus for $w=(p,r)\in\CC^l\times\CC$ near
$(\omega_s,\nu)$ we put
\begin{equation}
 \begin{aligned}
 b&=\frac{\nu p}{r},\qquad
 V_s(w)=\frac r\nu\Omega_s\!\left(\frac{\nu p}{r}\right),\\
 F_s(w)&=(p,r,V_s(w))=\frac r\nu(b,\nu,\Omega_s(b)).
 \end{aligned}
 \tag{13}\label{eq:homogeneous}
\end{equation}
In particular $F_s(b,\nu)=U_s(b)$. For $n=(k,j)\in\ZZ^L$ and
$m\in\ZZ^{d-l}$ the corresponding linear form satisfies
\[
 \begin{aligned}
 n\cdot w+m\cdot V_s(w)
   &= k\cdot p+jr+\frac r\nu m\cdot\Omega_s(b)\\
   &=\frac r\nu\,d_{k,j,m}(b).
 \end{aligned}
\]
When $1/2\le |r/\nu|\le2$, a lower bound on the modulus of either
divisor gives half that bound on the modulus of the other. The Hamiltonian and
the counterterm equations retain the coefficient $\nu$ of $E$.
The variable $r$ enters only in the arithmetic analysis of the
frequency map already constructed. We may use it even for
autonomous data. In the autonomous chains of
Section~\ref{sec:termination} only $j=0$ occurs in the
homological equations, while the arithmetic conditions still
range over every $j\in\ZZ$.

There are two different ways to vary $r$. At fixed $b$ we must
vary $p$ proportionally to $r$. Indeed, whenever both arguments
belong to the domain and $\zeta\ne0$,
\[
 \frac{\nu(\zeta p)}{\zeta r}=b,\qquad
 F_s(\zeta p,\zeta r)=\zeta F_s(p,r).
\]
This radial change preserves every resonance. At fixed $p$, on the
other hand, varying $r$ changes $b$ according to $\dd_r b=-b/r$.
To see what this contributes, take an affine normal frequency
$\Omega(b)=B_0b+c$. Its homogeneous extension is
\[
       V(p,r)=\frac r\nu\left(B_0\frac{\nu p}{r}+c\right)
             =B_0p+\frac c\nu r .
\]
The intercept $c$ now contributes a column $c/\nu$ to the
derivative. The affine map with slope $B_0$ passing through
$(\alpha_T,\alpha_N)$ has intercept $\alpha_N-B_0\alpha_T$.
This predicts the last column of the limiting matrix below.

\paragraph{Domain of the substitution.}
Return to the general map and let $R=s^{b_*}$, where $b_*=b'+1$.
For any fixed $C>0$ consider the complex ball
\[
                         |w-(\omega_s,\nu)|\le CR .
\]
For sufficiently small $s$ we have $1/2\le|r/\nu|\le2$ on this
ball. Since $\omega_s=\alpha_T+O(s)$ is bounded, the identity
\[
 b-\omega_s=\frac{\nu}{r}(p-\omega_s)
                        -\frac{r-\nu}{r}\omega_s
\]
gives $|b-\omega_s|\le C'R=C's\,s^{b'}<s^{b'}$. Consequently $b$
lies in the domain $\mathcal W_s$ of the inverse branch from
Section~\ref{sec:local-inverses}. This is the reason for leaving
a power of $s$ between the two radii. It allows any fixed enlargement
of the balls used for complex continuation.

On this domain $x^{(s)}(b)=sv+O(s^{a+1})$. Evaluating
\eqref{eq:implicit-derivatives} at that point and using polynomiality
of $\omega_P$ gives
\[
 (b,\Omega_s(b))
    =\omega_P(x^{(s)}(b))+O(s^{L_*})
    =(\alpha_T,\alpha_N)+O(s).
\]
Since $r/\nu=1+O(R)$, we have $F_s(w)=\alpha_*+O(s)$ uniformly.
These estimates only use values in $\mathcal W_s$. The point
$\alpha_T$ itself need not belong to that ball.

\paragraph{The real differential and the uniform error.}
For a complex increment $(a',t)\in\CC^l\times\CC$ we differentiate
along the real line $w+\epsilon(a',t)$ at $\epsilon=0$. The quotient
rule and the chain rule in \eqref{eq:homogeneous} give
\[
 \begin{aligned}
 D_{\RR}b(w)[a',t]
    &=\frac{\nu}{r}a'-\frac{\nu p}{r^2}t
      =\frac{\nu}{r}\left(a'-\frac{bt}{\nu}\right),\\
 D_{\RR}V_s(w)[a',t]
    &=\frac{t}{\nu}\Omega_s(b)
     +\frac r\nu D_{\RR}\Omega_s(b)
          \left[\frac{\nu}{r}\left(a'-\frac{bt}{\nu}\right)\right].
 \end{aligned}
\]
The differential of $\Omega_s$ on this ball is a priori only real
linear. If $r$ is complex, one cannot cancel the scalar factors
on opposite sides of this differential. For instance, conjugation
$Tz=\overline z$ is real linear and $T(\ii z)=-\ii Tz$.

We therefore apply \eqref{eq:normal-slope} first, writing
\[
 D_{\RR}\Omega_s(b)=B_0+\mathcal R_s(b),\qquad
        \sup_{b\in\mathcal W_s}\|\mathcal R_s(b)\|\le C_0s .
\]
The real matrix $B_0$ acts complex linearly, so the two scalar
factors cancel in its contribution. This gives the exact formula
\[
 \begin{aligned}
 D_{\RR}V_s(w)[a',t]
   ={}&B_0a'+\frac{t}{\nu}\bigl(\Omega_s(b)-B_0 b\bigr)\\
      &+\frac r\nu\mathcal R_s(b)
             \left[\frac{\nu}{r}\left(a'-\frac{bt}{\nu}\right)\right].
 \end{aligned}
\]
Subtracting $B_0a'+t(\alpha_N-B_0\alpha_T)/\nu$ leaves the exact
remainder
\[
 \frac{t}{\nu}\bigl(\Omega_s(b)-\alpha_N-B_0(b-\alpha_T)\bigr)
 +\frac r\nu\mathcal R_s(b)
        \left[\frac{\nu}{r}\left(a'-\frac{bt}{\nu}\right)\right].
\]
The first term is bounded by $C_1s|t|$ because both
$\Omega_s(b)-\alpha_N$ and $b-\alpha_T$ are $O(s)$. For the second
term the real operator norm gives the bound
\[
 \left|\frac r\nu\right|\|\mathcal R_s(b)\|
 \left|\frac{\nu}{r}\right|
 \left(|a'|+\frac{|b|}{\nu}|t|\right)
       \le C_2s(|a'|+|t|).
\]
Only absolute values of the scalar factors enter this estimate.
Taking the supremum over real unit increments in
$\CC^{l+1}\simeq\RR^{2l+2}$ proves
\begin{equation}
 D_{\RR}V_s(w)=B^++O(s),\qquad
 B^+=\left[B_0,\frac{\alpha_N-B_0\alpha_T}{\nu}\right]
       \in\RR^{(d-l)\times L}.
 \tag{14}\label{eq:augmented-slope}
\end{equation}
The error is uniform in real operator norm on
$|w-(\omega_s,\nu)|\le CR$ for each fixed $C$. No small-divisor
condition on $b$ has been used to obtain this estimate.

\paragraph{An irrational entry in every nonzero integer combination of rows.}
Write $\bar\alpha=\binom{\alpha_T}{\nu}\in\RR^L$, so that
$\alpha_*=(\bar\alpha,\alpha_N)$ in the chosen order. The last
column in \eqref{eq:augmented-slope} gives the exact identity
\[
 B^+\bar\alpha
    =B_0\alpha_T+\frac{\alpha_N-B_0\alpha_T}{\nu}\,\nu
    =\alpha_N .
\]
Equivalently, the linear map $w\mapsto(w,B^+w)$ sends
$\bar\alpha$ to the full reference vector $\alpha_*$. The same identity follows from homogeneity. Differentiating
$V_s(\zeta w)=\zeta V_s(w)$ in real $\zeta$ at $\zeta=1$ gives
$D_{\RR}V_s(w)[w]=V_s(w)$. At $w=(\omega_s,\nu)$ the two sides
converge respectively to $B^+\bar\alpha$ and $\alpha_N$.

Suppose that $0\ne m\in\ZZ^{d-l}$ and that every entry of $m^tB^+$
is rational. Clearing all denominators at once gives $q\in\ZZ_{>0}$
and $a\in\ZZ^L$ with $qm^tB^+=a^t$. Multiplying by $\bar\alpha$
on the right yields
\[
 a^t\bar\alpha=qm^tB^+\bar\alpha=qm^t\alpha_N,
 \qquad (-a,qm)\cdot\alpha_*=0.
\]
Since $qm\ne0$, condition (7) gives instead
\[
 |(-a,qm)\cdot\alpha_*|
 \ge \gamma_0\bigl(|a|_1+q|m|_1\bigr)^{-\tau_0}>0 .
\]
This contradiction proves
\[
       \boxed{\displaystyle m^tB^+\notin\mathbb Q^L
                     \quad(0\ne m\in\ZZ^{d-l}).}
\]
Only rational independence of the components of $\alpha_*$ was
needed here. In particular, if $m^tB_0$ is rational in every entry,
the last entry $(m^t\alpha_N-m^tB_0\alpha_T)/\nu$ must be irrational.
For $l=d$ there are no normal rows and the assertion is vacuous.

\paragraph{Consequences for integer directions.}
For each nonzero $m\in\ZZ^{d-l}$ let
\[
 H_m=\Span_{\RR}\{e\in\ZZ^L:m^tB^+e\in\ZZ\}.
\]
If $H_m=\RR^L$, we could form an invertible matrix $M$ from $L$
integer columns satisfying $m^tB^+e\in\ZZ$. Then
$m^tB^+M$ would be an integer row, and
$M^{-1}=\operatorname{adj}(M)/\det M$ would have rational entries.
This would make $m^tB^+=(m^tB^+M)M^{-1}$ rational, a contradiction.
Thus $H_m$ is a proper subspace for each $m\ne0$.

For any $e\in\ZZ^L$ outside $H_m$ and any $n\in\ZZ^L$, integrality
of $n\cdot e$ gives
\[
 |n\cdot e+m^tB^+e|\ge\dist(m^tB^+e,\ZZ)>0 .
\]
By \eqref{eq:augmented-slope} the directional derivative of
$n\cdot w+m\cdot V_s(w)$ differs from the expression inside the
absolute value by at most $Cs|m|\,|e|$. The term $n\cdot w$ is
exactly linear, so this error is independent of the size of $n$.
For the finite list $0<|m|_1\le2$ we shall choose a single basis
of integer directions $e_i$ with a common separation $2\delta>0$
in (15). For small $s$ this gives, simultaneously for all $n$,
\[
 \big|\dd_{e_i}\big(n\cdot w+m\cdot V_s(w)\big)\big|
            \ge 2\delta-Cs\ge\delta .
\]
For $m=0$ the slope is the integer $n\cdot e_i$. If it vanishes,
the divisor is constant on that line. The comparison argument in
Appendix~\ref{sec:comparison} will handle unrestricted normal indices
separately.

\paragraph{Returning to the prescribed time frequency.}
The auxiliary coordinate can be removed after the measure estimate.
Indeed, if a compact set of good real $(p,r)$ has positive
$(l+1)$-dimensional measure, Fubini's theorem gives some $r_*>0$
for which the section in $p$ has positive $l$-dimensional measure.
There is no need to assume this for the particular section $r=\nu$.
On the selected section the map $p\mapsto b=\nu p/r_*$ multiplies
measure by $(\nu/r_*)^l$, and
\[
                   U_s(b)=\frac{\nu}{r_*}F_s(p,r_*).
\]
Thus every resulting frequency vector has time component exactly
$\nu$. Proposition~\ref{prop:slice} carries out this step with
uniform divisor bounds.

\subsection{Choice of lines and measure of the weakly admissible set}\label{sec:weak-measure}

We need two estimates for the same set of parameters. The first
controls the fraction excluded from a whole box. In proving it we
can choose a direction separately for each divisor. The second
controls the fraction excluded from \emph{every nonempty section}
in each of a fixed set of directions. For this estimate we must
choose the line before we examine any of the divisors. We begin
by choosing the directions once for all scales.

\paragraph{Integer directions from a Vandermonde matrix.}
Let $L=l+1$ and put
\[
 \mathcal M=\{m\in\ZZ^{d-l}:0<|m|_1\le2\}.
\]
Suppose first that $l<d$. For each $m\in\mathcal M$ the space
\[
 H_m=\Span_{\RR}\{e\in\ZZ^L:m^tB^+e\in\ZZ\}
\]
is a proper subspace by Section~\ref{sec:homogeneous}. Choose a
nonzero real linear functional $\ell_m$ vanishing on $H_m$.
For $u\in\ZZ$ consider the integer column
\[
                    e(u)=(1,u,\ldots,u^{L-1})^t.
\]
If $e(u)\in H_m$, then
\[
        0=\ell_m(e(u))=\sum_{j=1}^L c_{m,j}u^{j-1},
\]
where $c_{m,1},\ldots,c_{m,L}$ are the coefficients of $\ell_m$.
Since at least one coefficient is nonzero, this polynomial has at
most $L-1$ roots. There are only finitely many $m$ in $\mathcal M$.
We may therefore choose $L$ distinct integers $u_1,\ldots,u_L$
avoiding all these roots. Set $e_i=e(u_i)$ and $P=(e_1,\ldots,e_L)$.
The Vandermonde determinant gives
\[
 \det P=
 \begin{vmatrix}
  1&1&\cdots&1\\
  u_1&u_2&\cdots&u_L\\
  \vdots&\vdots&&\vdots\\
  u_1^{L-1}&u_2^{L-1}&\cdots&u_L^{L-1}
 \end{vmatrix}
 =\prod_{1\le i<j\le L}(u_j-u_i)\ne0 .
\]
Thus the columns form a basis of $\RR^L$. Moreover $e_i\notin H_m$
implies $m^tB^+e_i\notin\ZZ$. The finitely many distances
$\dist(m^tB^+e_i,\ZZ)$ are all positive. Taking $\delta$ to be
half their minimum yields
\begin{equation}
 \dist(m^tB^+e_i,\ZZ)\ge2\delta
      \qquad (1\le i\le L,\ 0<|m|_1\le2).
 \tag{15}\label{eq:line-separation}
\end{equation}
If $l=d$, the list $\mathcal M$ is empty and we take the standard
basis and $\delta=1/2$. In either case all constants below may
depend on the fixed basis and on $\delta$.

\paragraph{The parameter box and the weak inequalities.}
Put $w_s=(\omega_s,\nu)$ and $R=s^{b_*}$. Use real coordinates
$t=(t_1,\ldots,t_L)^t$ in the box
\[
 Q_s=\{w_s+Pt:t\in[-R,R]^L\},\qquad
 |Q_s|=|\det P|(2R)^L.
\]
The determinant need not be $\pm1$. Its absolute value enters both
the volume of a subset of the box and the volume of the box itself,
so it cancels in relative measures. Since $|Pt|\le R\sum_i|e_i|$,
the estimates in Section~\ref{sec:homogeneous} hold on $Q_s$ for
all sufficiently small $s$.

For $n=(k,j)\in\ZZ^L$ and $m\in\ZZ^{d-l}$ write
\[
 K=|n|_1+|m|_1,\qquad D_{n,m}(w)=n\cdot w+m\cdot V_s(w).
\]
Let $E_s$ consist of the points $w\in Q_s$ satisfying
\begin{equation}
 |D_{n,m}(w)|\ge\gamma K^{-\lambda}
 \quad\text{for all } K>0,\quad |m|_1\le2,\qquad
 \gamma=\gamma_0/16 .
 \tag{16}\label{eq:weak-set}
\end{equation}
This is a closed subset of $Q_s$. Since $|\nu/r|\ge1/2$,
\eqref{eq:homogeneous} gives the weak inequalities for the physical
frequencies with constant $\gamma/2>\kappa$. These indices suffice
for the center equations and the homogeneous normal equation at
$\delta J=0$. Terms of type $JZ$ may still couple the full variations
until weight three has been removed.

\paragraph{The first possible resonances.}
For each index in \eqref{eq:weak-set} let
\[
 \mathcal R_{n,m}=
       \{w\in Q_s:|D_{n,m}(w)|<\gamma K^{-\lambda}\}.
\]
If $w\in\mathcal R_{n,m}$, the Diophantine bound (7) and the
uniform estimate $F_s(w)=\alpha_*+O(s)$ give
\[
 \begin{aligned}
 \gamma_0K^{-\tau_0}
   &\le |(n,m)\cdot\alpha_*|\\
   &\le |D_{n,m}(w)|+
           |(n,m)\cdot(\alpha_*-F_s(w))|\\
   &\le\gamma K^{-\lambda}+CsK .
 \end{aligned}
\]
Recall that $\lambda>l+b_*(\tau_0+1)>\tau_0$. For $K\ge1$ the
first term in the last line is at most $\gamma_0K^{-\tau_0}/16$.
It follows that
\[
 \frac{15\gamma_0}{16}K^{-\tau_0}\le CsK,\qquad
 \mathcal R_{n,m}\ne\varnothing
       \ \Longrightarrow\ K\ge H_s:=c s^{-1/(\tau_0+1)} .
\]
Thus the first possible index size tends to infinity as $s$ tends
to zero. This lower cutoff will compensate for the factor $R^{-1}$
that appears when we divide an excluded length by the side length
of the shrinking box.

\paragraph{A one-dimensional estimate.}
If $g$ is a real $C^1$ function on an interval $I$ and
$|g'|\ge A>0$ there, then
\[
         |\{t\in I:|g(t)|<\varepsilon\}|
                 \le\frac{2\varepsilon}{A}.
\]
Indeed, the derivative has constant sign, so the set is an interval
if nonempty. For any two of its points $t_1,t_2$ the mean value
theorem gives $A|t_1-t_2|\le |g(t_1)-g(t_2)|<2\varepsilon$.
We will apply this estimate twice, with different lower bounds
for the derivative.

\paragraph{Measure in the whole box.}
Fix an index for which $\mathcal R_{n,m}$ is nonempty.
As $K\ge H_s$ and $|m|_1\le2$, we have $|n|_1\ge K/2$ for small
$s$. The components of $P^tn$ are $n\cdot e_i$. Invertibility of
$P^t$ gives
\[
  |n|_1\le C_P\max_{1\le i\le L}|n\cdot e_i|.
\]
Choose an $i$ attaining the maximum, so $|n\cdot e_i|\ge c_1 K$
with $c_1>0$ independent of the index. We use this same $i$ at
every point of $Q_s$ for the chosen index. By
\eqref{eq:augmented-slope}, the short normal indices and the fixed
columns satisfy $|m^tD_{\RR}V_s(w)e_i|\le C_0$ uniformly. Hence
\[
 \left|\frac{\dd}{\dd t_i}D_{n,m}(w_s+Pt)\right|
   =|n\cdot e_i+m^tD_{\RR}V_s(w_s+Pt)e_i|
   \ge c_1 K-C_0\ge \tfrac12 c_1 K
\]
once $H_s\ge 2C_0/c_1$. With the other $L-1$ coordinates fixed,
the excluded $t_i$-interval has length at most
$4\gamma K^{-\lambda-1}/c_1$. Applying Fubini's theorem to this
one strip yields
\[
 \begin{aligned}
 |\mathcal R_{n,m}|
     &\le |\det P|(2R)^{L-1}\frac{4\gamma}{c_1}K^{-\lambda-1},\\
 \frac{|\mathcal R_{n,m}|}{|Q_s|}
     &\le C\gamma R^{-1}K^{-\lambda-1}.
 \end{aligned}
\]
Having estimated each strip separately, we can sum these bounds
even though the chosen direction may vary from strip to strip.

For an exact integer value of $K$ and a fixed $m$, put
$K'=K-|m|_1\ge0$. The $L$ nonnegative integers $|n_j|$ must sum to
$K'$. Counting these choices and then allowing all signs gives
\[
       \#\{n\in\ZZ^L:|n|_1=K'\}
        \le 2^L\binom{K'+L-1}{L-1}\le C K^l ,
\]
since $L-1=l$. There are only finitely many choices of $m$.
The complement of $E_s$ is the union of the excluded strips.
By subadditivity and comparison of the series with an integral
we obtain
\begin{equation}
 \begin{aligned}
 \epsilon_s:=1-\frac{|E_s|}{|Q_s|}
   &\le C R^{-1}\sum_{K\ge H_s} K^{l-\lambda-1}\\
   &\le C R^{-1}H_s^{\,l-\lambda}
    \le C s^{(\lambda-l)/(\tau_0+1)-b_*}=o(1).
 \end{aligned}
 \tag{17}\label{eq:box-measure}
\end{equation}
The integral converges since $\lambda>l$. The final exponent
\[
          \vartheta=\frac{\lambda-l}{\tau_0+1}-b_*
\]
is positive by the choice of $\lambda$ in
Section~\ref{sec:truncation}.

\paragraph{Overlap at successive scales.}
For $s=s_j$, $s'=s_{j+1}$ as in Section~\ref{sec:local-inverses},
put $R'=(s')^{b_*}$. In the coordinates $t=P^{-1}(w-w_s)$ the
second box has center $h=P^{-1}(w_{s'}-w_s)$ and half-side $R'$.
The same matrix $P$ is used at both scales. Consequently
\[
 \frac{R'}{R}\longrightarrow1,\qquad
 |h|\le C s^{b_*+2}=O(s^2R).
\]
In each coordinate the two intervals overlap in length at least
$2\min(R,R')-|h_i|$ for small $s$. Taking the product shows that
$Q_s\cap Q_{s'}$ occupies a fraction $1-o(1)$ of each box.
Subtracting the two exceptional sets and using
\eqref{eq:box-measure} gives
\[
 |E_s\cap E_{s'}|\ge |Q_s\cap Q_{s'}|
       -\epsilon_s|Q_s|-\epsilon_{s'}|Q_{s'}|>0
\]
for every sufficiently late pair. On the overlap of the boxes,
$w=(p,r)$ gives the same $b=\nu p/r$ in both inverse domains.
By Section~\ref{sec:local-inverses} the inverse branches agree,
so \eqref{eq:homogeneous} gives $F_s(w)=F_{s'}(w)$ there.

\paragraph{Why a separate estimate on lines is needed.}
A set of nearly full measure can have very short nonempty sections.
For example, for $0<\varepsilon<1$ the closed set
\[
 \{(x,y)\in[-1,1]^2: |x|\ge\varepsilon
                       \ \text{or}\ |y|\le\varepsilon\}
\]
occupies a fraction $1-\varepsilon(1-\varepsilon)$ of the square.
Its section at $x=0$ occupies only a fraction $\varepsilon$ of
the vertical interval. Thus \eqref{eq:box-measure} alone cannot
supply the hypothesis on individual sections in
Lemma~\ref{lem:propagation}.

Fix any one of the directions $e_i$ and any values
$t_j\in[-R,R]$ for $j\ne i$, including the endpoints. Write
\[
 w_0=w_s+\sum_{j\ne i}t_je_j,\qquad
 w(t)=w_0+te_i,\qquad
 S=\{t\in[-R,R]:w(t)\in E_s\}.
\]
We assume only that $S\ne\varnothing$. All lengths below refer to
the coordinate $t$. Using arc length instead multiplies both $|S|$
and $2R$ by $|e_i|$ and leaves the relative measure unchanged.

\paragraph{The derivative along a prescribed line.}
For each index put $a=n\cdot e_i\in\ZZ$ and
$g_{n,m}(t)=D_{n,m}(w(t))$. Since $i$ is now fixed, $a$ can be
zero even when $K$ is arbitrarily large. By
\eqref{eq:augmented-slope},
\[
 g'_{n,m}(t)=a+m^tD_{\RR}V_s(w(t))e_i
            =a+m^tB^+e_i+O(s).
\]
The error is uniform in $n$, in $|m|_1\le2$, in the direction
index $i$ and in the fixed transverse coordinates.

If $m=0$ and $a=0$, the divisor is the constant $n\cdot w_0$ on
this line. Choose $t_*\in S$. Since \eqref{eq:weak-set} holds at
$t_*$, it holds for this divisor on the whole interval. Such an
index excludes no points. This is where nonemptiness is essential.
A constant divisor violating the inequality would exclude the
entire line.

For every other index we claim that
\[
                  |g'_{n,m}(t)|\ge c(1+|a|)
                    \qquad (-R\le t\le R)
\]
with one $c>0$. If $m=0$ and $a\ne0$, integrality gives
$|g'_{n,0}|=|a|\ge(1+|a|)/2$. For $m\ne0$ use the uniform bound
$C_0$ on the normal contribution established above. When
$|a|\ge2C_0+1$ we have
\[
 |g'_{n,m}(t)|\ge |a|-C_0\ge \tfrac14(1+|a|).
\]
For $|a|<2C_0+1$ the integer $-a$ is separated from $m^tB^+e_i$
by \eqref{eq:line-separation}. Hence for small $s$,
\[
 |g'_{n,m}(t)|\ge |a+m^tB^+e_i|-Cs\ge 2\delta-Cs
              \ge\delta\ge\frac{\delta}{2C_0+2}(1+|a|).
\]
Taking the smallest of these constants proves the claim.
In each case the derivative keeps its sign on the full interval.
Our one-dimensional estimate now gives
\[
 \bigl|\{t\in[-R,R]:w(t)\in\mathcal R_{n,m}\}\bigr|
              \le \frac{C\gamma K^{-\lambda}}{1+|a|}.
\]

\paragraph{Counting indices with a prescribed projection.}
Consider a dyadic shell $H\le K<2H$ with $H\ge H_s$. There are
$O(H^{l+1})$ possible indices in this shell. Using only the
lower bound $1+|a|\ge1$ would give an excluded length of order
$H^{l+1-\lambda}$. To retain the gain for large projections we
first count the indices for a fixed pair $(m,a)$.

Choose a component $h$ with $(e_i)_h\ne0$. The equation
$n\cdot e_i=a$ determines
\[
           n_h=\frac{a-\sum_{j\ne h}n_j(e_i)_j}{(e_i)_h}.
\]
Each of the other $L-1=l$ integers satisfies $|n_j|<2H$.
For every choice of those integers there is at most one admissible
$n_h$, since the quotient must be an integer and the index must
still belong to the shell. Thus, uniformly in $a$ and $m$,
\[
 \#\{n\in\ZZ^L:H\le |n|_1+|m|_1<2H,\ n\cdot e_i=a\}
                  \le (4H+1)^l .
\]
Also $|a|\le |n|_1\max_j|(e_i)_j|\le C H$. Summing first for fixed
$a$, then over $a$, and including the finitely many $m$, we find
\[
 \begin{aligned}
 \sum_{\substack{(n,m):\,H\le K<2H\\ |m|_1\le2}}
 \bigl|\{t\in[-R,R]:w(t)\in\mathcal R_{n,m}\}\bigr|
 &\le C\gamma H^{l-\lambda}
       \sum_{\substack{a\in\ZZ\\ |a|\le CH}}\frac{1}{1+|a|}\\
 &\le C'\gamma H^{l-\lambda}\log(2H).
 \end{aligned}
\]
Indeed the last sum is $1+2\sum_{a=1}^{\lfloor CH\rfloor}(1+a)^{-1}$.
Fixing the projection removes one free integer coordinate. Summing
over its values costs only a logarithm.

\paragraph{Summation and the strict half-length bound.}
Return to the general case. Put $\mu=\lambda-l>0$ and take
$H=2^qH_s$ for $q=0,1,\ldots$. These shells cover all indices
that can exclude any point. By subadditivity,
\[
 \begin{aligned}
 |[-R,R]\setminus S|
 &\le C\gamma\sum_{q\ge0}(2^qH_s)^{-\mu}\log(2^{q+1}H_s)\\
 &=C\gamma H_s^{-\mu}
      \sum_{q\ge0}2^{-q\mu}\bigl(\log(2H_s)+q\log2\bigr)\\
 &\le C' H_s^{-\mu}\log(2H_s).
 \end{aligned}
\]
Both $\sum_{q\ge0}2^{-q\mu}$ and $\sum_{q\ge0}q2^{-q\mu}$ converge.
Dividing by $2R$ and substituting $R=s^{b_*}$ and
$H_s=cs^{-1/(\tau_0+1)}$ gives
\begin{equation}
 \begin{aligned}
  1-\frac{|S|}{2R}
    &\le C R^{-1}H_s^{\,l-\lambda}\log(2H_s)\\
    &\le C' s^{(\lambda-l)/(\tau_0+1)-b_*}\log(2/s)=o(1).
 \end{aligned}
 \tag{17a}\label{eq:section}
\end{equation}
The exponent is the same positive $\vartheta$ as in
\eqref{eq:box-measure}. The argument was carried out on an arbitrary
nonempty section. No exceptional family of lines was discarded.
All constants are independent of the fixed transverse coordinates,
and there are only $L$ choices of direction. Since
$s^\vartheta\log(2/s)\to0$, we can choose a single $s_0>0$ such
that $C's^\vartheta\log(2/s)<1/2$ whenever $0<s<s_0$.
Consequently, at every such scale,
\[
           S\ne\varnothing\quad\Longrightarrow\quad
           \frac{|S|}{2R}>\frac12,\qquad\text{hence } |S|>R .
\]

To see why strictness matters, identify two nonempty parallel
sections with their coordinate sets $S_1,S_2\subset[-R,R]$.
Then
\[
               |S_1\cap S_2|\ge |S_1|+|S_2|-2R>0 .
\]
Even after deleting a null set from each section, one can choose
a common coordinate value. Lemma~\ref{lem:propagation} uses exactly
this freedom when replacing one coordinate of two points at a time.
If equality were allowed in the half-length bound, the sections
$[-R,0]$ and $[0,R]$ could meet only at a single point, which a
null deletion could remove.

\subsection{Simultaneous avoidance on complex cones}\label{sec:cones}

Theorem~\ref{thm:comparison} requires a single holomorphic function
on a complex region above each nonempty real section. We shall use
the restriction of $F_s$ itself. Two facts about its construction
play different roles here. The real differential estimate
\eqref{eq:augmented-slope} holds throughout a complex ball, including
points at which a divisor may vanish. Corollary~\ref{cor:implicit}
gives complex linearity of a differential at each point where the
weak inequalities hold. We first use the estimate to prove all the
inequalities on a common open cone. We then apply the corollary at
every point of that cone.

\paragraph{The real differential on the complex domain.}
Recall that the cutoff used in Appendix~\ref{sec:counter} allows
the implicit map $u$ to be defined even at resonances. The real
implicit and inverse function theorems in
Sections~\ref{sec:implicit-frequency} and~\ref{sec:local-inverses}
give $C^{d+1}$ maps in the real and imaginary parts of the
parameters. In particular, for each fixed $C>0$ and all sufficiently
small $s$, \eqref{eq:homogeneous} defines $F_s$ on a neighborhood of
\[
 \mathcal B_s(C)=\{w\in\CC^L: |w-w_s|\le CR\},\qquad
 w_s=(\omega_s,\nu),\qquad R=s^{b_*}.
\]
For every $w$ in this ball, \eqref{eq:augmented-slope} means that
\[
 \begin{aligned}
 D_{\RR}V_s(w)[h]&=B^+h+T_s(w)[h],\\
 |T_s(w)[h]|&\le C_1s|h|
          \qquad(h\in\CC^L\simeq\RR^{2L}),
 \end{aligned}
\]
where $C_1$ may depend on $C$. The real matrix $B^+$ acts complex
linearly. The error $T_s(w)$ is a priori only real linear. In
particular we have control of imaginary increments,
\[
 \big|D_{\RR}V_s(w)[\ii h]-\ii B^+h\big|\le C_1s|h|,
\]
without assuming $D_{\RR}V_s(w)[\ii h]=\ii D_{\RR}V_s(w)[h]$.
A bound on derivatives along the real box alone would leave these
increments uncontrolled.

\paragraph{The cone above a real section.}
Fix a column $e_i$ of $P$ and real coordinates $t_j\in[-R,R]$ for
$j\ne i$. Write
\[
 w_0=w_s+\sum_{j\ne i}t_je_j,\qquad
 w(z)=w_0+ze_i=(p(z),r(z)),\qquad z\in\CC .
\]
Here $z$ denotes the centered coordinate on this line. Let
\[
 S=\{t\in[-R,R]:w(t)\in E_s\},\qquad
 \Gamma(S)=\{t+\ii y:0<y<2R,\ \dist(t,S)<100y\}.
\]
We assume $S\ne\varnothing$. The length estimate
\eqref{eq:section} will enter the propagation argument in
Appendix~\ref{sec:comparison}. For the present argument it suffices
that $S$ is nonempty and compact.

Given $z=t+\ii y\in\Gamma(S)$, choose $t_0\in S$ nearest to $t$.
The same $t_0$ will serve for all indices. Put $\Delta=z-t_0$.
The aperture of the cone gives
\[
 |\Delta|=\sqrt{(t-t_0)^2+y^2}\le\sqrt{100^2+1}\,y\le101y .
\]
Thus the whole displacement is controlled by its imaginary part.
Consider the segment
\[
 W(\theta)=w(t_0)+\theta\Delta e_i,\qquad 0\le\theta\le1 .
\]
Since $w(t_0)\in Q_s$ and $|\Delta|\le202R$, we have
\[
 |W(\theta)-w_s|
 \le R\sum_{j=1}^L|e_j|+202R|e_i|
 \le203R\sum_{j=1}^L|e_j|.
\]
Taking $C=205\sum_j|e_j|$ once and for all places the segment
strictly inside $\mathcal B_s(C)$. The same bound holds up to
the boundary of the cone. Section~\ref{sec:homogeneous} ensures
that $b(z)=\nu p(z)/r(z)$ stays in the domain of the same inverse
branch $x^{(s)}$ and that $|\nu/r(z)|\ge1/2$.

\paragraph{A common lower bound for the slopes.}
Fix any weak index
\[
 n=(k,j)\in\ZZ^L,\qquad m\in\ZZ^{d-l},\qquad
 K=|n|_1+|m|_1>0,\qquad |m|_1\le2 .
\]
For this index abbreviate
\[
 D(z)=n\cdot w(z)+m^t V_s(w(z)),\qquad
 D_0=D(t_0),\qquad P_0=n\cdot e_i+m^tB^+e_i .
\]
By the real structure, $D_0$ and $P_0$ are real. Since $t_0\in S$,
\eqref{eq:weak-set} gives $|D_0|\ge\gamma K^{-\lambda}$.

If $m=0$ and $n\cdot e_i=0$, then $D(z)=n\cdot w_0=D_0$ everywhere
on the complex line. This is the only case in which the principal
slope can vanish. Indeed, for $m=0$ and $n\cdot e_i\ne0$ we have
$|P_0|\ge1$ by integrality. For $m\ne0$, the integer $-n\cdot e_i$
and \eqref{eq:line-separation} give
\[
 |P_0|\ge\dist(m^tB^+e_i,\ZZ)\ge2\delta .
\]
Thus in all remaining cases
\[
                 |P_0|\ge c_0:=\min(1,2\delta)>0 .
\]
This constant is independent of the line and of the size of $n$.

\paragraph{Two lower bounds for the affine function.}
For $P_0\ne0$ set
\[
 L_0(z)=D_0+P_0\Delta
       =D_0+P_0(t-t_0)+\ii P_0y .
\]
Even if the real terms cancel, the imaginary part gives
\[
                  |L_0(z)|\ge |P_0|y\ge c_0y .
\]
This lower bound becomes small as $y$ tends to zero. To retain
the estimate at the real point, use the same imaginary part once
more together with the aperture bound,
\[
 |D_0|\le |L_0(z)|+|P_0|\,|\Delta|
        \le |L_0(z)|+101|P_0|y
        \le102|L_0(z)|.
\]
We have proved
\[
 |L_0(z)|\ge
 \max\left\{c_0y,\frac{\gamma}{102}K^{-\lambda}\right\}.
\]
The first bound will absorb the error in the real differential.
The second preserves the divisor bound uniformly down to $S$.

\paragraph{Integration of the real differential.}
The term containing the unbounded index $n$ is exactly affine,
\[
 n\cdot w(z)-n\cdot w(t_0)=(n\cdot e_i)\Delta .
\]
It therefore cancels in the difference
\[
 D(z)-L_0(z)
 =m^t\bigl(V_s(w(z))-V_s(w(t_0))-B^+(\Delta e_i)\bigr).
\]
The path $\theta\mapsto W(\theta)$ has a real parameter. The real
chain rule and the fundamental theorem of calculus give
\[
 \begin{aligned}
 \frac{d}{d\theta}V_s(W(\theta))
    &=D_{\RR}V_s(W(\theta))[\Delta e_i],\\
 D(z)-L_0(z)
    &=\int_0^1 m^t\bigl(D_{\RR}V_s(W(\theta))-B^+\bigr)
                        [\Delta e_i]\,d\theta .
 \end{aligned}
\]
In this identity $B^+(\Delta e_i)=\Delta B^+e_i$ by complex
linearity. Factoring $\Delta$ out of the full real differential
would be unjustified. For example, the real linear map
$h\mapsto\overline h$ sends $\ii$ to $-\ii$. We keep $\Delta e_i$
inside the error operator and estimate its norm directly.

Put $C_e=\max_i|e_i|$. With $C$ already fixed, choose $s$ so small
that $C_1s\le c_0/(404C_e)$ in \eqref{eq:augmented-slope}.
Using $|m|\le |m|_1\le2$ gives
\[
 \begin{aligned}
 |D(z)-L_0(z)|
 &\le |m|_1\, C_1s\, |\Delta|\, |e_i|\\
 &\le 2C_e\frac{c_0}{404C_e}\,101y
     =\frac{c_0y}{2}\le\frac12|L_0(z)|.
 \end{aligned}
\]
Here $404=2\cdot101\cdot2$ accounts for the bound on $|m|_1$,
the cone aperture estimate and the factor $1/2$ reserved for the
error. Consequently
\[
 |D(z)|\ge\tfrac12|L_0(z)|\ge\frac{|D_0|}{204}
                           \ge\frac{\gamma}{204}K^{-\lambda}.
\]
The constant divisor considered above satisfies this bound as well.

\paragraph{Simultaneity and the return to the fixed time frequency.}
To see why the cancellation of $n$ matters, a direct estimate of
the full increment would give $|D(z)-D_0|\le C_2K|\Delta|$.
Comparing this with $\gamma K^{-\lambda}$ would guarantee the
desired separation only for displacements of order $K^{-\lambda-1}$.
Such radii tend to zero. In the integral estimate the error is
bounded by $2C_e C_1s|\Delta|$ for all indices. The choices of
$C$ and of the upper bound on $s$ are independent of the line,
the point $z$, and the integers $k,j,m$ in \eqref{eq:weak-set}.

By \eqref{eq:homogeneous}, with $b=b(z)$ and $r=r(z)$, we have
\[
 D(z)=\frac r\nu\bigl(k\cdot b+j\nu+m\cdot\Omega_s(b)\bigr).
\]
Since $|\nu/r|\ge1/2$, $\gamma=\gamma_0/16$ and
$\kappa\le\gamma_0/10000$ by Section~\ref{sec:truncation}, we obtain
\begin{equation}
 \begin{aligned}
 |k\cdot b+j\nu+m\cdot\Omega_s(b)|
    &=\left|\frac{\nu}{r}\right||D(z)|
      \ge\frac{\gamma}{408}K^{-\lambda}\\
    &=\frac{\gamma_0}{6528}K^{-\lambda}
      >\kappa K^{-\lambda}.
 \end{aligned}
 \tag{18}\label{eq:cone-bound}
\end{equation}
This holds on the entire cone, simultaneously for $K>0$ and
$|m|_1\le2$, with $k$ and $j$ unrestricted. For almost every real
$w\in E_s$, Theorem~\ref{thm:comparison} will give a bound for all
indices with a different exponent and a constant depending on $w$.

\paragraph{What the cutoff implies at a single point.}
We recall why Corollary~\ref{cor:implicit} applies without a
holomorphic frequency map on an ambient neighborhood. Denote the
independent external frequency in Appendix~\ref{sec:counter} by
$U=(U_T,U_N)$, and put
\[
 d_U=k\cdot U_T+j\nu+m\cdot U_N,\qquad
 \lambda_K=\kappa K^{-\lambda}.
\]
The inverse multiplier used to prove \eqref{eq:counter-A3} is
\[
       \frac{\chi(|d_U|^2/\lambda_K^2)}{\ii d_U},
\]
extended by zero at $d_U=0$. The factor $|d_U|^2=d_U\overline{d_U}$
can introduce a dependence on $\overline U$. At a point
$U_0\in\mathcal D$ we have $|d_{U_0}|\ge\lambda_K$. Since
$\chi=1$ on $[1/2,\infty)$, each fixed multiplier agrees with
$1/(\ii d_U)$ in a neighborhood of $U_0$. These neighborhoods can
shrink as $K$ increases.

Section~\ref{sec:pointwise} first takes a finite Fourier sum and
differentiates at $U_0$. The tail estimate following
\eqref{eq:counter-A3} controls the first real frequency derivatives
as well as the values. Thus the differentiated identities pass
to the Fourier limit at $U_0$. More explicitly, at a fixed
strip loss $\delta$ the tail over $K>N$ in an ordinary first
frequency derivative is bounded by
$C\underline\kappa^{-2}\delta^{-a_*}e^{-N\delta/2}$ times the
input norm of Appendix~\ref{sec:counter}. The two powers of
$\underline\kappa^{-1}$ account for division and recovery of the
unweighted derivative. The Newton steps preserve the vanishing of
the antiholomorphic derivatives there, and convergence in the
parameter $C^1$ norm gives $G_{\overline U}=0$ at $U_0$ by
\eqref{eq:counter-A2}. The neighborhoods for the finite sums may
shrink to a point.

For clarity, write $\zeta$ for the amplitude of
Section~\ref{sec:implicit-frequency} and $\xi$ for $\zeta$ or a free
component of $V$. Differentiating
$u_*=G(\zeta,V,u_*)$ on the ambient open parameter domain gives
\[
  (\Id-G_U)\dd_{\bar\xi}u_*
       =G_{\overline U}\,\overline{\dd_\xi u_*},
       \qquad U=u_*(\zeta,V).
\]
The direct $\dd_{\bar\xi}$ derivative of $G$ at fixed $U$ vanishes
by holomorphy in $\zeta,V$. Also
$\|G_U\|\le\|D_{\RR,U}G\|<1/2$. At each point where
$u_*\in\mathcal D$ the right side vanishes, so
$\dd_{\bar\xi}u_*=0$. Composing with the holomorphic substitution
$(\zeta,V)=(\sqrt{x_1},x/x_1)$ gives the pointwise implication
of Corollary~\ref{cor:implicit},
\[
 u(x)\in\mathcal D\quad\Longrightarrow\quad
 D_{\RR}u(x)[\ii h]=\ii D_{\RR}u(x)[h]\qquad(h\in\CC^l).
\]

\paragraph{The Cauchy--Riemann equations on the cone.}
For every $z\in\Gamma(S)$ put $b=b(z)$ and $x=x^{(s)}(b)$.
Equation \eqref{eq:cone-bound} implies
\[
                  u(x)=(b,\Omega_s(b))\in\mathcal D .
\]
Both blocks $A=D_{\RR}\omega(x)$ and $D_{\RR}\Omega(x)$ of the
differential of $u$ are consequently complex linear. We already
know from Section~\ref{sec:local-inverses} that $A$ is invertible
over $\RR$. For $v\in\CC^l$ the equality
$A(\ii A^{-1}v)=\ii v$ gives $A^{-1}(\ii v)=\ii A^{-1}v$.
Thus the real inverse function theorem and the real chain rule give
two complex linear maps at the points in question,
\[
 D_{\RR}x^{(s)}(b)=A^{-1},\qquad
 D_{\RR}\Omega_s(b)=D_{\RR}\Omega(x)A^{-1}.
\]

The functions $p(z)$ and $r(z)$ are affine in $z$ and $r(z)$
stays away from zero. Hence $b(z)=\nu p(z)/r(z)$ is holomorphic.
Writing $z=t+\ii y$ and $H(z)=\Omega_s(b(z))$, we obtain
\[
 \begin{aligned}
 \dd_y H(z)
    &=D_{\RR}\Omega_s(b(z))[\dd_y b(z)]\\
    &=D_{\RR}\Omega_s(b(z))[\ii\dd_t b(z)]\\
    &=\ii D_{\RR}\Omega_s(b(z))[\dd_t b(z)]
      =\ii\dd_t H(z).
 \end{aligned}
\]
The third equality uses the exact complex linearity just proved.
It follows that $\dd_{\bar z}H=(\dd_t H+\ii\dd_y H)/2=0$.
The same equation holds componentwise for
\[
               f(z)=F_s(w(z))
                    =\left(p(z),r(z),\frac{r(z)}{\nu}H(z)\right).
\]
Since $f$ is real $C^1$ and these identities hold at every point
of the open set $\Gamma(S)$, the Cauchy--Riemann equations prove
holomorphy there.

This order of proof rules out circularity. The estimate
\eqref{eq:cone-bound} used only real differentiation along
$W(\theta)$, including at points whose admissibility was still
unknown. It puts the image of an open set of the \emph{line
parameter} inside $\mathcal D$. This is precisely what makes the
pointwise conclusion of Corollary~\ref{cor:implicit} sufficient.
We need no interior point of $\mathcal D$ in the ambient frequency
space and claim holomorphy only for the restriction to the cone.

\paragraph{A single function and its boundary derivatives.}
The same inverse branch $x^{(s)}$ defines $f$ throughout the cone.
The nearest point $t_0$ entered only the estimate, so a change of
nearest point has no effect on $f$. The open triangles
$0<y<2R$, $|t-t_0|<100y$ with $t_0\in S$ all contain $\ii R$.
Their union $\Gamma(S)$ is therefore connected even if $S$ is
disconnected.

Let $g(t)=F_s(w(t))$ on $[-R,R]$. In the interior of the cone,
$f^{(q)}(z)=\dd_t^q(F_s(w(z)))$ for $0\le q\le d$.
The expression on the right is a real directional derivative
of a $C^{d+1}$ map defined on a neighborhood of the compact
closed cone. It is bounded there, and
\[
       \lim_{\substack{z\to t_0\\z\in\Gamma(S)}} f^{(q)}(z)
             =g^{(q)}(t_0)
              \qquad (t_0\in S,\ 0\le q\le d).
\]
These are the boundary values required in
Theorem~\ref{thm:comparison} for target dimension $d+1$.
The bounds may depend on the box. Holomorphic continuation
across $S$ is unnecessary.

\subsection{Full Diophantine estimates on actual parameters}\label{sec:full-bound}

In the present dimensions Theorem~\ref{thm:comparison} compares
the joint frequency on a box with the reference vector $\alpha_*$.
For each $\sigma_1>d(d+1)$, once the hypotheses are verified,
the theorem gives for almost every $w\in E_s$ and simultaneously
for all $0\ne a\in\ZZ^{d+1}$
\[
 |a\cdot F_s(w)|\ge c(w)|a|_1^{-(l+1)\sigma_1}|\pi_V a|,
 \qquad V=\Span_{\RR}F_s(E_s),\qquad \alpha_*\in V .
\]
Here $c(w)>0$ and $\pi_V$ denotes orthogonal projection. All
sufficiently late boxes have the same $V$. We use the uniform
version on a compact set to obtain a lower bound for the measure
of the physical parameters.

For $A\subset\RR^l\times\RR$ put $A[r]=\{p:(p,r)\in A\}$, and let
$|\cdot|_k$ denote $k$-dimensional Lebesgue measure. Recall the
basis $P=(e_1,\ldots,e_L)$ from Section~\ref{sec:weak-measure}.
Since its last row is nonzero,
\[
 h_P=\sum_{i=1}^{L}|(e_i)_L|>0 .
\]

\begin{proposition}[Joint frequencies on a real slice]\label{prop:slice}
Fix $\sigma_1>d(d+1)$, put $\tau_1=\tau_0+(l+1)\sigma_1$ and
let $0<\eps<1$. At every sufficiently late scale $s=s_i$, write
$R=s^{b_*}$ and $\epsilon_s=1-|E_s|/|Q_s|$. There exist a compact
$C\subset E_s$, a number $\gamma_s>0$ and a height $r_*>0$ such that
\[
 \begin{aligned}
 |C|_{l+1}&>(1-\eps)|E_s|_{l+1},\qquad
            F_s(C)\subset\DC(\gamma_s,\tau_1),\\
 |(\dd Q_s)[r_*]|_l&=0,\qquad
 |C[r_*]|_l>\frac{(1-\eps)|E_s|_{l+1}}{2Rh_P}.
 \end{aligned}
\]
The compact set
$S_0=(\nu/r_*)C[r_*]\subset\mathcal W_s\cap\RR^l$ satisfies
\begin{equation}
 |S_0|_l>(1-\eps)(1-\epsilon_s)\frac{|\det P|}{h_P}\,R^l.
 \tag{18a}\label{eq:slice-volume}
\end{equation}
For every $b\in S_0$, the vector $(b,\nu,\Omega_s(b))$ satisfies
the weak inequalities of Section~\ref{sec:frequency} with constant
$\gamma/2$ and the full Diophantine condition with constant
$\gamma_s/2$ and exponent $\tau_1$. The constant $\gamma_s$ may
depend on $s$, $\eps$ and $\sigma_1$.
\end{proposition}

\paragraph{Why information about a family is needed.}
Write $a=(k,j,m)\in\ZZ^{d+1}$ and $K=|a|_1=|k|_1+|j|+|m|_1>0$.
In the proof we use $i$ to index the scales. A vector can satisfy
the weak inequalities and still have an exact resonance. For instance,
take $d=2$, $l=1$ and $v=(\sqrt2,1,1/3)$. When $|m|\le2$, the integer
$18k^2-(3j+m)^2$ is nonzero. Indeed, its vanishing would imply $k=0$
and $3j+m=0$, hence $j=m=0$. Multiplication by the algebraic
conjugate gives
\[
 |a\cdot v|=\frac{|18k^2-(3j+m)^2|}{3|3k\sqrt2-3j-m|}
             \ge \frac{1}{9\sqrt2\,K}.
\]
This suffices for any $\lambda\ge1$ with weak constant at most $1/(9\sqrt2)$. Yet $(0,-1,3)\cdot v=0$. To remove the restriction on $m$ we shall
use both the variation along lines and the agreement of the maps
on overlapping boxes.

\begin{proof}
We apply Theorem~\ref{thm:comparison} once to a whole tail of the
sequence $(Q_{s_i},E_{s_i},F_{s_i})$. After verifying the hypotheses
we explain the loss in the exponent and select a real slice.

\paragraph{The hypotheses of Theorem~\ref{thm:comparison}.}
The parameter is $w=(p,r)$, and $F_s(w)=(p,r,V_s(w))$. Thus the
parameter dimension, the target dimension and the required order
of boundary derivatives are respectively
\[
       L=l+1,\qquad D=d+1,\qquad r_B=\max(1,D-1)=d .
\]
We use $r_B$ for the derivative order to distinguish it from the last
coordinate $r$ of $w$. The boxes have the same basis
$P=(e_1,\ldots,e_L)$ at all scales. The sets $E_s$ are closed by
\eqref{eq:weak-set}. By \eqref{eq:box-measure} and the overlap
estimate in Section~\ref{sec:weak-measure}, for consecutive scales
$s=s_i$ and $s'=s_{i+1}$ we have
\[
 |E_s\cap E_{s'}|\ge |Q_s\cap Q_{s'}|
                -\epsilon_s|Q_s|-\epsilon_{s'}|Q_{s'}|>0
\]
for all sufficiently large $i$. At a common point $w$, the same
$b=\nu p/r$ lies in both inverse domains. The equality of the inverse
branches in Section~\ref{sec:local-inverses} implies
$F_s(w)=F_{s'}(w)$ by \eqref{eq:homogeneous}.

By \eqref{eq:section}, every nonempty coordinate section $S$ has
length greater than half the interval length $2R$.
Section~\ref{sec:cones} supplies the single holomorphic function on
$\Gamma(S)$ and its bounded derivatives through order $d$, with
the prescribed continuous boundary values on $S$. The maps are
continuous and real on the boxes and are nonzero since $r$ stays
near $\nu>0$. Finally, Section~\ref{sec:homogeneous} and (7) give
\[
 \sup_{w\in E_s}|F_s(w)-\alpha_*|=O(s),\qquad
 \alpha_*=(\alpha_T,\nu,\alpha_N)\in\DC(\gamma_0,\tau_0).
\]
All hypotheses of Theorem~\ref{thm:comparison} hold on this tail.
For a fixed box its conclusion gives
\[
 |a\cdot F_s(w)|\ge c_s(w)K^{-L\sigma_1}|\pi_V a|
 \ge \frac{\gamma_0 c_s(w)}{|\alpha_*|}K^{-\tau_1}
 \qquad(0\ne a\in\ZZ^D)
\]
at almost every $w\in E_s$, with one $c_s(w)>0$ for all indices.
Here it matters that the common span $V$ contains $\alpha_*$.
Only the $L$ coordinate comparisons within this box cost powers
of $K$. Overlaps transfer an equality of spans.

For $N=1,2,\dots$ the compact sets
\[
 C_N=\{w\in E_s: |a\cdot F_s(w)|\ge N^{-1}|a|_1^{-\tau_1}
                   \text{ for all }0\ne a\in\ZZ^D\}
\]
increase to a set of full measure in $E_s$. Choose $N$ so that
$C=C_N$ has measure greater than $(1-\eps)|E_s|$, and set
$\gamma_s=1/N$. This choice does not require a measurable
selection of the pointwise constants.

\paragraph{Choosing a height and estimating its section.}
In the original coordinates $w=(p,r)=w_s+Pt$, the last component
is $r=\nu+\sum_i(e_i)_L t_i$. As $t$ varies over $[-R,R]^L$, its
range is the entire interval $J_s=[\nu-Rh_P,\nu+Rh_P]$. By Fubini,
\[
 \int_{J_s}|C[r]|_l\,dr=|C|_{l+1}>(1-\eps)|E_s|_{l+1},\qquad
 \int_{J_s}|(\dd Q_s)[r]|_l\,dr=|\dd Q_s|_{l+1}=0.
\]
The set of heights with
$|C[r]|_l>(1-\eps)|E_s|_{l+1}/(2Rh_P)$ has positive measure.
Otherwise integration over $J_s$ would contradict the first
inequality. Discard the null set where $|(\dd Q_s)[r]|_l>0$ and
choose $r_*$ among the remaining heights. It is positive since
$J_s$ lies near $\nu>0$. The second requirement places almost
every point of this section in the interior of $Q_s$, as required
for the radial variation in Section~\ref{sec:exactdrift}. Fubini
alone would not justify setting $r_*=\nu$.

\paragraph{Restoring the prescribed frequency by homogeneity.}
The change of variables $(b,r)\mapsto(p,r)=(rb/\nu,r)$ has
differential and absolute Jacobian
\[
 \begin{pmatrix}
       (r/\nu)\Id_l & b/\nu\\
       0 & 1
 \end{pmatrix},
 \qquad \left(\frac r\nu\right)^l
 \quad (r>0).
\]
At the fixed height $r_*$ the inverse map on the first $l$
coordinates is simply $p\mapsto b=\nu p/r_*$. It gives the compact
set
\[
 S_0=\{\nu p/r_*:p\in C[r_*]\},\qquad
 |S_0|_l=\left(\frac{\nu}{r_*}\right)^l |C[r_*]|_l>0.
\]
We have $\nu/r_*\ge1/2$ and
$|E_s|_{l+1}=(1-\epsilon_s)|\det P|(2R)^{l+1}$. Consequently
\[
 \begin{aligned}
 |S_0|_l
 &>2^{-l}\frac{(1-\eps)(1-\epsilon_s)|\det P|(2R)^{l+1}}
                    {2Rh_P}\\
 &=(1-\eps)(1-\epsilon_s)\frac{|\det P|}{h_P}R^l .
 \end{aligned}
\]
This proves \eqref{eq:slice-volume}. In fact, using
$r_*\le\nu+Rh_P$ in the same calculation gives the stronger bound
\[
 |S_0|_l>
 \left(\frac{2\nu}{\nu+Rh_P}\right)^l
 (1-\eps)(1-\epsilon_s)\frac{|\det P|}{h_P}R^l .
\]
We retain the scale-independent geometric factor in
\eqref{eq:slice-volume}. Section~\ref{sec:homogeneous}
places $S_0$ in the real domain of
$x^{(s)}$. We only need $(p,r_*)\in C$. The rescaled point
$(b,\nu)$ need not belong to $Q_s$.

For every $b\in S_0$ put $p=r_*b/\nu$. The exact identity
\eqref{eq:homogeneous} gives
\[
 U_s(b)=(b,\nu,\Omega_s(b))=\frac{\nu}{r_*}F_s(p,r_*).
\]
All components acquire the same factor. In particular the integer
index $a=(k,j,m)$ and its size $K$ stay unchanged. As
$\nu/r_*\ge1/2$, we obtain for \emph{every} nonzero $a$
\[
 \begin{aligned}
 |k\cdot b+j\nu+m\cdot\Omega_s(b)|
 &=\frac{\nu}{r_*}|k\cdot p+jr_*+m\cdot V_s(p,r_*)|\\
 &\ge\frac{\nu}{r_*}\gamma_s K^{-\tau_1}
  \ge\frac{\gamma_s}{2}K^{-\tau_1}.
 \end{aligned}
\]
In the notation of Section~1 this is precisely
\begin{equation}
       (b,\nu,\Omega_s(b))\in\DC(\gamma_s/2,\tau_1)
                       \qquad(b\in S_0).
       \tag{19}\label{eq:physical-dc}
\end{equation}
Since $C\subset E_s$, the same scaling applied to \eqref{eq:weak-set}
also gives
\[
     |a\cdot U_s(b)|\ge\frac{\gamma}{2}K^{-\lambda}
                    \qquad(K>0,\ |m|_1\le2).
\]
The implicit equation in Section~\ref{sec:implicit-frequency}
has already canceled the counterterm at $x^{(s)}(b)$. Since
$\gamma/2=\gamma_0/32>\kappa$, the weak estimate ensures that
\eqref{eq:counter-A1} holds for the original Hamiltonian there.
The auxiliary height $r_*$ has no effect on
the equations of motion.
\end{proof}

\paragraph{The order of the smallness conditions.}
The parameters in $S_0$ retain two estimates. For $|m|_1\le2$,
(16) gives the bound $(\gamma/2)K^{-\lambda}$ in physical
frequencies, enough for the already completed Newton iteration.
For all $m$, (19) gives $(\gamma_s/2)K^{-\tau_1}$. The second
constant can be much smaller, and the exponents can differ.
The compact exhaustion is used in a single box. No rate for
$\gamma_s$ in terms of $s$ is required by \eqref{eq:slice-volume}.

Fix this $s$ and use (19) for the two finite normalizations of
Section~\ref{sec:twist}. Their phase domains can shrink with
$\gamma_s$. If a member of the resulting family admits another
increase, choose that member first. The next application of
Section~\ref{sec:frequency} has its own scale $t$, truncation order $\widetilde q$
and threshold $0<\widetilde\kappa\le\gamma_s/(2\cdot10^4)$.
Fix the new input domains, the loss of width, the weak exponent
and the margin $\widetilde d_0>0$ as in
Section~\ref{sec:truncation}. Put $M'=2\widetilde q-1$ and
$\kappa'=\min(1,\widetilde\kappa)$. Let $\widetilde C_0$ and
$\widetilde C_1$ denote the bounds for the frequency correction
and its first real frequency derivative after factoring out
$|z|^{M'}$. These constants include the powers of $\kappa'$ in
Theorem~\ref{thm:counter}. Choose an output radius $\widetilde\rho$
within the new input disc and at most one, with
\[
 \begin{gathered}
  \widetilde\rho^{M'}\le c_{s,b}(\kappa')^6,\qquad
  \widetilde C_0\widetilde\rho^{M'}<\widetilde d_0/2,\qquad
  \widetilde C_1\widetilde\rho^{M'}<1/2 .
 \end{gathered}
\]
Here $c_{s,b}>0$ absorbs the fixed width factor of the new
Newton iteration. The first inequality suffices for convergence
since $2m_{\rm inv}\le6$ and $\kappa'\le1$, including a step
reaching full dimension. The other two give the self-map and
contraction required by Corollary~\ref{cor:implicit}. All three
right-hand sides are positive and independent of $\widetilde\rho$
and $t$. Finally take $t$ small enough that the required amplitude
range $|z|\le C_{s,b}\sqrt t$ lies inside this disc. In particular
the perturbation at the old scale $s$ never has to satisfy a Newton
smallness condition involving the newly extracted $\gamma_s$.

\subsection{Exact polynomial drift across scales}\label{sec:exactdrift}

The example $t^M$ in Section~\ref{sec:strategy} suggests two questions.
How many distinct degrees can occur in exact polynomial identities
on sets of positive measure at different scales? How high can the
order of contact be at a single point? Once the slices have
been chosen, boundary uniqueness and propagation in
Appendix~\ref{sec:comparison} give a dimension bound for the first
question. An integrable example shows why that bound allows
arbitrarily high orders of contact as the system varies.

Use the same physical frequency coordinates $b$ at every scale and put
\[
 U_s(b)=(b,\nu,\Omega_s(b)),\qquad
 \pi(p,r)=\frac{\nu p}{r}.
\]
Fix a tail of the sequence of boxes on which the conclusions of
Sections~\ref{sec:weak-measure}--\ref{sec:full-bound} hold. Denote
by $S_{0,s}$ a compact set $S_0$ with the slice representation
and boundary condition of Proposition~\ref{prop:slice} at scale $s$.
The height and the compact subset of $E_s$ are chosen with this set.
The proof below uses the boundary condition to lift a relation from
a slice to positive $(l+1)$-dimensional measure.

\begin{corollary}[Polynomial identities on frequency slices]\label{cor:drift}
For each $j$, let $s_j$ be a scale in this tail, let
$a_j\in\RR^{d+1}$ and let $P_j\in\RR[b_1,\ldots,b_l]$ be nonzero.
Suppose that
\[
 a_j\cdot U_{s_j}(b)=P_j(b)\qquad(b\in A_j),
 \qquad A_j\subset S_{0,s_j},\qquad |A_j|_l>0 ,
\]
where the $A_j$ are measurable. The sets $A_j$ may be disjoint.
Then the number of distinct total degrees at least two satisfies
\[
                 \#\{\deg P_j:\deg P_j\ge2\}\le d-l .
\]
Moreover, $a_i=a_j$ implies $P_i\equiv P_j$. In particular, if
all the $a_j$ coincide, there is a single polynomial for the
whole family.
\end{corollary}

\begin{proof}
We will transfer every identity to the same frequency map on a
common set of positive measure. First fix one identity, with data
$s,a,P,A$.

\paragraph{From a slice to a set of positive volume.}
By Proposition~\ref{prop:slice}, for the corresponding height
$r_*$ and compact set $C\subset E_s$ we have
\[
 S_{0,s}=\{\nu p/r_*:p\in C[r_*]\},\qquad
 |(\dd Q_s)[r_*]|_l=0.
\]
Thus $w_*(b)=(r_*b/\nu,r_*)$ belongs to $C$ for every $b\in A$.
The map $b\mapsto r_*b/\nu$ is a nonsingular dilation, so the
second equality puts $w_*(b)$ in the interior of $Q_s$ for almost
every $b\in A$. Discard the exceptional null set. The lifted set
$w_*(A)$ still lies in a hyperplane and has zero $(l+1)$-dimensional
measure. To apply Lemma~\ref{lem:propagation} we need positive
measure in the box.

For $w=(p,r)$ and $t>0$ with $w,tw\in Q_s$, equation
\eqref{eq:homogeneous} gives
\[
 \pi(tw)=\pi(w),\qquad
 F_s(tw)=t F_s(w),\qquad
 \frac{\nu}{tr}F_s(tw)=U_s(\pi(w)).
\]
Consequently both sides of $a\cdot U_s(\pi(w))=P(\pi(w))$ are
constant on each radial segment. This holds for a polynomial
with terms of any degrees, since its argument stays fixed.
To keep the points in $E_s$ we move outwards. Indeed, for every
index in \eqref{eq:weak-set},
\[
 |D_{n,m}(tw)|=t|D_{n,m}(w)|
 \ge t\gamma K^{-\lambda}\ge\gamma K^{-\lambda}
 \qquad(w\in E_s,\ t\ge1,\ tw\in Q_s).
\]
The index and $K$ are unchanged. If a divisor attains its lower
bound, moving inwards would violate \eqref{eq:weak-set}.

With Euclidean distance and norm, put
\[
 \delta(b)=\frac{\dist(w_*(b),\dd Q_s)}{2|w_*(b)|},\qquad
 \mathcal D=\{(b,t):b\in A,\ 1<t<1+\delta(b)\}.
\]
The denominator is positive since $r_*>0$. For $(b,t)\in\mathcal D$
the distance from $tw_*(b)$ to $w_*(b)$ is less than half the
distance to the boundary. Thus $tw_*(b)\in E_s$ and the identity
persists there. The measurable function $\delta$ is positive on
$A$, so Fubini's theorem gives
\[
 |\mathcal D|_{l+1}=\int_A\delta(b)\,db>0 .
\]
No uniform lower bound for $\delta$ is needed. Indeed, the sets
$\{b\in A:\delta(b)\ge 1/n\}$ cover $A$ as $n$ ranges over the
positive integers, so at least one has positive measure.

The map $\Psi(b,t)=tw_*(b)$ has inverse
$(p,r)\mapsto(\nu p/r,r/r_*)$ for $r>0$. Its derivative and
Jacobian are
\[
 D\Psi=
 \begin{pmatrix}
 (tr_*/\nu)\Id_l &(r_*/\nu)b\\
 0&r_*
 \end{pmatrix},
 \qquad
 \det D\Psi=r_*\left(\frac{tr_*}{\nu}\right)^l .
\]
The change of variables therefore gives
\[
 \begin{aligned}
 \widehat A&=\Psi(\mathcal D)\subset E_s,\\
 |\widehat A|_{l+1}
 &=\int_A\int_1^{1+\delta(b)}
      r_*\left(\frac{tr_*}{\nu}\right)^l\,dt\,db
 \ \ge\ r_*\left(\frac{r_*}{\nu}\right)^l
         \int_A\delta(b)\,db>0 .
 \end{aligned}
\]
This is the required set of positive volume. Only the starting
points of the segments need to belong to $C$.

\paragraph{Clearing the denominators.}
On $\widehat A$ we have
\[
       \frac{\nu}{r}\,a\cdot F_s(p,r)=P(\nu p/r).
\]
To obtain a polynomial in the ambient coordinates of
Lemma~\ref{lem:propagation}, put $M=\max(1,\deg P)$ and write
$P=\sum_{q=0}^M P^{[q]}$ in homogeneous parts, allowing zero
parts. The choice $M\ge1$ also covers a constant $P$.
Since $P^{[q]}(\nu p/r)=(\nu/r)^q P^{[q]}(p)$, define
\[
 H_{a,P}(p,r,v)
   =\nu r^{M-1}a\cdot v
     -\sum_{q=0}^M \nu^q r^{M-q}P^{[q]}(p),
       \qquad v\in\RR^{d+1}.
\]
Every term has total degree $M$ in $(p,r,v)$. For any scale $s'$
in the tail and $w=(p,r)\in Q_{s'}$ we have the exact identity
\[
 H_{a,P}(w,F_{s'}(w))
    =r^M\bigl(a\cdot U_{s'}(\pi(w))-P(\pi(w))\bigr).
\]
As $r>0$, the two zero sets agree. In particular the left side
vanishes on $\widehat A$ at scale $s$. The coefficients of $H_{a,P}$
depend only on $a,P,\nu$. The same polynomial works for
all box centers and all choices of $r_*$.

For example, with $d=3$ and $l=2$, the relation
$\Omega_s(b)=1+b_1+b_2^2$ becomes
\[
             \nu r V_s(p,r)-r^2-\nu rp_1-\nu^2p_2^2=0 .
\]
The constant, linear and quadratic terms in $b$ now all contribute
to a single homogeneous quadratic equation.

\paragraph{Propagation within one box.}
Fix $H=H_{a,P}$ and consider any box $Q_{s'}$ in the tail,
with $R=(s')^{b_*}$. On each coordinate
line $w(u)=w_0+ue_i$ of the fixed basis with nonempty good section
$S$, Section~\ref{sec:cones} supplies one bounded holomorphic
extension $f$ on $\Gamma(S)$ with boundary values $F_{s'}(w(u))$.
Extend $H$ with its coefficients unchanged. Then
\[
                   z\longmapsto H(w_0+ze_i,f(z))
\]
is bounded and holomorphic on the cone. If its boundary values vanish
on a subset of $S$ of positive length, Lemma~\ref{lem:boundary}
makes the function identically zero. Continuity up to $S$ gives
vanishing at every point of $S$. Thus on each such line the zero
set has length zero or fills the good section. This is the
one-dimensional hypothesis of Lemma~\ref{lem:propagation}.

The other hypothesis needed for propagation within the box is
the strict length estimate \eqref{eq:section}. For two nonempty
parallel good sections, identified with subsets of $[-R,R]$, it
gives
\[
 |S_1\cap S_2|_1\ge |S_1|_1+|S_2|_1-2R>0 .
\]
This allows the simultaneous coordinate replacements in
Lemma~\ref{lem:propagation} even after null sets have been removed.
The lemma turns vanishing on $\widehat A$ into vanishing at
\emph{every} point of $E_s$, including points on exceptional lines.

\paragraph{Passing to a common scale.}
The remaining hypotheses of Lemma~\ref{lem:propagation} hold
on the whole tail. For any consecutive scales $s',s''$ we have
\[
 |E_{s'}\cap E_{s''}|_L>0,\qquad
 F_{s'}(w)=F_{s''}(w)\quad(w\in E_{s'}\cap E_{s''}).
\]
The measure assertion follows from Section~\ref{sec:weak-measure}.
The equality uses the agreement of the inverse branches in
Section~\ref{sec:local-inverses} and \eqref{eq:homogeneous}.
If $H(w,F_{s'}(w))$ vanishes on $E_{s'}$, then $H(w,F_{s''}(w))$
vanishes on the intersection. This supplies a set of positive
volume in the next box, and the same argument works in reverse.
A finite chain reaches any prescribed box in the tail. The sets
$S_{0,s'}$ need never overlap, and the heights used to construct
them may differ.

Fix one such scale $\bar s$ once and for all. Applying the argument
separately to each pair $(a_j,P_j)$ gives
\[
 H_{a_j,P_j}(w,F_{\bar s}(w))=0
                \qquad(w\in E_{\bar s},\ \text{every }j).
\]
The conclusion holds on the entire good set for each pair, so the
choice of $\bar s$ is independent of $j$. Put $B=\pi(E_{\bar s})$.
It is compact and has positive $l$-dimensional measure. Indeed,
in the coordinates $(b,r)$ of Section~\ref{sec:full-bound},
\[
 0<|E_{\bar s}|_{l+1}
   =\int_B\int_0^\infty
    \mathbf 1_{E_{\bar s}}(rb/\nu,r)
       \left(\frac r\nu\right)^l\,dr\,db .
\]
Positivity also follows directly from $S_{0,\bar s}\subset B$.
Dividing out the power of $r$ in each identity gives
\[
       a_j\cdot U_{\bar s}(b)=P_j(b)
                         \qquad(b\in B,\ \text{every }j).
\]

\paragraph{Uniqueness for a fixed linear form.}
A real polynomial vanishing on $B$ is the zero polynomial. For
$l=1$ this follows from the finite number of roots of a nonzero
polynomial. For $l>1$ write $b=(b',b_l)$ and expand in powers of
$b_l$. By Fubini, for a set of $b'$ of positive $(l-1)$-dimensional
measure the fiber of $B$ has positive length. All coefficients of
the expansion vanish at every such $b'$, so induction on $l$ makes
each coefficient identically zero. In particular, $a_i=a_j$ gives
$P_i-P_j=0$ on $B$, and hence $P_i\equiv P_j$ as polynomials on
$\RR^l$. This determines every coefficient, even if the original
identities were observed on disjoint slices.

\paragraph{Counting the distinct degrees.}
On $B$ write $\Omega_{\bar s}=(\Omega_1,\ldots,\Omega_{d-l})$.
Consider the spaces of real functions
\[
 \begin{aligned}
 \mathcal V&=\Span_{\RR}\{b_1,\ldots,b_l,\nu,
                                   \Omega_1,\ldots,\Omega_{d-l}\},\\
 \mathcal A&=\Span_{\RR}\{1,b_1,\ldots,b_l\}.
 \end{aligned}
\]
Here $\nu$ denotes the constant function. Since $\nu\ne0$, we have
$\mathcal A\subset\mathcal V$. Polynomial uniqueness on $B$ makes
$1,b_1,\ldots,b_l$ linearly independent. There are only $d+1$
generators of $\mathcal V$, so
\[
 \dim\mathcal A=l+1,\qquad
 \dim(\mathcal V/\mathcal A)\le(d+1)-(l+1)=d-l.
\]
Every $P_j|_B$ belongs to $\mathcal V$. Choose any finite collection
of distinct degrees at least two that occur. Select one polynomial
of each degree and relabel the selected pairs so that
\[
             2\le\deg P_1<\cdots<\deg P_N .
\]
Their classes in $\mathcal V/\mathcal A$ are linearly independent.
Indeed, if $\sum_i c_i P_i$ agrees on $B$ with an affine polynomial,
the equality is a polynomial identity. For the largest $i$ with
$c_i\ne0$, the homogeneous part of degree $\deg P_i$ on the left
is $c_i P_i^{[\deg P_i]}\ne0$, whereas on the right it vanishes.
Thus every $c_i$ is zero and $N\le d-l$. Since the finite list was
arbitrary, the bound holds for the entire family.

In terms of $a_j=(k_j,\eta_j,m_j)$, the same calculation reads
\[
 P_j(b)=k_j\cdot b+\eta_j\nu+m_j\cdot\Omega_{\bar s}(b).
\]
If $\sum_{j=1}^N c_jm_j=0$, the normal terms cancel and
\[
 \sum_{j=1}^N c_jP_j(b)
   =\Bigl(\sum_{j=1}^N c_jk_j\Bigr)\cdot b
       +\nu\sum_{j=1}^N c_j\eta_j .
\]
The right side is affine. The same highest-degree argument gives
$c_1=\cdots=c_N=0$. Thus the selected normal coefficient vectors
are themselves linearly independent in $\RR^{d-l}$.
\end{proof}

\paragraph{Arbitrarily high order of contact.}
We finish with an integrable realization. First take $d=2$, $l=1$,
choose $(\alpha_1,\nu,\alpha_2)$ Diophantine and fix any integer
$M\ge2$. Let $t=t(x,y)$ solve
\[
                t=x+Myt^{M-1},\qquad t(0,0)=0 .
\]
The derivative of $t-x-Myt^{M-1}$ with respect to $t$ equals one
at the origin, so the implicit function theorem gives a unique
local analytic solution. Define
\[
 N(x,y)=\alpha_1x+\alpha_2y+xt+yt^M-\tfrac12 t^2 .
\]
The coefficient of $dt$ in the differential is
$x+Myt^{M-1}-t=0$. Thus, before restricting to the face,
\[
 \nabla N=(\alpha_1+t,\alpha_2+t^M),\qquad
 N_{AA}=\binom{1}{Mt^{M-1}}\begin{pmatrix}t_x&t_y\end{pmatrix}.
\]
Differentiating the defining equation gives
\[
        t_x=\frac{1}{1-M(M-1)yt^{M-2}}.
\]
Thus $t_x(0,0)=1$ and the Hessian has rank one near the origin.
On $y=0$ we have $t=x$, so $b=\alpha_1+x$ and
$\Omega(b)=\alpha_2+(b-\alpha_1)^M$.

For the three-dimensional version take $A=(x_1,x_2,y)$, choose
$(\alpha_1,\alpha_2,\nu,\alpha_3)$ Diophantine and use
$t=t(x_1,y)$ from the same equation. Set
\[
 N(A)=\alpha\cdot A+\tfrac12 x_2^2
             +x_1t+yt^M-\tfrac12 t^2 .
\]
The full gradient and the Hessian are
\[
 \begin{aligned}
 \nabla N&=(\alpha_1+t,\alpha_2+x_2,\alpha_3+t^M),\\
 N_{AA}&=
 \begin{pmatrix}
 t_{x_1}&0&t_y\\
 0&1&0\\
 Mt^{M-1}t_{x_1}&0&Mt^{M-1}t_y
 \end{pmatrix}.
 \end{aligned}
\]
The first two rows are independent near the origin and the third
is a multiple of the first. Thus $l=2$. At $y=0$,
\[
 b_1=\alpha_1+x_1,\qquad b_2=\alpha_2+x_2,\qquad
 \Omega(b)=\alpha_3+(b_1-\alpha_1)^M .
\]

For both Hamiltonians $\nu E+N$ these are the actual frequencies
of Section~\ref{sec:frequency}. Indeed, take $h=0$ and retain the
$x$-actions, writing $x_1=x$ in the two-dimensional case.
On the face $N_{xx}=\Id_l$, so $\beta=0$ and we may take the
positive ray with every retained coordinate equal to $s$. The
value and first $y$-derivative on this face give
\[
 N(A)=\alpha\cdot A+\tfrac12\sum_{i=1}^l x_i^2+yx_1^M+O(y^2).
\]
For $q\ge\max(4,M+1)$ every term of $N-N^q$ is divisible by $y^2$.
Under the scaling of Section~\ref{sec:truncation}, the substitution $y=z^2 I_Z$
and division by $z^2$ leave these terms of weight at least four
in the phase variables. The Newton iteration requires no frequency
correction, and $x=b-\alpha_T$ gives the inverse on each scale.

In the three-dimensional model, every linear form with nonzero
normal coefficient has degree $M$ and every other one is affine.
The set of non-affine degrees is exactly $\{M\}$, of cardinality
$1=d-l$. At the limiting frequency $b=\alpha_T$ the difference
$\Omega(b)-\alpha_3$ has order of vanishing $M$. This measures
contact with the real affine hyperplane of last frequency
$\alpha_3$. The offset $\alpha_3$ is a real constant. No nonzero
integer linear form vanishes on the limiting joint frequency, by
(7). We can prescribe this order by choosing the Hamiltonian.
For each such choice, Corollary~\ref{cor:drift} bounds the number
of distinct degrees. The relative comparison of values in
Appendix~\ref{sec:comparison} accommodates such contact.

\section{Tangential twist from the actual frequencies}\label{sec:twist}

We complete the proof of Proposition~\ref{prop:raise}. Fix one of the
boxes of Proposition~\ref{prop:slice} and the corresponding compact
set $S_0\subset\RR^l$. Write
\[
 x=x^{(s)}(b),\qquad \omega(x)=b,\qquad
 u_b=(b,\Omega_s(b)),\qquad A=(J,I_Z).
\]
Here $J$ has $l$ components and $Z$ consists of $d-l$ oscillator pairs.
Write $\widehat\Psi^{\rm old}$ for the reference chart and
$\Phi_x$ for the transformation of Theorem~\ref{thm:counter} at
$u=u_b$. The composition
\[
 \widehat\psi_b=
 \widehat\Psi^{\rm old}\circ\widehat\Lambda\circ\widehat R_x\circ\Phi_x
\]
has conformal factor $c_b=c\,x_1>0$. The two outer maps are fixed
embeddings. The polar map $\widehat R_x$ is injective because the
new actions are strictly positive on its real domain, and $\Phi_x$
is an exact symplectic embedding. Each map preserves the time angle.
The equation $u=G$ of Corollary~\ref{cor:implicit} cancels the
counterterm. On $S_0$, (16) in physical frequencies permits us to
apply (A1) and gives (7) through weight two. Its full Diophantine
condition follows from (19).

As $s$ tends to zero, the old angles on the new center have displacement
$o(1)$, the old momenta are $O(s)$, and the oscillator coordinates are
$O(\sqrt s)$, uniformly in the angles and in the selected parameters.
To see this, first use $\Phi_x-\Id=O_\kappa(s^{L_*})$ in the
scaled domain. After $\widehat R_x$ the old momenta and oscillator
coordinates are respectively $O(s)$ and $O(\sqrt s)$. On a domain
of these radii the finitely many old normalizing flows change the
angles by $O(\sqrt s)$, the momenta by $O(s^{3/2})$ and the
oscillator coordinates by $O(s)$, by Section~\ref{sec:charts}.
Compactness of the old center now allows us to place every new
center in the prescribed open neighborhood.

Fix this scale $s$ from now on. The inverse branch $x^{(s)}$ and
the positive square root have $C^{p_*}$ regularity on an
open real neighborhood of $S_0$. By Theorem~\ref{thm:counter}, the
non-affine terms in $\Phi_x$ and their first parameter derivatives
are continuous and holomorphic in the phase variables on a common
complex domain. Restricting to a relatively compact subdomain gives $C^1$ dependence in the supremum norm. This follows
by integrating the parameter differential along real segments and
using its uniform continuity on compact sets. We use the same
argument for the composition, keeping a positive margin for each
outer map.

\paragraph{Normalization through weight four.}
Let $P_j$ denote extraction of weight $j$ and $\Pi$ the resonant
projection of Appendix~A. Use the cutoff homological inverse of (A3)
with
\[
  K=|k|_1+|j|+|m|_1,\qquad |m|_1\le 4,\qquad
  \lambda_K=(\gamma_s/2)K^{-\tau_1}\quad(K>0),
\]
where $k,j$ are the spatial and time Fourier indices and $m$ is the
difference of the two normal multi-indices. Set
$\mathscr K_b=c_b^{-1}\mathscr H\circ\widehat\psi_b$. Apply the
inverse first to $(1-\Pi)P_3\mathscr K_b$ to obtain $F_3$.
Writing $\Phi_{F_3}^1$ for its time-one map, use
$(1-\Pi)P_4(\mathscr K_b\circ\Phi_{F_3}^1)$ for the second
generator $F_4$. Both generators have zero resonant part.
The division by $c_b$ puts the linear frequencies in the same
units as the divisors. The second projection includes the
weight-four contributions of the first flow.
On $S_0$ the multiplier is the true homological inverse on every
nonresonant mode, including at equality in (19). There are no
resonances of weight three. The resonances of weight four are precisely
the quadratic monomials in $A$.

On the open parameter neighborhood we use these same two formulas
even at parameters where the lower weights have not been normalized.
We spell out the extension of (A3) needed here. For either fixed
weight $r=3,4$, only finitely many normal monomials occur and
$|m|_1\le r$. For an input Fourier coefficient $f_{k,j,m}$ the
cutoff inverse multiplier and its first $b$ derivative are bounded
by $C(s) K^{\tau_1}$ and $C(s) K^{2\tau_1+1}$, respectively.
Indeed its argument is the linear divisor evaluated at the $C^1$
map $u_b$, whose derivative contributes at most $C(s) K$.
The same finite monomial list gives $O_r(K^l)$ modes per shell.
For any fixed strip loss $\delta>0$ the sum
$\sum_{K\ge1}K^{l+2\tau_1+1}e^{-\delta(K-r)}$ is finite.
This proves the required bounds, also when the derivative hits the
input. Here $C(s)$ may depend on $\gamma_s$. The full bound (19)
is essential for using the uncut inverse on $S_0$.
On $|J|\le r^2$, $|Z|\le r$, the angle, momentum and oscillator
velocities of a generator of weight $j\ge3$ are respectively
$O(r^{j-2})$, $O(r^j)$ and $O(r^{j-1})$. Both time-one maps therefore
exist on a common smaller domain. They fix the center pointwise, even
though their differentials there need not be the identity. Neither
generator involves $E$. Differentiation of the flow equation with
respect to the parameters gives a linear inhomogeneous equation
with bounded holomorphic coefficients on a smaller domain. Its
solution has the same continuity and holomorphy there. Consequently
the composition satisfies the parameter regularity required in
Proposition~\ref{prop:raise}. In particular, Cauchy's formula on an
interior contour permits the interchange of parameter and phase
derivatives.

Denote the resulting chart by $\widehat\Psi_b$. For $b\in S_0$ we have
\begin{equation}
 \mathscr H_b=c_b^{-1}\mathscr H\circ\widehat\Psi_b
 =e_b+\nu E+u_b\cdot A+\tfrac12 A^tD_b A+O_{\wt}(5).
 \tag{20}\label{eq:terminal-normal}
\end{equation}
On the entire open parameter neighborhood define $D_b$ as the
symmetric Hessian in $A$ of $\Pi P_4\mathscr H_b$. This gives a $C^1$
extension of the coefficient in \eqref{eq:terminal-normal}. Write
\[
 D_b=\begin{pmatrix}T_b&C_b\\ C_b^t&L_b^{\,N}\end{pmatrix}.
\]
Invertibility of the tangential block $T_b$ remains to be proved.

We use variation of the actual frequencies to determine $T_b$
at density points. The same computation supplies the parameter
columns required in Section~\ref{sec:volume}.

\subsection{Comparison in a fixed chart and variation at a density point}\label{sec:variation}

Each torus in the family is given by $J=Z=0$ in its own chart.
To measure its displacement we have to specify which origin we
keep fixed. In the elementary example $H(I)=\alpha I+I^2/2$ the
circle of frequency $b$ has action $I_b=b-\alpha$. In the coordinate
$J=I-I_b$ the neighboring circle of frequency $\tilde b$ therefore
has $J=I_{\tilde b}-I_b=\tilde b-b$. Recentering at $I_{\tilde b}$
would erase precisely the displacement we want to measure.

In the general case we first compare two actual tori and average
their angle equations. This will prove invertibility of $T_b$ using
only finite differences. We then return to the full equations to
recover the variation at each angle, as required for the Jacobian
on a prescribed time section in Section~\ref{sec:volume}.

\paragraph{One chart for the whole comparison.}
Choose $b\in S_0$ at which $S_0$ has Lebesgue density one, so that
\[
       \lim_{R\downarrow0}\frac{|S_0\cap B_R(b)|_l}{|B_R(b)|_l}=1.
\]
Keep this $b$ fixed throughout the comparison. Let $\psi_{b,\varphi}$
be the spatial part of $\widehat\Psi_b$ and put
$\iota(\theta)=(\theta,0,0)$. At time angle $\varphi$ the center
of the chart with parameter $\tilde b$ is parametrized in physical space by
$K_{\tilde b}(\theta,\varphi)=\psi_{\tilde b,\varphi}(\iota(\theta))$.
Represent it in the chart of $b$ by setting
\[
 \begin{aligned}
 M_{\tilde b}&=\psi_{b,\varphi}^{-1}\circ\psi_{\tilde b,\varphi},
 & L_{\tilde b}(\theta,\varphi)&=M_{\tilde b}(\iota(\theta)),\\
 \psi_{b,\varphi}(L_{\tilde b})&=K_{\tilde b},
 & L_b&=\iota .
 \end{aligned}
\]
In $M_{\tilde b}$ we suppress the time angle. Both spatial maps
are evaluated at the same $\varphi$, which is free to vary.

To justify the common inverse, consider the map
\[
 (z,\varphi)\longmapsto(\psi_{b,\varphi}(z),\varphi),
                  \qquad z=(\theta,J,Z).
\]
Its differential is block triangular with diagonal blocks
$D_{\rm sp}\psi_{b,\varphi}$ and $1$. The first is invertible by
$\psi_{b,\varphi}^*\sigma=c_b\sigma_{\st}$ with $c_b>0$.
The map is injective on the compact real center by (6). If
injectivity failed on arbitrarily small neighborhoods of the center,
two sequences of distinct preimages with equal images would have
subsequences converging to points of the center with the same image.
The two limits must coincide, contradicting local invertibility
there. Thus a single inverse is available on an open neighborhood of
the center image. By compactness and continuity in $\tilde b$, this
neighborhood contains the nearby centers and, after shrinking the
domains, the images of a common neighborhood of their zero sections.

The complex differential is also invertible along the real
center. Applying the same compactness argument to the complexified
map gives a holomorphic inverse on a smaller neighborhood. The angular part of $L_{\tilde b}$ is
uniformly close to $\theta$ on the real torus. Its difference from
$\theta$ therefore has a unique small lift, periodic in all $l+1$
angles. In this lift write
\[
 L_{\tilde b}=(\theta+f_{\tilde b},J_{\tilde b},Z_{\tilde b}),\qquad
 (f_b,J_b,Z_b)=(0,0,0).
\]
On an open real ball about $b$, the periodic increment
$L_{\tilde b}-\iota$ has a $C^1$ extension in $\tilde b$ with values
in the space of bounded holomorphic functions on a common angle
strip. Indeed the preceding parameter estimates apply to the inner
maps, whose images stay a positive distance from the boundary of
the inverse domain. On this smaller domain the fixed inverse has
bounded first and second derivatives, so the chain rule holds in the
supremum norm.

\paragraph{The invariance equation in the reference chart.}
Put $X_b=X^{\rm sp}_{\mathscr H_b}$ and
$\mathcal D_{\tilde b}=\nu\dd_\varphi+\tilde b\cdot\dd_\theta$.
For $\tilde b\in S_0$, the normal form
\eqref{eq:terminal-normal} in its own chart gives spatial velocity
$(\tilde b,0,0)$ on the center. Hence in physical coordinates
\[
 \mathcal D_{\tilde b}K_{\tilde b}
    =X_{H(\cdot,\varphi)}(K_{\tilde b}).
\]
On substituting $K_{\tilde b}=\psi_{b,\varphi}(L_{\tilde b})$,
the chain rule gives
\[
 \begin{aligned}
 &D_{\rm sp}\psi_{b,\varphi}(L_{\tilde b})\,
       \mathcal D_{\tilde b}L_{\tilde b}
   +\nu(\dd_\varphi\psi_{b,\varphi})(L_{\tilde b})\\
 &\hspace{28mm}=X_{H(\cdot,\varphi)}
                   \bigl(\psi_{b,\varphi}(L_{\tilde b})\bigr).
 \end{aligned}
\]
The derivative in parentheses holds the spatial argument fixed.
By the spatial conjugacy following (6), the right side also equals
\[
 D_{\rm sp}\psi_{b,\varphi}(L_{\tilde b})\,
       X_b(L_{\tilde b},\varphi)
   +\nu(\dd_\varphi\psi_{b,\varphi})(L_{\tilde b}).
\]
Subtracting cancels the two terms from the motion of the chart.
Inverting the common spatial differential gives
\begin{equation}
  \mathcal D_{\tilde b}L_{\tilde b}
    =X_b(L_{\tilde b},\varphi).
 \tag{21}\label{eq:terminal-frozen}
\end{equation}
The transport operator uses the frequency of the moving torus,
whereas the vector field is that of the fixed reference chart.

Both charts describe the same physical time. In fact (6) gives
\[
 c_b^{-1}\mathscr H\circ\widehat\Psi_b
   =\nu E+c_b^{-1}\bigl(H(\psi_{b,\varphi}(z),\varphi)
                                  +\nu g_{b,\varphi}(z)\bigr).
\]
Division by $c_b$ compensates for the factor in the symplectic form,
and the energy translation supplies the time-dependent term in
the spatial Hamiltonian. The identical construction for $\tilde b$
also gives $\dot\varphi=\nu$. Thus no factor $c_{\tilde b}/c_b$
enters \eqref{eq:terminal-frozen}.

\paragraph{The averaged finite difference.}
Set $v=\tilde b-b$ and use the lift to write
\[
      \Delta L_v=L_{b+v}-\iota=(f_{b+v},J_{b+v},Z_{b+v}).
\]
Let $\|\cdot\|_\rho$ denote the supremum norm on a common angle
strip of width $\rho>0$. Integrating the bounded parameter
differential of the extension along the segment from $b$ to $b+v$
gives $\|\Delta L_v\|_\rho\le C|v|$. Only the endpoints need
belong to $S_0$ when we use \eqref{eq:terminal-frozen}. For
$0<\rho'<\rho$, Cauchy's estimate also gives
\[
 \|D_{(\theta,\varphi)}\Delta L_v\|_{\rho'}
             \le \frac{C}{\rho-\rho'}\|\Delta L_v\|_\rho
             =O(|v|).
\]
Constants in this comparison may depend on the fixed scale and chart.

Write $\mathscr R_b=O_{\wt}(5)$ for the remainder in
\eqref{eq:terminal-normal}. The angle velocity in the reference
chart is
\[
 \begin{aligned}
 \dd_J\mathscr H_b
    &= b+T_bJ+C_bI_Z+\dd_J\mathscr R_b\\
    &= b+T_bJ+O\big((|J|+|Z|)^2\big).
 \end{aligned}
\]
Indeed $I_Z=O(|Z|^2)$, and a $J$-derivative lowers weight by two.
Every surviving monomial of $\dd_J\mathscr R_b$ has weight at least
three and hence ordinary degree at least two in $(J,Z)$. This is
where the removal of the weight-three terms $J_iZ_j$ matters.
Such a term would give a contribution linear in $Z$, whose average
along the neighboring torus could be of order $|v|$.

Since $\mathcal D_{b+v}\theta=b+v$, the angle component of
\eqref{eq:terminal-frozen} for $b+v\in S_0$ reads
\[
        v+\mathcal D_{b+v}f_{b+v}=T_bJ_{b+v}+O(|v|^2).
\]
The error is uniform in the angles. Denote normalized integration
over $\TT^l\times\TT$ by $\avg{\cdot}$. Each first derivative of
the periodic function $f_{b+v}$ has zero average. Since $T_b$ is
independent of the angles, we obtain
\[
                   v=T_b\avg{J_{b+v}}+O(|v|^2).
\]
The left side is exactly $v$ because the parameter is the actual
tangential frequency. With an arbitrary parameter $a$ and a frequency
map $\omega$, the increment would be $\omega(a+\Delta a)-\omega(a)$.

\paragraph{Invertibility from density.}
If $T_b$ were singular, take a unit vector $n$ with $n^tT_b=0$.
For every admissible increment with $|v|\le R$ the last formula
would give $|n\cdot v|\le C|v|^2\le CR^2$. Rotate the last axis
to $n$. In the rotated coordinates the possible increments lie in
$[-R,R]^{l-1}\times[-CR^2,CR^2]$. Thus, writing $\omega_l$ for
the volume of the Euclidean unit ball,
\[
 \frac{|S_0\cap B_R(b)|_l}{|B_R(b)|_l}
 \le\frac{(2R)^{l-1}\,2CR^2}{\omega_l R^l}
 =\frac{2^l C}{\omega_l}R\longrightarrow0.
\]
This contradicts density one. Thus $T_b$ is invertible before any
differentiation of the invariance equation.

\paragraph{Differentiating an identity on the parameter set.}
To determine the first variation of the momentum on each time
section we return to the full equation \eqref{eq:terminal-frozen}. The set $S_0$ may have
empty interior, and a prescribed line through $b$ may contain no
other admissible point nearby. The following lemma permits the
direction of the difference quotient to vary.

\begin{lemma}[Differentiation at a density point]\label{lem:density-variation}
Let $U\subset\RR^l$ be open and let $B\subset U$ be measurable.
Suppose $b\in B$ is a point of density one of $B$. For every
$\xi\in\RR^l$ there exist $t_n\downarrow0$ and increments $v_n$
such that
\[
             b+v_n\in B,\qquad v_n/t_n\longrightarrow\xi .
\]
If $F:U\to Y$ takes values in a normed space, is Fr\'echet
differentiable at $b$ and vanishes on $B$, then $DF(b)=0$.
Consequently two extensions of the same function on $B$ that are
differentiable at $b$ have the same differential there.
\end{lemma}
\begin{proof}
Fix $\eps>0$. For $t>0$ consider
\[
    B_{\eps t}(b+t\xi)\subset B_{(|\xi|+\eps)t}(b).
\]
If the smaller ball missed $B$ for arbitrarily small $t$, the
fraction of the larger ball outside $B$ would be at least
$(\eps/(|\xi|+\eps))^l$ along a sequence of radii tending to zero.
Density one rules this out. Taking $\eps=1/n$ in turn, choose $t_n$
small enough, with $t_n<t_{n-1}/2$ for $n>1$, and take
$b+v_n\in B$ with $|v_n-t_n\xi|<t_n/n$. This proves the first
assertion. Since $|v_n|=O(t_n)$, differentiability gives
\[
 0=\frac{F(b+v_n)-F(b)}{t_n}
      =DF(b)[v_n/t_n]+o(1)\longrightarrow DF(b)[\xi].
\]
The direction was arbitrary. Applying the result to the difference
of two extensions proves the last assertion.
\end{proof}

Apply the lemma on the open parameter ball to the residual
\[
 \mathcal E(\tilde b)=
   \mathcal D_{\tilde b} L_{\tilde b}
      -X_b(L_{\tilde b},\varphi).
\]
This is periodic in all angles, since
$\mathcal D_{\tilde b}\theta=\tilde b$. The extension and the
Cauchy estimate above make $\mathcal E$ a $C^1$ map into the
space of continuous functions on $\TT^{l+1}$ with the supremum
norm. It vanishes on the part of $S_0$ in the ball.
Lemma~\ref{lem:density-variation} gives $D\mathcal E(b)=0$ in
that space. Thus a single density point works for every angle
simultaneously. The differential of $L_{\tilde b}$ at $b$ is also
independent of how the family was extended off $S_0$.

\paragraph{The full finite difference.}
We now compute the linearized equation along admissible increments.
Subtract \eqref{eq:terminal-frozen} at $b$ from the same equation at
$b+v\in S_0$. Using $\mathcal D_{b+v}=\mathcal D_b+v\cdot\dd_\theta$
and $L_b=\iota$ gives
\[
 \begin{aligned}
 \mathcal D_b\Delta L_v
       +(v\cdot\dd_\theta)\iota
       +(v\cdot\dd_\theta)\Delta L_v
   &=X_b(\iota+\Delta L_v,\varphi)-X_b(\iota,\varphi).
 \end{aligned}
\]
Here $(v\cdot\dd_\theta)\iota=(v,0,0)$ and the last term on the
left is $O(|v|^2)$ by the angle derivative bound. On the right we
expand the fixed analytic vector field in its spatial variables.
Its second derivatives are bounded near the compact center, and
$\|\Delta L_v\|_\infty=O(|v|)$. Hence
\[
 \mathcal D_b\Delta L_v+
       \begin{pmatrix}v\\0\\0\end{pmatrix}
 =D_{\rm sp}X_b(\iota,\varphi)\Delta L_v+O(|v|^2).
\]
The quadratic error comes from a spatial Taylor expansion and
a product of first differences. Only one parameter derivative is
needed. In particular there is no parameter derivative of $X_b$,
since the reference chart has stayed fixed.

Given $\delta b\in\RR^l$, choose $v_n,t_n$ as in
Lemma~\ref{lem:density-variation} for $B=S_0$ locally and
$\xi=\delta b$. Write
\[
 \delta L=(\delta\theta,\delta J,\delta Z)
   =\left.\dd_{\tilde b}L_{\tilde b}\right|_{\tilde b=b}[\delta b].
\]
In the norm on the strip of width $\rho$ we have
\[
 \frac{\Delta L_{v_n}}{t_n}
   =\left.\dd_{\tilde b}L_{\tilde b}\right|_{\tilde b=b}[v_n/t_n]
       +o(1)\ \longrightarrow\ \delta L .
\]
For any one of the angles $u=\theta_i$ or $u=\varphi$, Cauchy's
formula yields
\[
 \left\|\dd_u\left(\frac{\Delta L_{v_n}}{t_n}-\delta L\right)
       \right\|_{\rho'}
 \le\frac{1}{\rho-\rho'}
      \left\|\frac{\Delta L_{v_n}}{t_n}-\delta L\right\|_\rho
 \longrightarrow0 .
\]
We may therefore pass to the limit through $\mathcal D_b$.
Dividing the full difference by $t_n$ and using
$|v_n|^2/t_n=O(t_n)$ gives
\[
 \mathcal D_b\delta L+
       \begin{pmatrix}\delta b\\0\\0\end{pmatrix}
    =D_{\rm sp}X_b(\iota,\varphi)\,\delta L .
\]

\paragraph{Linearization along the center.}
In the order of the oscillator pairs put
\[
 \mathbb J_2=\begin{pmatrix}0&1\\-1&0\end{pmatrix},
 \qquad R_\eta=\bigoplus_i\eta_i\mathbb J_2 .
\]
The spatial equations are $\dot\theta=\dd_J\mathscr H_b$,
$\dot J=-\dd_\theta\mathscr H_b$ and
$(\dot q_i,\dot p_i)=(\dd_{p_i}\mathscr H_b,-\dd_{q_i}\mathscr H_b)$.
In \eqref{eq:terminal-normal}, the terms $J^tC_bI_Z$ and
$\tfrac12 I_Z^tL_b^N I_Z$ have ordinary degrees three and four.
Every monomial of weight at least five has ordinary degree at least
three. None of these terms contributes to the spatial linearization
at the center. The terms through weight four are angle independent.
The quadratic term in $J$ gives $T_b$ in the angle equation, and
$\Omega_s(b)\cdot I_Z$ gives the rotations in the oscillator
equations. Consequently
\[
 D_{\rm sp}X_b(\iota,\varphi)=
 \begin{pmatrix}
   0&T_b&0\\
   0&0&0\\
   0&0&R_{\Omega_s(b)}
 \end{pmatrix}.
\]
In components the limiting equation is
\begin{equation}
 \begin{aligned}
  \mathcal D_b\,\delta J&=0,&
  \mathcal D_b\,\delta Z&=R_{\Omega_s(b)}\,\delta Z,\\
  \delta b+\mathcal D_b\,\delta\theta&=T_b\delta J .
 \end{aligned}
 \tag{22}\label{eq:terminal-variation}
\end{equation}
Averaging the angle equation yields $T_b\avg{\delta J}=\delta b$.
Since $\delta b$ is arbitrary, this also proves surjectivity of
$T_b$ independently of the slab estimate.

\paragraph{From the mean to every angle.}
For the Fourier mode $e^{\ii(k\cdot\theta+j\varphi)}$ write
$\lambda_{k,j}=k\cdot b+j\nu$. The first equation of
\eqref{eq:terminal-variation} gives
$\ii\lambda_{k,j}\widehat{\delta J}(k,j)=0$.
Taking the normal index zero in \eqref{eq:physical-dc} shows that
$\lambda_{k,j}\ne0$ whenever $(k,j)\ne(0,0)$. Thus
$\delta J=\avg{\delta J}$.
For each normal pair, with $\Omega_i=\Omega_{s,i}(b)$, the second
equation gives
\[
 \begin{pmatrix}
    \ii\lambda_{k,j}&-\Omega_i\\
    \Omega_i&\ii\lambda_{k,j}
 \end{pmatrix}
 \binom{\widehat{\delta q_i}(k,j)}{\widehat{\delta p_i}(k,j)}
 =0 .
\]
The determinant is $\Omega_i^2-\lambda_{k,j}^2$. Taking the normal
index to be either sign of the $i$th normal coordinate vector in
\eqref{eq:physical-dc} excludes $\lambda_{k,j}=\pm\Omega_i$ even
for $(k,j)=(0,0)$. All normal coefficients vanish. In fact only
nonresonance for normal indices of length at most one has been
used in these Fourier arguments. We conclude that
\begin{equation}
 \delta Z=0,\qquad \delta J=T_b^{-1}\delta b
             \quad\text{at every }(\theta,\varphi).
 \tag{23}\label{eq:terminal-columns}
\end{equation}
The normal equation is absent if $l=d$. Substitution in the angle
equation gives $\mathcal D_b\delta\theta=0$, so $\delta\theta$
is a constant vector whose value depends on the choice of phase.

\paragraph{The parameter columns on a prescribed time section.}
Differentiate $\psi_{b,\varphi}(L_{\tilde b})=K_{\tilde b}$ with
$b$ held fixed. For every $\varphi$ and $\theta$,
\[
 \big[D_{\rm sp}\psi_{b,\varphi}(\iota)\big]^{-1}
  \left.\dd_{\tilde b}K_{\tilde b}(\theta,\varphi)\right|_{\tilde b=b}
       =\begin{pmatrix} *\\ T_b^{-1}\\ 0\end{pmatrix}.
\]
Under the same left multiplication the combined angle and parameter
columns become
\[
 \begin{pmatrix}
     \Id_l & *\\
     0 & T_b^{-1}\\
     0 & 0
 \end{pmatrix}.
\]
Their rank is $2l$ at every point on each prescribed time section.
An identity for the mean alone would not give this conclusion.

The Lebesgue density theorem and inner regularity give a compact
$S\subset S_0$ of positive measure all of whose points have density
one in $S_0$. By continuity the smallest singular value of $T_b$
has a positive minimum on $S$ and retains at least half this
minimum on a smaller open neighborhood of $S$. Together with the
parameter regularity above, \eqref{eq:physical-dc} and
\eqref{eq:terminal-normal}, this completes the proof of
Proposition~\ref{prop:raise}.

\subsection{Termination of the dimension increase}\label{sec:termination}

Proposition~\ref{prop:raise}, proved in Sections~\ref{sec:face}
through~\ref{sec:variation}, gives a way to increase the number of
spatial angles. Two questions remain. How many times can this be
done? How can we select a family for which \emph{no member} permits
another increase? The first question concerns a strictly increasing
sequence of integers. For the second we apply
Lemma~\ref{lem:maximal-dimension} to all families attainable in the
prescribed neighborhood $U$.

\paragraph{Choosing the terminal family.}
Recall the definition of attainability in Section~3.2. A sequence
$\mathcal F_0,\ldots,\mathcal F_m$ begins with the identity chart
at the origin, which satisfies (7) by (2) and has empty tangential
block of determinant one. At step $i$ one chooses a single chart
$\widehat\Psi_i\in\mathcal F_i$ with $l(\widehat\Psi_i)>h_i$,
where $h_i=\dim\mathcal F_i$, and applies Proposition~\ref{prop:raise}
inside $U$. Hence
\[
 0=h_0<h_1<\cdots<h_m\le d,\qquad
 h_{i+1}=l(\widehat\Psi_i).
\]
Each increase adds at least one angle, so $m\le d$. An arbitrary
finite sequence may end while a further increase is still possible.
In particular, attainability imposes no terminal rank condition on
$\mathcal F_m$.

To select the family, take the set of dimensions of all such last
terms,
\[
 \mathcal D(U)=
 \{\,\dim\mathcal F:\mathcal F\text{ is attainable in }U\,\}
       \subset\{0,\ldots,d\}.
\]
The sequence of length zero gives $0\in\mathcal D(U)$. By
Lemma~\ref{lem:maximal-dimension} the maximum is attained. Set
\[
 h=h_*=\max\mathcal D(U),\qquad
 \mathcal F_*=\{\widehat\Psi_b:b\in S_*\},\qquad
 \dim\mathcal F_*=h,
\]
and fix a sequence ending in such a family. We call this family
terminal. If $h>0$, retain the penultimate chart and the neighborhood
in the last step. We may replace the last family by the particular
family constructed in Section~\ref{sec:variation} from this same
chart in that neighborhood. It is attainable and its dimension is
still $h$, so Lemma~\ref{lem:maximal-dimension} applies to every one
of its members. This choice supplies extensions that are real on
real arguments, also in the parameter gaps. By compactness we may
shrink the open parameter neighborhood so that $c_b>0$ and $T_b$
remains invertible. Only parameters in $S_*$ are used for identities
of normalized Hamiltonians.

For $h>0$ the last application of Proposition~\ref{prop:raise}
provides a compact parameter set $S_*\subset\RR^h$ of positive
measure, a common Diophantine bound and the stated $C^1$ extensions.
Each chart has invertible $T_b$ by the definition of a reference
chart. In the construction of Section~\ref{sec:variation} we
obtained this property on the density points of the good set
$S_0$ of the last step. Inner regularity then gave a compact
positive-measure subset of those points. A point of that compact
subset need not be a density point of the subset itself. For $h=0$
the family consists of the initial chart alone.

\paragraph{Identifying the formal series in the terminal chart.}
Fix $b\in S_*$. Write $A=(J,I_Z)$, where $J$ now has $h$
components. If $h>0$, the chart already satisfies
\eqref{eq:terminal-normal}. Its term of weight three is zero and
its term of weight four is the resonant polynomial
$\tfrac12 A^tD_bA$. In the prescription of
Section~\ref{sec:finite-formal}, the equations
\[
 \{F_j,H_{\rm lin}\}=H_j-\Pi H_j,\qquad
 \Pi F_j=0,\qquad j=3,4,
\]
therefore give $F_3=F_4=0$. Indeed the right sides vanish in
succession, and the kernel of the homological operator is exactly
the range of $\Pi$. If $h=0$, first carry out these two prescribed
steps for the identity chart to obtain \eqref{eq:terminal-normal}
with $J$ omitted.

In either case continuing from weight five gives exactly the series
used in Lemma~\ref{lem:maximal-dimension}. Each subsequent step
preserves all lower weights. After omitting the constant and the
time term, we thus have
\[
 N_b(A)=u_b\cdot A+\tfrac12 A^tD_bA+\sum_{j\ge3}N_{b,j}(A),
 \qquad (N_b)_{AA}(0)=D_b,\qquad (N_b)_{JJ}(0)=T_b .
\]
The continuation here is coefficientwise. Its definition requires
no convergence of the infinite composition of normalizing maps.

\paragraph{Why the rank identity holds for every member.}
We spell out how the two bounds in Lemma~\ref{lem:maximal-dimension}
apply to this series. For $h>0$, the minor
$\det (N_b)_{JJ}$ has constant term $\det T_b\ne0$ and hence is a
unit of $\RR[[A]]$. For $h=0$ use the empty minor. Thus the
formal rank is at least $h$ at every parameter.

For the reverse inequality, suppose there were even one
$b_0\in S_*$ with $r=l(\widehat\Psi_{b_0})>h$. Its center
$K_{b_0}$ is the continuous image of $\TT^h\times\TT$, hence
compact in $U$. Choose an open neighborhood $V$ with
$K_{b_0}\subset V$ and $\overline V\subset U$. The chart
$\widehat\Psi_{b_0}$ has invertible tangential block and satisfies
the full frequency condition (7). Proposition~\ref{prop:raise}
applied to this chart in $V$ produces an $r$-dimensional family
$\mathcal F_{\rm new}$ with centers in $V$. Appending it gives
\[
 \mathcal F_0,\ldots,\mathcal F_m=\mathcal F_*,\mathcal F_{\rm new}.
\]
This is an admissible sequence in the original neighborhood $U$.
It would put $r$ in $\mathcal D(U)$, contradicting $r>h_*$. The
two bounds prove
\begin{equation}
 \rank_{\operatorname{Frac}(\RR[[A]])}(N_b)_{AA}=h
                    \qquad\text{for every } b\in S_* .
 \tag{24}\label{eq:terminal-rank}
\end{equation}

The new parameter set has positive measure in $\RR^r$ by the
proposition itself. The argument would therefore work even if
$b_0$ were isolated in $S_*$. We never have to select a
positive-measure subset of old parameters with excess rank or to
intersect parameter sets from different steps. No measurability
assumption on $b\mapsto l(\widehat\Psi_b)$ enters the proof.

\paragraph{Choosing a maximal chain for an autonomous Hamiltonian.}
We now verify the extension property for $\mathcal D_{\rm aut}(U)$
introduced in Section~3.2. Suppose an autonomous chart has excess
rank. After division by its conformal factor the Hamiltonian has
the form $\nu E+H_0(\theta,J,Z)$. We follow the actual construction
of Proposition~\ref{prop:raise} at this one chart.

First, extraction of a weight, resonant projection and the
homological inverse preserve the time Fourier index $j=0$.
Poisson brackets of spatial functions are spatial, and the
bracket of any such generator with $\nu E$ is zero. The flow of
the generator fixes $\varphi,E$ and its spatial part is independent
of $\varphi$. This proves the assertion inductively for every
finite normalization. The polar substitution and dilation of
Section~5 are independent of time in their spatial entries. The
energy is multiplied by the conformal factor without a translation.

Second, the Newton construction of Appendix~\ref{sec:counter}
starts with spatial perturbations and spatial counterterm
monomials. Its Fourier multipliers, including their cutoff
extensions, preserve the zero time mode. Solving the finite
average equation takes linear combinations with constant
coefficients at a fixed parameter. The next generator and its
flow therefore have the same independence of time. Induction
and uniform convergence on the smaller domains preserve this
property for the limiting embedding. This applies on the open
parameter domains before the implicit substitution. Substitution
of the frequency, local inversion and restriction to a compact
set of density points preserve it as well. The two final finite
flows giving \eqref{eq:terminal-normal} again fix $E$. Thus the
new charts, including their extensions, are autonomous. Throughout
this argument the frequency selection of Section~6 tests all time
indices, as required for (7).

Choose a chain realizing $h_{\rm aut}=\max\mathcal D_{\rm aut}(U)$.
For positive final dimension use the autonomous construction above
for its last step, with the same input chart and neighborhood.
If a member of its last family had rank greater than $h_{\rm aut}$,
the construction just verified in a neighborhood of that member
would append a step in the same class. This contradicts maximality
in $\mathcal D_{\rm aut}(U)$. The tangential minor gives the
opposite inequality at each member, so \eqref{eq:terminal-rank}
holds with $h=h_{\rm aut}$, also when the chain has length zero.
The remaining argument uses only this rank identity and the
properties of the selected family. It requires no equality
between $h_{\rm aut}$ and $\max\mathcal D(U)$.

\paragraph{The role of the terminal rank.}
If $h=d$, the tangential block already has full size, and we pass
directly to Section~\ref{sec:volume}. If $h=0$, any positive
formal rank of the initial chart would give a positive attainable
dimension. Thus $(N_b)_{AA}\equiv0$, and $N_b$ is linear after
the constant is omitted. For $0<h<d$ write $Y$ for the $d-h$
normal actions and fix $b$, suppressing its subscript on $N$.
Since $N_{JJ}$ is invertible over $\RR[[J,Y]]$, the rank of the
full Hessian over the fraction field equals $h$ plus the rank of
\[
 N_{YY}-N_{YJ}N_{JJ}^{-1}N_{JY}.
\]
Equation~\eqref{eq:terminal-rank} makes this entire formal matrix
zero. A rank calculation at $A=0$ alone would give only the
constant term $L_b^N-C_b^t T_b^{-1}C_b=0$. For $h<d$ the
all-orders identity is what allows Section~\ref{sec:terminal} to
construct the plane of constant formal frequency.

\section{The terminal rank and tori with unchanged frequencies}\label{sec:terminal}

Suppose that $D_0=d-h>0$. Fix a member $b\in S_*$ of the
terminal family and set $u_b=(b,\Omega_b)$. We seek $D_0$ parameters
that vary the embedding of a full-dimensional torus while preserving
its entire frequency vector $(u_b,\nu)$. We first find a plane in
action space on which the formal frequency is constant. We then
show that the analytic counterterm at this fixed frequency vanishes
by comparing the action periods of the invariant torus with those
of the coordinate zero section in the same chart. The zero section
serves as a reference for periods and need not be invariant under
the Hamiltonian used for the comparison.

\paragraph{A high-order drift and the rank test.}
Consider the two-action polynomial
\[
 N(J,Y)=bJ+\Omega Y+\tfrac12(J+cY)^2+\eta Y^M,\qquad M\ge3.
\]
Here $J$ is a signed displacement of the old action and $Y$ is the
action of a normal oscillator. Imposing $N_J=b$ forces $J=-cY$,
along which $N_Y=\Omega+M\eta Y^{M-1}$. The Hessian at the origin
has rank one for all $\eta$. Yet
\[
                   \det N_{AA}=M(M-1)\eta Y^{M-2}.
\]
If $\eta\ne0$, the formal rank is two, however late the drift first
appears. Such a chart still admits an increase of dimension by
Proposition~\ref{prop:raise}. If $\eta=0$, both frequencies stay
fixed along $J=-cY$. The calculation below gives the corresponding
plane for a general formal normal form satisfying
\eqref{eq:terminal-rank}.

\subsection{A plane of constant formal frequency}

Fix $b\in S_*$ throughout this argument. We use $Y$ for the
$D_0=d-h$ normal actions and $J$ for the $h$ tangential momenta.
Omit the constant and the term $\nu E$ from the formal normal form
of this one chart. With $A=(J,Y)$ and $u=u_b=(b,\Omega_b)$, write
\[
 \begin{aligned}
 N(J,Y)&=b\cdot J+\Omega_b\cdot Y+\sum_{i\ge2}N_i(J,Y),\\
 N_2(A)&=\tfrac12 A^tD_bA
       =\tfrac12 J^tTJ+J^tCY+\tfrac12 Y^tLY,\qquad
 D_b=\begin{pmatrix}T&C\\ C^t&L\end{pmatrix}.
 \end{aligned}
\]
Here $N_i$ is homogeneous of degree $i$ in the actions,
$T=T_b$, $C=C_b$ and $L=L_b^N$. We first assume $0<h<d$.

\paragraph{The compensation suggested by the quadratic terms.}
Increasing the normal actions by $Y$ changes the tangential
frequency to first order by $CY$. The corresponding change due
to a displacement $J$ is $TJ$. Thus the unique first-order
compensation is $J=-T^{-1}CY$. With this choice the first-order
change in the normal frequency is
\[
 C^tJ+LY=(L-C^tT^{-1}C)Y .
\]
The rank calculation at the end of Section~\ref{sec:termination}
makes this expression zero. Two questions remain for the full
series. Does keeping the tangential frequency fixed preserve the
normal frequency to every order? Does the compensating momentum
remain exactly linear in $Y$? The first conclusion will follow
from the Schur complement identity. For the second we will need
that identity with the tangential frequency still free to vary.

\paragraph{Block elimination over the formal series ring.}
Set $\mathcal R=\RR[[J,Y]]$ and let $\mathcal K$ be its fraction
field. Distinguish the matrices of formal series
\[
 B=N_{JJ},\qquad K=N_{JY},\qquad D=N_{YY}
\]
from their constant terms $T,C,L$, respectively. Since
$\det B(0,0)=\det T\ne0$, the determinant of $B$ is a unit of
$\mathcal R$. Indeed, writing $\det B=\det T(1+r)$ with $r(0,0)=0$,
the series $\sum_{n\ge0}(-r)^n$ inverts $1+r$ coefficient by
coefficient. The adjugate formula now gives $B^{-1}$ over
$\mathcal R$ itself. This is the simplification relative to the
proof of \eqref{eq:face-plane}, where the selected block could be
singular at the origin.

Two triangular factors, both invertible over $\mathcal R$, give
\[
 \begin{pmatrix}\Id_h&0\\-K^tB^{-1}&\Id_{D_0}\end{pmatrix}
 \begin{pmatrix}B&K\\K^t&D\end{pmatrix}
 \begin{pmatrix}\Id_h&-B^{-1}K\\0&\Id_{D_0}\end{pmatrix}
 =
 \begin{pmatrix}B&0\\0&D-K^tB^{-1}K\end{pmatrix}.
\]
The left multiplication subtracts $K^tB^{-1}$ times the top block
row from the bottom one. The right multiplication then eliminates
the upper right block. Over $\mathcal K$ the rank on the right is
$h+\rank_{\mathcal K}(D-K^tB^{-1}K)$, whereas the rank on the left
is $h$ by \eqref{eq:terminal-rank}. Thus every entry of the second
diagonal block vanishes in $\mathcal K$. These entries belong to
$\mathcal R$, which embeds injectively into $\mathcal K$. We obtain
\begin{equation}
 S(J,Y):=N_{YY}-N_{YJ}N_{JJ}^{-1}N_{JY}
          \equiv0\qquad\text{in }\mathcal R^{D_0\times D_0}.
 \tag{24a}\label{eq:plane-schur}
\end{equation}
Its constant term is $L-C^tT^{-1}C$. We shall use the identity
in all the variables $(J,Y)$.

\paragraph{Solving the tangential equation with a free frequency.}
In this subsection $v=b+\zeta$ is an auxiliary $h$-vector,
with $\zeta$ a vector of indeterminates. We keep $N=N_b$ fixed. Differentiating with
respect to $v$ below means formal differentiation in $\zeta$.
There is no differentiation of the family $b\mapsto N_b$ and
no assumption that a neighboring $v$ is realized by an invariant
torus. We seek an $h$-vector $g$ in $\RR[[\zeta,Y]]$ such that
\begin{equation}
          N_J(g(v,Y),Y)=v,\qquad g(b,0)=0 .
 \tag{24b}\label{eq:plane-tangential}
\end{equation}
Write $N_J=b+TJ+CY+R_{\ge2}(J,Y)$, where $R_{\ge2}$ starts in
total degree two. Let $[\,\cdot\,]_n$ denote the homogeneous part
of degree $n$ in $(\zeta,Y)$ and put $g=\sum_{n\ge1}g^{[n]}$.
Comparing degrees gives
\[
 \begin{aligned}
 g^{[1]}&=T^{-1}(\zeta-CY),\\
 g^{[n]}&=-T^{-1}
 \left[R_{\ge2}\!\left(\sum_{j=1}^{n-1}g^{[j]},Y\right)\right]_n,
                  \qquad n\ge2 .
 \end{aligned}
\]
Any occurrence of $g^{[n]}$ inside $R_{\ge2}$ would be multiplied
by at least one further factor of positive degree. It could first
contribute in degree $n+1$. Thus the recursion gives existence and
uniqueness. Since $(g,Y)$ has zero constant term in $(\zeta,Y)$,
only finitely many terms of any outer series contribute to a given
degree after substitution. In particular we may substitute into
\eqref{eq:plane-schur} and differentiate the resulting series.

At fixed $v$, differentiate \eqref{eq:plane-tangential} in $Y$.
Writing $g=g(v,Y)$, we obtain
\[
 B(g,Y)g_Y+K(g,Y)=0,\qquad g_Y=-(B^{-1}K)(g,Y) .
\]
The change in normal frequency under the same constraint is
\[
 \begin{aligned}
 D_Y\big[N_Y(g(v,Y),Y)\big]
    &=N_{YJ}g_Y+N_{YY}\\
    &=(D-K^tB^{-1}K)(g(v,Y),Y)=0 .
 \end{aligned}
\]
Hence $N_Y(g(v,Y),Y)$ is independent of $Y$. In particular the
graph $J=g(b,Y)$ carries the constant formal frequency $u$.
So far its tangent at the origin is known,
$g_Y(b,0)=-T^{-1}C$. To identify the entire graph with this tangent
plane, we need to exclude terms of degree two and higher in $Y$.

\paragraph{The partial Legendre transform.}
The goal is to recover $g$ by differentiating a function whose
dependence on $Y$ is already controlled by \eqref{eq:plane-schur}.
We replace the tangential momenta by the tangential frequencies
and retain the normal actions. With our sign convention the
partial Legendre transform is
\[
 \mathcal L(v,Y)=N(g(v,Y),Y)-v^tg(v,Y).
\]
The invertibility of $T$ suffices for this formal change of
variables. No convexity is required. In the total differential the
terms containing $dg$ cancel by \eqref{eq:plane-tangential}. We obtain
\[
 \begin{aligned}
 d\mathcal L
   &=N_J(g,Y)^t dg+N_Y(g,Y)^t dY-g^t dv-v^t dg\\
   &=-g^t dv+N_Y(g,Y)^t dY .
 \end{aligned}
\]
Its first derivatives recover the compensating momentum and
the constrained normal frequency. Its $Y$-Hessian is precisely the
Schur complement after substitution,
\begin{equation}
 \mathcal L_v=-g,\qquad
 \mathcal L_Y=N_Y(g,Y),\qquad
 \mathcal L_{YY}=S(g,Y)\equiv0 .
 \tag{24c}\label{eq:plane-legendre}
\end{equation}
Here $S(g,Y)$ vanishes in the \emph{joint} series ring
$\RR[[\zeta,Y]]$. In characteristic zero, a series with zero
$Y$-Hessian is affine in $Y$. Indeed, any monomial $Y^\beta$ of
degree at least two admits either a repeated or a mixed second
derivative with a nonzero multiplier. In that derivative its
coefficient cannot cancel with that of another $Y$-monomial.
Thus, for a scalar series $\ell$ and a $D_0$-vector $a$ in
$\zeta$ alone,
\[
 \begin{aligned}
 \mathcal L(b+\zeta,Y)&=\ell(\zeta)+a(\zeta)^tY,\\
 g(b+\zeta,Y)&=-\nabla_\zeta\ell(\zeta)-(D_\zeta a(\zeta))^tY .
 \end{aligned}
\]
Equivalently, for each component $g_j$ the commutation of formal
derivatives gives
\[
 \dd_{Y_i}\dd_{Y_k}g_j
     =-\dd_{\zeta_j}(\mathcal L_{Y_iY_k})=0 .
\]
This is the step for which we retained $v$. Specializing to
$\zeta=0$ before taking $\dd_{\zeta_j}$ would discard the needed
derivative.

\paragraph{The plane through the origin.}
We may now set $\zeta=0$. An affine function is determined by its
value and first derivative at zero. By \eqref{eq:plane-tangential}
and the formula for $g_Y$,
\[
 \begin{aligned}
 g(b,Y)&=g(b,0)+g_Y(b,0)Y\\
       &=-N_{JJ}(0,0)^{-1}N_{JY}(0,0)Y=-T^{-1}CY .
 \end{aligned}
\]
The first $h$ frequency components equal $b$ by
\eqref{eq:plane-tangential}. The other components satisfy
\[
 N_Y(g(b,Y),Y)=\mathcal L_Y(b,Y)
   =\mathcal L_Y(b,0)=N_Y(0,0)=\Omega_b .
\]
These are the components of the full gradient taken before
restriction to the plane. Together they give the formal identity
\begin{equation}
 \nabla N(-T^{-1}CY,Y)\equiv u .
 \tag{25}\label{eq:terminal-plane}
\end{equation}
For $h=0$, \eqref{eq:terminal-rank} gives $N_{AA}\equiv0$
directly. The gradient is then constant in all the actions and
\eqref{eq:terminal-plane} holds with the tangential variables omitted.

The linear map from normal actions to the plane is represented by
\[
 \mathcal P=\begin{pmatrix}-T^{-1}C\\ \Id_{D_0}\end{pmatrix},
 \qquad
 D_b\mathcal P=
 \begin{pmatrix}0\\ L-C^tT^{-1}C\end{pmatrix}=0 .
\]
Its lower block makes it injective. The numerical Hessian $D_b$
has rank $h$ by the same elimination at the origin, so
$\operatorname{im}\mathcal P=\ker D_b$ has dimension $D_0$.
For $h=0$ we take $\mathcal P=\Id_d$. The kernel calculation
controls the first variation. Equation~\eqref{eq:terminal-plane}
asserts constancy of the gradient on this very plane to all orders.

\paragraph{A counterexample if one uses only the branch $v=b$.}
To see what the auxiliary variable detects, take $h=1$, $d=2$
and consider
\[
 N(J,Y)=bJ+\Omega Y+\tfrac12(J-Y^2)^2 .
\]
Here $T=1$, $C=0$, and
\[
 N_J=b+J-Y^2,\qquad N_Y=\Omega-2Y(J-Y^2).
\]
The equation $N_J=b$ gives $J=Y^2$, along which both frequencies
are constant. Nevertheless the tangent line $J=0$ has
\[
 \nabla N(0,Y)=(b-Y^2,\Omega+2Y^3)^t .
\]
Indeed the Hessian and its Schur complement are
\[
 N_{AA}=\begin{pmatrix}1&-2Y\\-2Y&-2J+6Y^2\end{pmatrix},
 \qquad S(J,Y)=2(Y^2-J).
\]
The complement vanishes on the parabola but has a nonzero
coefficient of $J$. Thus the formal rank is two and the hypothesis
\eqref{eq:terminal-rank} fails. Solving for $v=b+\zeta$ makes the
loss under specialization explicit. We obtain
\[
 g(b+\zeta,Y)=\zeta+Y^2,\qquad
 \mathcal L(b+\zeta,Y)
       =-\tfrac12\zeta^2+\Omega Y-\zeta Y^2 .
\]
Setting $\zeta=0$ gives $\mathcal L(b,Y)=\Omega Y$ and hides
the term $-\zeta Y^2$. Yet this term contributes $Y^2$ to
$-\mathcal L_v$ at $v=b$. In fact
$\mathcal L_{YY}=-2\zeta$ and $g_{YY}=-\dd_\zeta\mathcal L_{YY}=2$.
Thus a constant frequency on a single curved graph would not
justify replacing that graph by its tangent plane.

\paragraph{One direction for all orders.}
Return to the general terminal chart. For the real scaling in the
next subsection we want to excite all $D_0$ remaining oscillators.
Choose $w=(1,w')$ with $w'=(w_2,\ldots,w_{D_0})$ in a fixed box
$W\Subset(0,\infty)^{D_0-1}$ of nondegenerate closed intervals.
For $D_0=1$ take $w=1$ with no free weights. The normalization
$w_1=1$ separates the size from the ratios. For positive real
actions the inverse relations to $Y=\xi^2w$ are
$\xi=\sqrt{Y_1}$ and $w_j=Y_j/Y_1$ for $j\ge2$. All normal
actions are positive for real $\xi>0$, while the old momenta
may have either sign. Set
\[
      a_0=-T^{-1}Cw,\qquad A_*=(a_0,w)=\mathcal P w .
\]
If $h=0$, omit $a_0$.

In the formal identity \eqref{eq:terminal-plane}, set $Y=\xi^2w$
with $\xi$ an indeterminate. This substitution is legitimate since
each component has positive order in $\xi$. Each $N_i$ has degree
$i$ and its gradient has degree $i-1$. Therefore in $\RR[[\xi]]^d$
\[
 0=\nabla N(\xi^2 A_*)-u
   =\sum_{i\ge2}\xi^{2i-2}\nabla N_i(A_*)
   =\xi^2 D_b A_*+\xi^4\nabla N_3(A_*)+\cdots .
\]
Different degrees give different powers of $\xi$, so no two
frequency corrections can cancel each other. Comparing coefficients
gives
\begin{equation}
 \nabla N_i(A_*)=0\quad(i\ge2),\qquad D_b A_*=0 .
 \tag{25a}\label{eq:plane-homogeneous}
\end{equation}
The direction $A_*$ depends on $b$ and $w$ alone. For every
truncation $N^q$ of Section~\ref{sec:finite-formal} we obtain
the polynomial identity $\nabla N^q(\xi^2 A_*)=u$. Only the
homogeneous polynomials and their derivatives have been evaluated
at the possibly nonzero vector $A_*$. The expression
$\nabla N(\xi^2 A_*)$ is a formal series in $\xi$ throughout.

For the analytic comparison below, write $A=\xi^2(A_*+P)$ with
$P$ the new momentum vector. Subtract the value at $P=0$ and
divide by $\xi^2$. For each $i\ge2$ we obtain
\[
 \frac{N_i(\xi^2(A_*+P))-N_i(\xi^2A_*)}{\xi^2}
   =\xi^{2i-2}\big[N_i(A_*+P)-N_i(A_*)\big].
\]
By \eqref{eq:plane-homogeneous} the linear term in brackets is
$\nabla N_i(A_*)\cdot P=0$. The difference is thus $O_i(|P|^2)$. This applies to every finite
list of degrees with the same center and requires no estimate
uniform in the truncation order.

Finally, $T_b$ and $C_b$ are blocks of the weight-four coefficient
in \eqref{eq:terminal-normal}. For $h>0$ they have $C^1$ extensions,
and compactness of $S_*$ gives a positive lower bound for
$|\det T_b|$ there. After shrinking the open parameter neighborhood
the inverse remains $C^1$, as does $a_0=-T_b^{-1}C_bw$. This is
all the parameter regularity of the plane needed below. The formal
identities were proved separately at each $b\in S_*$.

\subsection{A counterterm at a fixed joint frequency}

Fix $b\in S_*$ and prescribe the joint frequency $(u_b,\nu)$, where
$u_b=(b,\Omega_b)$. We will vary the size and the ratios of the
normal actions while keeping this frequency fixed. The plane in
\eqref{eq:terminal-plane} tells us where to center the new action
coordinates. To construct an embedding we return to the analytic
Hamiltonian \eqref{eq:terminal-normal}, normalized only through
weight four. We will allow a correction to its linear coefficients
and prove that this correction is holomorphic in the amplitude.
The next subsection will prove that this correction vanishes.

\paragraph{The choice of center and scale.}
For real $\xi>0$ each level $Y_i=\xi^2w_i>0$ is a circle of radius
$\xi\sqrt{2w_i}$. Its angle $\phi_i$ supplies one of the $D_0$
missing angles. Moving the normal actions by $\xi^2 w$ with $J=0$
would change the tangential frequency in the quadratic approximation
by $\xi^2 C_bw$. Moving $J$ by $\xi^2a_0$ at the same
time cancels this change, since $T_ba_0+C_bw=0$. The corresponding
normal change is $\xi^2(C_b^ta_0+L_b^Nw)=0$ by the Schur complement.
Thus we take the center $\xi^2 A_*=\xi^2(a_0,w)$ found above.
For $h=0$ the tangential variables are absent and $D_b=0$.

Write $\vartheta=(\theta,\phi)$, $P=(P_T,P_N)$ for the $d$ spatial
angle--momentum pairs. Keep $\theta,\varphi$ fixed and define
$\widehat S_{\xi,w}$ in the chart at $b$ by
\begin{equation}
 \begin{aligned}
 E_{\rm old}&=\xi^2E,\qquad J=\xi^2(a_0+P_T),\\
 (q_i,p_i)&=\xi\sqrt{2(w_i+P_{N,i})}\,(\cos\phi_i,-\sin\phi_i)
                     \qquad (1\le i\le D_0).
 \end{aligned}
 \tag{25b}\label{eq:amplitude-map}
\end{equation}
Since $Y_i=(q_i^2+p_i^2)/2$, the old actions are precisely
$A=\xi^2(A_*+P)$. A neighborhood of the center of width proportional
to $\xi^2$ in the actions now corresponds to a fixed polydisc about
$P=0$. In particular a Cauchy estimate in $P$ on a smaller fixed
polydisc has a constant independent of $\xi$. The normalization
$w_1=1$ leaves one size parameter $\xi$ and $D_0-1$ ratios $w'$.
When $D_0=1$ only the size varies.

We use the amplitude as parameter because the analytic remainder
can contain odd powers of the oscillator variables. For instance,
with the action scale $s=Y_1$ at the center, a term $q_1^5$ would
carry a factor $s^{5/2}$, leaving $s^{3/2}$ after division by $s$.
In \eqref{eq:amplitude-map} the corresponding factors are $\xi^5$
and $\xi^3$. To fix the remaining square roots, let $w_{\min}>0$
be the minimum of all $w_i$ on the box. Take a bounded complex
neighborhood of $W$ on which $\Re w_i>3w_{\min}/4$ and impose
$|P_{N,i}|<w_{\min}/4$. Then
$\Re(w_i+P_{N,i})>w_{\min}/2$, so a single holomorphic branch,
positive on positive reals, works for every oscillator. The factor
$\xi$ stands outside this square root. For small positive real
$\xi$ the real map is an embedding near the zero section.

\paragraph{The symplectic factor and the time variable.}
In taking exterior differentials keep $b,\xi,w$ fixed. With
$r_i=\sqrt{2(w_i+P_{N,i})}$ we have
\[
 \begin{aligned}
 dq_i&=\xi(\cos\phi_i\,dr_i-r_i\sin\phi_i\,d\phi_i),\\
 dp_i&=-\xi(\sin\phi_i\,dr_i+r_i\cos\phi_i\,d\phi_i),\\
 dq_i\wedge dp_i
    &=\xi^2r_i\,d\phi_i\wedge dr_i
      =\xi^2d\phi_i\wedge dP_{N,i}.
 \end{aligned}
\]
Also $dJ=\xi^2dP_T$. Scaling $E_{\rm old}$ in the same way gives
the time pair exactly the factor of the spatial pairs. With the
sum over pairs understood, the extended forms satisfy
\[
 \widehat S_{\xi,w}^*
 (d\varphi\wedge dE_{\rm old}+d\theta\wedge dJ+dq\wedge dp)
    =\xi^2(d\varphi\wedge dE+d\vartheta\wedge dP).
\]
For $\xi>0$ set $S=\widehat S_{\xi,w}$ and denote these old and
new forms by $\sigma_o,\sigma_n$. If
$\mathcal K_b=\xi^{-2}(\mathscr H_b\circ S-\mathfrak c)$, with
$\mathfrak c$ independent of phase, then for every vector $V$,
\[
 \sigma_o(DS\,X_{\mathcal K_b},DS\,V)
   =\xi^2\sigma_n(X_{\mathcal K_b},V)
   =d(\mathscr H_b\circ S)(V)
   =\sigma_o(X_{\mathscr H_b}\circ S,DS\,V).
\]
Consequently $DS\,X_{\mathcal K_b}=X_{\mathscr H_b}\circ S$.
Division by $\xi^2$ preserves the time parametrization of the flow.
In particular $\nu E_{\rm old}/\xi^2=\nu E$ and
$\dot\varphi=\nu$ throughout.

\paragraph{The linear term after scaling.}
Write $R_{5,b}$ for the remainder of weight at least five in
\eqref{eq:terminal-normal}. Substitution gives
\[
 \mathscr H_b\circ S
 = e_b+\xi^2\big[\nu E+u_b\cdot(A_*+P)\big]
   +\tfrac12\xi^4(A_*+P)^tD_b(A_*+P)+R_{5,b}\circ S .
\]
Take $\mathfrak c=e_b+\xi^2u_b\cdot A_*+
\tfrac12\xi^4 A_*^tD_bA_*$. By symmetry of $D_b$, subtraction
and division give
\[
 \mathcal K_b
 =\nu E+u_b\cdot P+\xi^2(D_bA_*)\cdot P
   +\tfrac12\xi^2 P^tD_bP+\xi^{-2}R_{5,b}\circ S .
\]
The coefficient of $\xi^2$ in
$\nabla N(\xi^2 A_*)-u_b$ is $\nabla N_2(A_*)=D_bA_*$.
By \eqref{eq:terminal-plane} it vanishes. This is precisely the
case $i=2$ of \eqref{eq:plane-homogeneous}, the only degree needed
in this computation. We obtain
\begin{equation}
 \begin{aligned}
 \mathcal K_b&=\nu E+K_b,\\
 K_b&=u_b\cdot P+\tfrac12\xi^2 P^tD_bP+\xi^3 R_b,\\
 R_b&=\xi^{-5}R_{5,b}\circ\widehat S_{\xi,w}.
 \end{aligned}
 \tag{26}\label{eq:terminal-scaled}
\end{equation}
The remainder can still contain terms of degrees zero and one in
$P$. Indeed, the spatial equations at $P=0$ read
\[
 \dot\vartheta=u_b+\xi^3\dd_P R_b(\vartheta,0,\varphi),\qquad
 \dot P=-\xi^3\dd_\vartheta R_b(\vartheta,0,\varphi),
\]
where we suppress the parameters. The identities for $i\ge3$ in
\eqref{eq:plane-homogeneous} concern the successive normalized
polynomials. They do not force these two derivatives of the
analytic remainder to vanish pointwise in the current chart.

\paragraph{A common analytic extension at zero amplitude.}
We also need one real derivative in $b$ for the volume calculation.
For $h>0$ work on a relatively compact open neighborhood of $S_*$
where the extensions of the chart, $u_b,D_b$ and $a_0$ are $C^1$.
The lower weights in \eqref{eq:terminal-normal} are prescribed
only on $S_*$. On the whole neighborhood define
\[
 R_{5,b}=(\Id-P_{\le4})(\mathscr H_b-\nu E_{\rm old}),
\]
where $P_{\le4}$ takes the Taylor terms of weights zero through
four in $(J,q,p)$ with the angles unchanged. Use the right hand side
of \eqref{eq:terminal-scaled} to define the auxiliary Hamiltonian
there. It agrees with the actual scaling for $b\in S_*$. Removing
all low weights on the open set ensures divisibility even at
parameters where the normalization identities may fail. For
example a residual $q_1^3$ term would produce a pole of order two
in the quotient defining $R_b$.

Let $F_b=R_{5,b}\circ\widehat S_{\xi,w}$. On a fixed complex angle
strip and smaller fixed polydiscs the expressions in
\eqref{eq:amplitude-map} satisfy $J=O(\xi^2)$ and $(q,p)=O(\xi)$.
For $|\xi|<\rho_0$ with $\rho_0$ sufficiently small they lie in
the common domain of the original analytic functions. There
$F_b$ is jointly holomorphic in $\xi,w'$ and the phase variables.
A Taylor monomial $J^\alpha q^\beta p^\gamma$ acquires a factor
$\xi^{2|\alpha|+|\beta|+|\gamma|}$ times a function independent of
$\xi$. Thus $[\xi^j]F_b=0$ for $0\le j<5$ throughout the open set.

Taylor projection commutes with $\dd_b$ by the Cauchy formula.
For a single component of $b$ the chain rule gives
\[
 \dd_{b_j}F_b=
 (\dd_{b_j}R_{5,b})\circ\widehat S_{\xi,w}
 +\xi^2\big[(\dd_J R_{5,b})\circ\widehat S_{\xi,w}\big]
           \cdot\dd_{b_j}a_0 .
\]
The first term starts at order five. The $J$ derivative in the
second term lowers the weight by two, and $\xi^2$ restores these
two powers. Thus the first five coefficients also vanish for
$\dd_{b_j}F_b$. This argument requires no differentiation of a
formal identity restricted to $S_*$.

Fix $0<r<\rho_0$ and bound $F_b$ and its first $b$ derivatives by
$M_r$ on $|\xi|=r$, uniformly on the smaller domains. For any of
these functions $F$ the Cauchy formula gives
\begin{equation}
 \left.\frac{F}{\xi^5}\right|_{\xi=0}
   =\frac{\dd_\xi^5 F(0)}{5!},\qquad
 \sup_{|\xi|\le r/2}\left|\frac{F}{\xi^5}\right|
   \le M_r r^{-5}\sum_{j\ge0}2^{-j}=2M_r r^{-5}.
 \tag{26a}\label{eq:scale-quotient}
\end{equation}
The quotient series converges locally uniformly in all the complex
variables, also after one real $b$ derivative. This proves the
required holomorphy and uniform bounds for $R_b$, with
$\mathcal K_b|_{\xi=0}=\nu E+u_b\cdot P$. The polar map collapses
at $\xi=0$. The calculation extends the Hamiltonian across that
point without ever inverting the polar map there.

\paragraph{The inputs to Theorem~\ref{thm:counter}.}
Return to \eqref{eq:terminal-scaled}. Take common Diophantine
constants $(\gamma_*,\tau_*)$ on $S_*$. For
$k\in\ZZ^d$, $j\in\ZZ$ and $K=|k|_1+|j|>0$ we have
\[
 |k\cdot u_b+j\nu|\ge\gamma_* K^{-\tau_*}.
\]
Every oscillator now contributes an angle. Its Fourier index is a
component of $k$, with no bound on its size. There are no remaining
normal indices in Appendix~A. This is where the full joint bound
obtained in Section~\ref{sec:full-bound} enters for a family
produced by the dimension increase. For the initial chart the
bound is part of the hypothesis.

Use $v$ for the independent external \emph{spatial} frequency of
Theorem~\ref{thm:counter}. Here $v$ has $d$ components and is
distinct from the formal tangential variable of the preceding
subsection. Take a bounded complex box, invariant under conjugation,
containing the values $u_b$ with a positive margin. The time
frequency $\nu$ stays fixed. The data for the theorem are
\[
 \begin{gathered}
 n=d,\qquad m_0=0,\qquad z=\xi,\qquad M=3,\qquad
 p_*=1,\qquad a=w',\qquad y=b,\\
 A=P,\qquad \omega_P=u_b,\qquad
 Q_{\ge3}=\tfrac12\xi^2 P^tD_bP,\qquad R=R_b,\qquad
 \kappa=\gamma_*/2,\qquad \tau=\tau_* .
 \end{gathered}
\]
Here $\mathcal A$ is the fixed complex neighborhood of the
ratio box $W$ chosen after \eqref{eq:amplitude-map}, and
$\mathcal Y$ is the relatively compact open neighborhood of
$S_*$ used in the extension of $R_{5,b}$. Omit $\mathcal A$
for $d-h=1$ and $\mathcal Y$ for $h=0$. The phase domain
consists of a common strip for $(\vartheta,\varphi)$ and a
polydisc $|P|_\infty<r_J$ with $r_J\le w_{\min}/4$.
Use a fixed amplitude disc inside the range of
\eqref{eq:scale-quotient}. The action vector of the theorem is
$P$. Each component has spatial weight two, so the term
$\xi^2 P^t D_bP/2$ has spatial weight four. Its value and first
$P$ derivative vanish at $P=0$, and all initial low weights
come from $\xi^3 R_b$. The bounds in \eqref{eq:scale-quotient}
apply also to the first $b$ derivatives on the open neighborhood.

The theorem first adds $(v-u_b)\cdot P$ to the input. The
homological operator then remains
$\mathscr D_v=v\cdot\dd_\vartheta+\nu\dd_\varphi$ at every step.
This construction on an open box provides the real derivatives
in the frequency needed below. We then set $v=u_b$ in the
output. For $b\in S_*$ every nonzero mode satisfies
$|k\cdot v+j\nu|\ge2\kappa K^{-\tau}$, so all cutoff inverses are
the true inverses and the unsolved nonresonant part vanishes.

\paragraph{The average equation with a singular twist matrix.}
We spell out the first step at an admissible $v$ to see which
matrix has to be inverted. Denote evaluation at $P=0$ by a
subscript $0$ and average over $(\vartheta,\varphi)$. Set
\[
 \begin{aligned}
 f&=\xi^3\big[(R_b)_0-\avg{(R_b)_0}\big],\qquad
 g=\xi^3(\dd_P R_b)_0,\\
 \mathcal T&=\xi^2D_b+\xi^3(\dd^2_{PP}R_b)_0 .
 \end{aligned}
\]
After putting the scalar average into the constant, the terms
through degree two in $P$ are
\[
 \nu E+v\cdot P+f+g\cdot P+\tfrac12 P^t\mathcal T P .
\]
Take a generator $F=S_0(\vartheta,\varphi)+B(\vartheta,\varphi)\cdot P$
and add $\delta\mu\cdot P$ with $\delta\mu$ independent of phase.
The bracket with the linear Hamiltonian gives $-\mathscr D_v F$.
The bracket of $\tfrac12P^t\mathcal T P$ with $S_0$ gives
$-P^t\mathcal T\dd_\vartheta S_0$. Hence cancellation to first
order in the error requires
\begin{equation}
 \mathscr D_v S_0=f,\qquad
 \mathscr D_v B=g+\delta\mu-\mathcal T\dd_\vartheta S_0 .
 \tag{26b}\label{eq:scale-step}
\end{equation}
The first equation has a zero-average solution with coefficients
$\widehat f(k,j)/[\ii(k\cdot v+j\nu)]$ for $K>0$. Its differentiated
Fourier series converges on a smaller strip by exponential decay
and the polynomial divisor bound. The second equation is solvable
precisely when its right hand side has mean zero, that is, when
\[
 \delta\mu=\avg{\mathcal T\dd_\vartheta S_0}-\avg g .
\]
A second homological inversion now gives $B$. With fixed losses
of width we have $S_0,B,\delta\mu=O(\xi^3)$. For example, a
constant $g$ with $f=0$ requires the correction $-g$. A translation
of the actions using only the quadratic polynomial would instead
require solving $\xi^2 D_b\Delta P=-g$, which can fail for
$g\notin\operatorname{im}D_b$.

The coefficient of $\delta\mu$ in the first step is
$\Id_d$. At later steps we still add each correction to the
\emph{original scaled} Hamiltonian. After a partial transformation
$\Phi$ it contributes $\delta\mu\cdot(P\circ\Phi)$. The constant
and linear Taylor coefficients of $P\circ\Phi-P$ perturb the average
equation. With $\underline\kappa=\min(1,\kappa)$, the estimate of
Section~\ref{sec:avloss} for $n=d$ reads
\[
 L_{\rm av}\delta\mu=-b_{\rm av},\qquad
 \|L_{\rm av}-\Id_d\|\le
 C\underline\kappa^{-1}\|\Phi-\Id\|\le\tfrac12.
\]
The Neumann series inverts $L_{\rm av}$ even when $D_b=0$.
The two successive homological inversions in
\eqref{eq:scale-step} give $m_{\rm inv}=2$ in Appendix~A.
For clarity, denote the width exponent $W$ in that appendix
by $W_{\rm it}$ here, reserving $W$ for the ratio box. Then
\[
 a_*=d+2+2\tau_*,\qquad W_{\rm it}=2(a_*+2),\qquad
 \rho^3\le c\,\underline\kappa^4(\delta_0/2)^{2W_{\rm it}}
\]
is the sufficient amplitude condition of
Theorem~\ref{thm:counter}, with $\delta_0$ chosen from the fixed
phase domain. The fourth power results from squaring the cost
of two inversions in \eqref{eq:counter-A6}. Choose a single such
$\rho>0$ inside the input disc, with $\rho\le1$. The common
bounds on the data and the fixed $\gamma_*$ make this choice
uniform over the parameter domain.

\paragraph{The counterterm and its dependence on amplitude.}
If $\delta\mu_j$ are the successive increments, the frequency
map of the theorem is $G=u_b-\sum_{j\ge0}\delta\mu_j$. Including
the initial adjustment, the total correction is
\[
 (v-u_b)+\sum_{j\ge0}\delta\mu_j=v-G(\xi,w',b,v).
\]
Set $v=u_b$ in this output and write $\widehat\Phi_b$ for the
corresponding transformation. For $b\in S_*$, the identity
\eqref{eq:counter-A1} applies to the actual scaled Hamiltonian.
Since there are only angle--momentum pairs, the vanishing of the
terms of weights zero through two in that identity gives
\begin{equation}
  (\mathcal K_b+\mu_b\cdot P)\circ\widehat\Phi_b
       =e'_b+\nu E+u_b\cdot P+O(|P|^2),
 \tag{27}\label{eq:terminal-conjugacy}
\end{equation}
where
\[
 \mu_b=u_b-G(\xi,w',b,u_b)=O(\xi^3),\qquad
 \widehat\Phi_b=\Id+O(\xi^3).
\]
In particular the counterterm contributes
$\mu_b\cdot(P\circ\widehat\Phi_b)$ on the left. On the right the zero section
has $\dot P=0$, $\dot\vartheta=u_b$ and $\dot\varphi=\nu$. Its
image therefore realizes the prescribed flow for the corrected
Hamiltonian. For real parameters $\widehat\Phi_b$ fixes the time
angle and is spatially exact symplectic on every time section.
Outside $S_*$ we use only the parameter bounds for the extension.

The cutoff of Appendix~A depends smoothly on the squared modulus
of $k\cdot v+j\nu$. Composing it with a varying frequency could
destroy holomorphy in the amplitude. Here $u_b$ is independent of
$\xi,w'$. Thus at fixed $b,v$ all the multipliers are constant in
these variables. The homological equations, inversion of the
average matrix and integration of the generating flows preserve
holomorphy in $\xi,w'$. Uniform convergence on smaller common
domains preserves it in the limit. In particular the expansion
\[
 \mu_b(\xi,w')=\sum_{k\ge3}\mu_{b,k}(w')\,\xi^k,\qquad |\xi|<\rho,
\]
is convergent after the common choice of radius in the theorem.
There is no convergence assumption on the formal normal form $N$.

For later use put $\Delta=\Phi-\Id$ before the substitution
$v=u_b$. For $i=0,1$ and $|\eta|\le1$, the ordinary derivative
estimates of Theorem~\ref{thm:counter} read
\[
 \begin{aligned}
 |D_{\RR,v}^{\,i}\dd_b^\eta(G-u_b)|
   &\le C\underline\kappa^{-1-i}|\xi|^3,\\
 \|D_{\RR,v}^{\,i}\dd_b^\eta\Delta\|_{\rm ph}
   &\le C\underline\kappa^{-2-i}\delta_0^{-W_{\rm it}}|\xi|^3 .
 \end{aligned}
\]
These are estimates on the open parameter domain at fixed
independent arguments. In particular the choice $p_*=1$
bounds both terms in the chain rule
\[
 \dd_b[\Delta(b,u_b)]=(\dd_b\Delta)(b,u_b)
       +(D_{\RR,v}\Delta)(b,u_b)\,\dd_b u_b=O(\xi^3),
\]
with the other arguments suppressed. Here $\dd_b u_b$ is bounded
on the ambient neighborhood. Cauchy's estimate on smaller fixed
domains gives $O(\xi^3)$ also for first phase and $w'$ derivatives.
The quotient $(\widehat\Phi_b-\Id)/\xi^3$ is bounded and holomorphic,
so $\dd_\xi(\widehat\Phi_b-\Id)=O(\xi^2)$ on a smaller disc.
These estimates will enter the Jacobian in Section~\ref{sec:volume}.
It remains to show that the particular counterterm in
\eqref{eq:terminal-conjugacy} vanishes.

\subsection{Vanishing of the counterterm}

\begin{proposition}[Vanishing at fixed frequency]\label{prop:vanishing}
For every $b\in S_*$ and every real $w'\in W$, the counterterm
in \eqref{eq:terminal-conjugacy} vanishes identically on the common
disc $|\xi|<\rho$. In particular,
$G(\xi,w',b,u_b)=u_b$ throughout that disc.
\end{proposition}

\begin{proof}
Fix $b\in S_*$ and $w=(1,w')$ with real $w'\in W$. Write $u=u_b$
and suppress these parameters. Throughout the proof we keep the
\emph{same} pair $(\mu_b,\widehat\Phi_b)$ constructed in
\eqref{eq:terminal-conjugacy}. We will view its invariant torus in
one further system of coordinates. There the momentum equation will
control the oscillatory part of the momentum, and the action periods
will control its mean. Together they will allow us to read off the
first possible nonzero coefficient of $\mu_b$ from the angle equation.

The fixed choice of $u$ makes the cutoff multipliers independent
of $\xi$. Thus $\mu_b$ is holomorphic on $|\xi|<\rho$ and vanishes
to order at least three at zero. If it does not vanish identically,
its convergent Taylor series has a first nonzero vector coefficient.
For some finite $k\ge3$ we then have
\begin{equation}
 \mu_b(\xi)=\xi^k\mu_k+O(\xi^{k+1}),\qquad
 \mu_k=\frac{1}{k!}\dd_\xi^k\mu_b(0)\ne0 .
 \tag{27a}\label{eq:vanish-leading}
\end{equation}
We fix this $k$ from now on. The constants in $O_k$ and the
smaller domains used for the comparison may depend on $b,w,k$.

\paragraph{Why weight $k+2$ suffices.}
Consider a monomial $J^\alpha q^\beta p^\gamma$ in the analytic
chart \eqref{eq:terminal-normal}. Write
$j=2|\alpha|+|\beta|+|\gamma|$ for its weight. The substitution
\eqref{eq:amplitude-map} produces a factor $\xi^j$ and the
division of the Hamiltonian by the symplectic factor $\xi^2$ leaves
$\xi^{j-2}$. To isolate the coefficient of degree $k$ in
\eqref{eq:vanish-leading}, we must therefore account for all
weights $j$ with $j-2\le k$. Stopping at weight $k+1$ could leave
an uncontrolled term of weight $k+2$, exactly of order $\xi^k$
after scaling. Stopping at weight $k+2$ leaves an error of weight
at least $k+3$, which becomes $O_k(\xi^{k+1})$.

Continue the analytic normalization from weight five through
weight $k+2$, using the generators $F_j$ of
Section~\ref{sec:finite-formal} that define the formal series $N$
of this chart. Write
$\widehat\Lambda_k=\phi_{F_5}^1\circ\cdots\circ\phi_{F_{k+2}}^1$.
The joint Diophantine bound allows us to solve each of these
finitely many homological equations on a smaller strip. The
composition and its inverse are analytic on a common neighborhood
of the original torus. With $A=(J,Y)$ we obtain
\[
 \begin{aligned}
 \mathscr H_b\circ\widehat\Lambda_k
  &=e_b+\nu E_{\rm old}+u\cdot A+
     \sum_{i=2}^{m_k}N_i(A)+\mathscr R_{k+3},\\
 m_k&=\lfloor(k+2)/2\rfloor,\qquad
 \mathscr R_{k+3}=O_{\wt}(k+3).
 \end{aligned}
\]
Indeed an action polynomial of degree $i$ has weight $2i$.
If $k+2$ is odd, its homological equation still removes the
nonresonant terms of that weight, although no action polynomial
of that weight survives. Using the same generators ensures that the
polynomials here are exactly those in \eqref{eq:plane-homogeneous}.

\paragraph{The finite change in the scaled coordinates.}
Put $S=\widehat S_{\xi,w}$. For $5\le j\le k+2$ the corresponding
scaled generator is
\[
 \widetilde F_j=\xi^{-2}F_j\circ S
              =\xi^{j-2} f_j(\vartheta,P,\varphi).
\]
For real $\xi>0$ the conformal factor of $S$ gives
$DS\,X_{\widetilde F_j}=X_{F_j}\circ S$ as in the derivation of
\eqref{eq:terminal-scaled}. This includes the energy equation
$\xi^2\dot E=-(\dd_\varphi F_j)\circ S$. Integrating the vector
fields gives $S\circ\phi_{\widetilde F_j}^1=\phi_{F_j}^1\circ S$.
Composing the scaled time-one maps in the same order gives a map
$\widehat\chi_k$ satisfying
\[
 S\circ\widehat\chi_k=\widehat\Lambda_k\circ S .
\]
Each $\widetilde F_j$ is periodic in the angles, independent of $E$
and holomorphic at $\xi=0$. Since $j-2\ge3$, its vector field is
$O_k(\xi^3)$ on a smaller fixed phase domain. For $|\xi|<r_k$
with $0<r_k<\rho$ sufficiently small, the forward and backward
flows of this finite list exist there, with room to shrink once
more for first phase derivatives. In particular
\[
 \widehat\chi_k^{\pm1}=\Id+O_k(\xi^3),\qquad
 D_{\rm ph}(\widehat\chi_k^{\pm1}-\Id)=O_k(\xi^3).
\]
Equality for positive $\xi$ identifies the holomorphic germs after
scaling. This avoids taking an inverse of $S$ at zero amplitude.

\paragraph{Keeping the counterterm in the comparison.}
Substitute $A=\xi^2(A_*+P)$ into the finite normal form. Collect
the remaining constants from the normal polynomial in $c_k(\xi)$.
By homogeneity,
\[
 \begin{aligned}
 \mathcal K_b\circ\widehat\chi_k
  &=c_k(\xi)+\nu E+u\cdot P+Q_k(P,\xi)+R_k,\\
 Q_k(P,\xi)
  &=\sum_{i=2}^{m_k}\xi^{2i-2}
        \big[N_i(A_*+P)-N_i(A_*)\big].
 \end{aligned}
\]
By \eqref{eq:plane-homogeneous}, every linear term
$\nabla N_i(A_*)\cdot P$ is zero at this same $A_*$. Each
difference in brackets is therefore $O_i(|P|^2)$ and its gradient
is $O_i(|P|)$. Since the smallest power of $\xi$ is two,
\[
 Q_k=O_k(\xi^2|P|^2),\qquad
 \nabla_P Q_k=O_k(\xi^2|P|).
\]
Also $Q_k$ is independent of all angles. The remainder
$R_k=\xi^{-2}\mathscr R_{k+3}\circ S$ is $O_k(\xi^{k+1})$ by
the weight count above. A Cauchy estimate on smaller angle strips
and a smaller $P$ polydisc preserves this order for one phase
derivative, since the margins are independent of $\xi$ for fixed $k$.

The counterterm in \eqref{eq:terminal-conjugacy} was added before
the coordinate change. It must be pulled back as well. By
\eqref{eq:vanish-leading},
\[
 \begin{aligned}
 (\mu_b\cdot P)\circ\widehat\chi_k
   &=\mu_b\cdot P+\mu_b\cdot(P\circ\widehat\chi_k-P)\\
   &=\mu_b\cdot P+O_k(\xi^{k+3}).
 \end{aligned}
\]
The same order holds for the first phase derivatives of the last
error, since $\mu_b$ is independent of phase. Thus the full
Hamiltonian in the comparison coordinates is
\begin{equation}
 \begin{aligned}
 H'_k&=(\mathcal K_b+\mu_b\cdot P)\circ\widehat\chi_k\\
     &=c_k(\xi)+\nu E+(u+\mu_b)\cdot P+Q_k(P,\xi)+R'_k,\\
 R'_k&=R_k+\mu_b\cdot(P\circ\widehat\chi_k-P),\\
 |R'_k|+|D_{\rm ph}R'_k|&=O_k(|\xi|^{k+1}).
 \end{aligned}
 \tag{27b}\label{eq:vanish-transformed}
\end{equation}
In particular the transformation of the momentum multiplying
$\mu_b$ leaves the coefficient of degree $k$ unchanged.

\paragraph{The same torus in the two coordinates.}
The Newton map $\widehat\Phi_b$ takes the zero section to a torus
of $\mathcal K_b+\mu_b\cdot P$. To express it in the coordinates
of \eqref{eq:vanish-transformed}, apply $\widehat\chi_k^{-1}$ to
that image. The relative map is therefore
$\widehat\Gamma=\widehat\chi_k^{-1}\circ\widehat\Phi_b$. On a
smaller common domain,
\[
 \begin{aligned}
 H'_k\circ\widehat\Gamma
  &=(\mathcal K_b+\mu_b\cdot P)
       \circ\widehat\chi_k\circ\widehat\chi_k^{-1}
       \circ\widehat\Phi_b\\
  &=e'_b+\nu E+u\cdot P+O(|P|^2).
 \end{aligned}
\]
All first derivatives of the last term vanish at $P=0$. Hence
$P=0$, $E=0$ is invariant on the right, with velocities $(u,\nu)$
in $(\vartheta,\varphi)$. Its image under $\widehat\Gamma$ is
invariant for $H'_k$. Both maps fix the time angle and their
spatial parts are independent of $E$. Thus we can suppress the
energy component of the image and write its spatial part as
\[
 \iota_k(\vartheta,\varphi)=
   \big(\vartheta+U(\vartheta,\varphi),V(\vartheta,\varphi)\big).
\]
On periodic lifts the increments $U,V$ are periodic in all angles
and holomorphic in $\xi$. The estimates for the two maps give
\[
 U,V,D_\vartheta U=O_k(\xi^3).
\]
These bounds alone would give $\nabla_PQ_k(V,\xi)=O_k(\xi^5)$.
For $k\ge5$ such a bound allows a contribution at the very order
we seek to detect. We next control the displacement in momentum
more precisely.

\paragraph{Action periods and the weighted mean.}
Fix a time angle $\varphi$ and write $\lambda=P\cdot d\vartheta$,
so that the spatial symplectic form is $-d_{\rm sp}\lambda$.
For the spatial flow $\phi_F^t$ of a periodic generator at this
time angle, Cartan's formula and
$\iota_{X_F}d_{\rm sp}\lambda=-d_{\rm sp}F$ give
\[
 \frac{d}{dt}(\phi_F^t)^*\lambda
  =(\phi_F^t)^*\big[d_{\rm sp}(\lambda(X_F))-d_{\rm sp}F\big]
  =d_{\rm sp}\big[(\lambda(X_F)-F)\circ\phi_F^t\big].
\]
Integration from zero to one produces a single-valued periodic
primitive for $(\phi_F^1)^*\lambda-\lambda$. If
$f^*\lambda-\lambda=d_{\rm sp}S_f$ and
$g^*\lambda-\lambda=d_{\rm sp}S_g$, then
\[
 \begin{aligned}
 (f\circ g)^*\lambda-\lambda&=d_{\rm sp}(S_f\circ g+S_g),\\
 (f^{-1})^*\lambda-\lambda&=-d_{\rm sp}(S_f\circ f^{-1}).
 \end{aligned}
\]
This proves spatial exactness for $\widehat\chi_k^{-1}$. For
$\widehat\Phi_b$ it follows from Theorem~\ref{thm:counter} and
Section~\ref{sec:newtonlimit}. Indeed the Newton maps converge
with their first phase derivatives, so the integrals of the
difference of the one-forms on the basic angle cycles remain zero
in the limit. These cycles generate the first homology, and the
limiting difference is closed. We conclude that the spatial part
$\Gamma_\varphi$ of $\widehat\Gamma$ satisfies
\[
 \Gamma_\varphi^*\lambda-\lambda=d_{\rm sp}\mathcal S_\varphi
\]
with a single-valued primitive. Both maps being compared act in
the same scaled variables. The scaling $S$ itself can have nonzero
action periods and is absent from this identity.

Let $\iota_0(\vartheta)=(\vartheta,0)$. Since $\iota_0^*\lambda=0$
and $\Gamma_\varphi\circ\iota_0=\iota_k(\cdot,\varphi)$, restriction
of the last identity to the zero section yields
\[
 \begin{aligned}
 d_\vartheta(\mathcal S_\varphi\circ\iota_0)
   &=(\Gamma_\varphi\circ\iota_0)^*\lambda\\
   &=V^t d_\vartheta(\vartheta+U)
     =\big[(\Id+D_\vartheta U)^t V\big]\cdot d\vartheta .
 \end{aligned}
\]
Thus each component of $(\Id+D_\vartheta U)^t V$ is a spatial
derivative of a periodic function. Its integral over the spatial
angles vanishes for each fixed $\varphi$. Averaging also in
$\varphi$, with $\avg{\cdot}$ denoting normalized integration
over $\TT^d\times\TT$, gives
\begin{equation}
 \avg{(\Id+D_\vartheta U)^t V}=0 .
 \tag{28}\label{eq:terminal-periods}
\end{equation}
This identity controls a weighted mean. Directly inserting the
bounds $D_\vartheta U,V=O_k(\xi^3)$ gives only
$\avg V=-\avg{(D_\vartheta U)^tV}=O_k(\xi^6)$.
At $k=8$ even the term $\xi^2D_b\avg V$ could then have order
eight. To use \eqref{eq:terminal-periods} fully, we first estimate
the oscillatory part of $V$.

\paragraph{The invariance equations.}
Distinguish the ambient angle $\Theta$ in \eqref{eq:vanish-transformed}
from the parameter $\vartheta$ on the torus. Put
\[
 \mathcal D=u\cdot\dd_\vartheta+\nu\dd_\varphi,\qquad
 [f]_k=f(\vartheta+U(\vartheta,\varphi),V(\vartheta,\varphi),\varphi).
\]
Along the parameter flow $\dot\vartheta=u$, $\dot\varphi=\nu$,
the chain rule gives $\dot\Theta=u+\mathcal D U$ and
$\dot P=\mathcal D V$. On the other hand, Hamilton's equations for
$H'_k$ at an arbitrary point are
\[
 \dot\Theta=u+\mu_b+\nabla_P Q_k(P,\xi)+\dd_P R'_k,\qquad
 \dot P=-\dd_\Theta R'_k .
\]
Only $R'_k$ occurs in the momentum equation because $Q_k$ is
angle independent. Evaluating on the embedded torus and cancelling
$u$ in the angle equation gives
\begin{equation}
 \begin{aligned}
 \mathcal D V&=-[\dd_\Theta R'_k]_k,\\
 \mathcal D U&=\mu_b+\nabla_P Q_k(V,\xi)+[\dd_P R'_k]_k .
 \end{aligned}
 \tag{28a}\label{eq:vanish-invariance}
\end{equation}
The derivatives inside the brackets are taken in the ambient
coordinates \emph{before} substitution. In particular
$[\dd_\Theta R'_k]_k$ is evaluated without differentiating the
embedding. By \eqref{eq:vanish-transformed} both bracketed terms
are $O_k(\xi^{k+1})$ on the smaller common domain.

\paragraph{The momentum equation determines the nonconstant modes.}
The first equation in \eqref{eq:vanish-invariance} yields
$\mathcal D V=O_k(\xi^{k+1})$. The kernel of $\mathcal D$ contains
all constant vectors. To isolate exactly what the equation controls,
expand $V=\sum_{j\ge3}\xi^j V_j(\vartheta,\varphi)$.
On a smaller strip the convergent expansion can be differentiated
in the angles by Cauchy's formula. The operator $\mathcal D$ is
independent of $\xi$, so comparison of coefficients gives
$\mathcal D V_j=0$ for $3\le j\le k$. Equivalently,
\[
 \ii(m\cdot u+n\nu)\widehat V_j(m,n)=0,\qquad
 (m,n)\in\ZZ^d\times\ZZ,\quad 3\le j\le k.
\]
Joint nonresonance implies that only $(m,n)=(0,0)$ can survive.
In particular each $V_j$ through degree $k$ is independent of
both the spatial angles and the time angle. This step uses only
the nonvanishing of the divisors. With
$\overline V=\avg V$ and $V^\circ=V-\overline V$, we obtain
\[
 V^\circ=\sum_{j\ge k+1}\xi^j(V_j-\avg{V_j})=O_k(\xi^{k+1}).
\]
The bound follows from holomorphy on the smaller disc, since the
first $k+1$ coefficients of $V^\circ$, starting at degree zero,
vanish.

\paragraph{The action periods determine the constant mode.}
Insert $V=\overline V+V^\circ$ in \eqref{eq:terminal-periods}.
Since $\overline V$ is independent of all angles, this gives
\[
 0=\overline V+\avg{V^\circ}
   +\avg{D_\vartheta U}^{t}\overline V
   +\avg{(D_\vartheta U)^t V^\circ}.
\]
The second term is zero by definition. The third is zero because
$U$ is periodic. Thus only the already estimated oscillatory part
enters the product, and
\begin{equation}
 \begin{aligned}
 \overline V&=-\avg{(D_\vartheta U)^t V^\circ},\\
 |\overline V|&\le \|D_\vartheta U\|_\infty\|V^\circ\|_\infty
       \le C_k|\xi|^3|\xi|^{k+1}=C_k|\xi|^{k+4},\\
 V&=\overline V+V^\circ=O_k(\xi^{k+1}).
 \end{aligned}
 \tag{28b}\label{eq:vanish-momentum}
\end{equation}
The momentum equation leaves the mean undetermined. Exactness
recovers it with three extra powers of $\xi$. For this estimate
it suffices to work on real time sections with real $\xi>0$.

\paragraph{The angle equation excludes the leading coefficient.}
By \eqref{eq:vanish-momentum}, the gradient of the normalized
polynomial on the torus satisfies
\[
 \|\nabla_P Q_k(V,\xi)\|_\infty
 \le C_k|\xi|^2\|V\|_\infty=O_k(|\xi|^{k+3}).
\]
The average of $\mathcal D U$ is zero by periodicity in all
angles, whereas the average of $\mu_b$ is $\mu_b$ itself. Averaging
the second equation of \eqref{eq:vanish-invariance} now yields
\[
 \begin{aligned}
 0&=\mu_b+\avg{\nabla_P Q_k(V,\xi)}+\avg{[\dd_P R'_k]_k}\\
  &=\mu_b+O_k(\xi^{k+3})+O_k(\xi^{k+1}).
 \end{aligned}
\]
In particular $\mu_b=O_k(\xi^{k+1})$. In view of
\eqref{eq:vanish-leading}, this implies
$\mu_k=\lim_{\xi\downarrow0}\xi^{-k}\mu_b(\xi)=0$, a contradiction.

Consequently all Taylor coefficients of the fixed holomorphic
counterterm vanish. Its convergent series gives zero near the
origin and the identity theorem gives zero on the connected
disc $|\xi|<\rho$. We used only one finite normalization for the
hypothetical first degree $k$. Its radius $r_k$ only had to be
positive for the limit just taken. No lower bound for $r_k$ as
$k$ varies, and no convergence of the formal normal form, is
required. Since $b,w'$ were arbitrary, \eqref{eq:terminal-conjugacy}
holds without a counterterm for the entire stated family.
\end{proof}

\paragraph{A counterexample if one assumes only symplecticity.}
Let $d=3$, $c\in\RR$ and $e_2=(0,1,0)^t$. Consider the singular matrix
\[
 D_b=\begin{pmatrix}1&0&c\\0&1&0\\c&0&c^2\end{pmatrix},
 \qquad D_b e_2=e_2,\qquad D_b(-c,0,1)^t=0 .
\]
Take the quadratic model
$\mathcal K=\nu E+u\cdot P+\tfrac12\xi^2 P^tD_bP$ with $(u,\nu)$
Diophantine. It already has a constant-frequency line through
$P=0$. Consider the trial counterterm $\widetilde\mu=-\xi^8e_2$
and the translation
$\mathcal T_t(\vartheta,P)=(\vartheta,P+t)$, $t=\xi^6e_2$,
fixing the time pair. Its displacement is $O(\xi^6)$ and it is
symplectic. The extra linear coefficient after translation is
$\xi^2D_bt+\widetilde\mu=0$. In fact
\[
 (\mathcal K+\widetilde\mu\cdot P)\circ\mathcal T_t
   =\mathcal K+u_2\xi^6-\tfrac12\xi^{14}.
\]
The translated torus has $U=0$ and $V=t$. Its momentum equation
holds since $\mathcal D t=0$, and its angle equation holds since
$\xi^2 D_b V=-\widetilde\mu$. But
$\mathcal T_t^*\lambda-\lambda=\xi^6d\vartheta_2$ has integral
$2\pi\xi^6$ around the second basic cycle. This translation
violates \eqref{eq:terminal-periods}. The example shows why a
symplectic conjugacy of the form \eqref{eq:terminal-conjugacy}
alone would be insufficient to identify the counterterm.

\paragraph{A counterexample to an unweighted zero mean.}
Even an exact symplectic map may give $\avg V\ne0$ on the image
of the zero section. In one angle--momentum pair take real
$\alpha,\beta$ with $|\alpha|<1$ and put
\[
 \Theta=\theta+\alpha\sin\theta,\qquad
 P'=\frac{P+\beta\cos\theta}{1+\alpha\cos\theta}.
\]
The angular map is a diffeomorphism and
$P'\,d\Theta-P\,d\theta=\beta\cos\theta\,d\theta=d(\beta\sin\theta)$.
At $P=0$ we have $U=\alpha\sin\theta$ and
$V=\beta\cos\theta/(1+\alpha\cos\theta)$. Hence
\[
 \avg{(1+U')V}=\avg{\beta\cos\theta}=0,\qquad
 \avg V=-\tfrac12\alpha\beta+O(|\alpha|^3|\beta|).
\]
Indeed, as $\alpha\to0$ the geometric series for the reciprocal
gives $\beta\cos\theta-\alpha\beta\cos^2\theta+
\alpha^2\beta\cos^3\theta+O(|\alpha|^3|\beta|)$ for $V$.
The odd moments vanish and $\avg{\cos^2\theta}=1/2$.
For $\alpha=\xi^3$ and $\beta=\xi^9$, this gives
$V^\circ=O(\xi^9)$ and $\avg V=-\xi^{12}/2+O(\xi^{18})$.
These are exactly the two orders in \eqref{eq:vanish-momentum}
for $k=8$. This example tests the period identity alone. The
additional estimate on $V^\circ$ in the proof comes from invariance.

\paragraph{Where holomorphy is used.}
A smooth function such as $e^{-1/\xi^2}$ on the punctured real
axis, extended by zero at the origin, has every Taylor coefficient
zero despite being positive for $\xi\ne0$. No comparison of finite
orders could detect such a term. The holomorphic dependence on
amplitude established for \eqref{eq:terminal-conjugacy} rules it
out for the counterterm.

\section{Volume on a prescribed time section}\label{sec:volume}

We now prove the volume assertion of Theorem~\ref{thm:periodic}.
We have $h$ parameters that vary the frequency and $D_0=d-h$
that move the torus at fixed frequency. Together with the $d$
spatial angles these give $2d$ variables. We compute their Jacobian
at $\varphi=0$, keeping both the time angle and its conjugate
momentum out of the calculation.

Write $\psi_{b,\varphi}$ for the spatial part of the terminal
chart. If $h=0$, the attainable family consists of the identity
chart alone. As in Section~\ref{sec:termination}, we first apply
the prescribed steps of weights three and four to that chart.
Here and in \eqref{eq:terminal-scaled}, the terminal coordinates
include these two steps. The base parameter is absent and the
conformal factor is one.

If $h=0$, use the empty label $b_0$, set $c_{b_0}=1$ and take
the determinant of every empty block to be one.
If $h>0$, choose $b_0\in S_*$ at which $S_*$ has density one.
Then \eqref{eq:terminal-columns} gives
\[
 \big[D_{\rm sp}\psi_{b_0,0}(\iota)\big]^{-1}
       \left.\dd_b\big[\psi_{b,0}(\iota)\big]\right|_{b=b_0}
     =\begin{pmatrix} *\\ T_{b_0}^{-1}\\ 0\end{pmatrix}
\]
for every $\theta$, where $\iota(\theta)=(\theta,0,0)$.
The derivative is taken on the open extension. Since $b_0$ is
a density point, the proof of
\eqref{eq:terminal-frozen}--\eqref{eq:terminal-columns} applies
on the terminal parameter set itself.

When $h=d$, take
$K_b(\theta,\varphi)=\psi_{b,\varphi}(\theta,0)$.
By \eqref{eq:terminal-normal}, these maps solve (3) with $u_b=b$.
Their spatial images are Lagrangian by (6), since the zero section
is isotropic of dimension $d$. After the same left multiplication
the angle columns are
$\binom{\Id_d}{0}$, so the absolute Jacobian in $(\theta,b)$ at $b_0$
is $c_{b_0}^d|\det T_{b_0}^{-1}|$.

Suppose now that $D_0=d-h>0$. For $\xi>0$ sufficiently small let
$S_{\xi,w}$ and $\Phi_{b,\varphi}$ be the spatial parts of
$\widehat S_{\xi,w}$ and $\widehat\Phi_b$, suppressing their remaining
parameters. Put
\[
 K_{b,\xi,w'}(\vartheta,\varphi)
    =\psi_{b,\varphi}\circ S_{\xi,w}\circ
             \Phi_{b,\varphi}(\vartheta,0).
\]
For $b\in S_*$ this satisfies (3) with frequency $u_b$ by
\eqref{eq:terminal-conjugacy} and Proposition~\ref{prop:vanishing}. All
transformations preserve the time angle, and the two constant
symplectic factors are compensated by the corresponding divisions
of the Hamiltonian. At each time angle the spatial zero section is
mapped by embeddings that multiply the symplectic form by a positive
constant. In particular the perturbed normal actions in the polar
map remain positive by the uniform $O(\xi^3)$ displacement estimate.
The zero section is Lagrangian, so its image is an embedded
Lagrangian torus on each time section.

\subsection{The spatial Jacobian from action periods}
\label{sec:exact-volume}

Assume for the moment that $m=d-h>0$. Put
$\eta=(b,\xi,w')$ and $\Gamma_b=T_b^{-1}C_b$, using the empty
block convention when $h=0$. At a fixed phase put
$\kappa_\eta=K_{b,\xi,w'}(\cdot,\varphi)$. We shall prove that,
at a density point $b$ of $S_*$, 
\begin{equation}
 \big|\det D_{(\eta,\vartheta)}\kappa_\eta(\vartheta)\big|
 =2 c_b^d\xi^{2m-1}
       \left|\det\big(T_b^{-1}-\xi^2\dd_b(\Gamma_b w)\big)\right|.
 \tag{29}\label{eq:terminal-volume}
\end{equation}
The derivative on the right holds $w$ fixed. For $h=0$ there
is no density hypothesis and the determinant on the right is one.
This calculation uses a single spatial section.

\paragraph{A general identity on a time section.}
Write $\lambda=p\cdot dq$, so $d\lambda=-\sigma$. For an angular
parametrization $\kappa_\eta$ put
\[
 U=D_\vartheta\kappa_\eta,\qquad V=D_\eta\kappa_\eta,\qquad
 M_{ij}=\sigma(U_i,V_j),\qquad
 \mathcal A_i(\eta)=\avg{\lambda(U_i)}_\vartheta .
\]
Subscripts on $U,V$ denote columns. On a Lagrangian torus the
pullback of $\lambda$ is closed. The integral along the $i$th
coordinate circle is then independent of the other angles, since
any two such circles are homologous. Averaging first in
$\vartheta_i$ and then in the other angles gives
\[
 \mathcal A_i(\eta)=\frac1{2\pi}
       \int_{\gamma_i}\kappa_\eta^*\lambda ,
\]
where $\gamma_i$ traverses that circle once in the positive
direction. The angular averages define an ambient extension of the
normalized periods even at parameters where the torus equations
are unavailable.

\begin{lemma}[Action periods and the spatial Jacobian]\label{lem:period-jac}
Let $E\subset O\subset\RR^d$, with $E$ measurable and $O$ open.
Suppose $\eta\mapsto\kappa_\eta$ is $C^1$ on $O$ with values in
$C^1(\TT^d,\RR^{2d})$, with each $\kappa_\eta$ of class $C^2$ in
the angles, and let $\omega:O\to\RR^d$ be $C^1$. For $\eta\in E$
suppose that $\kappa_\eta$ is a Lagrangian embedding and that a
single $C^1$ symplectic map $P_{\rm ret}$, defined on an open neighborhood
of the images, satisfies
\[
 P_{\rm ret}\circ\kappa_\eta(\vartheta)
           =\kappa_\eta(\vartheta+\omega(\eta)).
\]
At a point $\eta\in E$ of density one in $E$, assume also that
$k\cdot\omega(\eta)\notin2\pi\ZZ$ for every $0\ne k\in\ZZ^d$.
Then for every $\vartheta$,
\begin{equation}
 M(\eta,\vartheta)=D_\eta\mathcal A(\eta),\qquad
 \left|\det D_{(\eta,\vartheta)}\kappa_\eta(\vartheta)\right|
       =|\det D_\eta\mathcal A(\eta)|.
 \tag{29a}\label{eq:period-identity}
\end{equation}
\end{lemma}

\begin{proof}
We separate the linear algebra, the dynamics and the period
calculation. Let $\mathbb J$ be the matrix of $\sigma$ and put
$Q=V^t\mathbb J V$. The Lagrangian condition gives
$U^t\mathbb J U=0$, and hence
\[
 [U,V]^t\mathbb J[U,V]=
 \begin{pmatrix}0&M\\-M^t&Q\end{pmatrix}.
\]
The determinant of the left side is $(\det[U,V])^2$ because
$\det\mathbb J=1$. Interchanging the two groups of $d$ columns on
the right gives
\[
 (-1)^{d^2}\det\begin{pmatrix}M&0\\Q&-M^t\end{pmatrix}
   =(-1)^{d^2+d}(\det M)^2=(\det M)^2 .
\]
Thus $|\det[U,V]|=|\det M|$, even when $M$ is singular.
The order of the two column groups has no effect on this absolute
value. Also $U^t\mathbb J(V+UA)=M$ for every $d$ by $d$ matrix
$A$. In particular the pairing discards any tangential component
of a parameter variation.

Use a superscript $+$ for evaluation at
$\vartheta+\omega(\eta)$. Differentiate the return identity in
the angles and in the parameters. For the latter differentiation
the difference of the two sides has a $C^1$ extension vanishing
on $E$, so Lemma~\ref{lem:density-variation} applies. We obtain
\[
 DP_{\rm ret}\,U=U^+,\qquad
 DP_{\rm ret}\,V=V^++U^+D_\eta\omega .
\]
Here $DP_{\rm ret}$ is evaluated at $\kappa_\eta(\vartheta)$.
Since the return map is symplectic,
\[
 \begin{aligned}
 M(\eta,\vartheta)
  &=(DP_{\rm ret}\,U)^t\mathbb J(DP_{\rm ret}\,V)\\
  &=(U^+)^t\mathbb J V^+
       +(U^+)^t\mathbb J U^+D_\eta\omega
    =M(\eta,\vartheta+\omega).
 \end{aligned}
\]
The term from the moving translation vanishes by the Lagrangian
condition. Each Fourier coefficient satisfies
$(1-e^{\ii k\cdot\omega})\widehat M(k)=0$. By nonresonance all
nonconstant coefficients vanish, so continuity gives
$M=\avg{M}_\vartheta$ pointwise.

Finally, write $\kappa_\eta=(q,p)$. Commuting the mixed derivatives
in the two products below cancels the terms containing two
derivatives of $q$ and gives
\[
 \begin{aligned}
 \dd_{\eta_j}[\lambda(U_i)]-\dd_{\vartheta_i}[\lambda(V_j)]
 &=\dd_{\eta_j}(p\cdot q_{\vartheta_i})
       -\dd_{\vartheta_i}(p\cdot q_{\eta_j})\\
 &=q_{\vartheta_i}\cdot p_{\eta_j}
       -p_{\vartheta_i}\cdot q_{\eta_j}\\
 &=d\lambda(V_j,U_i)=\sigma(U_i,V_j).
 \end{aligned}
\]
The sign uses $d\lambda=-\sigma$. The full angle derivative has
zero average by periodicity. Hence
$\dd_{\eta_j}\mathcal A_i=\avg{M_{ij}}_\vartheta=M_{ij}$, proving
\eqref{eq:period-identity}.
\end{proof}

\paragraph{Application to the terminal family.}
For $\xi>0$ small the composition defining $K_{b,\xi,w'}$
extends as a real $C^1$ family to an open neighborhood of its
parameters, by the construction after \eqref{eq:terminal-scaled}
and the estimates after \eqref{eq:terminal-conjugacy}. Here the
real slice is used for the inverse function theorem. For each
admissible torus the solution of (3) stays inside the Hamiltonian
domain for a whole period. Indeed the centers form a compact
subset of $U$, and the displacement from the corresponding
center is $O(\xi)$ uniformly in all the angles. Continuous
dependence on initial conditions gives an open neighborhood of
each torus section on which the time-$2\pi/\nu$ return is defined.
Uniqueness identifies these maps on overlaps. Their union is a
single symplectic map for this initial phase.
Equation (3) gives $\omega=2\pi u_b/\nu$. A relation
$k\cdot\omega=2\pi n$ with $k\ne0$ would imply
$k\cdot u_b-n\nu=0$, contrary to joint nonresonance.
The $C^1$ dependence into the space of $C^1$ angular maps follows
from the ambient bounds and Cauchy's formula on a smaller common
angle strip. A density point $b$ of $S_*$ together with an interior
point of the amplitude and ratio domain gives a density point of
the product. Indeed the missing volume in a ball of radius $r$ is
bounded by $O(r^m)|B_r(b)\setminus S_*|_h=o(r^d)$. We first work
at these points and extend the identities to the boundary of $W$
by continuity. When $h=0$ the full parameter domain is locally open
at interior weights.

\paragraph{The periods of the center.}
In the terminal chart use
$\lambda_{\st}=J\cdot d\theta+p\cdot dq$, where $(q,p)$ now denotes
the oscillator coordinates. Let $\beta(b)$ be the normalized periods
of $\theta\mapsto\psi_{b,\varphi}(\theta,0,0)$ on this section,
suppressing the fixed phase. All exterior differentials in the
pullbacks below hold the parameters fixed. By (6),
\[
 d\big(\psi_{b,\varphi}^*\lambda-c_b\lambda_{\st}\big)
   =-\psi_{b,\varphi}^*\sigma+c_b\sigma_{\st}=0 .
\]
On a product neighborhood retracting onto the center, the $h$
central coordinate circles generate the first homology group.
The restriction of $\lambda_{\st}$ to the center is zero. Hence
subtracting $\beta(b)\cdot d\theta$ from this closed difference
kills every period and leaves an exact form. Write $\equiv$ for
equality modulo the differential of a single-valued function.
Then
\[
 \psi_{b,\varphi}^*\lambda
     \equiv c_b\lambda_{\st}+\beta(b)\cdot d\theta .
\]

For $h>0$ put $L=D_{\rm sp}\psi_{b,\varphi}(\theta,0,0)$ and
$\kappa_b^0(\theta)=\psi_{b,\varphi}(\theta,0,0)$. The angle and
base columns at the center are
\[
 L^{-1}\dd_{\theta_i}\kappa_b^0=
   \begin{pmatrix}e_i\\0\\0\end{pmatrix},
 \qquad
 L^{-1}\dd_{b_j}\kappa_b^0=
   \begin{pmatrix}*\\T_b^{-1}e_j\\0\end{pmatrix}
\]
by \eqref{eq:terminal-columns} at every $(\theta,\varphi)$.
The averaged differentiation in Lemma~\ref{lem:period-jac} applies
also to an $h$-dimensional isotropic torus, since that calculation
uses only periodicity and the mixed derivatives. Thus
\[
 \dd_{b_j}\beta_i
   =\avg{\sigma(\dd_{\theta_i}\kappa_b^0,
                 \dd_{b_j}\kappa_b^0)}_\theta
   =c_b e_i^t T_b^{-1}e_j,\qquad
 \dd_b\beta=c_bT_b^{-1}.
\]
The factor $c_b$ enters exactly once through the pullback of the
symplectic form by $L$.

\paragraph{Scaling and the exact Newton transformation.}
For one oscillator write $q=\sqrt{2I}\cos\phi$ and
$p=-\sqrt{2I}\sin\phi$. Direct differentiation gives
\[
 p\,dq=-\sin\phi\cos\phi\,dI+2I\sin^2\phi\,d\phi
       =I\,d\phi-d(I\sin\phi\cos\phi).
\]
In \eqref{eq:amplitude-map} we have $I_i=\xi^2(w_i+P_{N,i})$
and $J=\xi^2(a_0+P_T)$ with $a_0=-\Gamma_b w$. Summing over the
oscillators and adding the old momentum term gives
\[
 \begin{aligned}
 S_{\xi,w}^*\lambda_{\st}
 &\equiv \xi^2(a_0+P_T)\cdot d\theta
                +\xi^2(w+P_N)\cdot d\phi\\
 &=\xi^2\big(P\cdot d\vartheta+a_0\cdot d\theta+w\cdot d\phi\big).
 \end{aligned}
\]
The old angle $\theta$ is unchanged by this scaling.

Let $\iota_0(\vartheta)=(\vartheta,0)$ be the zero section in
the scaled variables. Write $\Phi=\Phi_{b,\varphi}$ for the
spatial Newton map. Its exact symplecticity gives
$\Phi^*(P\cdot d\vartheta)=P\cdot d\vartheta+dG$ with $G$
single-valued. On pulling back by $\iota_0$, the first term
vanishes and the second is exact. Furthermore the angle part of
$\Phi$ is $\vartheta$ plus a periodic vector, so
$\Phi^*d\vartheta_i\equiv d\vartheta_i$. This also preserves
the periods of the terms with coefficients $\beta(b),a_0,w$.
The identity $\kappa_\eta=\psi_{b,\varphi}\circ S_{\xi,w}
\circ\Phi\circ\iota_0$ now gives
\[
 \kappa_\eta^*\lambda
 \equiv \big(\beta(b)+c_b\xi^2 a_0\big)\cdot d\theta
              +c_b\xi^2w\cdot d\phi .
\]
In particular the vector of periods is exactly
\begin{equation}
 y=c_b\xi^2w,\qquad
 \mathcal A(\eta)=
 \begin{pmatrix}\beta(b)-\Gamma_b y\\ y\end{pmatrix}.
 \tag{29b}\label{eq:period-vector}
\end{equation}
All identities modulo exact forms were taken separately at each
parameter. The two sides of \eqref{eq:period-vector} have $C^1$
extensions defined by averages and by the displayed formula,
respectively. Lemma~\ref{lem:density-variation} makes their
derivatives equal at the density points under consideration. This
avoids any choice of primitives depending differentiably on $b$.

\paragraph{The two determinants.}
Set $s=(\xi,w')$. First change variables from $(b,s)$ to $(b,y)$.
Since $w_1=1$, the first component of $y$ is $c_b\xi^2$ and the
others are $c_b\xi^2w_i$. Keeping $b$ fixed gives
\[
 Y_s=D_sy
  =c_b\begin{pmatrix}2\xi&0\\2\xi w'&\xi^2\Id_{m-1}\end{pmatrix},
 \qquad
 \det Y_s=2c_b^m\xi^{2m-1}.
\]
With $Y_b^{\rm per}=\dd_b y=\xi^2 w \dd_b c_b$ the complete derivative
is
\[
 D_{(b,s)}(b,y)=
   \begin{pmatrix}\Id_h&0\\Y_b^{\rm per}&Y_s\end{pmatrix}.
\]
The derivative of the conformal factor lies in the lower left
block and contributes nothing to this determinant.

Next differentiate the right side of \eqref{eq:period-vector}
in the independent variables $(b,y)$. Put
\[
 Q_b(y)=\big[(\dd_{b_j}\Gamma_b)y\big]_{j=1}^h,\qquad
 H_b(w)=\dd_b(\Gamma_b w)
       =\big[(\dd_{b_j}\Gamma_b)w\big]_{j=1}^h .
\]
Both matrices are $h$ by $h$, with the indicated vectors as
columns. Holding $y$ fixed in the first block gives
\[
 D_{(b,y)}\mathcal A
  =\begin{pmatrix}
    c_bT_b^{-1}-Q_b(y)&-\Gamma_b\\
    0&\Id_m
    \end{pmatrix}.
\]
Only now substitute $y=c_b\xi^2 w$. Then
$Q_b(y)=c_b\xi^2 H_b(w)$, so the second determinant is
$c_b^h\det(T_b^{-1}-\xi^2 H_b(w))$. Multiplication by the first
determinant and \eqref{eq:period-identity} give
\[
 \left|\det D_{(\eta,\vartheta)}\kappa_\eta\right|
 =2c_b^{m+h}\xi^{2m-1}
    |\det(T_b^{-1}-\xi^2 H_b(w))|.
\]
This proves \eqref{eq:terminal-volume} since $m+h=d$.
Consequently the coefficient of $\xi^{2m-1}$ converges to
$2c_b^d |\det T_b^{-1}|>0$ uniformly in $w'\in W$ and in
$\vartheta$ at any fixed such $b$. We use the resulting local
invertibility at one positive amplitude.

\subsection{A compact family of positive measure}

For an admissible parameter $\eta$ write
\[
 \mathcal T_\eta(\varphi)=K_\eta(\TT^d,\varphi),\qquad
 \Lambda_\varphi=\bigcup_{\eta\in\mathcal P}\mathcal T_\eta(\varphi),
\]
where the compact parameter set $\mathcal P$ will be chosen below.
Each $\mathcal T_\eta(\varphi)$ has zero $2d$-dimensional volume.
We first obtain positive volume from a single angle chart at time
zero. We then show that, after shrinking the parameter neighborhood,
the parametrization is injective over the entire angle torus.
Finally the Hamiltonian flow transports this same family to each
prescribed time section.

\paragraph{What the parameter measure controls.}
Consider the circles parametrized by
$G(r,\theta)=(r\cos\theta,r\sin\theta)$ with $r\in C$, where
$C\subset[1,2]$ is compact. The formula for $G$ extends smoothly to
$(1/2,3)\times\TT$ and its Jacobian is $r$. Polar
integration gives
\[
 |G(C\times\TT)|_2=2\pi\int_C r\,dr .
\]
For a translate of the middle-thirds Cantor set this union of
uncountably many circles has area zero. For a fat Cantor set of
positive length it has area at least $2\pi|C|_1>0$, although
$C$ still has empty interior. Both cases use the same smooth map
on the open parameter interval. The radii retained in the integral
determine which circles contribute to the area.

\paragraph{The open domain for the inverse function theorem.}
For $h>0$ the set $S_*$ in our problem actually has empty interior.
Indeed $u_b$ begins with the $h$ coordinates of $b$. Every open ball
in $\RR^h$ meets a hyperplane $q b_1-p\nu=0$ with integers $p,q$
and $q>0$, since $\nu>0$ and the rationals are dense. This relation
is excluded by the Diophantine condition on $(u_b,\nu)$. Even a
point of density one in $S_*$ has no open ball contained in $S_*$.

For $h>0$, Proposition~\ref{prop:raise} gives $C^1$ extensions of
the terminal charts and frequencies to an open neighborhood of $S_*$.
For $m=d-h>0$, the auxiliary Hamiltonian used in \eqref{eq:terminal-scaled}
is defined on a neighborhood of $S_*$ by discarding all terms of
weight at most four from the remainder and prescribing the lower
weights separately. It agrees with the scaled Hamiltonian on $S_*$.
The parameter estimates following \eqref{eq:terminal-conjugacy}
apply to the Newton map on this neighborhood, including the
derivative of the substitution $v=u_b$. Thus, for $\xi>0$ small
and $w'$ in the interior of its box, the composition
\[
 \widetilde F(\eta,\vartheta)=
 \psi_{b,0}\circ S_{\xi,w}\circ\Phi_{b,0}(\vartheta,0),
 \qquad \eta=(b,\xi,w'),\qquad w=(1,w'),
\]
using the extended factors, is jointly $C^1$ on an open parameter
neighborhood times $\TT^d$. The arguments of the square roots in
\eqref{eq:amplitude-map} remain uniformly positive there.
The $h$ base coordinates, one amplitude and $m-1$ ratios give
$h+1+(m-1)=d$ parameters. For $h=0$ the base is absent. For $h=d$
we use $\eta=b$ and $\widetilde F(b,\vartheta)=
\psi_{b,0}(\vartheta,0)$, which already has the required extension.

On admissible parameters $\widetilde F$ agrees with
$F(\eta,\vartheta)=K_\eta(\vartheta,0)$. The inverse function
theorem will be applied to $\widetilde F$. In the volume integral
we retain only parameters for which (3) holds. The construction
requires no invariance equation for the extension at discarded
parameters.

\paragraph{Choosing the reference torus inside $U$.}
For $h>0$ take the point $b_0$ of density one in $S_*$ chosen at
the beginning of this section. Density in the earlier set of
Section~\ref{sec:termination} need not imply density in its compact
subset $S_*$. At $b_0$ the base columns in \eqref{eq:terminal-columns}
are independent of the chosen extension. Indeed, with the remaining
variables fixed, the difference of any two $C^1$ extensions vanishes
on $S_*$, so its $b$ derivative vanishes at $b_0$ by
Lemma~\ref{lem:density-variation}. This justifies using the same
columns in \eqref{eq:terminal-volume}. Density will also ensure
positive measure after we shrink the parameter neighborhood.

The set of centers
\[
 \mathcal C=\{\psi_{b,\varphi}(\theta,0,0):
        b\in S_*,\ \theta\in\TT^h,\ \varphi\in\TT\}
\]
is a compact subset of $U$ by continuity, with the single chart
understood when $h=0$. Choose $\delta>0$ such that the closed
$\delta$-neighborhood of $\mathcal C$ lies in $U$. For $m>0$ the
estimates on the scaled zero section are uniform also in the time
angle. The shifts in the old angles, old momenta and oscillators
are respectively $O(\xi^3)$, $O(\xi^2)$ and $O(\xi)$. The common
bound on the outer chart derivatives therefore gives
\[
 \big|K_{b,\xi,w'}(\vartheta,\varphi)
     -\psi_{b,\varphi}(\theta,0,0)\big|\le C\xi .
\]
By reducing the upper bound on the amplitude we keep the entire
family in $U$ for every time angle.

For $m>0$ put $A_0=2c_{b_0}^d|\det T_{b_0}^{-1}|>0$, with the
empty determinant equal to one. Then \eqref{eq:terminal-volume}
gives
\[
 |\det D\widetilde F(b_0,\xi,w',\vartheta)|
 =\xi^{2m-1}\big(A_0+R(\xi,w',\vartheta)\big),
 \qquad \sup_{w',\vartheta}|R(\xi,w',\vartheta)|\longrightarrow0 .
\]
In fact the determinant in \eqref{eq:terminal-volume} gives
$\sup_{w',\vartheta}|R|\le C_1\xi^2$. Choose $\xi_*>0$ so small
that $C\xi_*<\delta$
and the supremum is at most $A_0/2$ for $0<\xi<\xi_*$. Fix
$w'_0\in\operatorname{int}W$ if $m>1$ and $0<\xi_0<\xi_*$.
At $\eta_0=(b_0,\xi_0,w'_0)$, omitting absent factors, we have
\[
 j_{\rm ref}:=\min_{\vartheta\in\TT^d}
         |\det D\widetilde F(\eta_0,\vartheta)|
       \ge \tfrac12 A_0\xi_0^{2m-1}>0 .
\]
Fixing a positive amplitude matters because all the new angle
columns vanish at $\xi=0$. If $h=d$, take $\eta_0=b_0$ and use
$j_{\rm ref}=c_{b_0}^d|\det T_{b_0}^{-1}|>0$ from the beginning
of this section.

\paragraph{A positive-measure set in one angle chart.}
Fix any $\vartheta_0\in\TT^d$. Lift a small neighborhood of
$\vartheta_0$ to an open set in $\RR^d$. The differential of
$\widetilde F$ at $(\eta_0,\vartheta_0)$ is an invertible
$2d$ by $2d$ matrix. The real inverse function theorem gives an
open neighborhood on which $\widetilde F$ is a $C^1$
diffeomorphism onto its image. Choose a smaller product
$Q=O_\eta\times O_\vartheta$ in this neighborhood. By continuity
we may arrange that throughout $Q$
\[
 |\det D\widetilde F|\ge j_0,\qquad
 j_0=\tfrac12|\det D\widetilde F(\eta_0,\vartheta_0)|>0 .
\]
This step uses continuity of the ambient derivative. No estimate
of the form \eqref{eq:terminal-volume} at nearby base points
outside the good set is needed.

Positive total measure alone gives no local bound at an arbitrary
point of a compact set. For instance $[1,2]\cup\{0\}$ has length
one, yet its intersection with every ball of radius less than one
about zero has length zero. For $h>0$ and our choice of $b_0$ the Lebesgue
density theorem gives
\[
 \lim_{r_b\downarrow0}
 \frac{|S_*\cap B_{r_b}(b_0)|_h}{|B_{r_b}(b_0)|_h}=1 .
\]
Since spheres have measure zero, for every sufficiently small
$r_b>0$ the compact set $B=S_*\cap\overline B_{r_b}(b_0)$ satisfies
\[
 |B|_h\ge\tfrac12|\overline B_{r_b}(b_0)|_h>0 .
\]
When $m>0$ choose
$L_0=[\xi_0-\delta_\xi,\xi_0+\delta_\xi]\Subset(0,\xi_*)$ with
$0<\delta_\xi<\xi_0/2$. When $m>1$ choose a closed box $W_0$
of positive volume about $w'_0$ in $\operatorname{int}W$. Since
$O_\eta$ is open, all the radii and side lengths can be made
small enough that
\[
 \mathcal P=B\times L_0\times W_0\subset O_\eta,\qquad
 |\mathcal P|_d=|B|\,|L_0|\,|W_0|>0 .
\]
Throughout, an absent factor is omitted and contributes one to
the product of measures. In particular there is no density
argument for $h=0$, no ratio box for $m=1$, and only $B$ remains
for $h=d$.

\paragraph{Change of variables on the retained set.}
Take a closed rectangle $V$ of positive volume in the angle chart
$O_\vartheta$ and put $E_0=\mathcal P\times V\subset Q$.
Both $E_0$ and $\widetilde F(E_0)$ are compact and hence measurable.
Apply the ordinary change of variables on the open sets $Q$ and
$\widetilde F(Q)$ to the indicator of $\widetilde F(E_0)$. For
$x\in Q$, injectivity on $Q$ gives
\[
 \mathbf 1_{\widetilde F(E_0)}\big(\widetilde F(x)\big)
      =\mathbf 1_{E_0}(x).
\]
This is the step that permits a domain of integration with empty
interior. Every parameter in $E_0$ is admissible, so
$\widetilde F(E_0)=F(E_0)$ and all the tori counted here satisfy
(3). Consequently
\begin{equation}
 \begin{aligned}
 |F(E_0)|_{2d}
 &=\int_{\widetilde F(Q)}
          \mathbf 1_{\widetilde F(E_0)}(y)\,dy\\
 &=\int_Q\mathbf 1_{E_0}(x)
          |\det D\widetilde F(x)|\,dx\\
 &=\int_{\mathcal P\times V}|\det D\widetilde F(\eta,\vartheta)|
                              \,d\eta\,d\vartheta\\
 &\ge j_0\,|B|\,|L_0|\,|W_0|\,|V|>0 .
 \end{aligned}
 \tag{29c}\label{eq:local-volume}
\end{equation}
The full union $\Lambda_0=F(\mathcal P\times\TT^d)$ is compact
by continuity and contains $F(E_0)$. Thus \eqref{eq:local-volume}
already proves $|\Lambda_0|_{2d}>0$. Possible overlaps outside
the chosen angle chart have no bearing on this lower bound.

\paragraph{Injectivity over the whole angle torus.}
To integrate without multiplicities, we use the embedding at the
central parameter in addition to local invertibility.

\begin{lemma}[Injectivity near a compact torus]\label{lem:compact-torus-injectivity}
Let $O\subset\RR^p$ be open, $a_0\in O$, and let
$G:O\times\TT^k\to\RR^{p+k}$ be $C^1$. Suppose that
$\alpha\mapsto G(a_0,\alpha)$ is an embedding and that
\[
 \det D_{(a,\alpha)}G(a_0,\alpha)\ne0
                    \qquad\text{for every }\alpha\in\TT^k .
\]
There is an open neighborhood $O_0\subset O$ of $a_0$ such that
$G$ is injective on $O_0\times\TT^k$ and
\[
 \inf_{O_0\times\TT^k}|\det DG|
   \ge \tfrac12\min_{\alpha\in\TT^k}|\det DG(a_0,\alpha)|>0 .
\]
The convention $\TT^0=\{\mathrm{pt}\}$ is allowed.
\end{lemma}

\begin{proof}
Suppose injectivity fails on every product $O_0\times\TT^k$
with $O_0$ a neighborhood of $a_0$ in $O$.
For every $n\ge1$ there are then distinct pairs
$(a_n,\alpha_n)$ and $(a'_n,\alpha'_n)$ with
$a_n,a'_n\in O\cap B_{1/n}(a_0)$ and
\[
 G(a_n,\alpha_n)=G(a'_n,\alpha'_n).
\]
Both parameter sequences tend to $a_0$. Compactness of
$\TT^k\times\TT^k$ gives a common subsequence along which
$(\alpha_n,\alpha'_n)$ tends to $(\alpha_*,\alpha'_*)$.
Continuity gives $G(a_0,\alpha_*)=G(a_0,\alpha'_*)$.
Injectivity of the central embedding implies that
$\alpha_*=\alpha'_*$ in $\TT^k$. Thus both sequences of pairs
converge to the same point $(a_0,\alpha_*)$ of the product.
In a single angle chart about that point the inverse function
theorem gives a neighborhood on which $G$ is injective. Eventually
both pairs lie in this neighborhood, contradicting their
distinctness and equality of images.

The continuous function $|\det DG(a_0,\cdot)|$ has a positive
minimum on $\TT^k$. Uniform continuity of $|\det DG|$ on the
product of a closed ball about $a_0$ contained in $O$ with $\TT^k$
gives the claimed lower bound after a further reduction of the
parameter neighborhood.
\end{proof}

Apply Lemma~\ref{lem:compact-torus-injectivity} with $p=k=d$,
$G=\widetilde F$ and $a_0=\eta_0$. The central torus is embedded
by the construction at the start of this section. The bound
$j_{\rm ref}>0$ holds at every spatial angle, including the
limiting angle in the proof of the lemma. Choose the compact
factors of $\mathcal P$ again inside $O_0\cap O_\eta$. They retain
positive measure by the same density estimate. We use this smaller
$\mathcal P$ from now on. Distinct parameters in it give disjoint
tori at time zero, and
\[
 \begin{aligned}
 |\Lambda_0|_{2d}
 &=\int_{\mathcal P}\int_{\TT^d}
         |\det D\widetilde F(\eta,\vartheta)|
           \,d\vartheta\,d\eta\\
 &\ge \tfrac12 j_{\rm ref}(2\pi)^d|\mathcal P|_d>0 .
 \end{aligned}
\]
Indeed a finite cover by angle charts yields a disjoint measurable
partition by removing the preceding charts from each successive
one. Apply the indicator argument of \eqref{eq:local-volume} on
each piece. The images of the pieces are disjoint by the lemma.
The factor $(2\pi)^d$ is the unnormalized volume of $\TT^d$.
We do not need the neighborhood to stay fixed as $\xi_0$ decreases.
\paragraph{Transport to an arbitrary time section.}
We now keep the same $\mathcal P$ for all phases. Write
$\mathcal F_{t,s}$ for the spatial evolution from time $s$ to
time $t$ of the time-dependent vector field
$X_t(z)=X_{H(\cdot,\nu t)}(z)$ and put $T=2\pi/\nu$.
For $\eta\in\mathcal P$ and $\vartheta\in\TT^d$ define
$z(t)=K_\eta(\vartheta+t u_b,\nu t)$. The chain rule and (3) give
\[
 \dot z(t)=
 (D_\vartheta K_\eta\,u_b+\nu\dd_\varphi K_\eta)
                    (\vartheta+t u_b,\nu t)
 =X_t(z(t)),\qquad z(0)=K_\eta(\vartheta,0).
\]
Uniqueness of solutions therefore yields
\begin{equation}
 \mathcal F_{t,0}\big(K_\eta(\vartheta,0)\big)
      =K_\eta(\vartheta+t u_b,\nu t).
 \tag{29d}\label{eq:section-transport}
\end{equation}
For each fixed parameter the translation by $t u_b$ is a bijection
of $\TT^d$. In particular, for any prescribed final angle
$\vartheta'$ one obtains $K_\eta(\vartheta',\nu t)$ by starting
at $K_\eta(\vartheta'-t u_b,0)$. This proves equality of the
individual tori under transport and, on taking the union over
$\mathcal P$, equality of the transported families,
\[
 \mathcal F_{t,0}(\mathcal T_\eta(0))=\mathcal T_\eta(\nu t),
 \qquad
 \mathcal F_{t,0}(\Lambda_0)=\Lambda_{\nu t}.
\]
Although the translation depends on $b$, the evolution on the
left is a single spatial map for the entire family.

\paragraph{Existence on a neighborhood through one period.}
The Hamiltonian is given only locally, so we verify the open
domain needed for a second change of variables. By compactness,
\[
 \mathcal K=\{K_\eta(\vartheta,\varphi):
       \eta\in\mathcal P,\ \vartheta\in\TT^d,\ \varphi\in\TT\}
          \Subset U .
\]
Every trajectory from $\Lambda_0$ stays in $\mathcal K$ on $[0,T]$
by \eqref{eq:section-transport}. Choose $\rho>0$ so that the
closed $\rho$-neighborhood of $\mathcal K$ is contained in $U$
and let $M$ bound $\|D_zX_t\|$ there for $0\le t\le T$. If a
second solution starts at distance less than
$\rho e^{-MT}/2$ from a point of $\Lambda_0$, compare it with
the trajectory from that point up to their first separation by
$\rho$. Until then the line segment joining their values lies in
the chosen neighborhood. The mean value estimate and Gronwall's
inequality give
\[
 |\widetilde z(t)-z(t)|\le e^{Mt}|\widetilde z(0)-z(0)|<\rho/2 ,
\]
where $\widetilde z$ denotes the second trajectory. Thus such a first
separation is impossible, and continuation in the compact
neighborhood gives existence through $T$. This proves existence
on an open neighborhood of $\Lambda_0$. For each $t\in[0,T]$
smooth dependence and uniqueness give a diffeomorphism onto its
image, with inverse $\mathcal F_{0,t}$.

\paragraph{Equality of volumes for every phase.}
At each fixed $t$, the spatial Hamiltonian vector field has
zero divergence,
\[
 \operatorname{div}_z X_t
 =\sum_{i=1}^d
   \big(\dd_{q_i}\dd_{p_i}H-\dd_{p_i}\dd_{q_i}H\big)(z,\nu t)=0 .
\]
Only spatial derivatives occur, so explicit dependence on time
causes no extra term. Along a trajectory from $z_0$ the spatial
derivative $P(t)=D_{z_0}\mathcal F_{t,0}(z_0)$ satisfies
\[
 \dot P(t)=D_zX_t(z(t))P(t),\qquad P(0)=\Id_{2d}.
\]
Liouville's formula gives
$\frac{d}{dt}\det P(t)=(\operatorname{div}_z X_t)(z(t))\det P(t)=0$.
Hence $\det P(t)=1$ on the open neighborhood just constructed.
This is the volume consequence of symplecticity. For any
$\varphi\in\TT$ choose $t\in[0,T)$ with $\nu t=\varphi$ modulo
$2\pi$. Changing variables on the compact set $\Lambda_0$ gives
\begin{equation}
 \begin{aligned}
 |\Lambda_\varphi|_{2d}
 &=|\mathcal F_{t,0}(\Lambda_0)|_{2d}\\
 &=\int_{\Lambda_0}|\det D\mathcal F_{t,0}(z_0)|\,dz_0
   =|\Lambda_0|_{2d}>0 .
 \end{aligned}
 \tag{29e}\label{eq:all-section-volumes}
\end{equation}
There is no exceptional set of phases. Injectivity of the flow
also preserves the disjointness of distinct tori on each section.
At $t=T$, \eqref{eq:section-transport} reads
\[
 \mathcal F_{T,0}\circ K_\eta(\cdot,0)
    = K_\eta(\cdot,0)\circ R_{T u_b},\qquad
 R_{T u_b}(\vartheta)=\vartheta+T u_b .
\]
Each torus returns to itself as a set, with the indicated
translation of its points.

\paragraph{Uniform constants for the selected family.}
We verify the remaining quantitative assertions of
Theorem~\ref{thm:periodic}. Use $a=\eta$ on the final compact set
$\mathcal P\subset\RR^d$ and put $u_a=u_b$. For $h>0$ the
frequency depends continuously on $b$ and we can take
$(\gamma_r,\tau_r)=(\gamma_*,\tau_*)$ from the terminal family.
For $h=0$ there is no base parameter, $u_a=\alpha$ and we take
$(\gamma_r,\tau_r)=(\gamma_0,\tau_0)$. The lower bound obtained
from Lemma~\ref{lem:compact-torus-injectivity} gives
$j_r=j_{\rm ref}/2$ with
\[
 j_r\ge \tfrac14 A_0\xi_0^{2m-1}\quad(m>0),\qquad
 j_r=\tfrac12 c_{b_0}^d|\det T_{b_0}^{-1}|\quad(m=0).
\]
The lower bound at time zero and \eqref{eq:all-section-volumes}
therefore give the same \emph{volume} bound at every phase,
\[
 |\Lambda_\varphi|_{2d}=|\Lambda_0|_{2d}
               \ge (2\pi)^d j_r|\mathcal P|_d .
\]
The section identity gives this conclusion without requiring a
parameter derivative of the flow identity off the selected family.

It remains to choose a single angle strip. When $h=d$ the
maps $K_b$ are the restrictions of the terminal charts to the
zero section. They depend continuously on $b$ in the supremum
norm on a common strip by Proposition~\ref{prop:raise}. For
$h<d$ the corresponding formula is the composition at the start
of Section~\ref{sec:volume}. The terminal chart has the same
common-domain property, with a single analytic chart when $h=0$.
The parameters $\xi$ lie in a compact interval of positive
amplitudes and the ratios, if present, lie in a compact subbox.
The branch in \eqref{eq:amplitude-map} and the estimates for
\eqref{eq:terminal-conjugacy} thus hold on common domains.
All intermediate images of the real zero sections are compactly
contained in the domains of the subsequent maps. By continuity
and compactness, a single smaller closed strip in
$(\vartheta,\varphi)$ still has this property. On it the composite
maps are jointly continuous in parameter and angles and holomorphic
in the interior in the angles.

The real images form the compact set $\mathcal K\subset B_r^{\RR}$.
By uniform continuity we can reduce the strip to a width
$0<s_r<s_H$ with $\sup_{a\in\mathcal P}\|K_a\|_{s_r}<r$.
The same continuity on the closed strip gives continuity in its
supremum norm. For example, the Cauchy estimate yields
\[
 \sup_{a\in\mathcal P}\|\dd_{(\vartheta,\varphi)}^\beta K_a\|_{s_r/2}
       \le \beta!\,(2/s_r)^{|\beta|}r .
\]
This completes the proof of Theorem~\ref{thm:periodic}.

\paragraph{The extended tori.}
For completeness fix the extended energy $\mathcal E$. Solving
$\nu E+H=\mathcal E$ on a torus gives
\[
 E_\eta(\vartheta,\varphi)=
 \frac{\mathcal E-H(K_\eta(\vartheta,\varphi),\varphi)}{\nu},
 \qquad
 \widehat K_\eta=(\varphi,E_\eta,K_\eta).
\]
The first component separates different time angles, and the
spatial map embeds each section. The time column has first
component one and all spatial columns have first component zero.
Thus $\widehat K_\eta$ embeds $\TT^{d+1}$. Write
$K_i=\dd_{\vartheta_i}K_\eta$. Since $\sigma(K_j,K_i)=0$ for
all spatial tangent vectors, (3) gives
\[
 \dd_{\vartheta_i}E_\eta
 =-\nu^{-1}\sigma(X_H,K_i)
 =-\sigma(\dd_\varphi K_\eta,K_i).
\]
The mixed pairing for $d\varphi\wedge dE+\sigma$ is therefore
$\dd_{\vartheta_i}E_\eta+\sigma(\dd_\varphi K_\eta,K_i)=0$.
All tangent pairings vanish and the dimension is $d+1$, so the
extended torus is Lagrangian. Along the motion,
$d_zH(X_H)=0$ gives $\dot E_\eta=-\dd_\varphi H$, as required.

\paragraph{Autonomous flows and return maps.}
For autonomous data choose $\nu$ as in Corollary~\ref{cor:clock}
and take the chain maximizing in $\mathcal D_{\rm aut}(U)$ from
Section~\ref{sec:termination}. If $h<d$, the compensating actions
and the spatial dilation of Section~\ref{sec:terminal} are independent
of $\varphi$. The fixed-frequency iteration again preserves $j=0$
by the same argument as in Section~\ref{sec:termination}. Thus in
both cases $h=d$ and $h<d$ the final spatial embeddings are
independent of $\varphi$. Equation (3) gives the autonomous flow
with velocity $u_a$ itself. The time-zero argument in
Corollary~\ref{cor:clock} also covers a choice of time-dependent
charts. For the map in Section~\ref{sec:suspension} the return
time is the prescribed $2\pi/\nu$ throughout.

\appendix
\section{Newton iteration at a fixed frequency}\label{sec:counter}

Fix a spatial frequency \(u\) and keep the homological operator
unchanged throughout the iteration. We seek a vector correction to
the coefficients of the \emph{original} actions. At each step the
average equation determines its increment. We will use the result in
two ways. In Section~\ref{sec:frequency} we vary \(u\) until the
correction vanishes. In Section~\ref{sec:terminal} we prescribe \(u\)
and prove vanishing by comparing Taylor coefficients in the amplitude.

The first application requires a map on an open box of frequencies.
To define it even at resonances, we introduce a smooth cutoff in
the division by each Fourier multiplier. We subtract the unsolved
modes from an auxiliary Hamiltonian. The Newton estimates apply to
this auxiliary system throughout the box. In
Section~\ref{sec:pointwise} we recover the equation for the original
system at every admissible frequency, including the first derivative
of the equation with respect to the external frequency.

\subsection{Phase domains, parameters and the quantitative theorem}

Fix \(1\le n\le d\), put \(m_0=d-n\), and write \((\theta,J)\) for
the \(n\) spatial angle--momentum pairs and \((\varphi,E)\) for the
time angle and its conjugate momentum.  For the remaining \(m_0\)
oscillators put
\[
 X_i=(q_i-\ii p_i)/\sqrt{2},\qquad
 Y_i=(q_i+\ii p_i)/\sqrt{2},\qquad
 A=(J,X_1Y_1,\ldots,X_{m_0}Y_{m_0}).
\]
On the complex domain \(X,Y\) are independent variables, with
\(\{X_i,Y_j\}=\ii\delta_{ij}\). On the real slice \(Y=\overline X\).

\paragraph{The spatial Taylor projection.}
For fixed angles and parameters let
\[
 f=\sum_{\alpha,b,c} f_{\alpha bc}(\theta,\varphi)
       J^\alpha X^bY^c,\qquad
 P_r f=\sum_{2|\alpha|_1+|b|_1+|c|_1=r}
       f_{\alpha bc}(\theta,\varphi)J^\alpha X^bY^c .
\]
Set \(P_{\le 2}=P_0+P_1+P_2\) and write \(f=O_{\wt}(3)\) if
\(P_{\le2}f=0\). Equivalently, the coefficients of
\[
 1,\quad X_i,\ Y_i,\quad J_j,\quad X_iX_k,\ X_iY_k,\ Y_iY_k
\]
vanish identically as functions of the angles and parameters.
Thus \(P_{\le2}Q_{\ge3}=0\) excludes a direct contribution of
\(Q_{\ge3}\) to the initial low weights. The subscript \(\ge3\)
allows the entire Taylor series from weight three onwards.
For comparison, if \(Q_{\le3}=\sum_{i=0}^3P_iQ\) is a finite
truncation, then \(P_{\le2}Q_{\le3}=0\) says that this truncation
reduces to \(P_3Q\). The monomial \(J_jX_i\) has weight three
although its ordinary degree is two. A term \(\cos\theta_1\) has zero average but belongs
entirely to weight zero. The amplitude is a parameter and carries
no spatial weight. If \(n=d\), the condition reduces to
\(Q_{\ge3}=O(|J|^2)\). Section~\ref{sec:newtonstep} explains
how terms of weights three and four subsequently enter the
linearized equations.

\paragraph{External frequencies.}
Fix \(\nu>0\).  Let \(u=(u_T,u_N)\) vary in a bounded open box
\(\mathcal U\subset\CC^d\) invariant under conjugation.  For
\(k=(k',j)\in\ZZ^{n+1}\) and \(m\in\ZZ^{m_0}\) set
\[
 K=|k|_1+|m|_1,\qquad
 D=k'\cdot u_T+j\nu+m\cdot u_N .
\]
All scalar products of complex vectors here are bilinear.  For
\(\kappa,\tau>0\) put \(\lambda_K=\kappa K^{-\tau}\) for \(K>0\)
and define
\[
 \mathcal D=\bigl\{u\in\mathcal U:
 |D|\ge\lambda_K\ \text{whenever } K>0,\ |m|_1\le 2\bigr\}.
\]
We call this the weak condition.  The bound on \(m\) comes from the
weights to be normalized.  There is no restriction on the size of
the time index \(j\).

\paragraph{Analytic domains.}
Let \(s_{\rm ang},r_J,r_N,\rho_0>0\). Using the strips defined in
Section~\ref{sec:intro}, set for \(0<t\le1\)
\[
 \begin{aligned}
 \mathcal V(t)&=\big\{(\theta,\varphi,J,X,Y):
   (\theta,\varphi)\in\TT_{t s_{\rm ang}}^{n+1},\
   J\in\CC^n,\ X,Y\in\CC^{m_0},\\
 &\hspace{8mm}|J|_\infty<tr_J,\quad
       \max(|X|_\infty,|Y|_\infty)<tr_N\big\},\\
 r_{\min}&=\min(1,s_{\rm ang},r_J,r_N).
 \end{aligned}
\]
Angles are taken modulo \(2\pi\), and displacements are measured on
periodic lifts. Omit \(X,Y,r_N\) throughout if \(n=d\).
All embeddings below fix \(\varphi\), translate \(E\) by a function
of the other variables and have spatial part independent of \(E\).
We use the primitive
\(\lambda=E\,d\varphi+J\cdot d\theta+p\cdot dq\)
and its spatial part on a time section. For estimates we may restrict
\(E\) to the unit disc. The affine dependence on \(E\) then gives
the result for all \(E\).

Here \(z\) is a \emph{scalar} complex amplitude, distinct from
the phase point in (2). Fix nonnegative integers \(r_a,r_y\).
Let \(\mathcal A\subset\mathbb C^{r_a}\) and
\(\mathcal Y\subset\mathbb R^{r_y}\) be open, allowing either
parameter list to be empty. Put
\[
 \mathbb D_\rho=\{z\in\mathbb C: |z|<\rho\},\qquad
 \mathcal P_\rho=\mathbb D_\rho\times\mathcal A\times\mathcal Y,
 \qquad v=(\Re u,\Im u),\quad \underline\kappa=\min(1,\kappa).
\]
The real slice has \(z,a,u,\theta,\varphi,J,E\) real and
\(Y=\overline X\). Real data take real values there.
Fix a real \(C^\infty\) cutoff \(\chi\) on \([0,\infty)\) that
vanishes on \([0,1/4]\) and equals one on \([1/2,\infty)\).
For integers
\(p_*,M\ge1\) define
\[
 a_*=n+1+p_*+(p_*+1)\tau,\qquad
 m_{\rm inv}=\begin{cases}3& n<d,\\2& n=d,\end{cases}
 \qquad W=m_{\rm inv}(a_*+2).
\]

\begin{theorem}[Quantitative normal form at a fixed frequency]\label{thm:counter}
Consider the extended Hamiltonian on
\(\mathcal V(1)\times\CC_E\times\mathcal P_{\rho_0}\) given by
\[
 H_0=\nu E+\omega_P(z,a,y)\cdot A+Q_{\ge3}+z^M R,\qquad
 P_{\le2}Q_{\ge3}=0 .
\]
For each fixed \(y\in\mathcal Y\), let \(\omega_P(\cdot,\cdot,y)\) be
holomorphic on
\(\mathbb D_{\rho_0}\times\mathcal A\) and let \(Q_{\ge3},R\) be
jointly holomorphic on
\(\mathcal V(1)\times\mathbb D_{\rho_0}\times\mathcal A\).
The frequency \(\omega_P\) takes values in \(\CC^d\) and depends
only on \((z,a,y)\). The functions \(Q_{\ge3},R\) are scalar and
independent of \(u,E\). All three data are \(C^1\) in
\(y\), and their values and first \(y\)-derivatives are jointly
continuous and bounded in supremum norm by a common \(B_{\rm in}\ge1\) on
\(\mathcal P_{\rho_0}\) or
\(\mathcal V(1)\times\mathcal P_{\rho_0}\), as appropriate.
The projection condition holds at every angle and parameter value.
It excludes precisely the Taylor coefficients in \(Q_{\ge3}\)
of spatial weight at most two.

There are constants \(c,C>0\), depending only on \(B_{\rm in}\), the fixed
input domains, the dimensions, \(\nu,\tau,p_*,M\) and the cutoff,
independent of \(\kappa,\delta_0,\rho\), with the following property.
Choose
\[
 0<\delta_0\le \frac{r_{\min}}{256},\qquad
 0<\rho\le\min(1,\rho_0),\qquad
 \rho^M\le c\,\underline\kappa^{2m_{\rm inv}}(\delta_0/2)^{2W}.
\]
On the whole product \(\mathcal P_\rho\times\mathcal U\) there
exist a map \(G=G(z,a,y,u)\) with values in \(\CC^d\), a scalar
\(e=e(z,a,y,u)\) and a family of exact symplectic embeddings
\[
 \Phi=\Phi_{z,a,y,u}:\mathcal V(1/2)\times\mathbb C_E\longrightarrow
             \mathcal V(1)\times\mathbb C_E
\]
of the specified form. The spatial part is exact symplectic on
each time section. For fixed \(y,u\) all three outputs are holomorphic
in \((z,a)\), jointly with the phase variables for \(\Phi\).
They admit continuous mixed real derivatives
\(\partial_v^\beta\partial_y^\eta\) for
\(|\beta|\le p_*\), \(|\eta|\le1\), holomorphic in the same complex
variables. Uniformly on these domains,
\[
 \begin{aligned}
 |\partial_v^\beta\partial_y^\eta(G-\omega_P)|
 &\le C\underline\kappa^{1-m_{\rm inv}-|\beta|}|z|^M,\\
 \|\partial_v^\beta\partial_y^\eta(\Phi-\Id)\|_{\rm ph}
   +|\partial_v^\beta\partial_y^\eta e|
 &\le C\underline\kappa^{-m_{\rm inv}-|\beta|}
               \delta_0^{-W}|z|^M .
 \end{aligned}
\]
Here \(\|\cdot\|_{\rm ph}\) is the supremum over the indicated phase
domain. On \(\mathcal V(t)\) with \(0<t<1/2\) the displacement bound
holds after any fixed number of phase derivatives, with a constant
also depending on \(t\) and the derivative order. Real data give
real outputs on the real slice.

More explicitly, let \(f\) be any one of the differentiated
quantities on the left, with bound \(B_f|z|^M\) as above. If
\(\{a':|a'-a|_\infty<\ell\}\subset\mathcal A\), then for
\(|z|\le\rho/2\), \(j\ge0\) and any multi-index \(\lambda\)
in the complex parameters,
\[
 \|\dd_z^j\dd_a^\lambda f(z,a,y,u)\|_{\rm ph}
 \le 2^M B_f\, j!\lambda!\,\ell^{-|\lambda|}
           (2/\rho)^{(j-M)_+}|z|^{(M-j)_+}.
\]
Here \(x_+=\max(x,0)\), a zeroth power equals one, and for
phase-independent quantities the norm is just absolute value.
If \(r_a=0\) omit the \(a\)-derivatives and their factors.

Define
\[
 \mathcal E=P_{\le2}\bigl(
 [H_0+(u-G)\cdot A]\circ\Phi-e-\nu E-u\cdot A\bigr).
\]
At every \(u\in\mathcal D\) one has
\begin{equation}\tag{A1}\label{eq:counter-A1}
 \mathcal E=0,\qquad D_{\mathbb R,u}\mathcal E=0,
\end{equation}
and
\begin{equation}\tag{A2}\label{eq:counter-A2}
 \partial_{\bar u_i}G=0,\qquad
 \partial_{\bar u_i}=\tfrac12(\partial_{\Re u_i}
                  +\mathrm i\partial_{\Im u_i}),\quad 1\le i\le d .
\end{equation}
All frequency derivatives are taken on the open box before evaluation
on \(\mathcal D\). Here \(D_{\mathbb R,u}\) denotes the real
differential in \(v\).
\end{theorem}

\paragraph{Order of choices.}
The input domains, including the box \(\mathcal U\), the bound
\(B_{\rm in}\) and the exponents are fixed first. Given the
divisor threshold \(\kappa\) and the initial loss \(\delta_0\),
the stated inequality is sufficient for a single construction on
the whole amplitude disc. We keep \(\mathcal A,\mathcal Y,\mathcal U\)
unchanged. The radius \(\rho\) controls the low weights of \(z^M R\).
There is no smallness assumption on \(u-\omega_P\) or on the
Hessian of \(Q_{\ge3}\). The separation of the range of \(\omega_P\)
from the boundary of \(\mathcal U\) will enter only when solving
the fixed point equation in Corollary~\ref{cor:implicit}.
Constants in the proof have the dependencies listed in the theorem.
We derive the amplitude condition in Section~\ref{sec:newtonlimit}.

\subsection{A parameter norm and the homological equation}

For the estimates start with \(\mathcal V(1)\times\{|E|<1\}\).
Given a current phase domain \(\mathcal V\), write
\(\mathcal V_{-s}\) for the domain obtained by subtracting \(s\)
from each strip width and radius, including the temporary energy
radius. This is an additive loss, while the argument \(t\) of
\(\mathcal V(t)\) scales the original widths. With the supremum
over the current phase domain and all
\((z,a,y,u)\in\mathcal P_\rho\times\mathcal U\), put
\[
 \|f\|=\sum_{\substack{|\beta|\le p_*\\|\eta|\le1}}
 \frac{\underline\kappa^{|\beta|}}{\beta!\,\eta!}
 \sup|\dd_v^\beta\dd_y^\eta f| .
\]
The subscript \(-s\) on the norm denotes restriction to
\(\mathcal V_{-s}\).  We sum component norms for vectors and matrices,
and use periodic lifts of angular displacements. At fixed
\(\kappa\) the norm is equivalent to the unweighted norm. In
particular, the cost of recovering ordinary derivatives is given by
\[
 \sup|\dd_v^\beta\dd_y^\eta f|
 \le \beta!\,\eta!\,\underline\kappa^{-|\beta|}\|f\|
 \qquad (|\beta|\le p_*,\ |\eta|\le1).
\]

Leibniz's formula gives \(\|fg\|\le\|f\|\|g\|\). Each split of a
retained derivative involves two retained derivatives, and the
multinomial coefficients cancel against the factorials. In particular
a mixed derivative of orders \(p_*\) and one never requires a second
derivative in \(y\). Uniform limits of Cauchy sequences in this norm have the
indicated derivatives, by integration on compact coordinate segments.
Holomorphy in the other variables passes to the limit locally
uniformly. Thus we have a Banach algebra. Differentiation in the real
parameters commutes with Cauchy integration on interior contours.
The parameter derivatives are therefore holomorphic in the complex
variables, and we have
\[
 \|\dd_{\mathrm{ph}}^\alpha f\|_{-\delta}
       \le \alpha!\,\delta^{-|\alpha|}\|f\|,\qquad
 \|\{f,g\}\|_{-\delta}\le C\delta^{-2}\|f\|\|g\|.
\]
Here \(\mathrm{ph}\) refers to all phase coordinates.  All domains
used in the iteration contain one fixed inner domain of positive
width.  Taylor extraction in the spatial variables on fixed inner
circles therefore bounds each fixed \(P_b\) uniformly on the current
domain.  The same holds for angular averaging.

We use \(\{f,F\}=df(X_F)\). Our homological operator is
\[
 \mathscr D_u F=\{F,\nu E+u\cdot A\}.
\]
Here \(u\) is held fixed. We reserve \(D_{\RR,u}\) for the
real differential with respect to the external frequency.
On the monomial
\[
 e^{\ii(k'\cdot\theta+j\varphi)}J^\alpha X^bY^c
\]
this operator has multiplier \(\ii D\), with \(m=b-c\).
Let \(\Pi\) retain just the terms with \(k=0,\ b=c\).
This projection tests the Fourier index and the oscillator
imbalance. The projection \(P_{\le2}\) tests only spatial weight
and retains every Fourier mode of the selected monomials.
For \(K>0\) use the cutoff fixed above and define
\[
 \mathcal L_{k,m}=\frac{\chi(|D|^2/\lambda_K^2)}{\ii D},
 \qquad \mathcal B_{k,m}=1-\chi(|D|^2/\lambda_K^2),
\]
extending the first multiplier by zero at \(D=0\).  Set both
multipliers to zero for \(K=0\).  On functions of weight at most two
the resulting operators satisfy
\[
 \Id-\Pi=\mathscr D_u\mathcal L+\mathcal B .
\]
The cutoff leaves the resonant space \(K=0\) to \(\Pi\). For every
\(u\in\mathcal D\), all nonresonant multipliers of \(\mathcal B\)
of weight at most two vanish.

The function \(\chi(|w|^2)/(\ii w)\), extended by zero, and all its
derivatives of fixed finite order are bounded on the complex plane.
Applying the real chain rule to \(w=D/\lambda_K\), for
\(|\beta|=i\le p_*\) we obtain
\[
 \begin{aligned}
 \underline\kappa^i|\dd_v^\beta\mathcal L_{k,m}|
   &\le C\underline\kappa^i K^i\lambda_K^{-1-i}
    \le C\underline\kappa^{-1}K^{i+(i+1)\tau},\\
 \underline\kappa^i|\dd_v^\beta\mathcal B_{k,m}|
   &\le C\underline\kappa^i K^i\lambda_K^{-i}
    \le C K^{i+i\tau}.
 \end{aligned}
\]
At weight at most two the spatial monomials form a finite set. A shell
of index \(K\) has \(O(K^n)\) angular indices, since there are \(n+1\)
Fourier indices including the time index. Shifting contours in the
integral for each Fourier coefficient and narrowing the strip by
\(\delta\) gives a factor \(e^{-|k|_1\delta}\), with
\(|k|_1\ge K-2\). The product estimate in the parameter norm
accounts for every distribution of the derivatives between the
multiplier and the coefficient. Hence for \(0<\delta<1\) and
\(f=P_{\le2}f\),
\begin{equation}\tag{A3}\label{eq:counter-A3}
 \begin{aligned}
  \|\mathcal L f\|_{-\delta}+\|\mathcal B f\|_{-\delta}
       &\le C\underline\kappa^{-1}\delta^{-a_*}\|f\|,\\
  a_*&=n+1+p_*+(p_*+1)\tau .
 \end{aligned}
\end{equation}
Indeed the sum is bounded by a constant times
\(\sum_{K\ge1}K^{a_*-1}e^{-(K-2)\delta}\le C\delta^{-a_*}\),
by comparison with the corresponding integral.  For modes \(K>L\)
one gains the additional factor \(e^{-L\delta/2}\) by reserving
half of the exponential.  These estimates include all retained
parameter derivatives.  The same argument works at any fixed higher
weight upon enlarging the finite range of \(m\) accordingly.

\subsection{The equations for one step}\label{sec:newtonstep}

\paragraph{First step in full dimension.}
Consider first \(n=d\) and \(u\in\mathcal D\). Write the error of
weights zero and two as \(f+g\cdot J\), where \(\avg f=0\), and
let \(Q_4=J^tT(\theta,\varphi)J/2\) with \(T\) symmetric. All
averages in this calculation are over both sets of angles. Take a
generator \(S(\theta,\varphi)+B(\theta,\varphi)\cdot J\), add
\(\mu\cdot J\), and put \(\mathscr D=u\cdot\dd_\theta+\nu\dd_\varphi\).
Since \(\{Q_4,S\}=-J^tT\dd_\theta S\), cancellation to first order
in the error requires
\[
 \mathscr D S=f,\qquad
 \mathscr D B=g+\mu-T\dd_\theta S.
\]
Solve the first equation with zero average. The second then gives
\[
           \mu=\avg{T\dd_\theta S}-\avg g.
\]
The right side of the equation for \(B\) now has mean zero.
This calculation uses two homological inversions and works even
when \(T=0\). For example, if \(f=0\) and \(g\) is constant, the
correction is \(-g\). At later steps its coefficient in the average
equation is a matrix close to the identity, because the correction
is always added to the original Hamiltonian.

\paragraph{The general step.}

Set \(\Phi_0=\Id\) and
\[
 \mathcal H_0=H_0+(u-\omega_P)\cdot A
             =\nu E+u\cdot A+Q_{\ge3}+z^M R .
\]
The initial correction \(u-\omega_P\) need not be small. The error
to be reduced comes from the low weights of \(z^M R\). At an
arbitrary step, suppress the iteration index and write
\[
 \mathcal H=e+\nu E+u\cdot A+R_0+R_1+R_2+Q,\qquad
 R_i=P_i R_i,\quad \Pi R_0=0,\quad Q=O_{\wt}(3).
\]
Here \(e\) is a scalar and the terms other than \(\nu E\) are
independent of \(E\). At the first step the splitting is
\[
 \begin{aligned}
 e_0&=\Pi P_0(z^M R), & R_0&=(\Id-\Pi)P_0(z^M R),\\
 R_i&=P_i(z^M R)\quad(i=1,2), &
 Q^{(0)}&=Q_{\ge3}+(\Id-P_{\le2})(z^M R).
 \end{aligned}
\]
At each subsequent step the high part is extracted anew as
\(Q=(\Id-P_{\le2})(\mathcal H-\nu E)\).
In particular, \(Q_i\) below always refers to the current
Hamiltonian. Set
\[
 \epsilon=\sum_{i=0}^2\|R_i\|,\qquad
 D^\Phi=A\circ\Phi,\qquad D^\Phi_i=P_iD^\Phi,\qquad Q_i=P_iQ .
\]
When normal oscillators remain, the bracket of \(Q_3\) with the
weight-zero generator produces a term of weight one. Solving for
that term can in turn change the equation at weight two. These
couplings account for the third homological inversion below.
We add a correction \(\mu\cdot A\) in the original coordinates.
In the current coordinates it is \(\mu\cdot D^\Phi\).  For a tentative
vector \(\mu\) independent of the phase coordinates, define the
following quantities successively.
\[
 \begin{aligned}
 B_0&=R_0+\mu\cdot D^\Phi_0, & F_0&=\mathcal L B_0,\\
 B_1&=R_1+\mu\cdot D^\Phi_1+\{Q_3,F_0\}, & F_1&=\mathcal L B_1,\\
 B_2&=R_2+\mu\cdot D^\Phi_2+\{Q_3,F_1\}+\{Q_4,F_0\},
      & F_2&=\mathcal L B_2 .
 \end{aligned}
\]
Determine \(\mu\) from \(\Pi B_2=0\). This system consists of \(d\)
affine equations, since the weight-two terms retained by \(\Pi\)
are precisely the components of \(A\). The projection vanishes on
all terms of weight one. This description of \(\Pi\) is independent
of any additional resonances outside \(\mathcal D\).
Put \(F=F_0+F_1+F_2\), let \(\phi^t\) be its Hamiltonian flow and set
\(\phi=\phi^1\).  The update is
\begin{equation}\tag{A4}\label{eq:counter-A4}
 \Phi^+=\Phi\circ\phi,\qquad
 \mathcal H^+=(\mathcal H+\mu\cdot D^\Phi)\circ\phi
                 -\sum_{i=0}^2\mathcal B B_i .
\end{equation}

To check the cancellation, take two spatially homogeneous functions
independent of \(E\), of weights \(r\) and \(s\). A pairing of
\(\dd_\theta\) with \(\dd_J\) removes two units of weight through
the \(J\) derivative. A pairing of \(\dd_X\) with \(\dd_Y\)
removes one unit from each factor. The time pair contributes zero.
Every nonzero bracket thus has weight \(r+s-2\). For \(r\ge3\)
and \(0\le s\le2\), the only pairs with \(r+s-2\le2\) are
\((3,0),(3,1),(4,0)\). Consequently
\[
 P_{\le 2}\{Q,F\}=
       \{Q_3,F_0\}+\{Q_3,F_1\}+\{Q_4,F_0\}.
\]
Also \(\{\nu E+u\cdot A,F\}=-\mathscr D_u F\). Retain the whole bracket
\(\{\sum_iR_i+\mu\cdot D^\Phi,F\}\) in the quadratic error.
At each weight \(i\le2\) the remaining terms of the first
variation in \eqref{eq:counter-A4} give
\[
 B_i-\mathscr D_u F_i-\mathcal B B_i=\Pi B_i .
\]
Only the scalar \(\Pi B_0\) remains.  All \(F_i\) are independent of
\(E\), so their sum gives \(\dot\varphi=0\),
\(\dot E=-\dd_\varphi F\), and a spatial flow independent of \(E\).
Subtracting the terms \(\mathcal B B_i\) preserves the coefficient
\(\nu\) of \(E\).

\paragraph{A counterexample to discarding the high weights.}
The condition \(P_{\le2}Q_{\ge3}=0\) does not imply
\(P_{\le2}\{Q_{\ge3},F\}=0\). In one tangential pair with one
normal oscillator, take
\[
 Q_3=J(X+Y),\qquad Q_4=\tfrac12 J^2,\qquad
 S=\sin\theta,\qquad L=\ii(X-Y).
\]
Both \(S\) and \(L\) are real on the real slice. Direct calculation
using \(\{X,Y\}=\ii\) gives
\[
 \{Q_3,S\}=-(X+Y)\cos\theta,\quad
 \{Q_3,L\}=2J,\quad
 \{Q_4,S\}=-J\cos\theta .
\]
The middle term survives \(\Pi\). Thus even the average equation
that determines the counterterm can depend on the term of weight three.

These brackets occur together in an actual first step. Take
\(\nu=1\), fix an admissible real vector \(u^0=(a_0,b_0)\), and set
\[
 \omega_P=u^0,\qquad Q_{\ge3}=Q_3+Q_4,\qquad
 R=a_0\cos\theta+(\cos\theta-b_0)(X+Y).
\]
For example, \(a_0=\sqrt2,\ b_0=\sqrt3\) work with \(\tau=3\)
and \(0<\kappa\le3^{-3/2}\) in a box containing \(u^0\).
Indeed, for \(K=|k'|+|j|+|m|>0\) the four factors
\(j\pm k'\sqrt2\pm m\sqrt3\) are all nonzero by rational
independence of \(1,\sqrt2,\sqrt3\). Their product over
independent signs is the integer
\((j^2+2(k')^2-3m^2)^2-8j^2(k')^2\). Bounding the three
other factors by \(\sqrt3 K\) gives the asserted lower bound
for \(|j+k'\sqrt2+m\sqrt3|\).

Evaluate at \(u=u^0\), with \(t=z^M\) and \(\Phi_0=\Id\).
The zero-average solution for \(R_0=t a_0\cos\theta\) is \(F_0=tS\).
In the next equation the term \(t(X+Y)\cos\theta\) cancels,
leaving
\[
 B_1=-t b_0(X+Y),\qquad F_1=tL,
 \qquad \mathscr D_{u^0}L=-b_0(X+Y).
\]
Write \(\mu=(\mu_T,\mu_N)\). Since \(R_2=0\) and \(A=(J,XY)\), we get
\[
 B_2=\mu\cdot A+2tJ-tJ\cos\theta,\qquad
 \Pi B_2=(\mu_T+2t)J+\mu_N XY.
\]
Consequently \(\mu_0=(-2t,0)\). Dropping the three brackets
would give \(\mu_0=0\), missing a term of the same order as the
initial error.

\subsection{The average equation and the losses of domain}\label{sec:avloss}

The integer \(m_{\rm inv}\) in Theorem~\ref{thm:counter} counts
the largest number of successive applications of \(\mathcal L\)
in one step. When \(n<d\), the chain
\(F_0\mapsto\{Q_3,F_0\}\mapsto F_1\mapsto
\{Q_3,F_1\}\mapsto F_2\) uses three inversions, including that
for \(F_0\). When \(n=d\) all odd weights vanish and \(F_0\)
enters \(B_2\) directly through \(\{Q_4,F_0\}\). Thus there are
two inversions. Count two powers of the inverse width for each
intervening bracket and put
\[
 b_{\rm it}=m_{\rm inv}a_*+2(m_{\rm inv}-1),\qquad
 W=b_{\rm it}+2,\qquad N_{\rm it}=2W .
\]
The last exponent is \(6a_*+12\) if \(n<d\) and \(4a_*+8\) if \(n=d\).

Fix a uniform bound for \(\|\mathcal H\|\) and suppose that on the
current domain
\[
 \|\Phi-\Id\|\le c_0\underline\kappa^{m_{\rm inv}-1},
\]
where \(0<c_0\le1\) will be chosen below.  The bound on
\(\mathcal H\) controls \(Q,Q_3,Q_4\) by Taylor extraction.  Since
\(A\) is polynomial and has weight two,
\[
 \|D^\Phi_0\|+\|D^\Phi_1\|+\|D^\Phi_2-A\|
       \le C\|\Phi-\Id\|,\qquad \|D^\Phi\|\le C .
\]

We first solve the average equation on a fixed inner domain. Identify
each resonant polynomial \(w\cdot A\) of weight two with its
coefficient vector \(w\). For homogeneous inputs \(U_i=P_iU_i\)
define the linear operator
\[
 \begin{aligned}
 \mathcal T(U_0,U_1,U_2)=\Pi\bigl(&U_2+\{Q_3,\mathcal L U_1\}
                +\{Q_4,\mathcal L U_0\}\\
       &+\{Q_3,\mathcal L\{Q_3,\mathcal L U_0\}\}\bigr).
 \end{aligned}
\]
When \(n=d\) the two terms involving \(Q_3\) vanish. In general,
\(\mathcal T\) contains at most \(m_{\rm inv}-1\) successive
homological inversions, because the final inversion producing
\(F_2\) has yet to be performed. Allowing a fixed positive loss of
width for each of these finitely many operations within the inner
domain, we obtain from \eqref{eq:counter-A3}
\[
 \|\mathcal T(U_0,U_1,U_2)\|
       \le C\underline\kappa^{1-m_{\rm inv}}\sum_{i=0}^2\|U_i\| .
\]
Here the output is a vector of functions of the parameters alone.

Write \(\Pi B_2=(b_{\rm av}+L_{\rm av}\mu)\cdot A\). Then
\(b_{\rm av}=\mathcal T(R_0,R_1,R_2)\), and column \(j\) of
\(L_{\rm av}\) is the image under \(\mathcal T\) of the \(j\)-th
components of \(D^\Phi_0,D^\Phi_1,D^\Phi_2\). Subtracting
\(\mathcal T(0,0,A_j)\), which is the \(j\)-th unit vector, gives
\[
 \begin{aligned}
 \|b_{\rm av}\|&\le C\underline\kappa^{1-m_{\rm inv}}\epsilon,\\
 \|L_{\rm av}-\Id\|&\le C\underline\kappa^{1-m_{\rm inv}}\|\Phi-\Id\|.
 \end{aligned}
\]
Choose \(c_0\) so that \(\|L_{\rm av}-\Id\|\le1/2\). The Neumann
series in the parameter algebra gives \(\|L_{\rm av}^{-1}\|\le d+1\)
in the sum of component norms. Thus
\[
 \mu=-L_{\rm av}^{-1}b_{\rm av},\qquad
 \|\mu\|\le C\underline\kappa^{1-m_{\rm inv}}\epsilon .
\]

The same \(\mu\) solves the equation on the current domain.
Indeed, multiplication by a parameter function commutes with every
operation defining \(\mathcal T\), and all Taylor and Fourier
coefficients used in that calculation agree on smaller domains.
We can therefore recompute the \(B_i,F_i\) on the current domain
with this value of \(\mu\). The fixed losses used to estimate
\(\mathcal T\) do not accumulate over the steps.

We next estimate the generators on the current domain. The assumed
bound on \(\Phi-\Id\) compensates for the loss in \(\mu\) at
weights zero and one. In fact,
\[
 \|\mu\cdot D^\Phi_0\|+\|\mu\cdot D^\Phi_1\|\le C\epsilon,\qquad
 \|\mu\cdot D^\Phi_2\|\le C\underline\kappa^{1-m_{\rm inv}}\epsilon .
\]
For \(n<d\) the following table records the cumulative reduction of
the domain. Each bound is understood up to a fixed constant.
\begin{center}
\small
\renewcommand{\arraystretch}{1.22}
\begin{tabular}{@{}clll@{}}
\hline
Quantity & Loss of width & Norm bound & Term giving the bound\\
\hline
\(B_0\) & \(0\) & \(\epsilon\) & \(R_0+\mu\cdot D^\Phi_0\)\\
\(F_0\) & \(\delta\) & \(\underline\kappa^{-1}\delta^{-a_*}\epsilon\) & \(\mathcal L B_0\)\\
\(B_1\) & \(2\delta\) & \(\underline\kappa^{-1}\delta^{-a_*-2}\epsilon\) & \(\{Q_3,F_0\}\)\\
\(F_1\) & \(3\delta\) & \(\underline\kappa^{-2}\delta^{-2a_*-2}\epsilon\) & \(\mathcal L B_1\)\\
\(B_2\) & \(4\delta\) & \(\underline\kappa^{-2}\delta^{-2a_*-4}\epsilon\) & \(\{Q_3,F_1\}\)\\
\(F_2\) & \(5\delta\) & \(\underline\kappa^{-3}\delta^{-3a_*-4}\epsilon\) & \(\mathcal L B_2\)\\
\hline
\end{tabular}
\end{center}
In the row for \(B_2\), the terms \(\mu\cdot D^\Phi_2\) and
\(\{Q_4,F_0\}\) cost at most \(C\underline\kappa^{-2}\epsilon\)
and \(C\underline\kappa^{-1}\delta^{-a_*-2}\epsilon\), respectively.
For \(n=d\) the chain reduces to
\(B_0,F_0,B_2,F_2\), with
\(\|F_2\|_{-3\delta}\le
 C\underline\kappa^{-2}\delta^{-2a_*-2}\epsilon\).
The bound for each \(\mathcal B B_i\) follows from the same input
and with the same loss as for \(F_i\). Restricting all estimates
to \(\mathcal V_{-5\delta}\) gives
\begin{equation}\tag{A5}\label{eq:counter-A5}
 \begin{aligned}
 \|F\|_{-5\delta}+
 \sum_{i=0}^2\bigl(\|B_i\|_{-5\delta}+
                       \|\mathcal B B_i\|_{-5\delta}\bigr)
   &\le \eta,\\
  \eta&=C\underline\kappa^{-m_{\rm inv}}\delta^{-b_{\rm it}}\epsilon .
 \end{aligned}
\end{equation}

\subsection{Flows, composition and the quadratic error}

We give the estimates for composition in the same parameter norm.
If \(f\) is defined on a domain larger by \(\delta\) and \(\Delta\)
is a displacement, the degree-\(i\) part of the Taylor series of
\(f\circ(\Id+\Delta)\) is bounded by
\[
  \sum_{|\alpha|=i}
   \left\|\frac{\dd_{\mathrm{ph}}^\alpha f}{\alpha!}
              \Delta^\alpha\right\|
  \le C\|f\|_{\rm larger}(C\|\Delta\|/\delta)^i .
\]
This follows from the phase Cauchy estimate and the algebra inequality.
For two displacements \(\Delta_1,\Delta_2\), subtract the products
one factor at a time. At degree \(i\) this gives at most \(i\)
terms, each with one factor replaced by the difference. Summing the
series when \(C\max_j\|\Delta_j\|/\delta\le1/2\) gives
\[
 \|f\circ(\Id+\Delta_1)-f\circ(\Id+\Delta_2)\|
 \le C\delta^{-1}\|f\|_{\rm larger}\|\Delta_1-\Delta_2\|.
\]
All the parameter derivatives are already included in the algebra
norm. For maps with an identity part we estimate that part separately.

After losses of \(6\delta\) and \(7\delta\), respectively,
\(X_F\) and its phase derivative have bounds \(C\eta/\delta\)
and \(C\eta/\delta^2\).  On \(\mathcal V_{-10\delta}\) solve
\[
 \Delta(t)=\int_0^t X_F\circ(\Id+\Delta(s))\,ds,\qquad 0\le t\le1 .
\]
In the space of continuous paths with the supremum of the algebra
norms, the right side maps the ball of radius \(C'\eta/\delta\)
into itself and has Lipschitz constant at most \(1/2\) if \(C'\)
is fixed sufficiently large and \(\eta/\delta^2\) sufficiently
small.  In particular the displacement stays within the reserved
width.  Picard iteration yields \(\phi^t=\Id+O(\eta/\delta)\)
with all the parameter estimates and holomorphy in the indicated
variables.  For real data the Fourier--Taylor indices
\((k,b,c)\) and \((-k,c,b)\) have conjugate \(\mathcal L\)
multipliers and identical \(\mathcal B\) multipliers at real
frequencies.  Uniqueness in the average equation and in the flow
therefore preserves the real structure.

Set \(S=\sum_{i=0}^2R_i+\mu\cdot D^\Phi\) and
\(f=\mathcal H+\mu\cdot D^\Phi\). Taylor's formula along the flow
gives
\[
 f\circ\phi=f+\{f,F\}+\mathcal R,\qquad
 \mathcal R=\int_0^1(1-t)\{\{f,F\},F\}\circ\phi^t\,dt .
\]
The flow smallness condition bounds \(\eta\) and hence \(\|\mu\|\),
so \(\|f\|\) remains bounded. Estimate the two brackets in the
integral at losses of \(6\delta\) and \(7\delta\), respectively.
The composition estimate at loss \(12\delta\) gives
\[
 \begin{aligned}
 \|\mathcal R\|_{-12\delta}&\le C\delta^{-4}\eta^2,\\
 \|\{S,F\}\|_{-12\delta}
   &\le C\delta^{-2}(\epsilon+\|\mu\|)\eta .
 \end{aligned}
\]
The second estimate includes the high weights of the correction
\(\mu\cdot D^\Phi\). Put
\(W_{\rm low}=P_{\le2}(\{S,F\}+\mathcal R)\).
The cancellation in \eqref{eq:counter-A4} gives exactly
\[
 e^+=e+\Pi B_0+\Pi P_0W_{\rm low},\qquad
 \sum_{i=0}^2 R_i^+=W_{\rm low}-\Pi P_0W_{\rm low}.
\]
In particular \(\Pi R_0^+=0\). Apply the bounded projections
\(P_i\) separately and sum their norms. Using
\(\epsilon+\|\mu\|\le C\underline\kappa^{1-m_{\rm inv}}\epsilon\)
and \eqref{eq:counter-A5}, we obtain
\[
 \begin{aligned}
 \epsilon^+
 &\le C\bigl(\delta^{-2}(\epsilon+\|\mu\|)\eta
                           +\delta^{-4}\eta^2\bigr)\\
 &\le C\bigl(
       \underline\kappa^{1-2m_{\rm inv}}\delta^{-W}
       +\underline\kappa^{-2m_{\rm inv}}\delta^{-2W}
       \bigr)\epsilon^2 .
 \end{aligned}
\]
The first coefficient is \(\underline\kappa\delta^W\) times the
second, so the latter controls both terms.

In the increments of \(\Phi,\mathcal H\), composition contributes at
most \(C\eta/\delta^2\). The added correction costs \(C\|\mu\|\),
and the subtracted modes cost \(C\eta\). Allow a total loss of
\(32\delta\) at this step and set
\(L(\delta)=C_1\underline\kappa^{-m_{\rm inv}}\delta^{-W}\).
For \(C_1\ge1\) sufficiently large, we have
\begin{equation}\tag{A6}\label{eq:counter-A6}
 \begin{aligned}
 \epsilon^+&\le L(\delta)^2\epsilon^2,\\
 \|\Phi^+-\Phi\|_{-32\delta}
 +\|\mathcal H^+-\mathcal H\|_{-32\delta}+\|\mu\|
      &\le L(\delta)\epsilon .
 \end{aligned}
\end{equation}
All the flow and domain conditions hold when \(L(\delta)\epsilon\)
is below a fixed positive threshold.

\subsection{Convergence and exactness}\label{sec:newtonlimit}

Take \(\delta_0\) as in Theorem~\ref{thm:counter} and set
\[
 \delta_j=2^{-j}\delta_0,\qquad L_j=L(\delta_j),\qquad
 r_j=2^{N_{\rm it}} L_j^2\epsilon_j .
\]
The total loss is \(32\sum_{j\ge0}\delta_j=64\delta_0\le
r_{\min}/4\). Thus every domain contains
\(\mathcal V(3/4)\times\{|E|<3/4\}\), with a fixed margin for
Cauchy estimates on \(\mathcal V(1/2)\). In estimating the
average equation we may use a fixed fraction of the width of
this common inner domain, independently of \(\delta_0\).
Fix the bound for \(\|\mathcal H\|\) to be one plus a uniform
bound for \(\|\mathcal H_0\|\) on the initial domains.  With that
choice fix \(c_0\) and \(C_1\) as above.  The constants are uniform
for the smaller amplitude discs. Since \(L_{j+1}^2=2^{N_{\rm it}} L_j^2\),
\eqref{eq:counter-A6} gives \(r_{j+1}\le r_j^2\) whenever the step
is defined.

Take \(r_0\le c_*<1/2\). Suppose the first \(s\) steps have been
completed. Then \(r_j\le r_0^{2^j}\) for \(0\le j\le s\), and
\[
 \begin{aligned}
 \sum_{j<s}L_j\epsilon_j
 &=\sum_{j<s}\frac{r_j}{2^{N_{\rm it}}L_j}
 \le\frac{2^{1-N_{\rm it}}r_0}{L_0}\\
 &\le 2^{1-N_{\rm it}}c_* C_1^{-1}
              \underline\kappa^{m_{\rm inv}}\delta_0^W .
 \end{aligned}
\]
Here \(\sum_{j\ge0} r_0^{2^j}\le 2r_0\). Since
\(\underline\kappa^{m_{\rm inv}}\le\underline\kappa^{m_{\rm inv}-1}\),
we can choose \(c_*\) independently of \(\kappa\) so that the last
bound is smaller than both \(1\) and
\(c_0\underline\kappa^{m_{\rm inv}-1}\). Thus the inductive bounds
for \(\mathcal H_s\) and \(\Phi_s-\Id\) hold. Decreasing \(c_*\)
if necessary ensures that
\(L_s\epsilon_s=r_s/(2^{N_{\rm it}}L_s)\) is below the flow
threshold. This proves that step \(s\) can be performed, starting
at \(s=0\) with \(\Phi_0=\Id\). The condition on \(r_0\) is
\[
 \epsilon_0\le c_* C_1^{-2}\underline\kappa^{2m_{\rm inv}}
                        (\delta_0/2)^{N_{\rm it}} .
\]
The initial Taylor coefficients are taken on fixed circles in
\(J,X,Y\), and averaging preserves the supremum bound. Since
\(R\) is independent of \(u\), the same calculation for the
first \(y\)-derivatives yields
\[
 \|e_0\|+\epsilon_0\le C_{\rm in}\rho^M
\]
with \(C_{\rm in}\ge1\) independent of
\(\kappa,\rho,\delta_0\). Hence we may take the constant in
Theorem~\ref{thm:counter} to satisfy
\(c\le c_*C_1^{-2}/C_{\rm in}\), subject also to the fixed
embedding condition below. For \(\kappa\le1\) and fixed width
loss, this sufficient condition on \(\rho^M\) involves
\(\kappa^6\) with normal oscillators and \(\kappa^4\) in full
dimension.

The sequences \(\Phi_j,\mathcal H_j\) converge in the parameter
norm on the common inner domain to \(\Phi,\mathcal H_\infty\).
Taylor projection and averaging give
\[
 \mathcal H_\infty=e+\nu E+u\cdot A+O_{\wt}(3),\qquad
 G=\omega_P-\sum_{j\ge0}\mu_j .
\]
Indeed \(\epsilon_j\to0\) and \(e_j=\Pi P_0(\mathcal H_j-\nu E)\).
Since \(\sum_j\epsilon_j\le2\epsilon_0\), the average equation and
the increment bounds give
\[
 \begin{aligned}
 \|G-\omega_P\|&\le C\underline\kappa^{1-m_{\rm inv}}\epsilon_0,\\
 \|\Phi-\Id\|+\|\mathcal H_\infty-\mathcal H_0\|
     &\le C\underline\kappa^{-m_{\rm inv}}\delta_0^{-W}\epsilon_0 .
 \end{aligned}
\]

\paragraph{The scalar and ordinary parameter derivatives.}
Applying \(\Pi P_0\) to \(\mathcal H_\infty-\mathcal H_0\)
gives
\[
 \|e-e_0\|\le
 C\underline\kappa^{-m_{\rm inv}}\delta_0^{-W}\epsilon_0 .
\]
One must retain \(e_0\) separately. For example, if \(R\equiv1\)
and \(Q_{\ge3}=0\), then \(\epsilon_0=0\), every generator
vanishes and \(e=e_0=z^M\). Thus a bound for \(e\) by a constant
times \(\epsilon_0\) alone would fail.

In each of the last estimates, returning to an ordinary
\(\dd_v^\beta\dd_y^\eta\) derivative costs at most
\(\beta!\eta!\,\underline\kappa^{-|\beta|}\). For the scalar we
also use \(\underline\kappa^{-m_{\rm inv}}\delta_0^{-W}\ge1\)
to include \(e_0\). This proves the two bounds in the theorem
with \(\rho^M\) on the right. No formula of the iteration
depends on the radius. Restriction to \(|z|<\rho'\le\rho\)
gives the same functions, with the same constants and with
\((\rho')^M\) in those bounds. For each \(z\) let \(\rho'\)
decrease to \(|z|\). This proves the stated pointwise estimates,
including at \(z=0\), for all the indicated mixed derivatives.

\paragraph{Cauchy estimates in the amplitude and complex parameters.}
For any \(f\) as in the theorem the quotient \(g=f/z^M\)
has a removable singularity at zero and satisfies
\(\|g\|_{\rm ph}\le B_f\). Holomorphy across zero also follows
from the Taylor series with the other arguments fixed and the
Cauchy formula for its coefficients. On \(|z|\le\rho/2\) the
Cauchy radii \(\rho/2\) in \(z\) and \(\ell\) in the coordinates
of \(a\) give
\[
 \|\dd_z^i\dd_a^\lambda g\|_{\rm ph}
 \le B_f\,i!\lambda!\,(2/\rho)^i\ell^{-|\lambda|}.
\]
Use interior radii first and then pass to the limit. Applying
Leibniz's formula to \(z^M g\) gives
\[
 \|\dd_z^j\dd_a^\lambda f\|_{\rm ph}
 \le B_f\, j!\lambda!\,\ell^{-|\lambda|}
 \sum_{h=0}^{\min(j,M)}
       \binom Mh |z|^{M-h}(2/\rho)^{j-h}.
\]
For \(j\le M\) factor out \(|z|^{M-j}\), and for \(j>M\)
factor out \((2/\rho)^{j-M}\). The remaining powers of
\(2|z|/\rho\) are at most one. The binomial sum is at most
\(2^M\), proving the claim. This estimate records the distance
to the boundary in \(a\). Corollary~\ref{cor:scaled} will instead
use a fixed Cauchy radius in the parameter of a holomorphic
substitution.

\paragraph{Exactness and the embedding domain.}
Cauchy's formula on the reserved margin gives convergence of every
fixed phase derivative on \(\mathcal V(1/2)\), including the
indicated mixed parameter derivatives. Each generating flow is exact,
since \(-d\lambda\) is the symplectic form and
\[
 \frac{d}{dt}(\phi^t)^*\lambda
    =d\bigl[(\lambda(X_F)-F)\circ\phi^t\bigr].
\]
The primitive on the right is single-valued and periodic.  Exactness
is preserved by composition.  In the limit
\(\Phi^*\lambda-\lambda\) is closed and has zero integral on the
basic angle cycles, which generate the first homology of the domain.
It is therefore exact.  Restriction to a fixed \(\varphi\) and \(E\)
gives the spatial assertion on each time section.

Write \(\Delta=\Phi-\Id\) on a lift. Its components are
independent of \(E\). The increment bound on \(\mathcal V(3/4)\)
and Cauchy's estimate on \(\mathcal V(1/2)\) give
\[
 \begin{aligned}
 \|\Delta\|_{\rm ph}+r_{\min}\|D_{\rm ph}\Delta\|_{\rm ph}
 &\le C\underline\kappa^{-m_{\rm inv}}\delta_0^{-W}\rho^M\\
 &\le C c\,2^{-2W}\underline\kappa^{m_{\rm inv}}\delta_0^W .
 \end{aligned}
\]
Choose \(c\) once so that this is less than \(r_{\min}/4\)
throughout the stated range of \(\kappa,\delta_0\). The image
then lies in \(\mathcal V(1)\) in the coordinates other than
\(E\), and the displacement has derivative of norm below \(1/2\).
Integration on segments in the convex lift proves injectivity.
Equivariance under angular deck translations gives injectivity
on the quotient. Undoing the energy translation recovers \(E\)
uniquely, and the affine formula extends the result to all complex
\(E\). No further restriction of the amplitude disc is needed.

\subsection{The true equation and complex derivatives at a point}\label{sec:pointwise}

For fixed \(u\) the cutoff is independent of \(z,a\). Every
operation, including inversion in the average equation and integration
of the flows, preserves holomorphy in these parameters. Convergence
on common smaller domains preserves it as well. In contrast, the
dependence on \(|D|^2=D\overline D\) can destroy holomorphy in
\(u\). At an admissible point each individual multiplier agrees
locally with its uncut value, but the neighborhood depends on the
index. To establish \eqref{eq:counter-A1} and \eqref{eq:counter-A2}
we treat two limits separately, first the Fourier sums and then the
Newton iteration.

We first check passage through the infinite Fourier sums.  Fix any
\(u_0\in\mathcal D\), including a point where an inequality is an
equality.  For \(0<K\le L\) we have
\[
 |D(u)-D(u_0)|\le K\|u-u_0\|_\infty .
\]
Consequently, in the part of \(\mathcal U\) where
\[
 \|u-u_0\|_\infty<
     \tfrac12(1-2^{-1/2})\kappa L^{-(1+\tau)}
\]
all retained nonresonant multipliers of weight at most two are
\(1/(\ii D)\) and zero, respectively.  This follows from
\(|D(u)|>\lambda_K/\sqrt{2}\).  Write \(\mathcal T_L\) for truncation
to \(K\le L\).  The tail bound following \eqref{eq:counter-A3} gives
\[
 \begin{aligned}
 &\|(\Id-\mathcal T_L)\mathcal L f\|_{-\delta}
  +\|(\Id-\mathcal T_L)\mathcal B f\|_{-\delta}\\
 &\hspace{25mm}\le C\underline\kappa^{-1}e^{-L\delta/2}
                  \delta^{-a_*}\|f\| .
 \end{aligned}
\]
For fixed \(\kappa>0\) this controls at least one ordinary real
frequency derivative, since \(p_*\ge1\). Passing to the limit from
the finite sums gives, for any input \(f=P_{\le2}f\) in the
parameter algebra,
\[
 \begin{aligned}
 \dd_{\bar u_i}(\mathcal L f)(u_0)
   &=\mathcal L(u_0)\bigl[(\dd_{\bar u_i} f)(u_0)\bigr],\\
 (\mathcal B f)(u_0)&=0,\qquad
 D_{\RR,u}(\mathcal B f)(u_0)=0 .
 \end{aligned}
\]
The neighborhood used for each finite sum may shrink to a point.
The truncations here concern only these two linear operators.

To recover the true equation define the discrepancy
\[
 E_j=\left[H_0+
    \left(u-\omega_P+\sum_{i<j}\mu_i\right)\cdot A\right]
           \circ\Phi_j-\mathcal H_j .
\]
Here \(E_j\) is a function independent of the energy coordinate \(E\).
Equation \eqref{eq:counter-A4} gives
\[
 E_0=0,\qquad
 E_{j+1}=E_j\circ\phi_j+\sum_{i=0}^2\mathcal B B_{i,j}.
\]
At \(u_0\) each term in the sum vanishes with its first real
frequency derivative.  The same holds inductively for \(E_j\), since
the phase derivative of \(E_j\) in the chain rule vanishes whenever
the entire phase function is zero at \(u_0\).  These identities hold
for every choice of the other parameters.  By the convergence in
\eqref{eq:counter-A6} and the fixed margin for composition, they pass
to
\[
 E_\infty=[H_0+(u-G)\cdot A]\circ\Phi-\mathcal H_\infty .
\]
Since \(\mathcal E=P_{\le2}E_\infty\), both assertions in
\eqref{eq:counter-A1} follow. In particular, the frequency derivative
vanishes by the recursion for the discrepancy, without differentiating
an identity known only on \(\mathcal D\).

For \eqref{eq:counter-A2}, consider functions whose
\(\dd_{\bar u_i}\) derivatives all vanish at \(u_0\) for all phase
variables and remaining parameters.  The multiplier identities show
that \(\mathcal L,\mathcal B\) preserve this property.  So do
products, projections and phase differentiation.  The initial
\(\Phi_0,\mathcal H_0\) have the property.  If it holds at a given
step, evaluation at zero and at the constant unit vectors gives it
for \(b_{\rm av},L_{\rm av}\).  The identity
\(dL^{-1}=-L^{-1}(dL)L^{-1}\) gives it for \(\mu\), and hence for
\(F\).  Phase composition preserves it by holomorphy in the phase
variables.  In particular the derivative
\(V=(\dd_{\bar u_i}\phi^t)|_{u_0}\) satisfies
\[
 \dot V=(D_{\mathrm{ph}}X_F)(\phi^t)V
                 +(\dd_{\bar u_i}X_F)(\phi^t)
        =(D_{\mathrm{ph}}X_F)(\phi^t)V,\qquad V(0)=0
\]
at this frequency.  Thus \(V=0\), and \eqref{eq:counter-A4}
propagates the property to the next step.  Finally the series of
\(\mu_j\) converges with its first real frequency derivatives by
\eqref{eq:counter-A6}.  Passing to this second limit gives
\eqref{eq:counter-A2} and completes the proof of
Theorem~\ref{thm:counter}. \hfill\(\square\)

\subsection{Eliminating the external frequency}\label{sec:zerocorrection}

The total correction in the initial coordinates is
\[
       u-\omega_P+\sum_{j\ge0}\mu_j=u-G(z,a,y,u).
\]
Section~\ref{sec:frequency} uses the next corollary to choose \(u\).
Section~\ref{sec:terminal} keeps the prescribed value \(u_b\) and
instead studies the Taylor series of this correction in the amplitude.

\begin{corollary}\label{cor:implicit}
Under the hypotheses of Theorem~\ref{thm:counter}, suppose in
addition that
\[
 d_0:=\inf_{\mathcal P_{\rho_0}}\dist
       (\omega_P(z,a,y),\CC^d\setminus\mathcal U)>0 .
\]
One may first restrict the input amplitude disc to arrange this
condition when the range at \(z=0\) has a uniform interior margin.
Take the radius \(\rho\) of the theorem small enough that
\[
 C_G\underline\kappa^{1-m_{\rm inv}}\rho^M<d_0/2,\qquad
 C_G\underline\kappa^{-m_{\rm inv}}\rho^M<1/2 ,
\]
where \(C_G\) bounds the constants for the zeroth and first real
frequency derivatives of \(G-\omega_P\) in the theorem, using
the operator norm for the differential. On \(\mathcal P_\rho\)
the equation \(u=G(z,a,y,u)\) has a unique solution \(u_*\)
in the closed ball of radius \(d_0/2\) about \(\omega_P\), and
\[
 |u_*-\omega_P|\le C_G\underline\kappa^{1-m_{\rm inv}}|z|^M .
\]
It is \(C^{p_*}\) in the real and imaginary parts of \(z,a\)
for fixed \(y\), and \(C^1\) in \(y\). If the input data are real
on the real slice, then \(u_*\) is real for real parameters.
At each point where \(u_*\in\mathcal D\), the real
differential of \(u_*\) in \(z,a\) is complex linear and the
normal form identity in \eqref{eq:counter-A1} holds with zero
counterterm.
\end{corollary}

\begin{proof}
If the margin is initially given at \(z=0\), the uniform bound
on \(\omega_P\) and Cauchy's estimate in \(z\) give a uniform
bound for \(\dd_z\omega_P\) on a half disc. Integration from
zero proves the preliminary restriction assertion. The two
additional inequalities give
\(|G-\omega_P|<d_0/2\) and \(\|D_{\RR,u}G\|<1/2\) uniformly on
the open box, since \(\omega_P\) is independent of \(u\).
For fixed \(z,a,y\), the map \(u\mapsto G(z,a,y,u)\) is then a
contraction of the closed ball of radius \(d_0/2\) centered at
\(\omega_P\) into itself. For real data and real parameters,
iteration from \(\omega_P\) stays on the real slice. Its limit is
the unique fixed point. Cauchy estimates
in \(z,a\) at fixed \(u,y\) give the required mixed derivatives of
\(G\). The real implicit function theorem now gives the asserted
differentiability of \(u_*\).

Let \(\zeta\) denote \(z\) or any component of \(a\).  Differentiate
the fixed point identity on the ambient open set, evaluating the
derivatives of \(G\) at \((z,a,y,u_*)\).  At fixed \(u\) the direct
\(\dd_{\bar\zeta}\) derivative of \(G\) is zero.  The chain rule gives
the identity
\[
 (\Id-G_u)\dd_{\bar\zeta}u_*
     =G_{\bar u}\,\overline{\dd_\zeta u_*}
\]
on the open parameter domain. For a real-linear operator \(T\) the
complex-linear part \(w\mapsto(Tw-\ii T(\ii w))/2\) has norm at
most \(\|T\|\). Hence \(\|G_u\|<1/2\). At points with
\(u_*\in\mathcal D\), \eqref{eq:counter-A2} gives \(G_{\bar u}=0\), so
\(\dd_{\bar\zeta}u_*=0\).  At those same points we may apply
\eqref{eq:counter-A1}.  The fixed point identity eliminates the
counterterm everywhere, whereas the conjugacy assertion requires
the weak condition.
\end{proof}

This is a pointwise statement about complex linearity.  To deduce
holomorphy on an open complex slice by the Cauchy--Riemann equations,
one must verify the requisite differential identities at every point
of that slice.

\begin{corollary}\label{cor:scaled}
Fix the domains, \(\kappa,\delta_0\) and the other data of
Corollary~\ref{cor:implicit}. Make the holomorphic substitution
\[
 z=s^\sigma Z_s(h),\qquad a=a_s(h),\qquad \sigma>0,\quad s\downarrow0
\]
on the complex unit ball in \(h\in\CC^{r_h}\), independently
of \(y\), for some fixed \(r_h\ge1\). Suppose the \(Z_s\) are
uniformly bounded and \(a_s(h)\in\mathcal A\). For all sufficiently
small \(s\) the substituted amplitude belongs to \(\mathbb D_\rho\).
Denote the resulting \(\omega_P\) by \(P_s\) and
use \(u_*\) also for the resulting solution.  On the ball of radius
\(1/2\), using real coordinates for \(h\),
\[
 \sup|\dd_h^\beta\dd_y^\eta(u_*-P_s)|
      \le C s^{\sigma M},
 \qquad |\eta|\le1,\quad |\beta|+|\eta|\le p_* .
\]
Here \(C\) is independent of \(s\), and can depend on the fixed
divisor threshold and the uniform bound for \(Z_s\). If \(x=x_s+s h\)
with \(x_s\) independent of \(y\), the corresponding bound for
\(x\)-derivatives is \(Cs^{\sigma M-|\beta|}\).
\end{corollary}

\begin{proof}
After the substitution write \(G=P_s+R_s\), keeping \(u\)
independent. On the unit ball, \(R_s\) and all the allowed \(v,y\)
derivatives are \(O(s^{\sigma M})\). Apply the Cauchy estimate to
these composite functions of \(h\) on the unit ball. On the half
ball their derivatives of each fixed order in \(h\) have the same
bound. The analogous derivatives of \(P_s\) are uniformly bounded.
This argument takes place before substituting the implicit solution.
It needs no uniform separation of \(a_s(h)\) from the boundary of
the parameter domain.

For fixed \(y\) the solution is \(C^{p_*}\) in \(h\).  The identity
\[
 \dd_y u_*=(\Id-D_{\RR,u}G)^{-1}\dd_y G
\]
with the right side evaluated at \(u_*\) gives the mixed derivatives
with up to \(p_*-1\) differentiations in \(h\). The extra frequency
derivative is needed for the factor \(D_{\RR,u}G\). Put
\(W_s=u_*-P_s\). The zeroth order bound follows by substitution
into \(W_s=R_s(h,y,P_s+W_s)\). For any allowed derivative
\(\dd^\alpha\) of positive order the differentiated equation is
\[
 (\Id-D_{\RR,u}R_s)\dd^\alpha W_s
   = (D_{\RR,u}R_s)\dd^\alpha P_s+\mathcal R_\alpha .
\]
Every term of \(\mathcal R_\alpha\) contains a derivative of
\(R_s\) multiplied by a product of derivatives of \(P_s,W_s\)
of strictly lower order, possibly an empty product. The inverse on
the left has norm at most two. Induction on \(|\alpha|\) proves the
claim.  Each change from an \(h\)-derivative to an \(x\)-derivative
costs \(s^{-1}\).  To retain \(p_*\) derivatives in \(h\) together
with one in \(y\), one can start the construction with one further
frequency derivative.
\end{proof}

\section{Arithmetic comparison by one-dimensional continuation}
\label{sec:comparison}

The frequency image of an interval may lie in a proper subspace
that varies with the interval. We first compare each integer linear
form with its size on that subspace. This comparison costs a power
of the lattice norm for each coordinate direction. Passing from one
box to the next uses only equality of subspaces, so the number of
boxes plays no role in the final exponent.

\paragraph{Quantities associated with one box.}
We use Lebesgue measure $|\cdot|_k$ in dimension $k$, the Euclidean
norm $|\cdot|$ in the target, and the lattice norm $|n|_1$ of
Section~\ref{sec:intro}. Let $P=(e_1,\ldots,e_L)$ be a real invertible
matrix. For a center $w_c\in\RR^L$ and half-side $R>0$ write
\[
 \Phi(t)=w_c+Pt,\qquad Q=\Phi([-R,R]^L),\qquad
 \mu(A)=\frac{|A|_L}{|Q|_L}\quad(A\subset Q).
\]
Here and below sets whose measures occur are Lebesgue measurable.
For a compact $E\subset Q$ of positive measure and a continuous
$F:Q\to\RR^D$ nonzero on $E$, put
\[
 \rho_L=2^{-L},\qquad
 V_Q=\Span_{\RR}F(E).
\]
Let $\xi,\upsilon$ be independent and uniform on $[-R,R]^L$.
Starting at $X=\Phi(\xi)$ and ending at $Y=\Phi(\upsilon)$,
replace the coordinates in order, so that
\[
 Z_0=X,\qquad
 Z_i=\Phi(\upsilon_1,\ldots,\upsilon_i,\xi_{i+1},\ldots,\xi_L)
 \quad(1\le i\le L),\qquad Z_L=Y .
\]
Every $Z_i$ has law $\mu$. We shall compare the values of a
linear form at consecutive vertices of this path.
\begin{theorem}[Comparison on overlapping good sets]\label{thm:comparison}
Fix integers $1\le L\le D$, put $r=\max(1,D-1)$ and fix
$\gamma_*,\tau_0>0$. Let $P=(e_1,\ldots,e_L)$ be an invertible real
matrix. For $j=1,2,\ldots$ let
\[
 Q_j=w_j+P[-R_j,R_j]^L,\qquad R_j>0,\qquad E_j\subset Q_j
\]
with $E_j$ compact and $|E_j\cap E_{j+1}|_L>0$.
Let $F_j:Q_j\to\RR^D$ be continuous, nonzero on $E_j$, with
$F_j=F_{j+1}$ on $E_j\cap E_{j+1}$. Assume
\[
 \sup_{x\in E_j}|F_j(x)-\alpha_*|\longrightarrow0,\qquad
                 \alpha_*\in\DC(\gamma_*,\tau_0).
\]
For each $j\ge1$, $1\le i\le L$ and each choice of the other coordinates
$t_k\in[-R_j,R_j]$, write
\[
 x(t)=w_j+\sum_{k\ne i}t_ke_k+te_i,\qquad
 S=\{t\in[-R_j,R_j]:x(t)\in E_j\},\qquad g(t)=F_j(x(t)).
\]
Measure lengths in the coordinate $t$. Whenever $S$ is nonempty, assume $|S|_1>R_j$ and
$g\in C^r([-R_j,R_j],\RR^D)$. On that line assume there is a single holomorphic
map into $\CC^D$ on the whole open set
\[
 \Gamma(S)=\{t+\ii y:0<y<2R_j,\ \dist(t,S)<100y\}.
\]
Writing $f$ for this map, assume for each $0\le k\le r$ that
$\sup_{\Gamma(S)}|f^{(k)}|<\infty$ and that
$f^{(k)}(z)\to g^{(k)}(t_0)$ as $z\to t_0$ within $\Gamma(S)$,
for every $t_0\in S$. The bounds may depend on the line
and the box. Fix $\sigma>Dr$ and put $\tau_1=\tau_0+L\sigma$.

All $V_{Q_j}$ coincide with a subspace $V$ containing $\alpha_*$.
Let $\pi_V$ be orthogonal projection onto $V$. For every $j$ and
almost every $x\in E_j$ there is a number $c_j(x)>0$ such that,
simultaneously for every $0\ne n\in\ZZ^D$,
\begin{equation}
 |n\cdot F_j(x)|\ge c_j(x)|n|_1^{-L\sigma}|\pi_V n|
 \ge\frac{\gamma_*c_j(x)}{|\alpha_*|}|n|_1^{-\tau_1}.
 \tag{B1}\label{eq:B-relative}
\end{equation}
In particular $F_j(x)\in\DC_{\tau_1}$ almost everywhere on $E_j$.

For each fixed box and $0<\eps<1$ one can choose a compact
$C\subset E_j$ with $|C|_L>(1-\eps)|E_j|_L$ and a single
$c_j>0$ for all $x\in C$ in \eqref{eq:B-relative}.
\end{theorem}

\subsection{Boundary uniqueness and propagation}

Fix a nonempty section $S$ and put $R=R_j$. The open triangles
with vertices in $S$ whose union defines $\Gamma(S)$ all contain
$\ii R$. In particular $\Gamma(S)$ is connected, even when $S$
has empty interior.

\begin{lemma}[Boundary uniqueness on a union of cones]\label{lem:boundary}
If a bounded holomorphic scalar function $h$ on $\Gamma(S)$ has
continuous boundary value zero on a subset of $S$ of positive length,
then $h$ is identically zero.
\end{lemma}
\begin{proof}
Choose a compact subset of the zero set of positive length and a
density point $x$ belonging to it. Let $Z$ denote its intersection
with $[x-\rho,x+\rho]$, where $\rho$ is small enough that
$|Z|\ge\rho$ and $100\rho<2R$. On
$\mathcal O=\Gamma(S)\cap B(x,100\rho)$ put
\[
 p(t+\ii y)=\frac1\pi\int_Z\frac{y\,da}{(t-a)^2+y^2},
       \qquad B=\frac{p-1/20}{1-1/20}.
\]
The function $p$ is harmonic and $0\le p\le1$ by integration over
the entire real line. On a lateral boundary of the cone union at
positive height, $\dist(t,Z)\ge100y$. Integrating over
$|t-a|\ge100y$ gives $p\le 2/(100\pi)$. On the circular boundary,
$|t+\ii y-a|\ge99\rho$ and $y\le|t+\ii y-a|$, so
$p\le 2/(99\pi)$. At a point of the real boundary outside the
compact set $Z$ the limit of $p$ is zero. Since $100\rho<2R$,
the upper edge of the triangles does not meet $\overline{\mathcal O}$.
These estimates give $\limsup B\le0$ on the whole boundary outside $Z$.

Fix $M>\sup|h|$ and $0<m<M$. The subharmonic function
$\log(|h|/M)-B\log(m/M)$ is bounded above on $\mathcal O$. At
boundary points outside $Z$ its upper limit is at most zero by the
preceding inequalities and the sign of $\log(m/M)$. On $Z$ the
first term tends to $-\infty$ and the second is bounded. A positive
supremum would therefore be attained at an interior point of the
bounded open set $\mathcal O$. The subharmonic maximum principle
would force a positive constant on the component containing that
point, contradicting the boundary bounds. This argument requires
no regularity of the boundary. Thus $|h|\le M(m/M)^B$.
At $x+\ii\rho$ one has $p\ge |Z|/(2\pi\rho)\ge1/(2\pi)$.
Hence $B>0$ in a neighborhood of this point. Sending
$m$ to zero gives an open set of zeros, and connectedness finishes
the proof.
\end{proof}

\begin{lemma}[Propagation of polynomial identities]\label{lem:propagation}
Let $E_j$ be compact subsets of boxes $Q_j$ in $\RR^L$ with
$|E_j\cap E_{j+1}|>0$, and let continuous maps $G_j:E_j\to\RR^m$
agree on these intersections. In each box suppose every nonempty
coordinate section of $E_j$ occupies strictly more than half its
interval. For a fixed polynomial $\mathcal P$ in the ambient variables
$(x,v)\in\RR^L\times\RR^m$, assume that on every such section
the zeros of $\mathcal P(x,G_j(x))$ either have length zero or fill the section.
If this identity holds on a set of positive measure in one $E_j$,
it holds at every point of every $E_j$.
\end{lemma}

\begin{proof}
In one box pull the good set $E$ and its zero set $Z\subset E$
back to the affine coordinates of the box. This changes all
volumes by the same constant factor. Keep the notation $E,Z$
for these preimages.
For a Borel set $A\subset E$ write
\[
 A_i(x)=\{t:(x_1,\ldots,x_{i-1},t,x_{i+1},\ldots,x_L)\in A\}.
\]
The section lengths are Borel functions of $x$ by integration of
the indicator function. Starting with $A^0=Z$, put
\[
 A^i=\{x\in A^{i-1}:|E_i(x)\setminus (A^{i-1})_i(x)|=0\},
                       \qquad 1\le i\le L .
\]
Each $A^i$ has full measure in $Z$. Indeed, if $A^{i-1}$ does, then
on almost every $i$-line its section agrees with that of $Z$ up to
a null set. Sections of $Z$ of positive length fill the good section,
and the others contribute zero measure by Fubini. This proves the
assertion by induction, without discarding exceptional coordinate
lines from $E$.

If $|Z|>0$, take $x\in A^L$ and suppose $y\in E\setminus Z$.
For $i=L,\ldots,1$ replace coordinate $i$ of both points by the
same number. The choices keeping the first point in $A^{i-1}$ occupy
more than half the interval since it currently lies in $A^i$.
The second point lies on a line with a nonzero value. By hypothesis
the zero set on this line has length zero. Thus the choices keeping
the second point in $E\setminus Z$ also occupy more than half. These sets
intersect. After $L$ steps the two points coincide, a contradiction.
Thus $Z=E$. Apply this conclusion along consecutive intersections
in either direction.
\end{proof}

For $G_j=F_j$ the hypothesis on the zeros holds for every polynomial.
Indeed, extending the polynomial with its coefficients unchanged,
$\mathcal P(x(z),f(z))$ is bounded and holomorphic on the cone, where $x(z)$
is the affine line in ambient coordinates. Lemma~\ref{lem:boundary}
gives the assertion. We will use linear forms in the proof of the
theorem and general polynomials in Section~\ref{sec:exactdrift}.

The conclusion uses strict inequality in the hypothesis on section
lengths. Section~\ref{sec:B-limits} gives a counterexample at equality
both to propagation and to the Diophantine conclusion itself.

\subsection{Comparison on one line}\label{sec:B-line}

Fix a line as in Theorem~\ref{thm:comparison}, with $S\ne\varnothing$.
Let $V_S=\Span_{\RR}g(S)$ and $q=\dim V_S$, so $1\le q\le D$.
Choose a coordinate projection $T:\CC^D\to\CC^q$ that induces an
isomorphism $V_S\to\RR^q$. The components of $Tf$ are linearly independent
over $\CC$ since any relation would give two real relations on
$Tg(S)$ by taking boundary values and separating real and imaginary
parts. This set spans $\RR^q$.

\paragraph{The span of the derivatives at the boundary.}
The Wronskian of these $q$ functions is not identically zero. To see
this, choose an interior point as the origin of a local coordinate
$\zeta$. The germs there are independent by connectedness and the
identity theorem. Successive elimination of the lowest nonzero
coefficient by constant row operations gives a basis
\[
 h_i(\zeta)=c_i\zeta^{n_i}+O(\zeta^{n_i+1}),\qquad
 c_i\ne0,\quad 0\le n_1<\cdots<n_q.
\]
For $0\le j<q$, factor $\zeta^{n_i-j}$ out of $h_i^{(j)}$ on a
punctured disc. The factor that remains is
$c_i(n_i)_j+O(\zeta)$, where the falling factorial $(n_i)_j$
is zero for $j>n_i$. The leading coefficient of the determinant
at degree $\sum_i n_i-q(q-1)/2$ is therefore
\[
 \left(\prod_{i=1}^{q}c_i\right)
 \det[(n_i)_j]_{1\le i\le q,\,0\le j<q}
   =\left(\prod_{i=1}^{q}c_i\right)\prod_{i<k}(n_k-n_i)\ne0.
\]
The determinant identity follows since the falling factorials are
monic polynomials of successive degrees. The row operations change
the Wronskian only by a nonzero constant factor.

The Wronskian is bounded and has continuous boundary values on $S$,
as all derivatives in it have order at most $q-1\le r$.
Lemma~\ref{lem:boundary} shows that its boundary value is nonzero
almost everywhere on $S$. Conversely, each real linear form
annihilating $V_S$ vanishes on $g(S)$. Applied to $f$, it vanishes
throughout the cone by the same lemma, since $|S|>0$. Differentiating
in the cone and taking boundary values shows that the derivatives
belong to $V_S$. We conclude that
\begin{equation}
 \Span_{\RR}\{g(t),g'(t),\ldots,g^{(q-1)}(t)\}=V_S
             \quad\text{for a.e. }t\in S .
 \tag{B2}\label{eq:B-jets}
\end{equation}

For instance, on a fixed interval the curve $g(t)=(1,t^M)$ has
Wronskian $Mt^{M-1}$. For $M>1$ its first derivative detects the
second direction at every $t\ne0$, however large $M$ may be. On
intervals approaching zero the resulting lower bound can decay
rapidly. In the argument below we first work on compact subsets
of the set in \eqref{eq:B-jets}. We need no estimate uniform in the order of
contact at an exceptional point.

\paragraph{Relative estimates for integer linear forms.}
For $v,w\in\RR^D$ write $v\succeq_\sigma w$ when there exists
$c>0$ such that
\[
 |n\cdot v|\ge c|n|_1^{-\sigma}|n\cdot w|
               \qquad(0\ne n\in\ZZ^D).
\]
The constant may depend on both vectors. Restricting $c$ to the
reciprocals of positive integers shows that this relation is a
countable union of closed sets. Composition of comparisons adds
the exponents and multiplies the constants.

For a.e.\ $t\in S$ we claim that
\begin{equation}
 g(t)\succeq_\sigma g(t')\quad\text{for every }t'\in S.
 \tag{B3}\label{eq:B-line}
\end{equation}
In fact the same constant will work simultaneously for all $t'\in S$.
Let $\pi_S$ be orthogonal projection onto $V_S$. We will show that,
outside a single null subset of $S$, one has
\[
   |n\cdot g(t)|\ge c(t)|n|_1^{-\sigma}|\pi_S n|
   \qquad (0\ne n\in\ZZ^D)
\]
for some $c(t)>0$. This implies \eqref{eq:B-line} since
$\max_{t'\in S}|n\cdot g(t')|\le \|g\|_\infty|\pi_S n|$.
Thus an arbitrarily small nonzero projection is harmless.

For $t$ in the whole real interval put
\[
 \mu_S(t)=\min_{\substack{a\in V_S\\|a|=1}}\ 
               \max_{0\le i<q}|a\cdot g^{(i)}(t)|,\qquad
 K_m=S\cap\{\mu_S\ge 1/m\}\quad(m\ge1).
\]
The function $\mu_S$ is continuous by compactness of the unit sphere.
By \eqref{eq:B-jets} the increasing compact sets $K_m$ cover $S$ up to a null set.
Fix $m$. Partition the interval into finitely many subintervals on
each of which the oscillation of every $g^{(i)}$, $0\le i<q$, is less
than $1/(2m)$. In any subinterval meeting $K_m$, for each unit
$a\in V_S$ we may choose $i$ with
$|a\cdot g^{(i)}|\ge1/m$ at one point of $K_m$ in the subinterval.
The same derivative is bounded below in absolute value by $1/(2m)$
throughout the subinterval, including all gaps of $S$. The choice of
$i$ may depend on the subinterval and on $a$.

Consequently for every unit $a\in V_S$ we have
\[
 |\{t\in K_m:|a\cdot g(t)|<\delta\}|\le C_m\delta^{1/r}.
\]
Indeed, take first $0<\delta<1/(2m)$. A subinterval with $i=0$
contributes nothing. If $i\ge1$ and the sublevel set there has
length $\ell>0$, select $i+1$ points in it at pairwise distances
at least $\ell/(3i)$. Removing an interval of radius $\ell/(3i)$
after each choice removes at most $2\ell/3$ in the first $i$ steps.
The coefficient of degree $i$ in the polynomial of degree at most $i$
interpolating $a\cdot g$ at these points is bounded in modulus by
$(i+1)\delta(3i/\ell)^i$. Applying Rolle's theorem $i$ times to
the interpolation error identifies the coefficient of degree $i$
with the $i$th derivative of $a\cdot g$ at an intermediate point
divided by $i!$. Hence
\[
 \frac{1}{2m\,i!}\le(i+1)\delta(3i/\ell)^i .
\]
This gives $\ell\le C_{m,i}\delta^{1/i}\le C_{m,i}\delta^{1/r}$.
Summation over the partition and enlargement of the constant for
larger $\delta$ prove the asserted bound.

For $\pi_S n\ne0$ take $a=\pi_S n/|\pi_S n|$ and
$\delta=|n|_1^{-\sigma}$. On $K_m$ we have
$n\cdot g(t)=|\pi_S n|\,a\cdot g(t)$. The measures of the exceptional
sets are summable, since
$\sum_{N\ge1}N^{D-1-\sigma/r}<\infty$. By the Borel--Cantelli lemma
almost every $t\in K_m$ has only finitely many exceptions. An exact
zero with $\pi_S n\ne0$ would make every positive integer multiple
exceptional. Thus we can absorb the finitely many exceptions by
decreasing $c(t)$ from one to a positive value. Vectors with
$\pi_S n=0$ impose no condition. Taking the countable union over $m$
proves \eqref{eq:B-line}.

\subsection{From one box to a common subspace}\label{sec:B-span}

Fix $j$ and use $Q=Q_j$, $E=E_j$, $F=F_j$. Return to the random
points $X,Y$ and the intermediate points $Z_i$ defined before the
theorem. We first count paths, then compare the values along them.
For each fixed starting point $X=x\in E$, whenever all vertices
through $Z_{i-1}$ are in $E$, the next coordinate is independent
of the preceding choices and its good section occupies more than
half the interval. Thus the probability over $Y$ that every vertex
belongs to $E$ is at least $\rho_L=2^{-L}$. This follows by
successively integrating the independent coordinates of $\upsilon$.
The determinant of $P$ cancels in every volume fraction.

Consider separately the comparison at each step, under the original
product law of $(X,Y)$. The exceptional event
\[
 B_i=\{Z_{i-1},Z_i\in E,\quad F(Z_{i-1})\not\succeq_\sigma F(Z_i)\}
\]
is Borel by the countable description of $\succeq_\sigma$. For fixed
values of the $L-1$ shared box coordinates,
$\xi_i$ and $\upsilon_i$ are independent uniform coordinates. If the section is
nonempty, \eqref{eq:B-line} gives measure zero for the exceptional pairs on that
section. Thus $\Pr(B_i)=0$ by Fubini. This argument makes no assertion
of independence conditional on all preceding vertices lying in $E$.
Only the comparison relation is integrated, so we need no measurable
choice of the subspaces or constants from the line estimates.

By Fubini applied to the finite union of the $B_i$, for almost every
$x\in E$ there is a measurable set $A_x\subset E$ of endpoints with
$|A_x|\ge2^{-L}|Q|$ such that
\[
 F(x)\succeq_{L\sigma}F(y)\qquad(y\in A_x).
\]
Indeed, along each such path the exponents add. The constant in
this comparison can still depend on $y$. Fix this $x$ and put
\[
 W_x=\{v\in\RR^D:F(x)\succeq_{L\sigma}v\}.
\]
The defining bound is
$|n\cdot v|\le C_v|n|_1^{L\sigma}|n\cdot F(x)|$ for all
$0\ne n\in\ZZ^D$. The triangle inequality gives linearity of $W_x$,
and finite dimensionality gives closedness.

To identify the subspace on which to compare linear forms, let
$V_i=\Span_{\RR} F_i(E_i)$. The image of every measurable subset of
positive measure in $E_i$ spans $V_i$. Otherwise a linear functional
would vanish on the image of that subset without vanishing on all
of $F_i(E_i)$, contrary to the conclusion of
Lemma~\ref{lem:propagation} for a single box. The common image of $E_i\cap E_{i+1}$
therefore spans both $V_i$ and $V_{i+1}$. All these spaces coincide
with a single subspace $V$. For any choice $x_i\in E_i$ the vectors
$F_i(x_i)$ belong to $V$ and converge to $\alpha_*$. Since a
finite-dimensional subspace is closed, $\alpha_*\in V$.
Since $F(A_x)$ spans $V$, we have $V\subset W_x$.

Choose a basis $v_1,\ldots,v_q$ of $V$ from $F(A_x)$. With $\pi_V$
the orthogonal projection onto $V$, set
\[
 \eta_x=\min_{\substack{a\in V\\|a|=1}}\max_i |a\cdot v_i|>0 .
\]
For every $0\ne n\in\ZZ^D$ we then have
\[
 \eta_x|\pi_V n|\le\max_i|n\cdot v_i|
   \le\left(\max_i C_{v_i}\right)|n|_1^{L\sigma}|n\cdot F(x)|.
\]
The first bound follows by testing the minimum with the unit
vector $\pi_V n/|\pi_V n|$ when $\pi_V n\ne0$. The second uses
only the finitely many endpoint comparisons. Hence the first
inequality of \eqref{eq:B-relative} holds with
$c_j(x)=\eta_x/\max_i C_{v_i}$. For the second use
\[
 \gamma_*|n|_1^{-\tau_0}\le |n\cdot\alpha_*|
 =|(\pi_V n)\cdot\alpha_*|\le|\pi_V n|\,|\alpha_*| .
\]
In particular, $\pi_V n\ne0$ for each nonzero
integer $n$, even though the projection onto an individual
line's span may vanish. Only the $L$ comparisons inside the chosen
box cost powers of the index.

\subsection{The uniform Diophantine constant}\label{sec:B-quant}

To see first why some uniform constant exists, for $m\ge1$ take
the closed subset of $E$ on which the first inequality of
\eqref{eq:B-relative} holds for all nonzero $n$ with $c_j(x)=1/m$.
These compact sets increase to a set of full measure. Continuity
of measure from below gives a suitable $m$ for any prescribed
$\eps\in(0,1)$. This completes the proof of
Theorem~\ref{thm:comparison}. \hfill$\square$
\subsection{Limits of the comparison estimates}\label{sec:B-limits}

\paragraph{Counterexample 1. A section of exactly half the length.}
Replacing $|S|_1>R_j$ by $|S|_1\ge R_j$ can invalidate the conclusion
even for a positive-measure part of a single box. Take $L=D=2$,
$r=1$, use the standard basis and set
\[
 Q_1=[-1,1]^2,\qquad E_1=[-1,0]^2\cup[0,1]^2,\qquad
 Q_j=E_j=[1-2^{-j},1]^2\quad(j\ge2).
\]
Write $t_+=\max(t,0)$ and restrict the same $C^1$ map
\[
 F(x,y)=(1,\sqrt2\,x_+^2 y_+^2)
\]
to each box. In $E_1$ the horizontal section at $y>0$ is $[0,1]$.
On it the value and the first derivative come from the polynomial
$(1,\sqrt2\,y^2 x^2)$, including at $x=0$. For $y<0$ the section
is $[-1,0]$ and the map is constant. At $y=0$ it is constant on
the entire interval. The same verification holds vertically.
All later boxes lie in the positive quadrant. Each required
polynomial extends holomorphically with bounded derivative on
its bounded cone. The overlaps have positive area and the maps
converge uniformly on the shrinking boxes to $(1,\sqrt2)$. For
$(u,v)\in\ZZ^2\setminus\{0\}$,
\[
 |u+\sqrt2 v|=\frac{|u^2-2v^2|}{|u-\sqrt2 v|}
      \ge\frac{1}{\sqrt2(|u|+|v|)} .
\]
Thus the limit satisfies $\DC(1/\sqrt2,1)$. Yet $(0,1)\cdot F=0$
on the entire negative square and is positive in the interior of
the positive square. This violates both the propagation conclusion
and the almost-everywhere Diophantine conclusion under the weakened
length assumption.

\paragraph{Counterexample 2. Uniform upper bounds on fixed boxes.}
We now keep the strict length condition and vary the map. Set
$L=1$, $D=2$, $\sigma=3$, $\tau_0=1$, so $\tau_1=4$. For
$\delta=1/128$ and $a_j=256/(255+j)$ let
\[
 E_j=Q_j=[1-a_j,1-(1-\delta)a_j].
\]
The overlap length is $a_{j+1}-(1-\delta)a_j>0$, since
$a_{j+1}/a_j\ge256/257>1-\delta$. Its ratio to either interval
length tends to one. These boxes are fixed in the entire example.

Take the sequence $(1+\sqrt2)^k=p+q\sqrt2$ with $k\ge2$. Then
$p,q$ are positive integers, $q\to\infty$ and $p^2-2q^2=\pm1$.
For each such pair let $m=\lfloor\log_2 q\rfloor$ and restrict
one polynomial map to every box,
\[
 F^{(q)}(t)=\left(1,\frac pq+
              \left(\sqrt2-\frac pq\right)t^m\right).
\]
Here $|\sqrt2-p/q|\le q^{-2}$. In the original, uncentered
coordinate every point of a cone lies within $101\delta a_j$
of its interval, since $2R_j=\delta a_j$. Thus $|z|\le1+101\delta<2$.
As $2^m\le q$, for any fixed positive order $k'$ the corresponding
derivative has norm at most $m^{k'}/q$ there. The values and all
fixed orders of derivatives consequently have uniform upper
bounds independent of $j,q$. For $t\in Q_j$ we have
\[
 |F^{(q)}(t)-(1,\sqrt2)|
    \le q^{-2}|1-t^m|\le mq^{-2}a_j ,
\]
giving even a common rate of convergence to the same Diophantine
limit. On the fixed first box $Q_1=[0,\delta]$, however, the index
$n=(-p,q)$ satisfies
\[
 |n\cdot F^{(q)}(t)|\le q^{-1}\delta^m\le 128q^{-8},
 \qquad
 \sup_{t\in Q_1}|n|_1^4|n\cdot F^{(q)}(t)|
            \le128(3q)^4 q^{-8}\longrightarrow0 .
\]
We used $2^m>q/2$, $\delta=2^{-7}$ and $p+q\le3q$.
Thus even for fixed $\eps\in(0,1)$ these data give no positive
map-independent lower bound for the common Diophantine constant
on a compact subset of $E_1$ of relative measure greater than $1-\eps$.

\begin{remark}[One fixed map at different scales]
Even a linear curve need not admit one positive constant for all
boxes. Take $F(t)=(1,t)$, and choose reduced fractions $p_k/q_k$
converging to $\sqrt2$ with $q_k\to\infty$. Let $Q_{2k-1}$ be the
interval $I_k$ of radius $e^{-q_k}$ centered at $p_k/q_k$ and
$Q_{2k}$ the convex hull of $I_k\cup I_{k+1}$. Set $E_j=Q_j$ and
$F_j=F|_{Q_j}$. The hypotheses hold with limit $(1,\sqrt2)$.
Throughout $I_k$ the linear form with index $(-p_k,q_k)$ has
modulus at most $q_ke^{-q_k}$. For any fixed finite exponent this
rules out a common positive lower bound even at a single chosen point
of each odd box.
\end{remark}

\clearpage
\phantomsection

\end{document}